\documentclass[11pt]{article}
\usepackage{amssymb,amsmath}
\usepackage{bm}

\allowdisplaybreaks[4]
\def\E{\begin {document}}
\usepackage{amssymb}
\usepackage{mathrsfs}
\usepackage{amssymb,amsmath, amsthm, bm}

\newcommand{\cE}{\mathcal E}
\newcommand{\cB}{\mathcal B}
\newcommand{\cK}{\mathcal K}

\newcommand{\dd}{\,d}
\newcommand{\R}{\mathbb R}

\usepackage{cite}
\usepackage[unicode=true,hypertexnames=false]{hyperref}
\hypersetup{colorlinks=true,linkcolor=black,citecolor=blue,urlcolor=blue,
  pdftitle={Implosion for the compressible Euler equations with uniformly bounded  entropy}}
\begin{document}
	
	\title{\bf Implosion for the compressible Euler equations with uniformly bounded  entropy}

	\author{Jinkai Li \thanks{School of Mathematical Sciences,
			South China Normal University, Guangzhou 510631, China. E-mail: jklimath@m.scnu.edu.cn} and  \quad Yuxin Zhai\thanks {Corresponding author. School of Mathematical Sciences,
			South China Normal University, Guangzhou 510631, China. E-mail: 2025010159@m.scnu.edu.cn}
	}
	
	\date{}
	\maketitle
	\newtheorem{theorem}{Theorem}[section]
	\newtheorem{definition}{Definition}[section]
	\newtheorem{lemma}{Lemma}[section]
	\newtheorem{proposition}{Proposition}[section]
	\newtheorem{corollary}{Corollary}[section]
	\newtheorem{remark}{Remark}[section]
	\renewcommand{\theequation}{\thesection.\arabic{equation}}
	\catcode`@=11 \@addtoreset{equation}{section} \catcode`@=12
	
		{ \noindent \bf Abstract}\ \
	
{\small In this paper, we study the finite-time implosion for the full compressible Euler equations in two and three dimensions. It is proven that the implosion constructed in \cite{MRRSII} persists under suitable small, nonconstant entropy perturbations. Smooth and spherically symmetric initial data of finite-energy with pointwise positive density and temperature and nonconstant entropy is constructed such that, under the evolution of the system, the density and temperature blow up at the origin in finite time and the $L^\infty$ norm of the velocity tends to infinity when approaching the blow-up time, while the entropy keeps uniformly bounded. The blow-up behavior is asymptotically described by the isentropic self-similar Euler profile.

	}~\\

	{\noindent {\textbf{ Mathematics Subject Classification:}}}\ \  {35B44; 35Q35; 76N10}~\\

	{\noindent  {\textbf{Keywords:}}}\ \ {\small Non-isentropic compressible Euler equations, finite-time implosion, self-similar profiles, far-field vacuum, bounded entropy}~\\
	\section{Introduction}
	\subsection{ Setting of the problem.}
	
	Consider the non-isentropic compressible Euler equations
	\begin{equation}\label{Euler origin equation}
		\begin{cases}
			\partial_t \rho + \nabla \cdot (\rho u) = 0, \\[2pt]
			\rho (\partial_t u + u \cdot \nabla u) + \nabla p = 0, \\[2pt]
			C_v \rho (\partial_t \theta + u \cdot \nabla \theta) + p \nabla \cdot u = 0, \\[2pt]
			p = R \rho \theta, \\[2pt]
			(\rho, u, \theta)|_{t=0} = (\rho_0, u_0, \theta_0),
		\end{cases}
	\end{equation}
in $\mathbb R^d\times(0,\infty)$, with $d=2,3$, where \(\rho\), \(u\), \(\theta\), and \(p\) denote the density, velocity, absolute temperature, and pressure, respectively. The constants \(C_v > 0\) and \(R > 0\) satisfy
	\[
	R = (\gamma - 1) C_v, \qquad \gamma > 1.
	\]
	The specific entropy is given by
	\begin{equation}\label{entropy definition}
		S = C_v (\log \theta - (\gamma - 1) \log \rho) + S_0,
	\end{equation}
	where \(S_0\) is a fixed reference constant. For smooth solutions with positive density and temperature, the temperature equation is equivalently written as
	\begin{equation}\label{entropy transport}
		\partial_t S + u \cdot \nabla S = 0.
	\end{equation}

	In this paper, the density and temperature are pointwise positive but tend to zero at spatial infinity, that is
	\begin{equation}\label{far field vacuum}
		\lim_{|x| \to \infty} \rho(t, x) = 0, \qquad \lim_{|x| \to \infty} \theta(t, x) = 0.
	\end{equation}
The aim of this paper is to construct smooth and spherically symmetric initial data of finite-energy with nonconstant entropy whose solutions develop finite-time implosion. The density and temperature blow
up at the center but the
entropy remains bounded.
	\subsection{Singularity Formation in Compressible Fluids}
	
	For sufficiently smooth initial data bounded away from
	vacuum, the compressible Euler equations admit a unique
	local smooth solution \cite{Kato1975,MUK1986}.
	However, due to the nonlinear effects, local smooth
	solutions may not extend globally in time.
	Sideris \cite{Sideris1985} proved finite-time blow-up
	of smooth solutions to the three-dimensional compressible
	Euler equations under suitable conditions on the initial data,
	but did not characterize the structure of the singularity.
	
	Christodoulou \cite{Christodoulou2007} established shock formation, the corresponding theory for the classical compressible
	Euler equations was developed by Christodoulou and Miao
	\cite{ChristodoulouMiao2014}.
	Subsequent works \cite{LukSpeck2018, BSVPoint2023,BSVVorticity2023} studied shock formation and stability in the presence of vorticity and
	nonconstant entropy.
In these results, the density and velocity remain
bounded, while their first derivatives become unbounded.
Classical self-similar solutions describing
converging shock waves were studied by Guderley and
Sedov \cite{Guderley1942,Sedov1959}.
Jang, Liu, and Schrecker rigorously constructed
converging shock waves and studied their reflection
and continuation after collapse
\cite{JLSConverging2025,JLSReflection2025}.
These solutions contain shock discontinuities before
blow-up.
Jenssen and Tsikkou \cite{JT2023} also constructed
radially continuous solutions exhibiting finite-time
blow-up with positive pressure, which are isentropic
in the smooth region before blow-up.
	
Implosion is another type of finite-time singularity
formation for which the fluid variables themselves may become
unbounded. Merle, Rapha\"el, Rodnianski, and Szeftel
(MRRS) constructed smooth, spherically symmetric
isentropic Euler profiles at discrete similarity
speeds~\cite{MRRSI}. By combining these profiles with
far-field localization, spectral analysis, weighted
energy estimates, and finite-dimensional selection
of unstable modes, they obtained finite-time implosion
evolved from smooth and finite-energy initial data for the
compressible Euler and Navier--Stokes equations
in suitable parameter regimes~\cite{MRRSII}. The results obtained in \cite{MRRSI} was extended in several works.
Buckmaster, Cao-Labora, and G\'omez-Serrano constructed
smooth self-similar profiles in three dimensions for
all $\gamma>1$ and simplified the stability analysis,
including the viscous implosion in the diatomic case
\cite{BCG2025}.
Shao, Wei, Wang, and Zhang studied the degenerate
profiles and viscous implosion in the monatomic case
\cite{SWWZ2025}.
Nonradial implosion and vorticity blow-up have also
been studied in \cite{CGSS2025,CCSV2026}, respectively.
Related results for density-dependent viscosity
and capillarity were obtained in \cite{CLZ2026,HG2026},
where additional coefficients and higher-order terms
require separate estimates. For density-dependent viscosities of the form $\rho^\delta$,
	Chen, Liu, and Zhu \cite{CLZ2026} proved finite-time
	implosion for the three-dimensional compressible
	Navier--Stokes equations with sufficiently small $\delta>0$.
	On the other hand, Chen, Zhang, and Zhu
	\cite{CZZ2025,CZZ2026} established global regularity
	for spherically symmetric solutions with large initial
	data in the case $\delta\in(7-2\sqrt{10},1]$
	under suitable conditions on the adiabatic exponent $\gamma$.
	
	Recently, Chen, Shkoller, and Vicol ~\cite{CSV2026} constructed self-similar
	implosion solutions to the non-isentropic compressible Euler equations. In their construction, the
	pressure and temperature vanish and
	the entropy is unbounded at the origin. In contrast, in this paper, we construct
	non-isentropic implosion solutions with positive
	temperature at the origin and with nonconstant bounded
	entropy, of which the blow-up behavior is still described
	by an isentropic Euler profile.

	\subsection{Results}
	There are several important features of the singularity constructed in this paper.
	
	\medskip
	\noindent
\textit{1. Non-isentropic implosion.} For $d\in\{2,3\}$, we construct smooth, radial, finite-energy initial data for the full Euler equations, with positive density and temperature and bounded, nonconstant entropy. The solutions remain smooth for $t<T$ and form a singularity at $x=0$ at time $T$.

		\medskip
	\noindent
\textit{2. Blow-up rates.} As $t\uparrow T$, the density and temperature blow up at the origin, while $\|u(t)\|_{L^\infty}\to\infty$. Their rates are given in the theorem below.
	
	\medskip
	\noindent
\textit{3. Profile stability.} For a finite-codimensional family of initial data, the renormalized solution converges locally to the isentropic profile of \cite{MRRSI}, despite a small, nonconstant radial entropy perturbation.


	\subsection{Statement of the result}
	Set
	\[
	\ell = \frac{2}{\gamma - 1}, \qquad
	r^*(d, \ell) = \frac{d + \ell}{\ell + \sqrt{d}}, \qquad
	r_+(d, \ell) = 1 + \frac{d - 1}{(1 + \sqrt{\ell})^2},
	\]
	and
	\[
	r_{\text{eye}}(d, \ell) =
	\begin{cases}
		r^*(d, \ell), & 0 < \ell < d, \\
		r_+(d, \ell), & \ell > d.
	\end{cases}
	\]
	
	\begin{theorem}[Implosion for the non-isentropic
		Euler flow in two and three dimensions]\label{th1}
		For each $d\in\{2,3\}$, there exists a possibly
		empty countable exceptional set
		$\{\ell_n\}\subset(0,+\infty)$,
		whose only possible accumulation points
		are $0$, $d$, and $+\infty$,
		such that the following holds.
	 Assume
\begin{equation}\label{l range}
	\ell>0,\qquad \ell\neq d,\qquad
	\ell\notin\{\ell_n:n\in\mathbb N\}.
\end{equation}
		Then, there exists a discrete sequence of blow-up speeds
		\[
		1 < r_k < r_{\text{eye}}(d, \ell), \qquad \lim_{k \to \infty} r_k = r_{eye}(d, \ell).
		\]
	For every $k\ge1$, there exist smooth,
	spherically symmetric initial data,
	obtained by a suitable choice of finitely
	many unstable initial parameters,
		\[
		(\rho_0, u_0, \theta_0) \in \bigcap_{m \geq 0} H^m(\mathbb{R}^d; \mathbb{R}_+ \times \mathbb{R}^d \times \mathbb{R}_+),
		\]
		with a small nonconstant entropy perturbation
		\[
		\bar{S}_0(0) = 0, \qquad \bar{S}_0 \not\equiv 0,
		\]
		such that the corresponding solution blows up in finite time \( 0 < T < +\infty \) at the center of symmetry with
		\begin{equation}\label{th blow up rate }
			\begin{aligned}
				&\|u(t, \cdot)\|_{L^\infty} = \frac{c_{u_0}(1 + o_{t \to T}(1))}{(T - t)^{\frac{r_k - 1}{r_k}}},\\[2pt]
				&\|\rho(t, \cdot)\|_{L^\infty} = \frac{c_{\rho_0}(1 + o_{t \to T}(1))}{(T - t)^{\frac{\ell(r_k - 1)}{r_k}}},\\[2pt]
				&\|\theta(t, \cdot)\|_{L^\infty} = \frac{c_{\theta_0}(1 + o_{t \to T}(1))}{(T - t)^{\frac{2(r_k - 1)}{r_k}}},
			\end{aligned}
		\end{equation}
		for some constants depending only on \((r_k, d, \gamma)\),
		\[
		c_{\rho_0} > 0, \qquad c_{u_0} > 0, \qquad c_{\theta_0} > 0.
		\]
		More precisely, let
		\[
		T-t=\frac{2}{r}e^{-r\tau},
		\qquad
		Z=e^\tau x.
		\]
		The physical variables are recovered through
		\[
		\left\{
		\begin{aligned}
			\rho(t,x)
			&=(2R)^{-\frac{1}{\gamma-1}}
			e^{\ell(r-1)\tau}\rho_T^2(\tau,Z),\\[2mm]
			u(t,x)
			&=e^{(r-1)\tau}u_T(\tau,Z),\\[2mm]
			\theta(t,x)
			&=\frac{1}{2R}
			e^{2(r-1)\tau}\theta_T(\tau,Z),
		\end{aligned}
		\right.
		\]
		where
		\[
		u_T=\nabla_Z\Psi_T,
		\qquad
		u_P=\nabla_Z\Psi_P.
		\]
		Moreover,
		\[
		(\rho_T,u_T,\theta_T)(\tau,\cdot)
		\longrightarrow
		(\rho_P,u_P,\theta_P),
		\qquad \tau\to+\infty,
		\]
		locally in the self-similar variables, in the
		Sobolev topology established below.
	\end{theorem}
\subsection{Comments on the result}
\textit{1. Entropy and local decay.} We choose $S(0,0)=S_0$ but $S(0,\cdot)\not\equiv S_0$. Entropy transport gives
\[
S(t,0)=S_0,\qquad
\|S(t)-S_0\|_{L^\infty}=\|S(0)-S_0\|_{L^\infty}<\infty.
\]
Thus the entropy remains nonconstant and bounded. In self-similar variables, its perturbation decays near the origin, controlling the additional entropy forcing.

\medskip
\noindent
\textit{2. Nonlocal pressure and zeroth-order control.}
Unlike the isentropic case in \cite{MRRSII},
the pressure term in our velocity-potential equation
contains a radial integral:
\[
\mathcal P(\rho,\theta)(Z)
=\mathcal P(\rho,\theta)(0)
+\int_0^Z
\frac{\partial_s(\rho^2\theta)}{\rho^2}\,ds.
\]
This introduces additional zeroth-order terms
that cannot be controlled directly by the
first-order energy estimates.
We use local decay estimates, weighted Hardy inequalities,
and pointwise bounds in the exterior region
to control these terms.
This allows us to close the local and weighted
energy estimates without loss of derivatives.
\vspace{\baselineskip}

\noindent
\textit{3. Blow-up only at the origin.}
As $t\uparrow T$, the density and temperature blow up
at the origin. Although $u(t,0)=0$ by spherical symmetry,
the nonzero velocity profile implies that
\[
\|u(t,\cdot)\|_{L^\infty(B_\varepsilon(0))}
\longrightarrow+\infty,
\qquad t\uparrow T,
\]
for every $\varepsilon>0$.
On the other hand, the solution remains uniformly bounded
on every compact set away from the origin.
Thus, $x=0$ is the only blow-up point.
\vspace{\baselineskip}


\noindent
\textit{4. Behavior at infinity.}
As in \cite{MRRSII}, we modify the profile away from
the origin to obtain smooth initial data with finite energy.
The modified density and temperature remain positive
and tend to zero at infinity.
To preserve their positivity, we establish
the relative bounds
\[
\left\|\frac{\widetilde\rho}{\rho_D}\right\|_{L^\infty}
+
\left\|\frac{\widetilde\theta}{\theta_D}\right\|_{L^\infty}
\ll 1.
\]
These bounds also allow us to control the entropy
through
\[
S_T-S_0=C_v\left[
\log\left(1+\frac{\widetilde\theta}{\theta_D}\right)
-(p-1)\log\left(1+\frac{\widetilde\rho}{\rho_D}\right)
\right].
\]
We obtain the required bounds by combining
the exterior estimates with the weighted energy estimates,
and thus close the pointwise estimates.
\vspace{\baselineskip}

\noindent
\textit{5. Spherical symmetry and zero heat conductivity.}
We assume spherical symmetry throughout the proof.
This allows us to write $u=\nabla\Phi$ and is also used
in the characteristic and exterior estimates.
Our result is therefore restricted to spherically
symmetric solutions and does not cover nonradial
perturbations or nonzero vorticity.

We also assume zero heat conductivity, so that
the entropy satisfies
\[
\partial_t S+u\cdot\nabla S=0.
\]
This equation is used to establish the boundedness
and local decay of the entropy perturbation.
For positive heat conductivity $\kappa>0$,
the entropy equation becomes
\[
\rho\theta(\partial_t S+u\cdot\nabla S)
=\kappa\Delta\theta.
\]
In this case, the entropy equation is no longer
a pure transport equation, and the temperature equation
contains an additional diffusion term.
Thus, the characteristic argument, spectral estimates,
and exterior estimates cannot be applied directly.
The case $\kappa>0$ requires further analysis.

\subsection{Main Steps of the Proof}

\noindent
\textit{1. Selection and modification of the self-similar profile.}
We use the isentropic profile $(\rho_P,\Psi_P)$
of \cite{MRRSI}, with $S_P=S_0$, which determines
$\theta_P$ and the pressure potential.
We retain its smoothness across the sonic point
and repulsivity estimates.
We cut off the velocity,
modify the density tail for faster decay,
and adjust the temperature accordingly.
This gives finite-energy reference data without
changing the profile near the origin,
while the modification errors are supported
in the exterior region.

\vspace{\baselineskip}

\noindent
\textit{2. Initial data and bootstrap setup.}
 For $Y=(\Phi,\Theta)^\top$, the hydrodynamic spectral operator $\mathcal M_h$ is the one in \cite{MRRSII}, with an additional entropy forcing:
\begin{equation}\label{Y Mh}
	\partial_\tau Y=\mathcal M_hY+
	\begin{pmatrix}0\\ \mathcal E_S\bar S+G_\Theta\end{pmatrix}.
\end{equation}
The spectral decomposition from \cite{MRRSII,MRRSNLS}, $\mathcal H_{2k_b}=U\oplus V$, separates $(I-P)Y$ and the finite-dimensional component $PY$. We choose small smooth data with $\bar S_0(0)=0$ and $\bar S_0\not\equiv0$, leaving $PY(\tau_0)$ free. Local Cauchy theory starts the bootstrap on $[\tau_0,\tau^*)$, with bounds for $PY$, local Sobolev norms, weighted energies, and pointwise perturbations.
\vspace{\baselineskip}

\noindent
\textit{3. Global energy and pointwise estimates.}
We first establish exterior estimates for the relative
perturbations in the original variables.
In renormalized variables, we derive high-order energy
estimates for $(\widetilde\rho,\nabla\widetilde\Psi,
\widetilde\theta)$, using the cancellation of the
highest-order coupling terms.
When global coercivity is unavailable, we use localized
weights as in \cite[Section~8]{MRRSII}.
For the nonlinear pressure term, we introduce a small
energy correction using the continuity equation.
Combining the local Sobolev bounds with the profile decay,
we obtain
\[
I_m(\tau)\lesssim e^{-c_m\tau},
\qquad
\mathcal E_{m,\sigma}(\tau)\lesssim d_0e^{-2\sigma\tau}.
\]
Finally, the exterior estimates and radial Sobolev
inequalities improve the pointwise bootstrap bounds.

\vspace{\baselineskip}
\noindent

\noindent
\textit{4. Local decay estimates.}
The method of characteristics gives local decay of $\bar S$. Together with the high-order estimates, this controls $\mathcal E_S\bar S+G_\Theta$. Semigroup estimates and Duhamel's formula control $(I-P)Y$, which, with the bootstrap bound on $PY$, improves the local Sobolev estimates. Moving cutoffs propagate this decay to the weighted low-order norms; weighted Hardy and exterior estimates control the nonlocal pressure terms.

\vspace{\baselineskip}
\noindent
\textit{5. Closing the bootstrap.}
All bootstrap bounds except the one on $PY$
are now strictly improved.
The continuation criterion therefore implies
that a finite $\tau^*$ can occur only through
exit of the unstable component, which satisfies
\[
\partial_\tau(PY)=\mathcal M_hPY+PG,
\qquad PY\in V.
\]
The forcing estimate gives strict outward crossing
at the unstable bootstrap boundary.
Continuous dependence and the Brouwer argument
then select $PY(\tau_0)\in V$ so that no finite
exit occurs. Consequently,
\[
\begin{gathered}
	\tau^*=\infty,
	\qquad
	T-t=\frac{2}{r}e^{-r\tau},\\
	(\rho_T,\nabla\Psi_T,\theta_T)
	\longrightarrow
	(\rho_P,\nabla\Psi_P,\theta_P)
	\quad\text{locally as }\tau\to\infty.
\end{gathered}
\]
Combining this convergence with the uniform tail
estimates and returning to the original variables
gives the stated blow-up rates for
$\rho$, $u$, and $\theta$ as $t\uparrow T$.
The entropy remains bounded and nonconstant
by its transport equation.

\subsection{Organization of the paper}\label{subsec:organization}
Sections 2  introduce the front
renormalization, recall the stationary profiles, and derive the perturbation
system. Section 3 treats the local hydrodynamic spectral
problem and the entropy forcing. The localized initial data and bootstrap
bounds are specified in Section 4, and the exterior density
and temperature estimates are obtained in Section 5.
Sections 6--8 develop the quasilinear
energy identities and the highest-order and weighted estimates.
Section 9 improves the pointwise bounds, while
Section 10 establishes the local and weighted low-order
Sobolev estimates used in the bootstrap closure.
\subsection{Constants and notation}
\begin{itemize}
	\setlength{\itemsep}{4pt}
	\setlength{\parsep}{1pt}

\item \textit{Physical parameters.}
We consider the non-isentropic compressible Euler equations in dimension $d\in\{2,3\}$. The physical density, velocity, temperature and specific entropy are denoted by $\rho$, $u$, $\theta$ and $S$, respectively. The gas constants satisfy
\[
C_v>0,\qquad R=(\gamma-1)C_v,\qquad \gamma>1,
\]
and the entropy law is
\[
S=C_v\bigl(\log\theta-(\gamma-1)\log\rho\bigr)+S_0,
\qquad \partial_tS+u\cdot\nabla_xS=0.
\]
To avoid a conflict with the exponent $p$ below, we denote the physical gas pressure by $P=R\rho\theta$. The profile exponent $p$ is fixed by
\[
p-1=2(\gamma-1),\qquad \ell=\frac{2}{\gamma-1}=\frac{4}{p-1}.
\]
Here $S_0$ is the fixed reference entropy, and $\ell$ describes the admissible profile family.

\medskip
\item \textit{Blow-up parameters and coordinates.}
The physical blow-up time is $T$, and $r>1$ denotes the blow-up speed. The renormalized variables $(\tau,Z)$ are defined by
\[
\begin{aligned}
	T-t &= \frac{2}{r}e^{-r\tau},
	\qquad Z=e^\tau x,\\
	\tau_0 &= \frac{1}{r}\log\frac{2}{rT},
	\qquad
	t\uparrow T \iff \tau\to+\infty.
\end{aligned}
\]
The limiting admissible speed is
\[
r_{\mathrm{eye}}(d,\ell)=
\begin{cases}
	r_*(d,\ell)=\dfrac{d+\ell}{\ell+\sqrt d},&0<\ell<d,\\[2mm]
	r_+(d,\ell)=1+\dfrac{d-1}{(1+\sqrt\ell)^2},&\ell>d.
\end{cases}
\]
The profile theorem excludes $\ell=d$ and selects admissible discrete speeds $r_k$ with $1<r_k<r_{\mathrm{eye}}(d,\ell)$, subject to the stated exceptional-parameter restrictions.

\medskip
\item \textit{Renormalized solution and profiles.}
The renormalized unknowns are $(\rho_T,u_T,\theta_T,S_T)$, where $\rho_T$ is the renormalized square-root density and $u_T=\nabla_Z\Psi_T$, with $\Psi_T$ the velocity potential. The stationary self-similar Euler profile is denoted by
\[
(\rho_P,\Psi_P,\theta_P,S_P),\qquad S_P\equiv S_0,
\qquad \theta_P=\rho_P^{p-1},
\]
where the last identity corresponds to the thermodynamic normalization used in the paper. The damped profile is
\[
(\rho_D,\Psi_D,\theta_D,S_0),\qquad
u_D=\nabla_Z\Psi_D,\quad U_D=\partial_Z\Psi_D.
\]
It agrees with the stationary profile in the fixed core and has a sufficiently decaying tail at infinity. In particular, $\theta_D=\rho_D^{p-1}$.

\medskip
\item \textit{Perturbations.}
We write the renormalized solution as the damped profile plus perturbations:
\[
\begin{aligned}
	\rho_T&=\rho_D+\widetilde\rho,
	&\Psi_T&=\Psi_D+\widetilde\Psi,\\
	\theta_T&=\theta_D+\widetilde\theta,
	&S_T&=S_0+\overline S,
\end{aligned}
\qquad \widetilde u=\nabla_Z\widetilde\Psi.
\]
Thus $\widetilde\rho$, $\widetilde\Psi$ and $\widetilde\theta$ are the density-square-root, velocity-potential and temperature perturbations, respectively, while $\overline S$ is the entropy perturbation. The initial matching condition is $\overline S(\tau_0,0)=0$, with $\overline S(\tau_0,\cdot)\not\equiv0$. The entropy perturbation decays in a fixed self-similar core; this is a local statement and does not imply decay of its whole-space $L^\infty$ norm.

\medskip
\item \textit{Radial and spectral notation.}
For spherically symmetric functions, we identify $Z$ with its radius $|Z|$ when no confusion can arise, and write $\partial_Z$ for the radial derivative. We use
\[
\langle Z\rangle=(1+|Z|^2)^{1/2},\qquad
\Lambda=Z\cdot\nabla_Z,\qquad
H_2(Z)=1+\frac{2\partial_Z\Psi_P(Z)}{Z},
\]
where $H_2$ is understood by smooth extension at $Z=0$. The weighted hydrodynamic variable used in the spectral argument is
\[
\Phi=\rho_P\widetilde\Psi,\qquad
\Theta=\partial_\tau\Phi+aH_2\Lambda\Phi,\qquad
Y=(\Phi,\Theta),
\]
where $a>0$ is a fixed small parameter. The spectral projection onto the finite-dimensional unstable subspace of the hydrodynamic linearized operator is denoted by $\mathbb P$.

For a multi-index $\alpha=(\alpha_1,\ldots,\alpha_d)\in\mathbb N^d$, let $|\alpha|=\alpha_1+\cdots+\alpha_d$ and $\nabla_Z^\alpha=\partial_{Z_1}^{\alpha_1}\cdots\partial_{Z_d}^{\alpha_d}$. We use $H^s$ for standard Sobolev spaces, $L^\infty$ for the essential supremum norm, and $\lesssim$ for an inequality up to a constant depending only on fixed parameters and profiles; the constant may change from line to line. The initial renormalized time is $\tau_0$.
\end{itemize}

	\section{Front renormalization}
In this section, we derive the front renormalization
of the full non-isentropic Euler system and recall
the smooth self-similar Euler profiles constructed
in \cite{MRRSI}.
	\subsection{Non-isentropic Euler equation}
		
\begin{equation}\label{Euler equation}
		\begin{cases}
		\partial_t \rho + \nabla \cdot (\rho u) = 0, \\[6pt]
		\rho (\partial_t u + u \cdot \nabla u) + \nabla p = 0, \\[6pt]
		\partial_t S + u \cdot \nabla S =0.\\[6pt]
		C_v\rho (\partial_t \theta + u \cdot \nabla \theta) + p \nabla \cdot u =0.
	\end{cases}
\end{equation}
		Here $R,C_v>0$ and $\gamma>1$ satisfy $R=(\gamma-1)C_v$.
		For $e=C_v\theta$, the Gibbs relation gives
		\[
		\theta\,dS=de+p\,d(1/\rho)
		=C_v\,d\theta-R\theta\,\frac{d\rho}{\rho}.
		\]
		Thus, for a fixed constant $A>0$,
		\begin{equation*}
				S=C_v\left(\log\theta-(\gamma-1)\log\rho
				+\log\frac{R}{A}\right),
				\qquad
				p=Ae^{S/C_v}\rho^\gamma.
			\end{equation*}
		We use the harmless entropy normalization
		\begin{equation*}
				S_0:=C_v\log\frac{R}{A},
				\qquad
				\frac{A}{R}e^{S_0/C_v}=1.
			\end{equation*}
		Equivalently,
		\begin{equation}\label{S definition}
				S=C_v\bigl(\log\theta-(\gamma-1)\log\rho\bigr)+S_0.
			\end{equation}
	Firstly, we set
	\begin{equation}\label{front renormalization}
			\begin{cases}
			\rho(t,x) = (2R)^{-\frac{1}{\gamma-1}}\hat{\rho}^2(\frac{t}{2},x), \\[6pt]
			\theta(t,x) = \dfrac{1}{2R}\hat{\theta}(\frac{t}{2},x), \\[6pt]
			u (t,x)= \hat{u}(\frac{t}{2},x)=\nabla \hat{\Psi}\left(\frac{t}{2}, x\right),\\
			S(t,x) = \hat{S}\left(\frac{t}{2}, x\right).
		\end{cases}
	\end{equation}
	The first equation is logarithmic in density:
	\begin{align*}
		\frac{\partial_t \rho}{\rho} + \nabla \cdot u + \frac{\nabla \rho}{\rho} \cdot \nabla u = 0 &\Leftrightarrow \frac{\partial_t \hat{\rho}}{\hat{\rho}} + \nabla \cdot \hat{u} + \frac{2 \nabla \hat{\rho}}{\hat{\rho}} \cdot \hat{u} = 0 \\
		&\Leftrightarrow \partial_t \hat{\rho} + \hat{\rho} \nabla \cdot \hat{u} + 2 \nabla \hat{\rho} \cdot \hat{u} = 0 \Leftrightarrow \partial_t \hat{\rho} + \hat{\rho} \Delta \hat{\Psi} + 2 \nabla \hat{\Psi} \cdot \nabla \hat{\rho} = 0.
	\end{align*}
	The momentum equation is rewritten as follows:
	\begin{align*}
		\frac{\rho(\partial_t u + u \cdot \nabla u) + \nabla p}{\rho} = 0 &\Leftrightarrow \partial_t \hat{u} + 2\hat{u} \cdot \nabla \hat{u} + \frac{\nabla (\hat{\rho}^2 \hat{\theta})}{\hat{\rho}^2} = 0 \\
		&\Leftrightarrow \partial_t \hat{u} + 2\hat{u} \cdot \nabla \hat{u} + 2\frac{\nabla \hat{\rho}}{\hat{\rho}} \hat{\theta} + \nabla \hat{\theta} = 0
	\end{align*}
	For the entropy equation, the transformation reduces it to:
	\begin{align*}
		\partial_t S + u \cdot \nabla S = 0 &\Leftrightarrow \frac{1}{2}\partial_t \hat{S} + \hat{u} \cdot \nabla \hat{S} = 0 \\
		&\Leftrightarrow \partial_t \hat{S} + 2\hat{u} \cdot \nabla \hat{S} = 0
	\end{align*}
	The final equation reduces to:
\begin{align*}
	\frac{C_v \rho (\partial_t \theta + u \cdot \nabla \theta) + p \nabla \cdot u}{\rho} = 0 &\Leftrightarrow C_v \left( \frac{1}{2}\partial_t \left(\frac{1}{2R}\hat{\theta}\right) + \hat{u} \cdot \nabla \left(\frac{1}{2R}\hat{\theta}\right) \right) + \frac{1}{2}\hat{\theta} \nabla \cdot \hat{u} = 0 \\
	&\Leftrightarrow \frac{1}{2(\gamma-1)} \left( \frac{1}{2}\partial_t \hat{\theta} + \hat{u} \cdot \nabla \hat{\theta} \right) + \frac{1}{2}\hat{\theta} \nabla \cdot \hat{u} = 0 \\
	&\Leftrightarrow \partial_t \hat{\theta} + 2\hat{u} \cdot \nabla \hat{\theta} + 2(\gamma-1)\hat{\theta} \nabla \cdot \hat{u} = 0
\end{align*}
	we can obatin the equivalent flow
	\[
	\begin{cases}
		\partial_t \hat{\rho} + \hat{\rho} \nabla \cdot \hat{u} + 2\hat{u} \cdot \nabla \hat{\rho} = 0, \\
		\partial_t \hat{u} + 2\hat{u} \cdot \nabla \hat{u} + \hat{\rho}^{-2} \nabla (\hat{\rho}^2 \hat{\theta})
		= 0, \\
		\partial_t \hat{S} + 2\hat{u} \cdot \nabla \hat{S}
		= 0,\\
		\partial_t \hat{\theta} + 2\hat{u} \cdot \nabla \hat{\theta} + 2(\gamma - 1) \hat{\theta} \nabla \cdot \hat{u}
		= 0.
	\end{cases}
	\]
	then for spherically symmetric transformation
	and hence for spherically symmetric solutions,
	
	\begin{align*}
		&\frac{1}{2}\partial_t \partial_r \hat{\Psi} + \frac{1}{2} \partial_r (|\hat{u}|^2) + \frac{1}{2}\partial_r (\mathcal{P}(\hat{\rho}, \hat{\theta})) = 0 \\
		\Leftrightarrow\quad &\frac{1}{2} \partial_r \left[ \partial_t \hat{\Psi} + |\partial_r \hat{\Psi}|^2 + \mathcal{P}(\hat{\rho}, \hat{\theta})\right] = 0 \\
		\Leftrightarrow \quad&\partial_t \hat{\Psi} + |\partial_r \hat{\Psi}|^2 + \mathcal{P}(\hat{\rho}, \hat{\theta})= \mathcal{B}(t),
	\end{align*}
	Since the velocity potential is defined up to an
	additive function of time, we may fix the Bernoulli
	gauge so that $\mathcal B(t)=0$.
	Consequently,
	\begin{equation*}
		\partial_t\widehat\Psi
		+|\partial_r\widehat\Psi|^2
		+\mathcal P(\widehat\rho,\widehat\theta)=0.
	\end{equation*}
	where \(\mathcal{B}(t)\) is the Bernoulli function and
	\begin{equation}\label{P}
		\begin{aligned}
			\mathcal P(\hat{\rho},\hat{\theta})(t,r)
			={}&
			\int_0^r
			\hat{\rho}^{-2}(t,s)
			\partial_s\bigl(\hat{\rho}^2\hat{\theta}\bigr)(t,s)
			\,ds\\
			&+\mathcal P(\hat{\rho},\hat{\theta})(t,0).
		\end{aligned}
	\end{equation}
	The central value $\mathcal P(t,0)$ fixes only
	the additive time-dependent normalization of
	the pressure primitive. Indeed, the transformation
\begin{equation*}
	\begin{aligned}
		\mathcal{P}(\hat{\rho}, \hat{\theta})(t, r) &\longmapsto \mathcal{P}(\hat{\rho}, \hat{\theta})(t, r) - \mathcal{P}(\hat{\rho}, \hat{\theta})(t, 0), \\[2mm]
		\hat{\Psi}(t, r) &\longmapsto \hat{\Psi}(t, r) + \int_0^t \left[ \mathcal{P}(\hat{\rho}, \hat{\theta})(s, 0) - \mathcal{B}(s) \right] ds.
	\end{aligned}
\end{equation*}
	leaves the potential equation and
	$\widehat u=\nabla\widehat\Psi$ unchanged.
	We fix this normalization after introducing
	the renormalized variables below.
The equation under spherical symmetry is equivalent to:
\begin{equation}\label{peturbation equation }
	\left\{
	\begin{aligned}
		\partial_t \hat{\rho}
		&+ \hat{\rho}\Delta\hat{\Psi}
		+ 2\partial_r\hat{\Psi}\,\partial_r\hat{\rho}
		=0,\\[2pt]
		\partial_t\hat{\Psi}
		&+ \left|\partial_r\hat{\Psi}\right|^2
		+ \mathcal{P}(\hat{\rho},\hat{\theta})
		=0,\\[2pt]
		\partial_t\hat{S}
		&+ 2\partial_r\hat{\Psi}\,\partial_r\hat{S}
		=0,\\[2pt]
		\partial_t\hat{\theta}
		&+ 2\partial_r\hat{\Psi}\,\partial_r\hat{\theta}
		+ 2(\gamma-1)\hat{\theta}\Delta\hat{\Psi}
		=0.
	\end{aligned}
	\right.
\end{equation}
	\subsection{Front renormalization }
	Let $r$ be the front speed, and let
	\[\lambda(\tau) = e^{-\tau}, \quad \nu(\tau) = e^{-r\tau},\quad Z = \frac{x}{\lambda}, \quad  \quad \frac{d\tau}{dt} = \frac{1}{\nu}.\]
	then, we set
\begin{equation}	\label{profile_transformation}
	\left\{
	\begin{aligned}
		\hat{\rho}(t,x)
		&= \left(\frac{\lambda}{\nu}\right)^{\frac{1}{\gamma-1}}
		\rho_T(\tau,Z),\\[2pt]
		\hat{\Psi}(t,x)
		&= \frac{\lambda^2}{\nu}
		\bigl(\Psi_T(\tau,Z)+a(\tau)\bigr),\\[2pt]
		\hat{\theta}(t,x)
		&= \left(\frac{\lambda}{\nu}\right)^2
		\theta_T(\tau,Z),\\[2pt]
		\hat{S}(t,x)
		&= S_T(\tau,Z),\\[2pt]
		a(\tau)
		&= e^{-(r-2)\tau}.
	\end{aligned}
	\right.
\end{equation}
firstly, the notation \(\Lambda := Z\partial_Z\), then
\begin{align*}
	&\partial_\tau \rho_T + \frac{r - 1}{\gamma - 1}\rho_T + \Lambda \rho_T + \rho_T \Delta \Psi_T + 2\partial_Z \Psi_T \partial_Z \rho_T = 0 \\
	\Leftrightarrow\quad &\partial_\tau \rho_T = -\rho_T \Delta \Psi_T - \frac{\ell(r - 1)}{2}\rho_T - (2\partial_Z \Psi_T + Z)\partial_Z \rho_T.
\end{align*}
For the second equation,
\begin{align*}
	&\partial_\tau(\Psi_T + a(\tau)) + (r - 2)(\Psi + a) + \Lambda \Psi_T+ |\partial_Z \Psi_T|^2 + 	\mathcal{P}_T(\rho_T,\theta_T) = 0,\ \\[2pt]
	\Leftrightarrow \quad  &\partial_\tau \Psi_T= - \left[ (\partial_Z \Psi_T)^2 + (r - 2)\Psi_T + Z\partial_Z \Psi_T + 	\mathcal{P}(\rho_T,\theta_T) \right]
\end{align*}
with
\begin{equation}\label{PT}
	\begin{aligned}
		\mathcal P_T(\rho_T,\theta_T)
		={}&1+\frac{p+1}{p-1}
		\bigl(\theta_T(\tau,0)-1\bigr)+\int_0^Z
		\frac{\partial_\zeta(\rho_T^2\theta_T)}
		{\rho_T^2}\,d\zeta.
	\end{aligned}
\end{equation}
where we have used $a_\tau + (r - 2)a = 0$.
For the temperature equation,
\begin{align*}
	&\partial_\tau\theta_T+\Lambda \theta_T+2(r-1)\theta_T+2\partial_Z \theta_T \partial_Z \Psi_T+2(\gamma-1)\theta_T\Delta \Psi_T=0;\\[2pt]
	\Leftrightarrow \quad&\partial_\tau \theta_T=
	-\left(2\nabla \Psi_T + Z\right)\cdot\nabla \theta_T
	- 2(\gamma-1)\theta_T\Delta\Psi_T
	- (\gamma-1)\ell(r-1)\theta_T.
\end{align*}
	Hence, the equation transforms into
	\begin{equation}\label{self similar transformation}
			\begin{cases}
			\partial_\tau \rho_T
			= -\rho_T \Delta \Psi_T
			- \dfrac{\ell(r-1)}{2} \rho_T
			- \left( 2\nabla \Psi_T + Z \right) \cdot \nabla \rho_T, \\[1.5em]
			\partial_\tau \Psi_T
			=
			- \left[ |\nabla \Psi_T|^2 + (r-2)\Psi_T + Z \cdot \nabla \Psi_T + \mathcal{P}_T(\rho_T, \theta_T) \right], \\[1.5em]
			\partial_\tau \theta_T=
			-\left(2\nabla \Psi_T + Z\right)\cdot\nabla \theta_T
			- 2(\gamma-1)\theta_T\Delta\Psi_T
			- (\gamma-1)\ell(r-1)\theta_T,\\[1.5em]
			\partial_\tau S_T
			+ \left(2\nabla \Psi_T + Z\right)\cdot\nabla S_T
			= 0.
		\end{cases}
	\end{equation}
	\subsection{Blow up profile and Emden transform.}
	Let
	\[\partial_\tau \rho_T=\partial_\tau \Psi_T=\partial_\tau \theta_T=0.\]
	The staionary solution of the equation such that
	\begin{equation}\label{profile equation}
			\begin{cases}
			\rho_P \Delta \Psi_P + \dfrac{\ell(r-1)}{2} \rho_P +\left(2\nabla \Psi_P + Z\right) \cdot \nabla \rho_P=0, \\[1.5em]
			|\nabla \Psi_P|^2 + (r-2)\Psi_P + Z \cdot \nabla \Psi_P + \mathcal{P}_P(\rho_P, \theta_P) =0, \\[1.5em]
			\left(2\nabla \Psi_P + Z\right) \cdot \nabla S_P = 0.
		\end{cases}
	\end{equation}
	where
	\begin{equation}
		\begin{aligned}
			&\mathcal{P}_P(\rho_P, \theta_P) = 1 + \frac{p + 1}{p - 1} (\rho_P^{p - 1} - 1),\\
			&\nabla \mathcal{P}_P = \rho_P^{-2} \nabla\left(\rho_P^2 \theta_P\right).
		\end{aligned}
	\end{equation}
	which can be complemented by boundary term
	\[
	\Psi_P(0) = -\frac{1}{r-2}, \qquad \Psi_P'(0) = 0, \qquad \rho_P(0) = 1,\quad \theta_P(0)=1.
	\]
		We now impose a single constant entropy:
	\begin{equation}\label{SP=S0}
		\quad S_P(s)\equiv S_0,\qquad
		\theta_P(s)=\rho_P(s)^{2(\gamma-1)}.\quad
	\end{equation}
	Indeed, \eqref{S definition} gives
	\[
	\theta_P=\frac{A}{R}e^{S_P/C_v}\rho_P^{2(\gamma-1)},
	\]
	and  $S_P=S_0$ makes the prefactor exactly one.
	The entropy equation is then identically satisfied. In particular, on any
	smooth branch with $2\nabla \Psi_P+Z>0$ for $Z>0$, the last equation in
	\eqref{profile equation} already forces $\nabla S_P=0$; continuity gives the same
	constant at the center. No entropy interface is introduced.
	
	Then	from the entropy relation, Hence,
	\[
	\theta_P = \rho_P^{p-1}.
	\]
	For pressure
	\[
	\partial_Z \mathcal{P}_P = \rho_P^{-2} \partial_Z \left( \rho_P^2 \rho_P^{p-1} \right)=\frac{p+1}{p-1} \partial_Z \left( \rho_P^{p-1} \right).
	\]
	Then,
	\begin{equation}\label{Q}
		Q=\frac{p+1}{p-1}\rho_P^{p-1}
		=\mathcal P_P+\frac{2}{p-1}.
	\end{equation}
	from \cite{MRRSI,MRRSNLS}, the Emden transform
	\[
	\begin{cases}
		\phi = \dfrac{1}{2}\sqrt{\ell}, & p - 1 = \dfrac{4}{\ell}, \\[1.5em]
		Q = \mathcal{P}_P+\frac{2}{p-1}=\dfrac{1}{M^2}, & \dfrac{1}{M} = \phi Z \sigma, \quad y = \log Z, \\[1.5em]
		\dfrac{\Psi'_P}{Z} = -\dfrac{1}{2}w, & S_P(Z) \equiv S_0.
	\end{cases}
	\]
maps  equation into
	\[
	\begin{cases}
		(w - 1)w' + \ell\sigma\sigma' + (w^2 - rw + \ell\sigma^2) = 0, \\[1.5em]
		\dfrac{\sigma}{\ell}w' + (w - 1)\sigma' + \sigma\left[w\left(\dfrac{d}{\ell} + 1\right) - r\right] = 0.
	\end{cases}
	\]
	The system can be written in matrix form as
	\begin{equation*}
		\begin{pmatrix}
			a_1 & b_1\\
			a_2 & b_2
		\end{pmatrix}
		\begin{pmatrix}
			\dfrac{dw}{dy}\\[2mm]
			\dfrac{d\sigma}{dy}
		\end{pmatrix}
		=
		-\begin{pmatrix}
			d_1\\
			d_2
		\end{pmatrix},
	\end{equation*}
	where
	\begin{equation*}
		\begin{aligned}
			a_1&=w-1,
			&b_1&=\ell\sigma,
			&d_1&=w^2-rw+\ell\sigma^2,\\
			a_2&=\frac{\sigma}{\ell},
			&b_2&=w-1,
			&d_2&=\sigma\left[\left(1+\frac{d}{\ell}\right)w-r\right].
		\end{aligned}
	\end{equation*}
	
	To study the associated phase-plane dynamics, we introduce
	\begin{equation*}
		w_e=\frac{\ell(r-1)}{d}
	\end{equation*}
	and compute
	\begin{equation*}
		\left\{
		\begin{aligned}
			\Delta
			&=a_1b_2-a_2b_1
			=(w-1)^2-\sigma^2,\\[1mm]
			\Delta_1
			&=b_2d_1-b_1d_2\\
			&=w(w-1)(w-r)-d(w-w_e)\sigma^2,\\[1mm]
			\Delta_2
			&=a_1d_2-a_2d_1\\
			&=\frac{\sigma}{\ell}
			\Big[
			(\ell+d-1)w^2
			-(\ell+d+\ell r-r)w
			+\ell r-\ell\sigma^2
			\Big].
		\end{aligned}
		\right.
	\end{equation*}
	Whenever $\Delta\neq0$, Cramer's rule yields
	\begin{equation*}
		\frac{dw}{dy}=-\frac{\Delta_1}{\Delta},
		\qquad
		\frac{d\sigma}{dy}=-\frac{\Delta_2}{\Delta}.
	\end{equation*}
	Consequently, on any portion of a solution curve where
	$\Delta_2\neq0$, the system can also be expressed as
	\begin{equation*}
		\frac{dw}{d\sigma}
		=\frac{\Delta_1}{\Delta_2}.
	\end{equation*}
	
	The phase-plane formulation makes the role of the degeneracy
	set $\Delta=0$ explicit. The regularity conditions at the
	symmetry center determine a distinguished local solution
	curve, and its continuation is governed by the geometry of
	the vector field in the $(\sigma,w)$-plane.
	
	In particular, the continuation toward the far-field regime
	requires the solution curve to pass through the distinguished
	point $P_2$, characterized by
	\begin{equation}\label{sonic point}
		\Delta(P_2)=\Delta_1(P_2)=\Delta_2(P_2)=0.
	\end{equation}
	At this point, the differential system is degenerate.
	The simultaneous vanishing of the numerators and the
	denominator allows the possibility of a regular passage,
	but does not by itself guarantee smoothness.
	
	For generic values of the speed parameter $r$, the
	corresponding solution fails to remain smooth to all orders
	across $P_2$. The smooth Euler profile construction
	selects a discrete family of admissible speeds for which
	this degeneracy can be crossed in a $C^\infty$ manner.
	These profiles provide the constant-entropy stationary
	background used in our subsequent non-isentropic
	stability analysis.
	
	We recall the following properties of the smooth
	self-similar Euler profiles established in
	\cite{MRRSI}.
	\begin{theorem}[Smooth self-similar Euler profiles]
		\label{thm:Euler-profile}
		Let $d\in\{2,3\}$ and
		\[
		\ell=\frac{2}{\gamma-1}=\frac{4}{p-1}>0.
		\]
		There exists an at most countable exceptional set
		$\ell_n\subset(0,\infty)$, whose only possible
		accumulation points belong to $\{0,d,+\infty\}$.
		
		Suppose that
		\[
		\ell\neq d,\qquad \ell\notin\ell_n,
		\]
		and define
		\begin{equation}\label{r eye}
			r_{eye}(d,\ell)=
			\begin{cases}
				\displaystyle
				\frac{d+\ell}{\ell+\sqrt d},
				&0<\ell<d,\\[2mm]
				\displaystyle
				1+\frac{d-1}{(1+\sqrt\ell)^2},
				&\ell>d.
			\end{cases}
		\end{equation}
		Then there is a sequence of admissible speeds
		$\{r_k\}_{k\geq1}$ satisfying
		\begin{equation}\label{rk}
			1<r_k<r_{eye}(d,\ell),
			\qquad
			\lim_{k\to\infty}r_k=r_{eye}(d,\ell),
		\end{equation}
		for which the following properties hold.
	\end{theorem}
		\medskip
		\noindent
		\textit{1. Smooth continuation across the acoustic cone.}
		For each $r=r_k$, the unique radial profile determined
		by the regularity conditions at the origin extends
		to the distinguished sonic point $P_2$ at a finite
		radius $Z=Z_2$.
		
		Although the corresponding Emden system becomes
		degenerate at $P_2$, the selected solution admits
		a $C^\infty$ continuation through this point.
		In particular,
		\begin{equation}\label{sonic-point}
			\Delta(P_2)=\Delta_1(P_2)
			=\Delta_2(P_2)=0.
		\end{equation}
		
		\vspace{\baselineskip}
		\noindent
		\textit{2. Asymptotic behavior at the origin and infinity.} The regularity conditions at the symmetry center,
		together with the Emden transformation, yield
		the following expansions as $Z=e^x\to0^+$:
		\begin{equation}\label{origin-asymptotics}
				\begin{cases}
				\rho_P^{\gamma-1}(Z)
				=\dfrac{Z\sigma(x)}{\sqrt{p+1}}
				=1+O(Z^2),\\[6pt]
				\Psi_P'(Z)
				=-\dfrac12 Zw(x)
				=-\dfrac{w_e}{2}Z+O(Z^3).
			\end{cases}
		\end{equation}
		In particular,
		\begin{equation}\label{emden-origin-asymptotics}
		\begin{aligned}
			w(x)&=w_e+O(Z^2),\\
			\sigma(x)&=\frac{\sqrt{p+1}}{Z}
			\bigl(1+O(Z^2)\bigr).
		\end{aligned}
		\end{equation}
		
		At spatial infinity, the profile trajectory
		approaches the equilibrium $P_6$ and satisfies,
		as $Z\to+\infty$,
		\begin{equation}\label{infinity-asymptotics}
			\left\{
			\begin{aligned}
				w(Z)&=\frac{c_w}{Z^r}
				\left(1+O(Z^{-r})\right),\\
				\sigma(Z)&=\frac{c_\sigma}{Z^r}
				\left(1+O(Z^{-r})\right).
			\end{aligned}
			\right.
		\end{equation}
		Here $c_w$ and $c_\sigma$ are nonzero
		constants. The corresponding asymptotic estimates
		also hold after differentiation to any finite order.
		
	\vspace{\baselineskip}
		\noindent
		\textit{3. Positivity and interior repulsivity.}\cite{MRRSI}
		The density profile remains strictly positive:
		\begin{equation}\label{profile-positivity}
			\rho_P(Z)>0,\qquad Z\geq0.
		\end{equation}
		Let
		\[
		\Lambda=Z\partial_Z,\qquad
		F(Z)=\sigma(Z)+\Lambda\sigma(Z).
		\]
		There exists a constant $c=c(d,\ell,r)>0$ such that,
		throughout the region $0\leq Z\leq Z_2$,
		\begin{equation}\label{Interior repulsivity}
			\begin{aligned}
				(1-w-\Lambda w)^2-F^2&>c,\\[1mm]
				1-w-\Lambda w-\frac{1-w}{\sigma}F&\geq c.
			\end{aligned}
		\end{equation}

	The smoothness across $P_2$ is essential for the
	high-order analysis of the linearized flow, while
	the repulsivity estimates provide the coercivity
	required for the local stability argument.

	\vspace{\baselineskip}
\noindent
\textit{4. Exterior repulsivity.}\cite{MRRSI}
Let \(d = 3\) and
\begin{equation*}
	\ell_0(3) = \sqrt{3} < \ell.
\end{equation*}
Then
\begin{equation} \label{Exterior repulsivity}
	\text{(P)} \qquad \exists c = c_{d,p,r} > 0, \quad \forall Z \geq Z_2,
	\left|
	\begin{aligned}
		(1 - w - \Lambda w)^2 - F^2 > c, \\
		1 - w - \Lambda w > c.
	\end{aligned}
	\right.
\end{equation}
	In the present non-isentropic setting, we use a
constant-entropy stationary background, whereas
the evolving solution is allowed to have a
nonconstant entropy. The additional entropy
coupling is treated at the perturbative level
and does not require the construction of a new
family of self-similar profiles.
\begin{remark}
	The restriction $\ell>\sqrt{3}$ appearing in
	the Navier--Stokes analysis of \cite{MRRSII}
	is not imposed here. Indeed, the present
	problem concerns the inviscid Euler system,
	and the local spectral argument relies on
	the interior repulsivity estimates above.
	
	These estimates are available in both
	parameter regimes $0<\ell<d$ and $\ell>d$
	for $d=2,3$, with admissible speeds chosen
	sufficiently close to their limiting values.
	The exterior repulsivity estimates of
	\cite{MRRSI}, which require additional
	assumptions, are not invoked in this statement.
\end{remark}

	\subsection{Linearization of the renormalized flow}
	We linearize
	\begin{equation}\label{decompose bar }
		\rho_T = \rho_P + \bar{\rho}, \qquad
		\Psi_T = \Psi_P + \bar{\Psi}, \qquad
		S_T = S_P + \bar{S}.
	\end{equation}
	and we define
	\[
	H_2 = 1 + \frac{2\Psi'_P}{Z} = 1 - w,
	\]
	\[
	H_1 = -\left( \Delta\Psi_P + \frac{\ell(r-1)}{2} \right) = H_2 \frac{\Lambda \rho_P}{\rho_P}.
	\]
for the first equation we compute
	\[
	\partial_\tau \bar{\rho} = H_1 \bar{\rho} - H_2 \Lambda \bar{\rho} - \rho_T \Delta \bar{\Psi} - 2\nabla \rho_T \cdot \nabla \bar{\Psi}.
	\]
and for the second one,
expanding to first-order Taylor series:
	\[
	\begin{aligned}
		\mathcal{P}(\rho_P + \bar{\rho}, S_0 + \bar{S})& = \mathcal{P}(\rho_P, S_0)
		+ \partial_\rho \mathcal{P}(\rho_P, S_0)\bar{\rho}
		+ \partial_S \mathcal{P}(\rho_P, S_0)\bar{S}
		+ NL_{\mathcal{P}}\\
		&= \mathcal{P}_P + (p - 1)\frac{Q_P}{\rho_P}\bar{\rho} + \mathcal{K}_P \bar{S} + NL_\mathcal{P} \\
		&= Q_P - \frac{2}{p - 1}+ (p-1)\frac{Q_P}{\rho_P} \bar{\rho} + \mathcal K_P\bar{S} + NL_{\mathcal{P}},
	\end{aligned}
	\]
	where
	\[
	NL_{\mathcal{P}} = \mathcal{P}(\rho_P + \bar{\rho}, S_0 + \bar{S})
	- \mathcal{P}_P
	- (p-1)\frac{Q_P}{\rho_P} \bar{\rho}
	- \mathcal K_P\bar{S}.
	\]
	Hence,
	\[
	\partial_\tau \bar{\Psi} =
	- \left[ H_2 \Lambda \bar{\Psi} + (r - 2)\bar{\Psi} + |\nabla \bar{\Psi}|^2 + (p-1)\frac{Q_P}{\rho_P}\bar{\rho}+ \mathcal K_P\bar{S}  + NL_{\mathcal{P}} \right].
	\]
for the entropy equation
	\[
	\partial_\tau \bar{S} = -H_2 \Lambda \bar{S} - 2\nabla \bar{\Psi} \cdot \nabla \bar{S} .
	\]
	 for the temperature equation
	  \[
	 \begin{aligned}
	 	\partial_\tau \bar{\theta}
	 	&= - H_2 \Lambda \bar{\theta} - 2\nabla \bar{\Psi} \cdot \nabla \theta_T - (p - 1)\theta_T \Delta \bar{\Psi} \\
	 	&\quad - \left[ (p - 1)\Delta \Psi_P + 2(r - 1) \right]\bar{\theta}.
	 \end{aligned}
	 \]
	Hence the exact linearized flow
	\begin{equation}\label{bar peturbation equation}
		\begin{cases}
			\partial_\tau \bar{\rho} = H_1 \bar{\rho} - H_2 \Lambda \bar{\rho} - \rho_T \Delta \bar{\Psi} - 2 \nabla \rho_T \cdot \nabla \bar{\Psi}, \\[2mm]
			\partial_\tau \bar{\Psi} = - \left[ H_2 \Lambda \tilde{\Psi} + (r - 2) \bar{\Psi} + |\nabla \bar{\Psi}|^2 + (p - 1) \frac{Q_P}{\rho_P} \bar{\rho} + \mathcal{K}_P \bar{S} + NL_{\mathcal{P}} \right], \\[2mm]
			\partial_\tau \bar{\theta} = - H_2 \Lambda \bar{\theta} - 2 \nabla \bar{\Psi} \cdot \nabla \theta_T - (p - 1) \theta_T \Delta \bar{\Psi} - \left[ (p - 1)\Delta \Psi_P + 2(r - 1) \right] \bar{\theta}, \\[2mm]
			\partial_\tau \bar{S} = - H_2 \Lambda \bar{S} - 2 \nabla \bar{\Psi} \cdot \nabla \bar{S}.
		\end{cases}
	\end{equation}
	where
	\begin{equation}\label{KPS}
			\mathcal K_P\bar S
		:=
		\frac1{C_v}
		\int_0^Z
		\left[
		(p+1)\rho_P^{p-2}\rho_P'\bar S
		+
		\rho_P^{p-1}\partial_\zeta\bar S
		\right](\zeta)\,d\zeta .
	\end{equation}
	\section{Linear theory slightly beyond the light cone}
	In this section, we establish exponential decay slightly beyond the backward light cone, up to finitely many unstable modes. The hydrodynamic linearized operator retains the spectral structure of the isentropic case, while the entropy coupling is included in the forcing term \(G\). We then apply the propagator estimates of \cite{MRRSNLS}, together with entropy decay, to obtain the local stability estimates needed for the nonlinear analysis.
	\subsection{Linearized equations.}
	Set the new unknown
	\begin{equation}\label{Phi}
		\Phi = \rho_P \bar{\Psi}.
	\end{equation}
	
	Equivalently, using the density--temperature variables
	$(\bar\rho,\Phi,\bar\theta)$, we obtain
	\begin{equation}\label{Bar perturbation temperature}
		\left\{
		\begin{aligned}
			\partial_\tau\bar\rho
			={}&H_1\bar\rho-H_2\Lambda\bar\rho
			-\Delta\Phi+H_3\Phi+G_\rho,
			\\[2mm]
			\partial_\tau\Phi
			={}&-\rho_P\mathcal L_\rho\bar\rho
			-\rho_P\mathcal K_\theta\bar\theta
			-H_2\Lambda\Phi+\bigl(H_1-(r-2)\bigr)\Phi
			+G_\Phi^\theta,
			\\[2mm]
			\partial_\tau\bar\theta
			={}&-H_2\Lambda\bar\theta
			+(p-1)H_1\bar\theta-(p-1)\frac{\theta_P}{\rho_P}
			\bigl(\Delta\Phi-H_3\Phi\bigr)
			+G_\theta.
		\end{aligned}
		\right.
	\end{equation}
	where
	\begin{equation*}
		\left\{
		\begin{aligned}
			\mathcal L_\rho f
			&=2\int_0^Z
			\theta_P(\zeta)
			\partial_\zeta
			\left(\frac{f}{\rho_P}\right)(\zeta)
			\,d\zeta,
			\\[2mm]
			\mathcal K_\theta g
			&=\frac{p+1}{p-1}g(0)
			+\int_0^Z
			\left[
			\partial_\zeta g
			+2\frac{\partial_\zeta\rho_P}{\rho_P}g
			\right](\zeta)\,d\zeta,
		\end{aligned}
		\right.
	\end{equation*}
	and
	\begin{equation*}
		\left\{
		\begin{aligned}
			G_\Phi^\theta
			&=-\rho_P
			\left(
			|\nabla\bar\Psi|^2
			+\mathcal {NL}_{P}
			\right),
			\\[2mm]
			G_\theta
			&=-2\nabla\bar\Psi\cdot\nabla\bar\theta
			-(p-1)\bar\theta\Delta\bar\Psi,
		\end{aligned}
		\right.
	\end{equation*}
	with
	\begin{equation*}
		\begin{aligned}
			\mathcal {NL}_{P}
			=\mathcal P_T
			(\rho_P+\bar\rho,\theta_P+\bar\theta)
			-\mathcal P_T(\rho_P,\theta_P)
			-\mathcal L_\rho\bar\rho
			-\mathcal K_\theta\bar\theta.
		\end{aligned}
	\end{equation*}
	Equivalently,
	\begin{equation}\label{Bar peturbation Phi entropy}
		\begin{cases}
			\partial_\tau \bar{\rho} = H_1 \bar{\rho} - H_2 \Lambda \bar{\rho} - \Delta \Phi + H_3 \Phi + G_\rho,\\[1.2em]
			\partial_\tau \Phi = -(p-1) Q_P \bar{\rho} -\rho_{P}\mathcal{K}_{P}\bar{S} - H_2 \Lambda \Phi + \bigl(H_1 - (r-2)\bigr)\Phi + G_\Phi,\\[1.2em]
			\partial_\tau \bar{S} = -H_2 \Lambda \bar{S} + G_S,
		\end{cases}
	\end{equation}
	with
	\[
	Q_P = \frac{p+1}{p-1}\rho_P^{p-1},\quad H_3 = \frac{\Delta \rho_P}{\rho_P},
	\]
	and the nonlinear terms:
	\begin{equation}\label{G}
			\begin{cases}
			G_\rho = -\bar{\rho} \Delta \bar{\Psi} - 2 \nabla \bar{\rho} \cdot \nabla \bar{\Psi}\\[1.2em]
			G_\Phi = -\rho_P\left(|\nabla \bar{\Psi}|^2 + \mathcal {NL}_{P}^S\right) ,\\[1.2em]
			G_S = -2 \nabla \bar{\Psi} \cdot \nabla \bar{S} .
		\end{cases}
	\end{equation}
	By the equation of state,
	\[
	\theta_P+\bar\theta
	=(\rho_P+\bar\rho)^{p-1}e^{\bar S/C_v},
	\]
	the two pressure decompositions satisfy
	\[
	\begin{aligned}
		\mathcal L_\rho\bar\rho
		+\mathcal K_\theta\bar\theta
		+NL_P^\theta
		=(p-1)\frac{Q_P}{\rho_P}\bar\rho
		+\mathcal K_P\bar S+\mathcal {NL}_{P}^{S}.
	\end{aligned}
	\]
	
	\subsection{Fixed-profile entropy equation and hydrodynamic wave equation}
	Throughout this section the profile remains the fixed stationary profile
	\((\rho_P,\Psi_P,S_0)\).  No time-dependent profile parameter is introduced.

	Set
	\begin{equation*}
		D_P:=H_1+H_2\frac{\Lambda Q_P}{Q_P}.
	\end{equation*}
	For compact notation define
	\[
	A_P := (p - 1)Q_P, \qquad \mathcal{B}_P := \rho_P \mathcal{K}_P, \qquad c_P := H_1 - (r - 2).
	\]
	 differentiating the second equation gives
	\[
	\partial_\tau^2 \Phi = -A_P \partial_\tau \bar{\rho} - \mathcal{B}_P (\partial_\tau \bar{S}) - H_2 \Lambda \partial_\tau \Phi + c_P \partial_\tau \Phi + \partial_\tau G_\Phi.
	\]
	Differentiating the \(\Phi\)-equation above and using the equations for
	\(\bar\rho\) and \(\bar S\), we get
	\begin{equation}\label{Phi2}
		\begin{aligned}
			\partial_\tau^2\Phi
			={}&(p-1)Q_P\Delta\Phi-H_2^2\Lambda^2\Phi
			-2H_2\Lambda\partial_\tau\Phi
			+A_1\Lambda\Phi+A_2\partial_\tau\Phi+A_3\Phi\\
			&+\mathcal E_S\bar S+G_\Theta,
		\end{aligned}
	\end{equation}
	where
	\begin{equation*}
		\mathcal E_S f
		:=D_P(\mathcal B_Pf)-H_2\Lambda(\mathcal B_Pf)
		+\mathcal B_P(H_2\Lambda f),
		\qquad \mathcal B_Pf:=\rho_P\mathcal K_Pf,
	\end{equation*}
	\begin{equation*}
		G_\Theta
		:=\partial_\tau G_\Phi-D_PG_\Phi+H_2\Lambda G_\Phi
		-(p-1)Q_PG_\rho-\mathcal B_PG_S,
	\end{equation*}
	and
	\begin{equation*}
		\left\{
		\begin{aligned}
			A_1={}&H_2H_1-H_2\Lambda H_2
			+H_2\bigl(H_1-(r-2)\bigr)
			+H_2^2\frac{\Lambda Q_P}{Q_P},\\
			A_2={}&2H_1-(r-2)+H_2\frac{\Lambda Q_P}{Q_P},\\
			A_3={}&-\bigl(H_1-(r-2)\bigr)H_1+H_2\Lambda H_1
			-H_2\bigl(H_1-(r-2)\bigr)\frac{\Lambda Q_P}{Q_P}
			-(p-1)Q_PH_3.
		\end{aligned}
		\right.
	\end{equation*}
	Hence the principal hydrodynamic wave operator is exactly the one in the isentropic problem~\cite{MRRSII,MRRSNLS}.
	
	For \(0 < a \ll 1\), define
	\[
	\Theta = \partial_\tau \Phi + a H_2 \Lambda \Phi, \qquad Y = \begin{pmatrix} \Phi \\ \Theta \end{pmatrix}, \qquad G = \begin{pmatrix} 0 \\ \mathcal{E}_S \bar{S} + G_\Theta \end{pmatrix}.
	\]
	Then
	\begin{equation}\label{matrix}
		\partial_\tau Y = \mathcal{M}_h Y + G, \qquad \mathcal{M}_h = \begin{pmatrix} -a H_2 \Lambda & 1 \\ \mathcal{L}_\Phi & -(2 - a)H_2 \Lambda + A_2 \end{pmatrix},
	\end{equation}
	where
	\[
	\begin{aligned}
		\mathcal{L}_\Phi &= (p - 1)Q_P \Delta - (1 - a)^2 H_2^2 \Lambda^2 + \widetilde{A}_1 \Lambda + A_3, \\
		\widetilde{A}_1 &= A_1 + (2a - a^2)H_2 \Lambda H_2 - a A_2 H_2.
	\end{aligned}
	\]
	The fixed pressure normalization gives
	\[
	(p - 1)Q_P = (p + 1)\theta_P = Z^2 \sigma^2, \qquad \frac{\Lambda Q_P}{Q_P} = (p - 1)\frac{\Lambda \rho_P}{\rho_P}.
	\]
	Thus \(\mathcal{M}_h\) is the same hydrodynamic operator of \cite[(3.5)]{MRRSII}; entropy enters through \(G\), not through its spectral coefficients.


\subsection{ Shifted light cone and commutation}

The acoustic geometry is described in \cite[Remark 3.1]{MRRSII}. For the shifted operator, set
\[
D_a = (1 - a)^2 H_2^2 - \sigma^2 = (1 - a)^2(1 - w)^2 - \sigma^2.
\]
By \cite[Lemma 3.2]{MRRSII}, for \(0 < a < a^*\) sufficiently small,
\[
\begin{gathered}
	Z_{a=0} = Z_2, \qquad \partial_a Z_a > 0, \qquad D_a(Z_a) = 0, \\
	-D_a(Z) > 0 \quad (0 < Z < Z_a), \qquad \lim_{Z \to 0} Z^2 (-D_a(Z)) > 0.
\end{gathered}
\]
In particular, \(Z_a > Z_2\). For \(\Phi_k = \Delta^k \Phi\) and \(\Theta_k = \Delta^k \Theta\), \cite[Lemma 3.3]{MRRSII} provides the measure \(g\) and the operator
\[
\mathcal{L}_g \Phi_k = \frac{1}{g Z^{d-1}} \partial_Z \left( Z^{d-1} Z^2 g (-D_a) \partial_Z \Phi_k \right),
\]
such that
\[
\Delta^k(\mathcal{M}_h Y) =
\begin{pmatrix}
	-a H_2 \Lambda \Phi_k - 2a k(H_2 + \Lambda H_2)\Phi_k + \Theta_k \\
	\mathcal{L}_g \Phi_k - (2 - a)H_2 \Lambda \Theta_k - 2k(2 - a)(H_2 + \Lambda H_2)\Theta_k + A_2 \Theta_k
\end{pmatrix}
+ \widetilde{\mathcal{M}}_k Y,
\]
where the bound is componentwise:
\[
|\widetilde{\mathcal{M}}_k Y| \lesssim_k
\begin{pmatrix}
	\displaystyle \sum_{j=0}^{2k-1} |\partial_Z^j \Phi| \\[4mm]
	\displaystyle \sum_{j=0}^{2k} |\partial_Z^j \Phi| + \sum_{j=0}^{2k-1} |\partial_Z^j \Theta|
\end{pmatrix}.
\]
Moreover, for \(k \geq k_1\) sufficiently large,
\[
\begin{gathered}
	g > 0 \quad \text{on } [0, Z_a), \qquad c_g > 0, \\
	g(Z) = 1 + O(Z^2) \quad (Z \to 0), \\
	g(Z) = c_{a,d,r,\ell}(Z_a - Z)^{c_g} [1 + O(Z_a - Z)] \quad (Z \uparrow Z_a).
\end{gathered}
\]
The commuted forcing is exactly
\[
\partial_\tau \begin{pmatrix} \Phi_k \\ \Theta_k \end{pmatrix} = \Delta^k (\mathcal{M}_h Y) + \begin{pmatrix} 0 \\ \Delta^k (\mathcal{E}_S \bar{S} + G_\Theta) \end{pmatrix}.
\]
\subsection{Functional framework and spectral decay}
The abstract semigroup argument is the compact-perturbation framework of \cite{EngelNagel2000}, applied to the profile operator as in \cite[Section~3.4]{MRRSII}.

Following \cite[Section~3.4]{MRRSII},
let $\mathcal H_{2k}$ be the completion of the
radial test space under the norm
\[
\begin{aligned}
	\|Y\|_{\mathcal H_{2k}}^2
	={}&
	\int_0^{Z_a}
	\left[
	Z^2(-D_a)|\partial_Z\Phi_k|^2
	+|\Theta_k|^2
	\right]gZ^{d-1}\,dZ\\
	&+\int_0^{Z_a}
	\chi\left(g|\Phi|^2+|\Theta|^2\right)
	Z^{d-1}\,dZ,
\end{aligned}
\]
where $\chi\geq0$ is supported in $[0,Z_2)$
and $g\geq\frac12$ on $\operatorname{supp}\chi$.

The operator $\mathcal M_h$ is defined on
\[
D(\mathcal M_h)
=
\left\{
Y\in\mathcal H_{2k}:
\mathcal M_hY\in\mathcal H_{2k}
\right\}.
\]

\medskip
\noindent\textit{1. Spectral decomposition.}
By \cite[Proposition~3.4 and Lemma~3.5]{MRRSII},
for $k=k_b$ sufficiently large and $a>0$
sufficiently small, there exists a finite-rank
spectral projection $P$ such that
\begin{equation}\label{spectral-decomposition}
	\mathcal H_{2k_b}=U\oplus V,
	\qquad
	U=(I-P)\mathcal H_{2k_b},
	\qquad
	V=P\mathcal H_{2k_b},
	\qquad
	\dim V<\infty.
\end{equation}
The subspace $V$ consists of the generalized
eigenspaces corresponding to
\[
\operatorname{Re}\lambda>-\frac{\delta_g}{2}.
\]
On the stable subspace,
\begin{equation}\label{stable-semigroup}
	\left\|
	e^{-\tau\mathcal M_h}(I-P)Y
	\right\|_{\mathcal H_{2k_b}}
	\leq
	Ce^{-\frac{\delta_g}{2}\tau}
	\left\|(I-P)Y\right\|_{\mathcal H_{2k_b}},
	\qquad \tau\geq0.
\end{equation}

\medskip
\noindent\textit{2. Stable modes.}
Recall
\[
\partial_\tau Y=\mathcal M_hY+G,
\qquad
G=
\begin{pmatrix}
	0\\
	\mathcal E_S\bar S+G_\Theta
\end{pmatrix}.
\]
Duhamel's formula gives
\begin{align*}
	(I-P)Y(\tau)
	={}&
	e^{(\tau-\tau_0)\mathcal M_h}
	(I-P)Y(\tau_0)\\
	&+\int_{\tau_0}^{\tau}
	e^{(\tau-s)\mathcal M_h}
	(I-P)G(s)\,ds.
\end{align*}
Hence
\begin{align*}
	\|(I-P)Y(\tau)\|_{\mathcal H_{2k_b}}
	\leq{}&
	Ce^{-\frac{\delta_g}{2}(\tau-\tau_0)}
	\|(I-P)Y(\tau_0)\|_{\mathcal H_{2k_b}}\\
	&+C\int_{\tau_0}^{\tau}
	e^{-\frac{\delta_g}{2}(\tau-s)}
	\|G(s)\|_{\mathcal H_{2k_b}}\,ds.
\end{align*}
Under the bootstrap estimates
\[
\|(I-P)Y(\tau_0)\|_{\mathcal H_{2k_b}}
\lesssim e^{-\frac{\delta_g}{2}\tau_0},
\qquad
\|G(\tau)\|_{\mathcal H_{2k_b}}
\lesssim e^{-\frac{2\delta_g}{3}\tau},
\]
we obtain
\begin{equation}\label{stable-decay}
	\|(I-P)Y(\tau)\|_{\mathcal H_{2k_b}}
	\lesssim e^{-\frac{\delta_g}{2}\tau}.
\end{equation}

\medskip
\noindent\textit{3. Unstable modes and Brouwer argument.}
Projecting onto $V$, we have
\[
\frac{d}{d\tau}PY
=
\mathcal M_hPY+PG,
\qquad
PY(\tau_0)\in V.
\]
Since $\dim V<\infty$, this is a
finite-dimensional system.

By \cite[Lemma~3.6]{MRRSII}, if the forcing is
continuous in the unstable initial parameters and
\[
\|PG(\tau)\|_{\mathcal H_{2k_b}}
\leq e^{-\frac{2\delta_g}{3}\tau},
\]
for any $\Gamma>0$
and $\tau_0$ sufficiently large,
\begin{equation}
	\begin{aligned}
		\|PY(\tau_0)\|_{\mathcal H_{2k_b}}
		&\le e^{-\frac{3\delta_g}{5}\tau_0}\Longrightarrow\quad
		\|PY(\tau)\|_{\mathcal H_{2k_b}}
		\le e^{-\frac{\delta_g}{2}\tau},
	\end{aligned}
	\qquad
	\tau\in[\tau_0,\tau_0+\Gamma).
\end{equation}
Moreover, the Brouwer argument yields a choice
of $PY(\tau_0)\in V$ such that
\begin{equation}\label{unstable-decay}
	\|PY(\tau)\|_{\mathcal H_{2k_b}}
	\leq e^{-\frac{3\delta_g}{5}\tau},
	\qquad \tau\geq\tau_0.
\end{equation}
Indeed, if every choice of $PY(\tau_0)$
exited the above shrinking ball,
the corresponding exit-time map would
give a continuous retraction of the closed
ball in $V$ onto its boundary, contradicting
Brouwer's theorem.


\section{Set up and the bootstrap}
We first recall the local Cauchy theory, construct a damped profile outside the implosion core, and establish the corresponding estimates. We then specify the initial data and formulate the bootstrap assumptions for the subsequent nonlinear analysis.
	\subsection{Cauchy theory (local solution)}
We use the vacuum-compatible symmetrization of Makino--Ukai--Kawashima~\cite{MUK1986} and the local theory of Kato~\cite{Kato1975}.

\begin{theorem}[Local Cauchy theory, non-isentropic Euler]
	Let \(d \in \{2, 3\}\), \(\gamma > 1\), and \(S_* \in \mathbb{R}\). Assume
	\begin{equation}\label{local initial}
			\rho_0(x) > 0, \qquad \rho_0^{\frac{\gamma-1}{2}}, \qquad u_0, \qquad S(0,x) - S_* \in H^s(\mathbb{R}^d)
	\end{equation}
	for some \(s > 1 + \frac{d}{2}\), with the initial temperature determined by the ideal polytropic equation of state. Then there exist \(T_{\max} \in (0, \infty]\) and a unique maximal strong solution to the non-isentropic Euler equations satisfying
	\[
	\left( \rho^{\frac{\gamma-1}{2}}, u, S - S_* \right) \in C\left( [0, T_{\max}); H^s(\mathbb{R}^d) \right) \cap C^1\left( [0, T_{\max}); H^{s-1}(\mathbb{R}^d) \right),
	\]
	with \(\rho(t,x) > 0\) and \(\theta(t,x) > 0\) for all \((t,x) \in [0, T_{\max}) \times \mathbb{R}^d\). Moreover, if \(T_{\max} < \infty\), then
	\begin{equation}\label{blow up}
		\int_0^{T_{\max}} \left[ \|\nabla u(t)\|_{L^\infty(\mathbb{R}^d)} + \left\| \nabla\left( \rho^{\frac{\gamma-1}{2}} \right)(t) \right\|_{L^\infty(\mathbb{R}^d)} + \|\nabla S(t)\|_{L^\infty(\mathbb{R}^d)} \right] dt = \infty.
	\end{equation}
\end{theorem}

We claim that, for $\tau_0\gg1$, there exist
smooth, well-localized, spherically symmetric
initial data $(\rho_0,u_0,\theta_0)$, obtained
by a suitable choice of finitely many unstable
initial parameters, such that
\begin{equation}
	\bar S_0(0)=0,\qquad \bar S_0\not\equiv0,
\end{equation}
and the corresponding renormalized solution
exists globally and satisfies
\begin{equation}
	\begin{aligned}
		\tau^*&=+\infty,\\
		(\rho_T,\nabla\Psi_T,\theta_T)
		&\longrightarrow
		(\rho_P,\nabla\Psi_P,\theta_P)
		\quad\text{in }H^m_{\mathrm{loc}},\\
		S_T&\longrightarrow S_0
		\quad\text{locally},
		\qquad \tau\to+\infty.
	\end{aligned}
\end{equation}
Returning to the original variables yields finite-time implosion at $T$:
\begin{equation}
	\begin{aligned}
		\|\rho(t)\|_{L^\infty}
		&\sim c_\rho (T-t)^{-\frac{2(r-1)}{r(\gamma-1)}},\\
		\|u(t)\|_{L^\infty}
		&\sim c_u (T-t)^{-\frac{r-1}{r}},\\
		\|\theta(t)\|_{L^\infty}
		&\sim c_\theta (T-t)^{-\frac{2(r-1)}{r}},
	\end{aligned}
	\qquad t\uparrow T,
\end{equation}
where $c_\rho,c_u,c_\theta>0$.

The finite-dimensional selection of initial data
follows the framework of
\cite[Section~1.6 and Lemma~3.6]{MRRSII}.
For each admissible stable initial component
and entropy perturbation, the Brouwer argument
provides a suitable choice of the unstable
initial parameters, yielding global bootstrap
bounds.

	\subsection{Regularity and dampening of the profile outside the singularity}
	
	\textit{1. Stationary profile}
Recall \eqref{infinity-asymptotics}, as $x\to+\infty$,
	\[
	\begin{aligned}
		\sigma(x) &= \sigma_\infty e^{-rx} \left( 1 + O(e^{-rx}) \right), \\
		w(x) &= w_\infty e^{-rx} \left( 1 + O(e^{-rx}) \right).
	\end{aligned}
	\]
Consequently, as $Z\to+\infty$,
	\[
	\sigma(Z) = \frac{c_\sigma}{Z^r} \left[ 1 + O\left(\frac{1}{Z^r}\right) \right], \quad Z \to +\infty.
	\]
Using the profile relations, we obtain
	\[
	\begin{aligned}
			&Q(Z) = \frac{p+1}{p-1}\rho_P^{p-1}(Z) =\frac{Z^2\sigma^2}{p-1}= \frac{c_\rho}{Z^{2(r-1)}} \left[ 1 + O\left(\frac{1}{Z^r}\right) \right]\\
			&\rho_P(Z)=\frac{c_p}{Z^{\frac{2(r-1)}{p-1}}} \left[ 1 + O\left(\frac{1}{Z^r}\right) \right]=\frac{c_p}{Z^{\frac{\ell(r-1)}{2}}} \left[ 1 + O\left(\frac{1}{Z^r}\right) \right]\\
			&\theta_P(Z) = \rho_P^{p-1}(Z)= \frac{{c}_\theta}{Z^{2(r-1)}} \left[ 1 + O\left(\frac{1}{Z^r}\right) \right],
	\end{aligned}
	\]
Returning to the original variables, for fixed $x\neq0$,
we have $Z=|x|/\lambda\to+\infty$ as $t\uparrow T$.
	Thus,
	\begin{equation}\label{profile t x}
		\left\{
		\begin{aligned}
			\hat{\rho}_P(t,x)
			&=\left(\frac{\lambda}{\nu}\right)^{\frac{1}{\gamma-1}}
			\rho_P\left(\frac{|x|}{\lambda}\right)=\frac{c_\rho}{|x|^{\frac{2(r-1)}{p-1}}}
			\left(1+O(Z^{-r})\right),\\[6pt]
			\hat{U}_P(t,x)
			&=\frac{\lambda}{\nu}
			\partial_Z\Psi_P\left(\frac{|x|}{\lambda}\right)=\frac{c_\Psi}{x^{r-1}}
			\left(1+O(Z^{-r})\right),\\[6pt]
			\hat{\theta}_P(t,x)
			&=c_\theta\hat{\rho}_P^{p-1}(t,x)=\frac{c_\theta^*}{|x|^{2(r-1)}}
			\left(1+O(Z^{-r})\right).
		\end{aligned}
		\right.
	\end{equation}
	\textit{2. Damped profile}
	Define the dampened tail profile $\rho_{D}$:
	Let a smooth function $R_\rho(x)$ such that
	\[
	\mathcal{K}_\rho(x) =
	\begin{cases}
		0, & |x| \leq 5, \\[4pt]
		n_P - \dfrac{2(r-1)}{p-1}, & |x| \geq 10,\ n_P = n_P(d) \gg 1.
	\end{cases}
	\qquad
	\]
	 In the original variables
	\[
	\widehat{\rho}_{D}(t,x)
	=
	\widehat{\rho}_{P}(t,x)
	\exp\left(
	-\int_{0}^{x}
	\frac{\mathcal{K}_{\rho}(x')}{x'}\,dx'
	\right)
	=
	\begin{cases}
		\widehat{\rho}_{P}(t,x),
		& |x|\le 5,
		\\[2mm]
		\dfrac{c_{n,\delta}}{|x|^{n_{P}}}
		\left[1+O\!\left(e^{-r\tau}\right)\right],
		& |x|\ge 10.
	\end{cases}
	\]
	Let
	\[
	\zeta_\rho(x) = \exp\left(-\int_0^x \frac{\mathcal{K}_\rho(x')}{x'} \, dx'\right).
	\]
	Equivalently,
	\begin{equation}\label{zeta rho}
		\rho_D = \left( \frac{\nu}{\lambda} \right)^{\frac{2}{p-1}} \hat{\rho}_D = \left( \frac{\nu}{\lambda} \right)^{\frac{2}{p - 1}} \left( \frac{\lambda}{\nu} \right)^{\frac{2}{p-1}} \rho_P \left( \frac{x}{\lambda} \right) \zeta_\rho(x) = \zeta_\rho(\lambda Z) \rho_P(Z).
	\end{equation}
		Let a smooth function $\zeta_u(x) $ such that
	\[
	\zeta_u(x) =
	\begin{cases}
		1, & |x| \leq 5, \\
		0, & |x| \geq 10.
	\end{cases}
	\]
	We also define the damped velocity profile by
	\[
	U_D(t,x)=\widehat U_P(t,x)\zeta_u(x)
	=
	\begin{cases}
		\widehat U_P(t,x), & |x|\leq 5,\\[4pt]
		0, & |x|\geq 10.
	\end{cases}
	\]
	Equivalently,
\begin{equation}\label{zeta u}
		U_D(\tau, Z) = \frac{\nu}{\lambda} \hat{U}_D(t, x) = \zeta_u(\lambda Z) U_P(Z), \quad x = \frac{Z}{Z^*}.
\end{equation}
	We then let
	
	\[
	\Psi_D(\tau, Z) = -\frac{1}{r-2} + \int_0^Z U_D(\tau, z) \, dz \quad \theta_D(\tau, Z) := \rho_D^{p-1}(\tau, Z),
	\]
	then
	\[
	S_D = C_v \left( \log \theta_D - (p-1) \log \rho_D \right) + S_0 = S_0,\]
	Hence, in the interior region
	\[
	\rho_D = \rho_P, \quad \Psi_D = \Psi_P, \quad \theta_D = \theta_P, \quad 	Z \leq 5Z^*.
	\]
	\textit{3. Profile estimates}
	Set
	\[
	\alpha_P:=\frac{2(r-1)}{p-1},
	\qquad
	(a)_j:=a(a+1)\cdots(a+j-1),
	\qquad (a)_0:=1.
	\]
	By construction, for every $j\in\mathbb N^*$,
	\begin{equation*}
		-\frac{Z^j\partial_Z^j\rho_D}{\rho_D}
		=
		\begin{cases}
			(-1)^{j-1}(\alpha_P)_j
			+O\!\left(\langle Z\rangle^{-r}\right),
			& Z\leq 5Z^*,\\[6pt]
			(-1)^{j-1}(n_P)_j
			+O\!\left(\langle Z\rangle^{-r}\right),
			& Z\geq 10Z^*.
		\end{cases}
	\end{equation*}
	In particular,
	\begin{equation}\label{profile rhoD estimate}
		\left\|
		\frac{\langle Z\rangle^j\partial_Z^j\rho_D}{\rho_D}
		\right\|_{L^\infty}
		\leq C_j.
	\end{equation}
	Since the damped entropy profile is constant, $S_D=S_0$, Hence,
	\[
	\theta_D=\rho_D^{p-1}.
	\]
	Hence, for every $j\geq1$, the Fa\`a di Bruno formula and
	\eqref{profile rhoD estimate} give
	\begin{equation}\label{profile thetaD estimate}
			\begin{aligned}
			\left|\frac{\partial_Z^j\theta_D}{\theta_D}\right|
			&\leq
			C_j
			\sum_{\substack{\alpha_1,\ldots,\alpha_j\geq0\\
					\sum_{m=1}^j m\alpha_m=j}}
			\prod_{m=1}^j
			\left|\frac{\partial_Z^m\rho_D}{\rho_D}\right|^{\alpha_m}
			\lesssim \langle Z\rangle^{-j}.
		\end{aligned}
	\end{equation}
	Since
	\[
	U_P(Z) = \partial_Z \Psi_P(Z) = \frac{c_\Psi}{Z^{r-1}} \left[ 1 + O\left(\frac{1}{Z^r}\right) \right],
	\]
	and
	\[
	\langle Z \rangle^j \partial_Z^j U_D(\tau, Z) \lesssim \frac{c_j}{\langle Z \rangle^{r-1}}, \quad j \geq 0.\ 	U_D = \partial_Z \Psi_D.
	\]
Therefore
\begin{equation}\label{profile PsiD estimate}
	\left| \langle Z \rangle^{j-1} \partial_Z^j \Psi_D(\tau, Z) \right| \lesssim \frac{c_j}{\langle Z \rangle^{r-1}}.
\end{equation}
	Thus all coefficients generated by differentiating $\rho_D$, $\Psi_D$ and $\theta_D$ are smooth and satisfy the relative derivative bounds required in the weighted energy
	estimates below.
	\subsection{Perturbation variables}
We use the prescribed damped profile \((\rho_D, \Psi_D, S_0, \theta_D)\) and set
	\begin{equation}\label{decompose tlide peturbation }
		\left\{
		\begin{aligned}
			\rho_T&=\rho_D+\widetilde\rho,\\
			\Psi_T&=\Psi_D+\widetilde\Psi,\\
			S_T&=S_0+\bar S,\\
			\theta_T&=\theta_D+\widetilde\theta,\\
			u_D&=\nabla\Psi_D,
			\qquad \widetilde u=\nabla\widetilde\Psi,\\
			U_D&=\partial_Z\Psi_D,
			\qquad \widetilde U=\partial_Z\widetilde\Psi,\\
			\Phi&=\rho_P\widetilde\Psi.
		\end{aligned}
		\right.
	\end{equation}
	\textit{1. High-order and weighted energy norms}
	Choose a sufficiently large integer $m=m(d,r,\ell)$. We use $m$ throughout as the fixed highest derivative order.
		\vspace{\baselineskip}
		
	\noindent
\underline{Global Weighted Energy Norms}
	We use the weight functions
	\begin{equation}\label{chi function}
			\chi_k
		=
		\langle Z\rangle^{
			2k-2\sigma-d+\frac{2(r-1)(p+1)}{p-1}}
		\left\langle\frac{Z}{Z^*}\right\rangle^{
			2n_P+2\sigma-\frac{2(r-1)(p+1)}{p-1}},
	\end{equation}
	and the associated weighted energy norms
	\begin{equation}\label{weighted energy norms}
		\|\widetilde\rho,\widetilde\Psi,\widetilde\theta\|_{N,\sigma}^2
		:= \sum_{j=0}^N \sum_{|\alpha|=j}
		\int \chi_j
		\left[
		\frac{2\theta_D}{\rho_D} \rho_T \left|\nabla^\alpha \widetilde\rho\right|^2
		+ \rho_T^2 \left|\nabla\nabla^\alpha \widetilde\Psi\right|^2
		+ \frac{\rho_T^2}{2(\gamma-1)\theta_T} \left|\nabla^\alpha \widetilde\theta\right|^2
		\right].
	\end{equation}
\underline{Local Weighted Sobolev Norms}
Let \( 0 \leq N \leq 2k_b \) and
\begin{equation}\label{nv0}
		\nu_0 = -\frac{2(r-1)}{p-1} + \frac{\delta_g}{2},
\end{equation}
	and let the weight function be defined as follows.
	Define	
	\[
	\xi_{\nu_0,N} = \frac{1}{\langle Z \rangle^{d-2(r-1)+2(\nu_0-N)}} \zeta \left( \frac{Z}{Z^*} \right), \quad \zeta(Z) =
	\begin{cases}
		1, & Z \leq 2, \\
		0, & Z \geq 3.
	\end{cases}
	\]
	Then introduce
	\[
	\sum_{N=0}^{2k_b} \int \xi_{\nu_0,N} \left[ 2\rho_D^{p-2} \rho_T |\nabla^N \tilde{\rho}|^2 + \rho_T^2 |\nabla\nabla^N \tilde{\Psi}|^2  + \frac{\rho_T^2}{2(\gamma-1)\theta_T} |\nabla^N \widetilde{\theta}|^2\right] .
	\]
		\underline{Highest-Order Energy Norms}
	We define
	\[
	\| (\tilde{\rho}, \tilde{\Psi}, \widetilde{\theta}) \|_m^2 := \sum_{j=0}^m \sum_{|\alpha|=j} \int \frac{1}{\langle Z \rangle^{2(m-j)}} \left[ 2 \rho_D^{p-2} \rho_T |\nabla^\alpha \tilde{\rho}|^2 + \rho_T^2 |\nabla\nabla^\alpha \tilde{\Psi}|^2 + \frac{\rho_T^2}{2(\gamma-1)\theta_T} |\nabla^\alpha \widetilde{\theta}|^2 \right].
	\]
	\underline{Local Sobolev Norms}
	\[
	\| (\tilde{\rho}, \tilde{\Psi}, \tilde{\theta}) \|_{H^k(Z \leq \tilde{Z})}^2 := \sum_{|\alpha| \leq k} \int_{Z \leq \tilde{Z}} \left( |\nabla^\alpha \tilde{\rho}|^2 + |\nabla\nabla^\alpha \tilde{\Psi}|^2 + |\nabla^\alpha \tilde{\theta}|^2 \right) dZ.
	\]
	\subsection{Initial data}
	\noindent\textit{1. Initialization of the Brouwer argument.}
	Recall  that
	\[
	\Phi=\rho_P\bar\Psi,\qquad
	\Theta=\partial_\tau\Phi+aH_2\Lambda\Phi,
	\qquad
	Y=\begin{pmatrix}\Phi\\ \Theta\end{pmatrix},
	\]
	and
	\[
	\mathcal H_{2k_b}=U\oplus V,\qquad
	\dim V<\infty,\qquad V=P\mathcal H_{2k_b}.
	\]
	We denote by \(\mathcal{N}\) the nilpotent part of the matrix representing \(\mathcal{M}_h\) on \(V\):
	\begin{equation}\label{Mh}
		\mathcal{M}_h|_V = \mathcal{N} + \text{diag}.
	\end{equation}
	By the spectral gap estimate, there exist \(C, \delta_g > 0\) such that
	\[
	\left\|e^{-\tau\mathcal M_h}Y\right\|_{\mathcal H_{2k_b}}
	\le Ce^{-\frac{\delta_g}{2}\tau}
	\|Y\|_{\mathcal H_{2k_b}},
	\qquad Y\in U,\quad \tau\ge0.
	\]
	We choose the initial data at $\tau=\tau_0$ such that
	\begin{equation}\label{Y initial}
		\begin{aligned}
			\|(I-P)Y(\tau_0)\|_{\mathcal H_{2k_b}}
			\le e^{-\frac{\delta_g}{2}\tau_0}, \quad
			\|PY(\tau_0)\|_{\mathcal H_{2k_b}}
			\le e^{-\frac{3\delta_g}{5}\tau_0}.
		\end{aligned}
	\end{equation}
	The finite-dimensional component $PY(\tau_0)\in V$
	will be selected by the Brouwer argument.
	
	\noindent \textit{2.Bounds on local low Sobolev norms. }
	\begin{equation}\label{low Sobolev norms initial}
	\sum_{N=0}^{2k_b} \int \xi_{\nu_0,N} \left[ 2\rho_D^{p-2} \rho_T |\nabla^N \tilde{\rho}(\tau_0)|^2 + \rho_T^2 |\nabla\nabla^N \tilde{\Psi}(\tau_0)|^2 + \frac{\rho_T^2}{2(\gamma-1)\theta_T} |\nabla^N \widetilde{\theta}(\tau_0)|^2  \right]\leq e^{-\delta_g \tau_0}.
	\end{equation}
	
	\noindent \textit{3. Pointwise assumptions.}
	
\noindent
	\medskip
\noindent\underline{Interior region}
	For all \( 0 \leq k \leq 2m \),
	\begin{equation}\label{Interior point initial}
			\left\| \frac{\langle Z \rangle^k \partial_Z^k \tilde{\rho}(\tau_0)}{\rho_D} \right\|_{L^\infty(Z \leq Z_0^*)}
		+ \left\| \frac{\langle Z \rangle^k \partial_Z^k \widetilde{\theta}(\tau_0)}{\theta_D} \right\|_{L^\infty(Z \leq Z_0^*)}
		+ \left\| \langle Z \rangle^{r-1} \langle Z \rangle^k \nabla^k \tilde{u}(\tau_0) \right\|_{L^\infty(Z \leq Z_0^*)}
		\leq \lambda_0^{c_0}.
	\end{equation}
	
	\medskip
\noindent\underline{Exterior region}
	For all \( 0 \leq k \leq 2m \),
	\begin{equation}\label{Exterior point initial}
		\left\| \frac{Z^{k+1} \partial_Z^k \tilde{\rho}(\tau_0)}{\rho_D} \right\|_{L^\infty(Z \geq Z_0^*)}
		+ \left\| \frac{Z^{k+1} \partial_Z^k \widetilde{\theta}(\tau_0)}{\theta_D} \right\|_{L^\infty(Z \geq Z_0^*)}
		+ \left\| \frac{Z^{k+1} \nabla^k \tilde{u}(\tau_0)}{\lambda_0^{r-1}} \right\|_{L^\infty(Z \geq Z_0^*)}
		\leq \lambda_0^{C_0}.
	\end{equation}
	Taking \(\lambda_0\) sufficiently small, Hence,
	\[
	\left\| \frac{\tilde{\rho}(\tau_0)}{\rho_D} \right\|_{L^\infty} + \left\| \frac{\widetilde{\theta}(\tau_0)}{\theta_D} \right\|_{L^\infty} \leq d_0 \ll 1.
	\]
	\begin{remark}
		Throughout, $d_0$ denotes a generic sufficiently
		small constant depending on the initial data
		and $\tau_0^{-1}$, which may change from line to line.
	\end{remark}
	
	\noindent
\textit{	4. Global bounds for high energy norms. }
	We require:
	\[
	\| (\tilde{\rho}(\tau_0), \tilde{\Psi}(\tau_0), \widetilde{\theta}(\tau_0)) \|_m \leq d_0.
	\]
	We fix \(0 < \sigma(m) \ll \delta_g\) and require that, for \(\sigma = \sigma(m)\),
	\begin{equation}\label{initial energy data}
		\|\tilde{\rho}(\tau_0), \tilde{\Psi}(\tau_0), \widetilde{\theta}(\tau_0)\|_{m, \sigma} \leq d_0 e^{-\sigma\tau_0}
	\end{equation}
\noindent \textit{	5. Initial entropy perturbation.}
	 Define, using \(\theta_D = \rho_D^{p-1}\),
	 \begin{equation}\label{entropy initial}
	 	\bar{S}_0(Z) := C_v \left[ \log\left(1 + \frac{\tilde{\theta}(\tau_0, Z)}{\theta_D(\tau_0, Z)}\right) - (p-1) \log\left(1 + \frac{\tilde{\rho}(\tau_0, Z)}{\rho_D(\tau_0, Z)}\right) \right].
	 \end{equation}
	For sufficiently small \(\varepsilon_S > 0\), we require \(m \geq 2k_b + 13\) and
	\begin{equation}\label{entropy initial assumption}
			\bar{S}_0(0) = 0, \qquad \bar{S}_0 \not\equiv 0, \qquad 0 < \|\bar{S}_0\|_{H^m(Z \leq Z_a)} \leq \varepsilon_S e^{-\frac{2\delta_g}{3}\tau_0}.
	\end{equation}
	
	\subsection{Verification of the local Cauchy hypotheses}
	
	Fix an integer $3\le s\le m$. In addition to the preceding bounds, choose
	\[
	n_P(\gamma-1)>\frac d2,
	\qquad \widetilde u(\tau_0),\ \bar S_0\in L^2(\mathbb R^d).
	\]
	The last two conditions hold for compactly supported velocity and entropy
	perturbations. The profile bounds, the pointwise initial estimates, and the
	\[
	\partial_Z \left( \rho_T^{\gamma - 1} \right) = (\gamma - 1) \rho_T^{\gamma - 2} \partial_Z \rho_T,
	\]
	Hence
	\[
	\left| \partial_Z \left( \rho_T^{\gamma - 1} \right) \right| \lesssim \rho_D^{\gamma - 2} \rho_D Z^{-1} = \rho_D^{\gamma - 1} Z^{-1}.
	\]
	Define
	\[
	q_0 = \frac{\tilde{\rho}}{\rho_D}, \qquad h_0 = \frac{\tilde{\theta}}{\theta_D},
	\]
	The initial entropy satisfies
	\[
	\bar{S}_0 = C_v \left[ \log(1 + h_0) - (p - 1) \log(1 + q_0) \right].
	\]
	where
	\[
	\begin{aligned}
		|\partial_Z^k q_0|
		&= \left| \sum_{j=0}^{k} \binom{k}{j} \partial_Z^j \tilde{\rho} \, \partial_Z^{k-j} \left( \rho_D^{-1} \right) \right| \\
		&\lesssim_k \sum_{j=0}^{k} \left( \lambda_0^{C_0} \rho_D Z^{-j-1} \right) \left( \rho_D^{-1} Z^{-(k-j)} \right) \\
		&\lesssim_k \lambda_0^{C_0} Z^{-k-1}.
	\end{aligned}
	\]	
	The same holds for the temperature:
	\[
	|\partial_Z^k q_0| + |\partial_Z^k h_0| \lesssim_k \lambda_0^{C_0} Z^{-k-1}, \qquad 0 \leq k \leq s.
	\]
 for $Z\ge10Z_0^*$,
	\[
	\begin{aligned}
		\bigl|\nabla^k\bigl(\rho_T(\tau_0)^{\gamma-1}\bigr)\bigr|
		&\lesssim_{s,\tau_0} Z^{-n_P(\gamma-1)-k},
		&&0\le k\le s,\\[3pt]
		|\nabla^k\widetilde u(\tau_0)|+|\nabla^k\bar S_0|
		&\lesssim_{s,\tau_0} Z^{-1-k},
		&&1\le k\le s.
	\end{aligned}
	\]
	Since
\[
\begin{aligned}
	\int_{|y| \geq 10 Z_0^*} \left| \nabla^k \left( \rho_T(\tau_0)^{\gamma - 1} \right) \right|^2 dy
	&\lesssim \int_{10 Z_0^*}^{\infty} Z^{d-1} \, Z^{-2n_P(\gamma - 1) - 2k} \, dZ \\
	&= \int_{10 Z_0^*}^{\infty} Z^{d-1 - 2n_P(\gamma - 1) - 2k} \, dZ< \infty
\end{aligned}
\]
and
\[
\begin{aligned}
	\int_{|y| \geq 10 Z_0^*} \left( |\nabla^k \tilde{u}(\tau_0)|^2 + |\nabla^k \bar{S}_0|^2 \right) dy
	&\lesssim \int_{10 Z_0^*}^{\infty} Z^{d-1} \left( Z^{-1-k} \right)^2 dZ \\
	&= \int_{10 Z_0^*}^{\infty} Z^{-2k} \, dZ< \infty
\end{aligned}
\]
	smoothness on bounded sets and the compact support of $u_D(\tau_0)$ imply
	\[
	\bigl(\rho_T(\tau_0)^{\gamma-1},\ u_T(\tau_0),\ \bar S_0\bigr)
	\in H^s(\mathbb R^d).
	\]
	Recalling that $\rho_T$ is the renormalized square-root density, the fixed
	initial change of scale and the relative smallness assumptions yield
	\[
	\rho_0>0,\qquad \theta_0>0,\qquad
	\bigl(\rho_0^{\frac{\gamma-1}{2}},\ u_0,\ S_{0}-S_*\bigr)
	\in H^s(\mathbb R^d).
	\]
	Thus the local Cauchy theorem applies.
	
	\begin{remark}[Finite-codimensional initial data]
		Following \cite[Section~1.6 and Lemma~3.6]{MRRSII},
		we decompose
		\[
		\mathcal H_{2k_b}=U\oplus V,
		\qquad \dim V<\infty.
		\]
		For fixed admissible $(I-P)Y(\tau_0)$ and
		$\bar S_0$, only $PY(\tau_0)\in V$ is adjusted.
		The temperature is determined by
		\[
		\theta_T(\tau_0,Z)
		=\rho_T^{p-1}(\tau_0,Z)e^{\bar S_0(Z)/C_v}.
		\]
		Thus, no additional unstable parameters arise
		from the temperature, and the finite-dimensional
		selection follows the Brouwer argument of
		\cite[Section~11.3]{MRRSII}.
	\end{remark}
	
	\subsection{Bootstrap bounds}
	Let $[\tau_0,\tau^*)$ be the maximal interval
	on which the following bootstrap bounds hold,
	where $\tau_0<\tau^*\le+\infty$:
	
	\noindent
	\textit{1. Control of the unstable modes:}Recall \eqref{Mh}, assume
	\begin{equation}\label{unstable bootstrap}
		\left\| e^{-\tau \mathcal{N}} P Y(\tau) \right\|_{\mathbb{H}_{2k_b}} \le e^{-\frac{19\delta_g}{30} \tau}.
	\end{equation}
	
	\begin{remark}
		The strong and weak bootstrap bounds serve different purposes.
		Recall the Jordan decomposition on $V$:
		\begin{equation*}
			\mathcal M_h|_V=A+\mathcal{N},
			\qquad \mathcal{N}^J=0.
		\end{equation*}
		By the Brouwer argument of \cite[Lemma~3.5]{MRRSNLS},
		applied to
		\begin{equation*}
			W(\tau)
			=e^{\frac{19\delta_g}{30}\tau}
			e^{-\tau \mathcal{N}}PY(\tau),
		\end{equation*}
		one can choose $PY(\tau_0)\in V$ such that
		\begin{equation*}
			\begin{aligned}
				\|W(\tau)\|_V
				&\le 1,\\
				\|PY(\tau)\|_{\mathcal H_{2k_b}}
				&\lesssim (1+\tau)^{J-1}
				e^{-\frac{19\delta_g}{30}\tau}
				\lesssim e^{-\frac{3\delta_g}{5}\tau}
				\le e^{-\frac{\delta_g}{2}\tau},
				\qquad \tau\in[\tau_0,\tau^*).
			\end{aligned}
		\end{equation*}
		Thus, the exponent $19\delta_g/30$ is used
		for the Brouwer exit argument, while
		$\delta_g/2$ suffices for the remaining
		bootstrap estimates.
	\end{remark}

	
	\noindent\textit{2. Local decay of low Sobolev norms:}
	\noindent Assume
	\begin{equation}\label{low sobolev boots}
		\|(\tilde{\rho}, \tilde{\Psi}, \widetilde{\theta})\|_{H^k(Z\le \widehat{Z})} \le \widehat{Z}^C e^{-\frac{3\delta_g}{8}\tau}.
	\end{equation}
	Here the Sobolev norm is taken on the whole smooth domain, since there is no entropy interface.
	
	\noindent
	\textit{3. Global weighted energy bound:}
	Define the weight functions
	\begin{equation}\label{weighted boots}
			\chi_k = \langle Z \rangle^{2k - 2\sigma - d + \frac{2(r-1)(p+1)}{p-1}}
		\left\langle \frac{Z}{Z^*} \right\rangle^{2n_P + 2\sigma - \frac{2(r-1)(p+1)}{p-1}}
	\end{equation}
such that
	\[
	\left\| \tilde{\rho}, \tilde{\Psi}, \widetilde{\theta} \right\|_{m, \sigma}^2 \le e^{-2\sigma \tau}.
	\]
	\noindent
	\textit{4. Pointwise bounds:}
\begin{equation}\label{point}
		\begin{cases}
		0 \le k \le m - 2, & \left\| \dfrac{\langle Z \rangle^k \tilde{\rho}_k}{\rho_D} \right\|_{L^\infty}+\left\| \dfrac{\langle Z \rangle^k \widetilde{\theta}_k}{\theta_D} \right\|_{L^\infty} + \left\| \langle Z \rangle^k \langle Z \rangle^{r-1} \tilde{u}_k \right\|_{L^\infty(Z \le Z^*)} \le d, \\[10pt]
		0 \le k \le m - 1, & \left\| \langle Z \rangle^k \langle Z \rangle^{r-1} \left\langle \dfrac{Z}{Z^*} \right\rangle^{-(r-1)} \tilde{u}_k \right\|_{L^\infty(1 \le Z)} \le d.
	\end{cases}
\end{equation}
	\begin{proposition}[Bootstrap improvement]
		Assume that the bootstrap bounds hold on
		$[\tau_0,\tau^*)$, where $\tau^*$ is maximal
		and $\tau_0$ is sufficiently large.
		Then the following hold.
		
		\medskip
		\noindent\textit{1. Exit criterion.}
		All bootstrap bounds, except for the
		finite-dimensional unstable component, can
		be strictly improved. Consequently,
		if $\tau^*<+\infty$, the solution can exit
		the bootstrap regime \eqref{unstable bootstrap} only through the
		unstable projection $PY$.
		
		\medskip
		\noindent\textit{2. Forcing estimate.}
		Recall
		\[
		\partial_\tau Y=\mathcal M_hY+G,
		\qquad
		G=
		\begin{pmatrix}
			0\\
			\mathcal E_S\bar S+G_\Theta
		\end{pmatrix}.
		\]
		Then
		\begin{equation}\label{bootstrap-forcing}
			\|G(\tau)\|_{\mathcal H_{2k_b}}
			\le e^{-\frac{2\delta_g}{3}\tau},
			\qquad
			\tau\in[\tau_0,\tau^*).
		\end{equation}
	\end{proposition}
	
	The finite-dimensional unstable component satisfies
	\[
	\partial_\tau(PY)=\mathcal M_hPY+PG.
	\]
	Using the preceding proposition, the initial
	unstable parameters are selected by the
	Brouwer argument of \cite[Lemma~3.5]{MRRSNLS},
	which prevents finite-time exit.
	
	\begin{remark}
		The unstable-mode assumption implies
		\[
		\|PY(\tau)\|_{\mathcal H_{2k_b}}
		\le e^{-\frac{\delta_g}{2}\tau},
		\qquad \tau\in[\tau_0,\tau^*).
		\]
		Under this weaker assumption, we establish the
		strict improvement of the remaining bootstrap bounds,
		together with
		\[
		\|G(\tau)\|_{\mathcal H_{2k_b}}
		\le e^{-\frac{2\delta_g}{3}\tau},
		\qquad \tau\in[\tau_0,\tau^*).
		\]
	For each admissible stable initial component and
	entropy perturbation, the Brouwer argument
	provides a choice of $PY(\tau_0)\in V$ such that
	\begin{equation*}
		\tau^*=+\infty.
	\end{equation*}
	\end{remark}
	\section{Global non-renormalized estimate}
	\subsection{Translation back to the original variables}
	We now translate the bootstrap assumptions back to the original variables.
	The following estimates apply to the full solution
	$(\hat{\rho},\hat{u},\hat{\theta})$
	rather than the perturbation variables, and only in the exterior region
	$|x|\geq 10$.

		\noindent
	\textit{Exterior weighted Sobolev bounds.}
		The weighted bootstrap estimates yield, for $0\le k\le m$,
		\begin{equation}\label{hat u weighted estimate}
				\int_{|x|\ge 10}
			\langle x\rangle^{-d+2k}
			|\nabla^k\widehat u|^2\,dx
			\lesssim 1.
		\end{equation}
		Moreover, on the fixed annulus $10\le |x|\le 12$,
		\begin{equation}\label{hat rho weighted theta}
				\int_{10\le |x|\le 12}
			|\nabla^k\widehat\rho|^2\,dx
			+
			\int_{10\le |x|\le 12}
			|\nabla^k\widehat\theta|^2\,dx
			\lesssim 1.
		\end{equation}
		
		\noindent
	\textit{Exterior pointwise bounds.}
		The pointwise bootstrap estimates imply,
		for $0\le k\le m/2$,
		\begin{equation}\label{hat point estimate}
				\begin{aligned}
				&\left\|
				\frac{\langle x\rangle^k
					\nabla^k\widehat\rho}{\rho_D}
				\right\|_{L^\infty(|x|\ge10)}
				+
				\left\|
				\frac{\langle x\rangle^k
					\nabla^k\widehat\theta}{\theta_D}
				\right\|_{L^\infty(|x|\ge10)}
				+
				\left\|
				\langle x\rangle^k\nabla^k\widehat u
				\right\|_{L^\infty(|x|\ge10)}
				\lesssim 1.
			\end{aligned}
		\end{equation}

	\subsection{Exterior density estimates Improvement}
	We let
	\[\rho_I(x) = \frac{C_{n,\delta}}{|x|^{n_P}}\]
	By definition,
	\[
	\left|\frac{\rho_I-\rho_D}{\rho_D}\right|
	\lesssim e^{-r\tau},
	\qquad |x|\ge 10.
	\]
	Choose a smooth function $\zeta$ satisfying
	\[
	\zeta(x)=0,\qquad |x|\le 10,
	\]
	and
	\begin{equation}\label{Zeta function}
		\langle x\rangle|\nabla\zeta(x)|
		\lesssim
		\zeta(x)+\mathbf{1}_{\{10\le |x|\le 12\}}.
	\end{equation}
	The density equation takes the same form as in
	\cite[Section~5]{MRRSII}:
	\[
	\partial_t\widehat\rho
	+2\widehat u\cdot\nabla\widehat\rho
	+\widehat\rho\operatorname{div}\widehat u=0,
	\qquad
	\partial_t\widehat\rho_I=0.
	\]
	We follow the weighted transport estimates of
	\cite{MRRSII}, using the exterior velocity bounds.
	First, with
	\[
	\zeta^2(x)\sim\langle x\rangle^{-d-2\sigma},
	\]
	we obtain the required integrability of
	$\widehat\rho/\widehat\rho_I$.
	Next, taking
	\[
	\mu=\min\{1,2(r-1)\}>0,
	\qquad
	0<2\sigma<\mu,
	\qquad
	\zeta^2(x)\sim
	\langle x\rangle^{-d-2\sigma+\mu},
	\]
	the same argument applied to
	$\widehat\rho-\widehat\rho_I$ yields
	\begin{equation}\label{origin weighted estimate}
		\int_{|x|\ge12}
		\langle x\rangle^{-d-2\sigma+\mu+2k}
		\left|
		\frac{\nabla^k(\widehat\rho-\widehat\rho_I)}
		{\widehat\rho_I}
		\right|^2 dx
		\le \ell_0,
		\qquad 0\le k\le m-1.
	\end{equation}
	By the radial Sobolev embedding and
	\[
	\left|
	\frac{\widehat\rho_I-\widehat\rho_D}
	{\widehat\rho_D}
	\right|
	\lesssim e^{-r\tau},
	\]
	we obtain
	\begin{equation}\label{origin  point estimate}
		\left\|
		\langle x\rangle^{k+\frac{\mu}{2}-\sigma}
		\frac{\nabla^k(\widehat\rho-\widehat\rho_D)}
		{\widehat\rho_D}
		\right\|_{L^\infty(|x|\ge12)}
		\lesssim d_0,
		\qquad 0\le k\le m-2.
	\end{equation}
	Returning to the renormalized variables gives
	\begin{equation}\label{Exterior peturbation rho estimate}
		\begin{aligned}
			&\int_{Z\ge12Z^*}
			\langle Z\rangle^{-d+2k}
			\left\langle\frac{Z}{Z^*}\right\rangle^{\mu-2\sigma}
			\left|\frac{\nabla^k\widetilde\rho}{\rho_D}\right|^2
			\le d_0,
			\qquad 0\le k\le m-1,\\
			&\left\|
			\left\langle\frac{Z}{Z^*}\right\rangle^{
				\frac{\mu}{2}-\sigma}
			\frac{\langle Z\rangle^k\nabla^k\widetilde\rho}
			{\rho_D}
			\right\|_{L^\infty(Z\ge12Z^*)}
			\lesssim d_0,
			\qquad 0\le k\le m-2.
		\end{aligned}
	\end{equation}
	\subsection{Exterior temperature estimates Improvement}
	
	\noindent
	Define the time-independent exterior temperature tail
	\[
	\widehat\theta_I=\widehat\rho_I^{p-1}
	=C_{n,\delta}^{\,p-1}|x|^{-(p-1)n_P}.
	\]
	Then
	\[
	\frac{\nabla\widehat\theta_I}{\widehat\theta_I}
	=-(p-1)n_P\frac{x}{|x|^2},
	\qquad
	\left|
	\nabla^j\!\left(
	\frac{\nabla\widehat\theta_I}{\widehat\theta_I}
	\right)
	\right|
	\lesssim \frac{C_j}{\langle x\rangle^{j+1}}.
	\]
	Set, as before,
	\[
	g=\frac{\widehat\theta-\widehat\theta_I}{\widehat\theta_I},
	\qquad
	\widehat\theta=\widehat\theta_I(1+g).
	\]
Since \(\partial_t \widehat{\theta}_I = 0\), the temperature equation gives
	\[
	\partial_t g+2\widehat u\cdot\nabla g
	=-2(1+g)
	\left[
	\widehat u\cdot\frac{\nabla\widehat\theta_I}{\widehat\theta_I}
	+(\gamma-1)\operatorname{div}\widehat u
	\right].
	\]
	Also,
	\[
	g
	=\frac{\widehat\theta_D}{\widehat\theta_I}
	\frac{\widehat\theta-\widehat\theta_D}{\widehat\theta_D}
	+\frac{\widehat\theta_D-\widehat\theta_I}{\widehat\theta_I}
	=\frac{\widehat\theta_D}{\widehat\theta_I}
	\frac{\widetilde\theta}{\theta_D}
	+\frac{\widehat\theta_D-\widehat\theta_I}{\widehat\theta_I}.
	\]
	The relative bootstrap assumption gives, for $0\le j\le m-2$,
	\[
	\left|
	\partial_Z^j\!\left(\frac{\widetilde\theta}{\theta_D}\right)
	\right|
	\lesssim
	\sum_{a=0}^j
	\frac{|\partial_Z^a\widetilde\theta|}
	{\theta_D\langle Z\rangle^{j-a}}
	\lesssim \frac{d}{\langle Z\rangle^j},
	\]
	hence, with $Z=Z^*x$,
	\[
	\left|
	\nabla_x^j\!\left(\frac{\widetilde\theta}{\theta_D}\right)
	\right|
	\lesssim \frac{d}{\langle x\rangle^j}.
	\]
	Write
	\[
	\widehat\rho_D=\widehat\rho_I(1+h_\rho),
	\qquad
	\widehat\rho_I=\frac{C_{n,\delta}}{|x|^{n_P}}.
	\]
	From the exterior profile expansion,
	\begin{equation}\label{h estimate}
		|\nabla_x^j h_\rho|
		\lesssim e^{-r\tau}\langle x\rangle^{-r-j},
		\qquad 0\le j\le m.
	\end{equation}
	Since
	\[
	\frac{\widehat\theta_D}{\widehat\theta_I}
	=\left(\frac{\widehat\rho_D}{\widehat\rho_I}\right)^{p-1}
	=(1+h_\rho)^{p-1},
	\]
	Hence,
	\[
	\frac{\widehat\theta_D-\widehat\theta_I}{\widehat\theta_I}
	=(1+h_\rho)^{p-1}-1.
	\]
	By the Fa\`a di Bruno formula, for $j\ge1$,
\[
\begin{aligned}
	\nabla_x^j \big[ (1 + h_\rho)^{p-1} - 1 \big]
	={}& \sum_{m_1 + 2m_2 + \cdots + jm_j = j} C_{m_1, \dots, m_j} \frac{d^M}{ds^M} \big[ (1 + s)^{p-1} - 1 \big] \bigg|_{s = h_\rho} \\
	&\times \prod_{\ell=1}^j (\nabla_x^\ell h_\rho)^{m_\ell}, \qquad M = m_1 + \cdots + m_j.
\end{aligned}
\]
	Thus
	\begin{equation}\label{theta D I estimate}
			\left|
		\nabla_x^j\!\left(
		\frac{\widehat\theta_D-\widehat\theta_I}{\widehat\theta_I}
		\right)
		\right|
		\lesssim e^{-r\tau}\langle x\rangle^{-r-j},
		\qquad 0\le j\le m.
	\end{equation}
	Let
	\[
	h_D=\frac{\widehat\theta_D-\widehat\theta_I}{\widehat\theta_I}.
	\]
	Then
	\[
	g=(1+h_D)\frac{\widetilde\theta}{\theta_D}+h_D,
	\]
	and therefore
	\[
	\nabla_x^j g
	=
	\nabla_x^j\!\left(\frac{\widetilde\theta}{\theta_D}\right)
	+\nabla_x^j h_D
	+\sum_{a=0}^{j}
	C_{a,j}\nabla_x^a h_D\,
	\nabla_x^{j-a}\!\left(\frac{\widetilde\theta}{\theta_D}\right).
	\]
	Hence, after taking $\tau_0$ sufficiently large,
	\[
	|\nabla_x^j g|
	\lesssim \frac{d}{\langle x\rangle^j},
	\qquad
	0\le j\le m-2,
	\qquad |x|\ge10.
	\]
	In particular, $|1+g|\lesssim1$.
	For $0\le k\le m-1$,
	\begin{equation}\label{div u estimate}
			\left|
		\nabla^k\!\left(
		\widehat u\cdot\frac{\nabla\widehat\theta_I}{\widehat\theta_I}
		+(\gamma-1)\operatorname{div}\widehat u
		\right)
		\right|
		\lesssim
		C_k|\nabla^{k+1}\widehat u|
		+C_k\sum_{j=0}^{k}
		\frac{|\nabla^j\widehat u|}{\langle x\rangle^{k-j+1}}.
	\end{equation}
	Choose
	\[
	0<2\sigma<\mu,
	\qquad
	\mu:=\min\{1,2(r-1)\}>0.
	\]
	Since $-2\sigma+\mu-2<0$, the exterior weighted estimates for $\widehat u$ imply
	\begin{equation}\label{hat u estimate}
			\int_{|x|\ge10}
		\langle x\rangle^{-d-2\sigma+\mu+2k}
		\left|
		\nabla^k\!\left(
		\widehat u\cdot\frac{\nabla\widehat\theta_I}{\widehat\theta_I}
		+(\gamma-1)\operatorname{div}\widehat u
		\right)
		\right|^2dx
		\lesssim C_k.
	\end{equation}
	The exterior pointwise bounds also give
	\[
	|\nabla^j\widehat u|
	\lesssim \langle x\rangle^{-j},
	\qquad 0\le j\le \left\lfloor\frac m2\right\rfloor,
	\qquad |x|\ge10,
	\]
	hence
	\[
	\left|
	\nabla^j\!\left(
	\widehat u\cdot\frac{\nabla\widehat\theta_I}{\widehat\theta_I}
	+(\gamma-1)\operatorname{div}\widehat u
	\right)
	\right|
	\lesssim \frac{C_j}{\langle x\rangle^{j+1}},
	\qquad
	0\le j\le \left\lfloor\frac m2\right\rfloor-1.
	\]
	Let $\zeta$ be smooth and radial, with
	\[
	\zeta^2(x)=
	\begin{cases}
		0, & |x|\le10,\\
		>0, & 10<|x|<12,\\
		\langle x\rangle^{-d-2\sigma+\mu}, & |x|\ge12,
	\end{cases}
	\]
	and
	\[
	|\nabla\zeta^2|
	\lesssim
	\frac{\zeta^2}{\langle x\rangle}
	+\mathbf 1_{\{10\le|x|\le12\}}.
	\]
	On the fixed annulus $10\le|x|\le12$, the previously established weighted bounds give
	\begin{equation}\label{u, g weighted estimate}
		\sum_{j=0}^{m}
		\int_{10\le|x|\le12}
		\big(|\nabla^j\widehat u|^2+|\nabla^j g|^2\big)\,dx
		\lesssim C_m.
	\end{equation}
	Set
	\[
	w_k=\zeta^2\langle x\rangle^{2k},
	\qquad
	\mathcal E_k
	=\sum_{|\alpha|=k}
	\int_{|x|\ge10}w_k|\nabla^\alpha g|^2\,dx.
	\]
	For $|x|\ge12$,
	\[
	w_k=\langle x\rangle^{-d-2\sigma+\mu+2k},
	\qquad
	|\nabla w_k|\lesssim C_k\frac{w_k}{\langle x\rangle},
	\]
	whereas on $10\le|x|\le12$,
	\begin{equation}\label{wk  bounded square estimate}
			0<w_k\le C_k,
		\qquad
		|\nabla w_k|\le C_k.
	\end{equation}
	Applying $\nabla^\alpha$, $|\alpha|=k\le m-1$, to the equation for $g$ gives
	\[
	\begin{aligned}
		\partial_t\nabla^\alpha g
		+2\widehat u\cdot\nabla\nabla^\alpha g
		={}&-2\sum_{\substack{\beta+\gamma=\alpha\\|\beta|\ge1}}
		C_{\alpha,\beta}\nabla^\beta\widehat u\cdot\nabla\nabla^\gamma g\\
		&-2(1+g)\nabla^\alpha\!\left(
		\widehat u\cdot\frac{\nabla\widehat\theta_I}{\widehat\theta_I}
		+(\gamma-1)\operatorname{div}\widehat u
		\right)\\
		&-2\sum_{\substack{\beta+\gamma=\alpha\\|\beta|\ge1}}
		C_{\alpha,\beta}\nabla^\beta g\,
		\nabla^\gamma\!\left(
		\widehat u\cdot\frac{\nabla\widehat\theta_I}{\widehat\theta_I}
		+(\gamma-1)\operatorname{div}\widehat u
		\right).
	\end{aligned}
	\]
	Multiplying by $w_k\nabla^\alpha g$ and integrating, the transport term satisfies
	\[
	-2\int w_k\nabla^\alpha g\,
	\widehat u\cdot\nabla\nabla^\alpha g\,dx
	=
	\int \operatorname{div}(w_k\widehat u)|\nabla^\alpha g|^2\,dx.
	\]
	For $|x|\ge12$,
	\[
	|\operatorname{div}(w_k\widehat u)|
	\lesssim \frac{w_k}{\langle x\rangle},
	\]
	while on $10\le|x|\le12$, using \eqref{u, g weighted estimate} and \eqref{wk  bounded square estimate}
	\[
	\left|
	\int_{10\le|x|\le12}
	\operatorname{div}(w_k\widehat u)|\nabla^\alpha g|^2\,dx
	\right|
	\lesssim C_m.
	\]
	Hence
	\[
	\left|-2\int w_k\nabla^\alpha g\,
	\widehat u\cdot\nabla\nabla^\alpha g\,dx\right|\lesssim C_k\mathcal E_k+C_m.
	\]
	For the commutator term
	\[
	\int_{|x|\ge10}
	w_k|\nabla^\alpha g|\,|\nabla^\beta\widehat u|\,
	|\nabla\nabla^\gamma g|\,dx,
	\qquad |\beta|+|\gamma|=k,
	\]
	first assume $|x|\ge12$. If $1\le|\beta|\le k/2$, set
	\[
	s=|\gamma|+1=k-|\beta|+1\le k.
	\]
	Then
	\[
	|\nabla^\beta\widehat u|\lesssim \langle x\rangle^{-|\beta|},
	\qquad
	w_k\langle x\rangle^{-2|\beta|}
	=\langle x\rangle^{-2}w_s\le w_s,
	\]
	so
	\[
	\int_{|x|\ge12}
	w_k|\nabla^\alpha g|\,|\nabla^\beta\widehat u|\,
	|\nabla\nabla^\gamma g|\,dx
	\lesssim
	C_k\mathcal E_k^{1/2}\mathcal E_s^{1/2}.
	\]
	If $|\beta|>k/2$, then $s=|\gamma|+1\le\lfloor m/2\rfloor$ and
	\[
	|\nabla\nabla^\gamma g|
	\lesssim d\langle x\rangle^{-s}.
	\]
	Also,
	\[
	w_k\langle x\rangle^{-2s}
	=
	\langle x\rangle^{-2\sigma+\mu-2}
	\langle x\rangle^{-d+2|\beta|}
	\lesssim
	\langle x\rangle^{-d+2|\beta|}.
	\]
	Therefore
	\[
	\int_{|x|\ge12}
	w_k|\nabla^\alpha g|\,|\nabla^\beta\widehat u|\,
	|\nabla\nabla^\gamma g|\,dx
	\lesssim C_k\mathcal E_k^{1/2}.
	\]
	On $10\le|x|\le12$, the same two cases, using \eqref{u, g weighted estimate} and \eqref{wk  bounded square estimate}, give
	\[
	\int_{10\le|x|\le12}
	w_k|\nabla^\alpha g|\,|\nabla^\beta\widehat u|\,
	|\nabla\nabla^\gamma g|\,dx
	\lesssim C_m.
	\]
	Thus
	\[
	\left|	\int_{|x|\ge10}
	w_k|\nabla^\alpha g|\,|\nabla^\beta\widehat u|\,
	|\nabla\nabla^\gamma g|\,dx,\right|
	\lesssim C_k\sum_{j=0}^{k}\mathcal E_j+C_m.
	\]
	For the term with all derivatives on the coefficient, and using \eqref{div u estimate}, Cauchy--Schwarz gives directly
	\[
	\begin{aligned}
		&\left|
		2\int_{|x|\ge10}
		w_k(1+g)\nabla^\alpha g\,
		\nabla^\alpha\!\left(
		\widehat u\cdot\frac{\nabla\widehat\theta_I}{\widehat\theta_I}
		+(\gamma-1)\operatorname{div}\widehat u
		\right)dx
		\right|\\
	\qquad\lesssim	&
		C_k\mathcal E_k^{1/2}
		\lesssim C_k\mathcal E_k+C_k.
	\end{aligned}
	\]
	Finally consider
	\[
	\int_{|x|\ge10}
	w_k|\nabla^\alpha g|\,|\nabla^\beta g|\,
	\left|
	\nabla^\gamma\!\left(
	\widehat u\cdot\frac{\nabla\widehat\theta_I}{\widehat\theta_I}
	+(\gamma-1)\operatorname{div}\widehat u
	\right)
	\right|dx.
	\]
	For $|x|\ge12$, if $|\beta|\le k/2$, then combined with \eqref{hat u estimate}
	\[
	|\nabla^\beta g|\lesssim d\langle x\rangle^{-|\beta|},
	\qquad
	w_k\langle x\rangle^{-2|\beta|}=w_{|\gamma|},
	\]
	hence
	\[
	\int_{|x|\ge10}
	w_k|\nabla^\alpha g|\,|\nabla^\beta g|\,
	\left|
	\nabla^\gamma\!\left(
	\widehat u\cdot\frac{\nabla\widehat\theta_I}{\widehat\theta_I}
	+(\gamma-1)\operatorname{div}\widehat u
	\right)
	\right|dx \lesssim C_k\mathcal E_k^{1/2}.
	\]
	If $|\beta|>k/2$, then $|\gamma|\le\lfloor m/2\rfloor-1$ and
	\[
	\left|
	\nabla^\gamma\!\left(
	\widehat u\cdot\frac{\nabla\widehat\theta_I}{\widehat\theta_I}
	+(\gamma-1)\operatorname{div}\widehat u
	\right)
	\right|
	\lesssim \langle x\rangle^{-|\gamma|-1},
	\]
	while
	\[
	w_k\langle x\rangle^{-2(|\gamma|+1)}\le w_{|\beta|}.
	\]
	Thus\[
	\int_{|x|\ge10}
	w_k|\nabla^\alpha g|\,|\nabla^\beta g|\,
	\left|
	\nabla^\gamma\!\left(
	\widehat u\cdot\frac{\nabla\widehat\theta_I}{\widehat\theta_I}
	+(\gamma-1)\operatorname{div}\widehat u
	\right)
	\right|dx\lesssim C_k\mathcal E_k^{1/2}\mathcal E_{|\beta|}^{1/2}.
	\]
	On $10\le|x|\le12$, using the same low-order pointwise bounds and the local $L^2$ bounds gives a contribution bounded by $C_m$. Therefore
	\[
		\int_{|x|\ge10}
	w_k|\nabla^\alpha g|\,|\nabla^\beta g|\,
	\left|
	\nabla^\gamma\!\left(
	\widehat u\cdot\frac{\nabla\widehat\theta_I}{\widehat\theta_I}
	+(\gamma-1)\operatorname{div}\widehat u
	\right)
	\right|dx
	\lesssim C_k\sum_{j=0}^{k}\mathcal E_j+C_m.
	\]
	Combining the above estimates,
	\[
	\frac{d}{dt}\mathcal E_k
	\le C_k\sum_{j=0}^{k}\mathcal E_j+C_k,
	\qquad 0\le k\le m-1.
	\]
	Set
	\[
	\overline{\mathcal E}_{m-1}
	=\sum_{k=0}^{m-1}\mathcal E_k.
	\]
	By Gronwall's inequality,
	\[
	\begin{aligned}
		\frac{d}{dt}\overline{\mathcal E}_{m-1}
		\le C_m\overline{\mathcal E}_{m-1}+C_m,
	\end{aligned}
	\]
	we can obtain
	\[
	\overline{\mathcal E}_{m-1}(t)
	\le
	e^{C_m(t-T_0)}
	\left[
	\overline{\mathcal E}_{m-1}(T_0)+C_m(t-T_0)
	\right].
	\]
	At $t=T_0$, \eqref{theta D I estimate} and\eqref{Exterior point initial} yield
	\begin{equation*}
		\begin{aligned}
			|\nabla^k g(T_0,x)|
			&\lesssim C_k\left(
			\lambda_0^{C_0+1}\langle x\rangle^{-k-1}
			+e^{-r\tau_0}\langle x\rangle^{-k-r}
			\right),
		\end{aligned}
	\end{equation*}
	and consequently,
	\[
	\overline{\mathcal E}_{m-1}(T_0)
	\lesssim C_m\left(
	\lambda_0^{2(C_0+1)}+e^{-2r\tau_0}
	\right)\lesssim C_m e^{-2r\tau_0},
	\qquad C_0+1\ge r.
	\]
	Choosing $\tau_0$ sufficiently large and
	$T-T_0$ sufficiently small such that
	\[
	C_m e^{-2r\tau_0}
	+C_m|T-T_0|\ll\ell_0,
	\]
	we obtain
	\[
		\sum_{k=0}^{m-1}
	\int_{|x|\ge12}
	\langle x\rangle^{-d-2\sigma+\mu+2k}
	|\nabla^k g|^2\,dx
	\le\ell_0.
	\]
	For $|x|\ge12$, let
	\[
	F_k(R)=\partial_R^k g(R),
	\qquad
	a_k=2k+\mu-2\sigma>0.
	\]
	Then
	\[
	R^{a_k}|F_k(R)|^2
	=-\int_R^\infty\frac{d}{dS}
	\left(S^{a_k}|F_k(S)|^2\right)dS,
	\]
	hence
	\[
	R^{a_k}|F_k(R)|^2
	\lesssim
	\int_R^\infty S^{a_k-1}|F_k(S)|^2dS
	+
	\int_R^\infty S^{a_k+1}|F_k'(S)|^2dS.
	\]
	Using the weighted estimates at orders $k$ and $k+1$,
	\[
	R^{2k+\mu-2\sigma}|\partial_R^k g(R)|^2
	\lesssim C_m d_0,
	\qquad 0\le k\le m-2.
	\]
	After decreasing the initial-data constant $d_0$ if necessary, we keep the same notation and obtain
	\[
	\left\|
	\langle x\rangle^{k+\frac\mu2-\sigma}\nabla^k g
	\right\|_{L^\infty(|x|\ge12)}
	\le d_0,
	\qquad 0\le k\le m-2.
	\]
	Since
	\[
	\widehat\theta-\widehat\theta_I=\widehat\theta_I g,
	\]
	Hence,
	\[
	\frac{\nabla^k(\widehat\theta-\widehat\theta_I)}{\widehat\theta_I}
	=
	\nabla^k g
	+\sum_{j=0}^{k-1}
	C_{k,j}
	\frac{\nabla^{k-j}\widehat\theta_I}{\widehat\theta_I}
	\nabla^j g.
	\]
	Therefore
	\[
	\int_{|x|\ge12}
	\langle x\rangle^{-d-2\sigma+\mu+2k}
	\left|
	\frac{\nabla^k(\widehat\theta-\widehat\theta_I)}{\widehat\theta_I}
	\right|^2dx
	\lesssim C_m d_0,
	\qquad 0\le k\le m-1,
	\]
	After decreasing $\ell_0$ if necessary, we obtain
	\[
	\left\|
	\langle x\rangle^{k+\frac{\mu}{2}-\sigma}
	\frac{\nabla^k(\widehat\theta-\widehat\theta_I)}
	{\widehat\theta_I}
	\right\|_{L^\infty(|x|\ge12)}
	\le \ell_0,
	\qquad 0\le k\le m-2.
	\]
	Moreover,
	\[
	\left|
	\frac{\nabla^k(\widehat\theta_D-\widehat\theta_I)}
	{\widehat\theta_D}
	\right|
	\lesssim e^{-r\tau}\langle x\rangle^{-r-k},
	\qquad 0\le k\le m,
	\]
	which yields
	\[
	\begin{aligned}
		&\int_{|x|\ge12}
		\langle x\rangle^{-d-2\sigma+\mu+2k}
		\left|
		\frac{\nabla^k(\widehat\theta_D-\widehat\theta_I)}
		{\widehat\theta_D}
		\right|^2 dx\\
		&\qquad\lesssim
		e^{-2r\tau}
		\int_{|x|\ge12}
		\langle x\rangle^{-d-2\sigma+\mu-2r}\,dx\\
		&\qquad\lesssim C_m e^{-2r\tau}
		\lesssim C_m\ell_0.
	\end{aligned}
	\]
	Using
	\[
	\widehat\theta-\widehat\theta_D
	=(\widehat\theta-\widehat\theta_I)
	-(\widehat\theta_D-\widehat\theta_I),
	\qquad
	\widehat\theta_D\sim\widehat\theta_I,
	\]
	we conclude that
	\begin{equation}\label{hat theta-thateD weighted}
		\int_{|x|\ge12}
		\langle x\rangle^{-d-2\sigma+\mu+2k}
		\left|
		\frac{\nabla^k(\widehat\theta-\widehat\theta_D)}
		{\widehat\theta_D}
		\right|^2 dx
		\lesssim d_0,
		\qquad 0\le k\le m-1,
	\end{equation}
	and
	\begin{equation}\label{hat theta-thateD point}
		\left\|
		\langle x\rangle^{k+\frac{\mu}{2}-\sigma}
		\frac{\nabla^k(\widehat\theta-\widehat\theta_D)}
		{\widehat\theta_D}
		\right\|_{L^\infty(|x|\ge12)}
		\lesssim d_0,
		\qquad 0\le k\le m-2.
	\end{equation}
	Returning to the renormalized variables,
	\[
	\widehat\theta
	=\left(\frac{\lambda}{\nu}\right)^2\theta_T,
	\qquad
	\widehat\theta_D
	=\left(\frac{\lambda}{\nu}\right)^2\theta_D,
	\]
	\[
	\frac{\nabla_x^k(\widehat\theta-\widehat\theta_D)}
	{\widehat\theta_D}
	=(Z^*)^k
	\frac{\nabla_Z^k\widetilde\theta}{\theta_D},
	\qquad
	\langle Z\rangle
	\sim Z^*\left\langle\frac{Z}{Z^*}\right\rangle,
	\quad Z\ge12Z^*.
	\]
	Thus, for $0\le k\le m-1$,
	\begin{equation}\label{Exterior theta weighted}
			\int_{Z\ge12Z^*}
		\langle Z\rangle^{-d+2k}
		\left\langle\frac Z{Z^*}\right\rangle^{\mu-2\sigma}
		\left|
		\frac{\nabla_Z^k\widetilde\theta}{\theta_D}
		\right|^2dZ
		\lesssim C_m d_0,
	\end{equation}
	and, for $0\le k\le m-2$,
	\begin{equation}\label{Exterior theta}
			\left\|
		\left\langle\frac Z{Z^*}\right\rangle^{\frac\mu2-\sigma}
		\langle Z\rangle^k
		\frac{\nabla_Z^k\widetilde\theta}{\theta_D}
		\right\|_{L^\infty(Z\ge12Z^*)}
		\le d_0.
	\end{equation}

	\section{Quasilinear energy identity}
	\subsection{Linearized flow and control of the potentials}
	We derive the equations taking into account the localization of the profile.
	\medskip
	
	\noindent
	\textit{Step 1. Equation for
		$\widetilde{\rho}$, $\widetilde{\Psi}$ and $\widetilde{\theta}$.}
	Recall the renormalized non-isentropic system:
	\[
	\left\{
	\begin{aligned}
		\partial_\tau \rho_T
		={}&
		-\rho_T\Delta\Psi_T
		-\frac{\ell(r-1)}{2}\rho_T
		-(2\nabla\Psi_T+Z)\cdot\nabla\rho_T,
		\\
		\partial_\tau\Psi_T
		={}&
		-\left[
		|\nabla\Psi_T|^2
		+(r-2)\Psi_T
		+\Lambda\Psi_T
		+\mathcal{P}(\rho_T,\theta_T)
		\right],
		\\
		\partial_\tau\theta_T
		={}&
		-(2\nabla\Psi_T+Z)\cdot\nabla\theta_T
		-2(\gamma-1)\theta_T\Delta\Psi_T-(\gamma - 1)\ell(r - 1)\theta_T,
	\end{aligned}
	\right.
	\]
	where
	\begin{equation*}
		\begin{aligned}
			\mathcal P(\rho,\theta)(Z)
			:=1+\frac{p+1}{p-1}\bigl(\theta(0)-1\bigr)+\int_0^Z
			\frac{\partial_\zeta(\rho^2\theta)(\zeta)}
			{\rho^2(\zeta)}\,d\zeta.
		\end{aligned}
	\end{equation*}
	We define the localization errors by
	\begin{equation}\label{localization errors definition}
		\left\{
		\begin{aligned}
			\partial_\tau\Psi_D
			+
			\left[
			|\nabla\Psi_D|^2
			+(r-2)\Psi_D
			+\Lambda\Psi_D
			+\mathcal{P}(\rho_D,\theta_D)
			\right]
			&=
			\widetilde{\mathcal E}_{P,\Psi},
			\\
			\partial_\tau\rho_D
			+
			\rho_D
			\left[
			\Delta\Psi_D
			+\frac{\ell(r-1)}{2}
			+(2\nabla\Psi_D+Z)\cdot
			\frac{\nabla\rho_D}{\rho_D}
			\right]
			&=
			\widetilde{\mathcal E}_{P,\rho},
			\\
			\partial_\tau\theta_D
			+
			(2\nabla\Psi_D+Z)\cdot\nabla\theta_D
			+
			2(\gamma-1)\theta_D\Delta\Psi_D
			&\quad
			\\
			+
			(\gamma-1)\ell(r-1)\theta_D
			&=
			\widetilde{\mathcal E}_{P,\theta}.
		\end{aligned}
		\right.
	\end{equation}
	By construction,
	\[
	\operatorname{supp}
	\bigl(
	\widetilde{\mathcal E}_{P,\rho},
	\widetilde{\mathcal E}_{P,\Psi},
	\widetilde{\mathcal E}_{P,\theta}
	\bigr)
	\subset \{Z\geq 5Z^*\}.
	\]
	Set the modified potentials
	\begin{equation*}
		\widetilde H_2
		=
		1+2\frac{\partial_Z\Psi_D}{Z},
		\qquad
		\widetilde H_1
		=
		-\left(
		\Delta\Psi_D+\frac{\ell(r-1)}{2}
		\right).
	\end{equation*}
	Use the perturbation variables
	\[
	\rho_T=\rho_D+\widetilde\rho,
	\qquad
	\Psi_T=\Psi_D+\widetilde\Psi,
	\qquad
	\theta_T=\theta_D+\widetilde\theta.
	\]
	For the pressure potential, define the linear operators
	\begin{equation}\label{LD}
			\mathcal L_D f(Z)
		:=
		2\int_0^Z
		\theta_D(\zeta)
		\partial_\zeta
		\left(
		\frac{f}{\rho_D}
		\right)(\zeta)
		\,d\zeta,
	\end{equation}
	and
	\begin{equation}\label{KD}
		K_D g(Z)
		:=\frac{p+1}{p-1}g(0)
		+\int_0^Z
		\left[
		\partial_\zeta g
		+2\frac{\partial_\zeta\rho_D}{\rho_D}g
		\right](\zeta)\,d\zeta.
	\end{equation}
	We then set
	\begin{equation}\label{NLP}
			\begin{aligned}
			\mathcal{N}\mathcal{L}_{P}
			(\widetilde\rho,\widetilde\theta)
			:={}&
			\mathcal{P}
			(\rho_D+\widetilde\rho,\theta_D+\widetilde\theta)
			-\mathcal{P}(\rho_D,\theta_D)
			\\
			&\quad
			-\mathcal L_D\widetilde\rho
			-\mathcal K_D\widetilde\theta.
		\end{aligned}
	\end{equation}
	The exact perturbation equations are therefore
	\begin{equation}\label{perturbation equ}
		\left\{
		\begin{aligned}
			\partial_\tau\widetilde\rho
			={}&
			-\rho_T\Delta\widetilde\Psi
			-2\nabla\rho_T\cdot\nabla\widetilde\Psi
			+\widetilde H_1\widetilde\rho
			-\widetilde H_2\Lambda\widetilde\rho
			-\widetilde{\mathcal E}_{P,\rho},
			\\
			\partial_\tau\widetilde\Psi
			={}&
			-\Bigl[
			\widetilde H_2\Lambda\widetilde\Psi
			+(r-2)\widetilde\Psi
			+|\nabla\widetilde\Psi|^2
			+\mathcal L_D\widetilde\rho
			+\mathcal K_D\widetilde\theta
			+\mathcal{N}\mathcal{L}_{P}
			(\widetilde\rho,\widetilde\theta)
			\Bigr]
			-\widetilde{\mathcal E}_{P,\Psi},
			\\
			\partial_\tau\widetilde\theta
			={}&
			-\widetilde H_2\Lambda\widetilde\theta
			-2\nabla\widetilde\Psi\cdot\nabla\theta_D
			-2(\gamma-1)\theta_D\Delta\widetilde\Psi
			\\
			&
			-\Bigl[
			2(\gamma-1)\Delta\Psi_D
			+(\gamma-1)\ell(r-1)
			\Bigr]\widetilde\theta
			+\mathcal G_\theta
			-\widetilde{\mathcal E}_{P,\theta},
		\end{aligned}
		\right.
	\end{equation}
	where
	\begin{equation*}
		\mathcal G_\theta
		=
		-2\nabla\widetilde\Psi\cdot\nabla\widetilde\theta
		-2(\gamma-1)\widetilde\theta\Delta\widetilde\Psi.
	\end{equation*}
The estimates for the
	modified potentials remain valid after localization and will be systematically
	used in the sequel.
	
	\medskip
	\noindent
	\textit{Step 2. Estimates of the potentials and profile coefficients.}
	Recall the Emden transform formulas
\begin{equation}\label{H1}
		\left\{
	\begin{aligned}
		H_2&=1-w,
		\\
		H_1
		&=
		\frac{\ell}{2}(1-w)
		\left(
		1+\frac{\Lambda\sigma_P}{\sigma_P}
		\right),
		\\
		H_3&=\frac{\Delta\rho_P}{\rho_P},
		\\
		Q
		&=
		\mathcal P(\rho_P,\theta_P)+\frac{2}{p-1}
		=
		\frac{p+1}{p-1}\rho_P^{p-1},
		\\
		\theta_P&=\rho_P^{p-1}.
	\end{aligned}
	\right.
\end{equation}
	Using the asymptotic behavior of the stationary profile, we get
\begin{equation}\label{H1 ESTIMATE}
		\left\{
	\begin{aligned}
		H_2
		&=
		1+O\left(\frac{1}{\langle Z\rangle^r}\right),
		\\
		H_1
		&=
		-\frac{2(r-1)}{p-1}
		+O\left(\frac{1}{\langle Z\rangle^r}\right),
		\\
		\left|
		\langle Z\rangle^j\partial_Z^jH_1
		\right|
		+
		\left|
		\langle Z\rangle^j\partial_Z^jH_2
		\right|
		&\lesssim_j
		\frac{1}{\langle Z\rangle^r},
		\qquad j\geq1,
		\\
		\left|
		\langle Z\rangle^j\partial_Z^jH_3
		\right|
		&\lesssim_j
		\frac{1}{\langle Z\rangle^2},
		\\
		Q_P+\theta_P
		&\lesssim
		\frac{1}{\langle Z\rangle^{2(r-1)}},
		\\
		\left|
		\langle Z\rangle^j\partial_Z^jQ_P
		\right|
		+
		\left|
		\langle Z\rangle^j\partial_Z^j\theta_P
		\right|
		&\lesssim_j
		\frac{1}{\langle Z\rangle^{2(r-1)}}.
	\end{aligned}
	\right.
\end{equation}
	The same leading-order estimates hold for the modified potentials:
			\begin{equation}\label{H}
			\left\{
		\begin{aligned}
			\widetilde H_2
			&=
			1+O\left(\frac{1}{\langle Z\rangle^r}\right),
			\\
			\widetilde H_1
			&=
			-\frac{2(r-1)}{p-1}
			+O\left(\frac{1}{\langle Z\rangle^r}\right),
			\\
			\left|
			\langle Z\rangle^j\partial_Z^j\widetilde H_1
			\right|
			+
			\left|
			\langle Z\rangle^j\partial_Z^j\widetilde H_2
			\right|
			&\lesssim_j
			\frac{1}{\langle Z\rangle^r},
			\qquad j\geq1.
		\end{aligned}
		\right.
	\end{equation}
	Also, since
	\[
	\theta_D=\rho_D^{p-1},
	\]
	the relative derivative bounds for the damped density profile imply
	\[
	\left|
	\frac{\langle Z\rangle^j\partial_Z^j\rho_D}{\rho_D}
	\right|
	+
	\left|
	\frac{\langle Z\rangle^j\partial_Z^j\theta_D}{\theta_D}
	\right|
	\lesssim_j 1,
	\qquad j\geq1,
	\]
	and consequently
	\[
	\left|
	\langle Z\rangle^{j+1}
	\partial_Z^j
	\left(
	\frac{\partial_Z\rho_D}{\rho_D}
	\right)
	\right|
	\lesssim_j 1,
	\qquad j\geq0.
	\]
For the top-order Laplacian calculation, we assume that $m$ is even and write
\[
m=2K.
\]
\subsection{Higher-order perturbation equations}

For $m=2K$, set
\[
\widetilde\rho_{m}
=\Delta^K\widetilde\rho,
\qquad
\widetilde\Psi_{m}
=\Delta^K\widetilde\Psi,
\qquad
\widetilde u_{M}
=\nabla\widetilde\Psi_{m}.
\]
Using the commutator identities
\cite[Appendix B]{MRRSII},
\[
[\Delta^K,\Lambda]=m\Delta^K,
\]
we obtain
\[
\begin{aligned}
	\Delta^K(\widetilde H_2\Lambda\widetilde\rho)
	={}&
	\widetilde H_2\Lambda\widetilde\rho_{(m)}
	+m(\widetilde H_2+\Lambda\widetilde H_2)
	\widetilde\rho_{(m)}
	+\mathcal A_{m}(\widetilde\rho),
\end{aligned}
\]
where
\begin{equation}
	\label{commutator-remainder}
	\begin{aligned}
		|\mathcal A_{m}(\widetilde\rho)|
		&\lesssim
		C_K\sum_{j=1}^{m-1}
		\frac{|\nabla^j\widetilde\rho|}
		{\langle Z\rangle^{m+r-j}},\\
		|\nabla\mathcal A_{m}(\widetilde\rho)|
		&\lesssim
		C_K\sum_{j=1}^{m}
		\frac{|\nabla^j\widetilde\rho|}
		{\langle Z\rangle^{m+r+1-j}}.
	\end{aligned}
\end{equation}
Recall \eqref{perturbation equ}, for the first equation, we have
\begin{equation}\label{rhom}
	\begin{aligned}
		\partial_\tau \tilde{\rho}_m
		&= \left[ \tilde{H}_1 - m(\tilde{H}_2 + \Lambda \tilde{H}_2) \right] \tilde{\rho}_m - \tilde{H}_2 \Lambda \tilde{\rho}_m \\
		&\quad - (\Delta^K \rho_T) \Delta \tilde{\Psi} - m \nabla \rho_T \cdot \nabla \tilde{\Psi}_m - \rho_T \Delta \tilde{\Psi}_m \\
		&\quad - 2 \nabla (\Delta^K \rho_T) \cdot \nabla \tilde{\Psi} - 2 \nabla \rho_T \cdot \nabla \tilde{\Psi}_m + F_1,
	\end{aligned}
\end{equation}
	with
	\begin{equation}\label{F1}
		\begin{aligned}
			F_1
			&= -\Delta^K \tilde{\mathcal{E}}_{P,\rho} + [\Delta^K, \tilde{\mathcal{H}}_1] \tilde{\rho} - \mathcal{A}_m(\tilde{\rho})  - \sum_{\substack{j_1+j_2=m \\ j_1 \geq 2, j_2 \geq 1}} c_{j_1,j_2} \nabla^{j_1} \rho_T \nabla^{j_2} \Delta \tilde{\Psi} \\
			&\quad - 2 \sum_{\substack{j_1+j_2=m \\ j_1,j_2 \geq 1}} \tilde{c}_{j_1,j_2} \nabla^{j_1} \nabla \rho_T \cdot \nabla^{j_2}\nabla \tilde{\Psi}.
		\end{aligned}
	\end{equation}
	Similarily, for the potential equation,  we  can obtain
\begin{equation}\label{psim}
	\begin{aligned}
		\partial_\tau \tilde{\Psi}_m
		&= -m(\tilde{H}_2 + \Lambda \tilde{H}_2) \tilde{\Psi}_m - \tilde{H}_2 \Lambda \tilde{\Psi}_m - (r - 2) \tilde{\Psi}_m - 2 \nabla \tilde{\Psi} \cdot \nabla \tilde{\Psi}_m \\
		&\quad - \left[ 2\rho_D^{p-2} \tilde{\rho}_m + \bar{\theta}_m + 2m(p - 2)\rho_D^{p-3} \nabla \rho_D \cdot \nabla \Delta^{K-1} \tilde{\rho} \right] + F_2,
	\end{aligned}
\end{equation}
	with
	\begin{equation}\label{F2}
		\begin{aligned}
			F_2={}&
			-\Delta^K\widetilde{\mathcal E}_{P,\Psi}
			-\mathcal A_m(\widetilde\Psi)
			-
			\sum_{\substack{j_1+j_2=m\\ j_1,j_2\geq 1}}
			c_{j_1,j_2}\,
			\nabla^{j_1}\nabla\widetilde\Psi
			\cdot
			\nabla^{j_2}\nabla\widetilde\Psi
			\\
			&-2
			\sum_{\substack{|\alpha|+|\beta|=m\\ |\alpha|\geq 2}}
			c_{\alpha,\beta}\,
			\partial^\alpha (\rho_D^{p-2})\,
			\partial^\beta\widetilde\rho
			-\Delta^K\!\left(\mathcal R_{\rho,D}\widetilde\rho\right)
			-\Delta^K\!\left(\mathcal R_{\theta,D}\widetilde\theta\right)
			-\Delta^K\mathcal{NL}_P(\widetilde\rho,\widetilde\theta),
		\end{aligned}
	\end{equation}
where
	\[
	\begin{aligned}
		&R_{\theta,D}[g](Z) := 2 \int_{0}^{Z} \frac{\rho_D'(\zeta)}{\rho_D(\zeta)} g(\zeta) \, d\zeta.\\
		&\mathcal{R}_{\rho,D}[f](Z) := -2 \int_{0}^{Z} \frac{\theta_D'(\zeta)}{\rho_D(\zeta)} f(\zeta) \, d\zeta.
	\end{aligned}
	\]
For the temperature equation,
\begin{equation}\label{thetam}
	\begin{aligned}
		\partial_\tau \bar{\theta}_m
		&= -\left[ m(\tilde{H}_2 + \Lambda \tilde{H}_2) + \tilde{H}_\theta \right] \bar{\theta}_m - \tilde{H}_2 \Lambda \bar{\theta}_m \\
		&\quad - 2\nabla(\Delta^K \theta_T) \cdot \nabla \tilde{\Psi} - 2\nabla \theta_T \cdot \nabla \tilde{\Psi}_m \\
		&\quad - 2(\gamma - 1)(\Delta^K \theta_T) \Delta \tilde{\Psi} - 2m(\gamma - 1)\nabla \theta_T \cdot \nabla \tilde{\Psi}_m \\
		&\quad - 2(\gamma - 1)\theta_T \Delta \tilde{\Psi}_m + F_3,
	\end{aligned}
\end{equation}
	where
	\begin{equation}\label{F3}
		\begin{aligned}
			F_3
			&= -\Delta^K \tilde{\mathcal{E}}_{P,\theta} - \mathcal{A}_m(\widetilde{\theta}) - [\Delta^K, \tilde{\mathcal{H}}_\theta]\widetilde{\theta}   - 2 \sum_{\substack{j_1+j_2=m \\ j_1,j_2 \geq 1}} c_{j_1,j_2} \nabla^{j_1} \nabla \tilde{\Psi} \cdot \nabla^{j_2} \nabla \theta_T \\
			&\quad - 2(\gamma - 1) \sum_{\substack{j_1+j_2=m \\ j_1\geq 2,j_2 \geq 1}} \tilde{c}_{j_1,j_2} \nabla^{j_1} \theta_T \nabla^{j_2} \Delta \tilde{\Psi}.
		\end{aligned}
	\end{equation}
	Define
	\begin{align*}
		\mathcal E_m(\tau)
		:={}&
		\int \chi
		\left[
		\frac{2\theta_D}{\rho_D}\rho_T\widetilde\rho_m^2
		+\rho_T^2\left|\nabla\widetilde\Psi_m\right|^2
		+\frac{\rho_T^2}{2(\gamma-1)\theta_T}\widetilde\theta_m^2
		\right]
		\\
		={}&
		2\int \chi\rho_D^{p-2}\rho_T\widetilde\rho_m^2
		+\int \chi\rho_T^2
		\left|\nabla\widetilde\Psi_m\right|^2
		+\int \chi
		\frac{\rho_T^2}{2(\gamma-1)\theta_T}
		\widetilde\theta_m^2 .
	\end{align*}

	\noindent
	\textit{Step 1. Algebraic energy identity.}Let $\chi=\chi(\tau,Z)$ be a smooth weight function.
	We derive the corresponding quasilinear energy identity.
	\begin{align*}
		\frac{1}{2}\frac{d}{d\tau}\mathcal E_m
		={}&
		\int
		(\partial_\tau\chi)\rho_D^{p-2}\rho_T
		\widetilde\rho_m^2
		+
		\frac{1}{2}\int
		(\partial_\tau\chi)\rho_T^2
		\left|\nabla\widetilde\Psi_m\right|^2
		\\
		&+
		\int
		\frac{(\partial_\tau\chi)\rho_T^2}
		{4(\gamma-1)\theta_T}
		\widetilde\theta_m^2
		+
		(p-2)\int
		\chi(\partial_\tau\rho_D)\rho_D^{p-3}\rho_T
		\widetilde\rho_m^2
		\\
		&+
		\int
		\chi(\partial_\tau\rho_T)\rho_D^{p-2}
		\widetilde\rho_m^2
		+
		\int
		\chi\rho_T(\partial_\tau\rho_T)
		\left|\nabla\widetilde\Psi_m\right|^2
		\\
		&+
		\int
		\chi
		\frac{\rho_T(\partial_\tau\rho_T)}
		{2(\gamma-1)\theta_T}
		\widetilde\theta_m^2
		-
		\int
		\chi
		\frac{\rho_T^2(\partial_\tau\theta_T)}
		{4(\gamma-1)\theta_T^2}
		\widetilde\theta_m^2
		+
		2\int
		\chi\rho_D^{p-2}\rho_T
		\widetilde\rho_m\,
		\partial_\tau\widetilde\rho_m
		\\
		&-
		\int
		\partial_\tau\widetilde\Psi_m
		\left(
		2\chi\rho_T\nabla\rho_T
		\cdot\nabla\widetilde\Psi_m
		+
		\chi\rho_T^2\Delta\widetilde\Psi_m
		\right)
		\\
		&-
		\int
		\partial_\tau\widetilde\Psi_m\,
		\rho_T^2\nabla\chi
		\cdot\nabla\widetilde\Psi_m
	+
		\int
		\chi
		\frac{\rho_T^2}{2(\gamma-1)\theta_T}
		\widetilde\theta_m\,
		\partial_\tau\widetilde\theta_m .
	\end{align*}
We first use the commuted density equation~\eqref{rhom}
to obtain
	\begin{align*}
		&2\int
		\chi\rho_D^{p-2}\rho_T
		\widetilde\rho_m\,
		\partial_\tau\widetilde\rho_m
		\\
		={}&
		2\int
		F_1\,
		\chi\rho_D^{p-2}\rho_T
		\widetilde\rho_m
		\\
		&+
		2\int
		\Bigl\{
		\bigl[
		\widetilde H_1
		-m(\widetilde H_2+\Lambda\widetilde H_2)
		\bigr]\widetilde\rho_m
		-\widetilde H_2\Lambda\widetilde\rho_m
		-(\Delta^K\rho_T)\Delta\widetilde\Psi
		-2\nabla(\Delta^K\rho_T)\cdot\nabla\widetilde\Psi
		\Bigr\}
		\chi\rho_D^{p-2}\rho_T
		\widetilde\rho_m
		\\
		&-
		2m\int
		\bigl(
		\nabla\rho_T\cdot\nabla\widetilde\Psi_m
		\bigr)
		\chi\rho_D^{p-2}\rho_T
		\widetilde\rho_m
		-
		2\int
		\Bigl(
		\rho_T\Delta\widetilde\Psi_m
		+2\nabla\rho_T\cdot\nabla\widetilde\Psi_m
		\Bigr)
		\chi\rho_D^{p-2}\rho_T
		\widetilde\rho_m .
	\end{align*}
Next, integrating by parts and applying the commuted
potential equation~\eqref{psim}, we obtain
	\begin{align*}
		&-\int
		\partial_\tau\widetilde\Psi_m
		\Bigl[
		2\chi\rho_T\nabla\rho_T\cdot\nabla\widetilde\Psi_m
		+\chi\rho_T^2\Delta\widetilde\Psi_m
		+\rho_T^2\nabla\chi\cdot\nabla\widetilde\Psi_m
		\Bigr]
		\\
		={}&
		\int
		\chi\rho_T^2
		\nabla\widetilde\Psi_m\cdot\nabla F_2
		\\
		&-
		\int
		\Bigl[
		-m\bigl(\widetilde H_2+\Lambda\widetilde H_2\bigr)
		\widetilde\Psi_m
		-\widetilde H_2\Lambda\widetilde\Psi_m
		-(r-2)\widetilde\Psi_m
		-2\nabla\widetilde\Psi\cdot\nabla\widetilde\Psi_m
		\Bigr]
	\times
		\nabla\cdot
		\bigl(
		\chi\rho_T^2\nabla\widetilde\Psi_m
		\bigr)
		\\
		&+
		\int
		\Bigl[
		2\rho_D^{p-2}\widetilde\rho_m
		+\widetilde\theta_m
		\Bigr]
		\Bigl[
		2\chi\rho_T\nabla\rho_T\cdot\nabla\widetilde\Psi_m
		+\chi\rho_T^2\Delta\widetilde\Psi_m
		+\rho_T^2\nabla\chi\cdot\nabla\widetilde\Psi_m
		\Bigr]
		\\
		&+
		2m(p-2)
		\int
		\rho_D^{p-3}
		\nabla\rho_D\cdot\nabla\Delta^{K-1}\widetilde\rho\,
		\nabla\cdot
		\bigl(
		\chi\rho_T^2\nabla\widetilde\Psi_m
		\bigr).
	\end{align*}
Similarly, the commuted temperature
equation~\eqref{thetam} yields
	\begin{align*}
		&\int
		\chi\frac{\rho_T^2}{2(\gamma-1)\theta_T}
		\widetilde\theta_m\,\partial_\tau\widetilde\theta_m
		\\
		={}&
		\int
		\chi\frac{\rho_T^2}{2(\gamma-1)\theta_T}
		\widetilde\theta_m F_3\\
		&
		-
		\int
		\Bigl[
		m\bigl(\widetilde H_2+\Lambda\widetilde H_2\bigr)
		+2(\gamma-1)\Delta\Psi_D
		+(\gamma-1)\ell(r-1)
		\Bigr]
		\chi\frac{\rho_T^2}{2(\gamma-1)\theta_T}
		\widetilde\theta_m^2
		\\
		&-
		\int
		\widetilde H_2\Lambda\widetilde\theta_m\,
		\chi\frac{\rho_T^2}{2(\gamma-1)\theta_T}
		\widetilde\theta_m
		-
		\int
		\chi\frac{\rho_T^2}{(\gamma-1)\theta_T}
		\widetilde\theta_m
		\Bigl[
		\nabla\bigl(\Delta^K\theta_T\bigr)\cdot\nabla\widetilde\Psi
		+
		\nabla\theta_T\cdot\nabla\widetilde\Psi_m
		\Bigr]
		\\
		&-
		\int
		\chi\frac{\rho_T^2}{\theta_T}
		\bigl(\Delta^K\theta_T\bigr)
		\widetilde\theta_m\,\Delta\widetilde\Psi
		-
		m\int
		\chi\frac{\rho_T^2}{\theta_T}
		\widetilde\theta_m\,
		\nabla\theta_T\cdot\nabla\widetilde\Psi_m
		-
		\int
		\chi\rho_T^2
		\widetilde\theta_m\,\Delta\widetilde\Psi_m .
	\end{align*}
	Adding the above identities gives
		\begin{align}\label{highest chi energy identity}
			&\frac{1}{2}\frac{d}{d\tau}\mathcal E_m\notag\\
			={}&
			\frac{1}{2}\int
			\left(
			\frac{\partial_\tau\chi}{\chi}
			+\frac{\partial_\tau\rho_T}{\rho_T}
			+(p-2)\frac{\partial_\tau\rho_D}{\rho_D}
			\right)
			2\chi\rho_D^{p-2}\rho_T\widetilde\rho_m^2
			\notag\\
			&+
			\frac{1}{2}\int
			\left(
			\frac{\partial_\tau\chi}{\chi}
			+2\frac{\partial_\tau\rho_T}{\rho_T}
			\right)
			\chi\rho_T^2
			\left|\nabla\widetilde\Psi_m\right|^2
			\notag\\
			&+
			\frac{1}{2}\int
			\left(
			\frac{\partial_\tau\chi}{\chi}
			+2\frac{\partial_\tau\rho_T}{\rho_T}
			-\frac{\partial_\tau\theta_T}{\theta_T}
			\right)
			\chi\frac{\rho_T^2}{2(\gamma-1)\theta_T}
			\widetilde\theta_m^2
			\notag\\
			&+
			2\int
			F_1\chi\rho_D^{p-2}\rho_T\widetilde\rho_m
			+
			\int
			\chi\rho_T^2\nabla F_2\cdot\nabla\widetilde\Psi_m
			+
			\int
			\chi\frac{\rho_T^2}{2(\gamma-1)\theta_T}
			F_3\widetilde\theta_m
			\notag\\
			&+
			2\int
			\Bigl[
			\bigl(
			\widetilde H_1
			-m(\widetilde H_2+\Lambda\widetilde H_2)
			\bigr)\widetilde\rho_m
			-\widetilde H_2\Lambda\widetilde\rho_m
			-(\Delta^K\rho_T)\Delta\widetilde\Psi
			-2\nabla(\Delta^K\rho_T)\cdot\nabla\widetilde\Psi
			\Bigr]
			\chi\rho_D^{p-2}\rho_T\widetilde\rho_m
		\notag	\\
			&-
			\int
			\Bigl[
			-m(\widetilde H_2+\Lambda\widetilde H_2)\widetilde\Psi_m
			-\widetilde H_2\Lambda\widetilde\Psi_m
			-(r-2)\widetilde\Psi_m
			-2\nabla\widetilde\Psi\cdot\nabla\widetilde\Psi_m
			\Bigr]
			\nabla\cdot
			\bigl(
			\chi\rho_T^2\nabla\widetilde\Psi_m
			\bigr)
			\notag\\
			&-
			2m\int
			\bigl(
			\nabla\rho_T\cdot\nabla\widetilde\Psi_m
			\bigr)
			\chi\rho_D^{p-2}\rho_T\widetilde\rho_m
			+
			2m(p-2)\int
			\rho_D^{p-3}\nabla\rho_D\cdot
			\nabla\Delta^{K-1}\widetilde\rho\,
			\nabla\cdot
			\bigl(
			\chi\rho_T^2\nabla\widetilde\Psi_m
			\bigr)
		\notag	\\
			&+
			2\int
			\rho_D^{p-2}\widetilde\rho_m\,
			\rho_T^2\nabla\chi\cdot\nabla\widetilde\Psi_m
		\notag	\\
			&-
			\int
			\Bigl[
			m(\widetilde H_2+\Lambda\widetilde H_2)
			+2(\gamma-1)\Delta\Psi_D
			+(\gamma-1)\ell(r-1)
			\Bigr]
			\chi\frac{\rho_T^2}{2(\gamma-1)\theta_T}
			\widetilde\theta_m^2
			\notag\\
			&-
			\int
			\widetilde H_2\Lambda\widetilde\theta_m\,
			\chi\frac{\rho_T^2}{2(\gamma-1)\theta_T}
			\widetilde\theta_m
			\notag\\
			&-
			\int
			\chi\frac{\rho_T^2}{(\gamma-1)\theta_T}
			\widetilde\theta_m\,
			\nabla(\Delta^K\theta_T)\cdot\nabla\widetilde\Psi
			-
			\int
			\chi\frac{\rho_T^2}{\theta_T}
			(\Delta^K\theta_T)\widetilde\theta_m\Delta\widetilde\Psi
			\notag\\
			&+
			\int
			\widetilde\theta_m
			\left[
			2\chi\rho_T\nabla\rho_T
			+\rho_T^2\nabla\chi
			-\left(
			m+\frac{1}{\gamma-1}
			\right)
			\chi\frac{\rho_T^2}{\theta_T}\nabla\theta_T
			\right]
			\cdot\nabla\widetilde\Psi_m .
		\end{align}
	\textit{Step 2. Reorganized equation }
	Integrate by parts
	\begin{align*}
		-2\int
		\widetilde H_2\Lambda\widetilde\rho_m\,
		\chi\rho_D^{p-2}\rho_T\widetilde\rho_m
		&=
		-\int
		\chi\widetilde H_2\rho_D^{p-2}\rho_T\,
		\Lambda\bigl(\widetilde\rho_m^2\bigr)
		\\
		&=
		\int
		\chi\widetilde H_2\rho_D^{p-2}\rho_T
		\widetilde\rho_m^2
		\left(
		d
		+\frac{\Lambda\widetilde H_2}{\widetilde H_2}
		+\frac{\Lambda\chi}{\chi}
		+(p-2)\frac{\Lambda\rho_D}{\rho_D}
		+\frac{\Lambda\rho_T}{\rho_T}
		\right).
	\end{align*}
	Then
	\begin{align*}
		&m\int
		\bigl(\widetilde H_2+\Lambda\widetilde H_2\bigr)
		\widetilde\Psi_m\,
		\nabla\cdot
		\bigl(
		\chi\rho_T^2\nabla\widetilde\Psi_m
		\bigr)
		\\
		={}&
		-m\int
		\chi\rho_T^2
		\bigl(\widetilde H_2+\Lambda\widetilde H_2\bigr)
		\left|\nabla\widetilde\Psi_m\right|^2
		-
		m\int
		\chi\rho_T^2\widetilde\Psi_m
		\nabla\widetilde\Psi_m\cdot
		\nabla\bigl(
		\widetilde H_2+\Lambda\widetilde H_2
		\bigr).
	\end{align*}
	Using spherical symmetry, we get
	\begin{align*}
		&\int
		\widetilde H_2\Lambda\widetilde\Psi_m\,
		\nabla\cdot
		\bigl(
		\chi\rho_T^2\nabla\widetilde\Psi_m
		\bigr)
		\\
		={}&
		-\int
		\chi\rho_T^2\nabla\widetilde\Psi_m
		\cdot
		\nabla
		\bigl(
		\widetilde H_2\Lambda\widetilde\Psi_m
		\bigr)
		\\
		={}&
		\int
		\chi\widetilde H_2\rho_T^2
		\left|\nabla\widetilde\Psi_m\right|^2
		\left[
		\frac{d-2}{2}
		-\frac{1}{2}
		\frac{\Lambda\widetilde H_2}{\widetilde H_2}
		+\frac{1}{2}\frac{\Lambda\chi}{\chi}
		+\frac{\Lambda\rho_T}{\rho_T}
		\right].
	\end{align*}
	Meanwhile,
	\begin{align*}
		(r-2)\int
		\widetilde\Psi_m\,
		\nabla\cdot
		\bigl(
		\chi\rho_T^2\nabla\widetilde\Psi_m
		\bigr)
		=
		-(r-2)\int
		\chi\rho_T^2
		\left|\nabla\widetilde\Psi_m\right|^2.
	\end{align*}
	Integrating by parts
	\begin{align*}
		&2m(p-2)
		\int
		\rho_D^{p-3}\nabla\rho_D\cdot\nabla\Delta^{K-1}\widetilde\rho\,
		\nabla\cdot
		\bigl(
		\chi\rho_T^2\nabla\widetilde\Psi_m
		\bigr)
		\\
		={}&
		-2m(p-2)
		\int
		\chi\rho_T^2\nabla\widetilde\Psi_m
		\cdot
		\nabla
		\Bigl[
		\rho_D^{p-3}\nabla\rho_D
		\cdot\nabla\Delta^{K-1}\widetilde\rho
		\Bigr]
		\\
		={}&
		-2m(p-2)
		\int
		\chi\rho_T^2\rho_D^{p-3}
		\partial_Z\rho_D\,
		\widetilde\rho_m\,
		\partial_Z\widetilde\Psi_m
		\\
		&-
		2m(p-2)
		\int
		\chi\rho_T^2
		\partial_Z\widetilde\Psi_m
		\Bigl[
		\partial_Z
		\Bigl(
		\rho_D^{p-3}
		\partial_Z\rho_D\,
		\partial_Z\Delta^{K-1}\widetilde\rho
		\Bigr)
		-\rho_D^{p-3}
		\partial_Z\rho_D\,
		\widetilde\rho_m
		\Bigr].
	\end{align*}
	Then
	\begin{align*}
		&-\int
		\widetilde H_2\Lambda\widetilde\theta_m\,
		\chi\frac{\rho_T^2}{2(\gamma-1)\theta_T}\,
		\widetilde\theta_m
		\\
		={}&
		\frac{1}{2}\int
		\chi\widetilde H_2
		\frac{\rho_T^2}{2(\gamma-1)\theta_T}
		\widetilde\theta_m^2
		\left[
		d
		+\frac{\Lambda\widetilde H_2}{\widetilde H_2}
		+\frac{\Lambda\chi}{\chi}
		+2\frac{\Lambda\rho_T}{\rho_T}
		-\frac{\Lambda\theta_T}{\theta_T}
		\right].
	\end{align*}
	Adding above identites into \eqref{highest chi energy identity}, we derive the quasilinear identity

	\allowdisplaybreaks[4]
	\begin{align}\label{highest chi energy identity 2}
		&\frac{1}{2}\frac{d}{d\tau}\mathcal E_m \notag\\
		={}&
		\frac{1}{2}\int
		\left(
		\frac{\partial_\tau\chi}{\chi}
		+\frac{\partial_\tau\rho_T}{\rho_T}
		+(p-2)\frac{\partial_\tau\rho_D}{\rho_D}
		\right)
		2\chi\rho_D^{p-2}\rho_T\widetilde\rho_m^2
		\notag\\
		&+
		\frac{1}{2}\int
		\left(
		\frac{\partial_\tau\chi}{\chi}
		+2\frac{\partial_\tau\rho_T}{\rho_T}
		\right)
		\chi\rho_T^2\left|\nabla\widetilde\Psi_m\right|^2
		+
		\frac{1}{2}\int
		\left(
		\frac{\partial_\tau\chi}{\chi}
		+2\frac{\partial_\tau\rho_T}{\rho_T}
		-\frac{\partial_\tau\theta_T}{\theta_T}
		\right)
		\chi\frac{\rho_T^2}{2(\gamma-1)\theta_T}\widetilde\theta_m^2
		\notag\\[1mm]
		&-
		2\int
		\chi\rho_D^{p-2}\rho_T\widetilde\rho_m^2
		\Biggl[
		-\widetilde H_1
		+m\bigl(\widetilde H_2+\Lambda\widetilde H_2\bigr)
		-\frac{d}{2}\widetilde H_2
		-\frac{1}{2}\Lambda\widetilde H_2
		-\frac{p-2}{2}\widetilde H_2\frac{\Lambda\rho_D}{\rho_D}
		\notag\\[-1mm]
		&\hspace{68mm}
		-\frac{1}{2}\widetilde H_2\frac{\Lambda\rho_T}{\rho_T}
		-\frac{1}{2}\widetilde H_2\frac{\Lambda\chi}{\chi}
		\Biggr]
		\notag\\
		&-
		\int
		\chi\rho_T^2\left|\nabla\widetilde\Psi_m\right|^2
		\Biggl[
		m\bigl(\widetilde H_2+\Lambda\widetilde H_2\bigr)
		+r-2
		-\frac{d-2}{2}\widetilde H_2
		+\frac{1}{2}\Lambda\widetilde H_2
		-\frac{1}{2}\widetilde H_2\frac{\Lambda\chi}{\chi}
		-\widetilde H_2\frac{\Lambda\rho_T}{\rho_T}
		\Biggr]
		\notag\\
		&-
		\int
		\chi\frac{\rho_T^2}{2(\gamma-1)\theta_T}\widetilde\theta_m^2
		\Biggl[
		m\bigl(\widetilde H_2+\Lambda\widetilde H_2\bigr)
		+\widetilde H_\theta
		-\frac{d}{2}\widetilde H_2
		-\frac{1}{2}\Lambda\widetilde H_2
		-\frac{1}{2}\widetilde H_2\frac{\Lambda\chi}{\chi}
		\notag\\[-1mm]
		&\hspace{68mm}
		-\widetilde H_2\frac{\Lambda\rho_T}{\rho_T}
		+\frac{1}{2}\widetilde H_2\frac{\Lambda\theta_T}{\theta_T}
		\Biggr]
		\notag\\[1mm]
		&+
		2\int
		\widetilde\rho_m\partial_Z\widetilde\Psi_m
		\Biggl[
		-m\chi\rho_D^{p-2}\rho_T\partial_Z\rho_T
		-m(p-2)\chi\rho_T^2\rho_D^{p-3}\partial_Z\rho_D
		+\rho_D^{p-2}\rho_T^2\partial_Z\chi
		\Biggr]
		\notag\\
		&+
		\int
		\widetilde\theta_m
		\Biggl[
		2\chi\rho_T\nabla\rho_T
		+\rho_T^2\nabla\chi
		-\left(
		m+\frac{1}{\gamma-1}
		\right)
		\chi\frac{\rho_T^2}{\theta_T}\nabla\theta_T
		\Biggr]
		\cdot\nabla\widetilde\Psi_m
		\notag\\[1mm]
		&+
		2\int
		F_1\chi\rho_D^{p-2}\rho_T\widetilde\rho_m
		+
		\int
		\chi\rho_T^2\nabla F_2\cdot\nabla\widetilde\Psi_m
		+
		\int
		\chi\frac{\rho_T^2}{2(\gamma-1)\theta_T}F_3\widetilde\theta_m
		\notag\\
		&+
		2\int
		\Bigl[
		-(\Delta^K\rho_T)\Delta\widetilde\Psi
		-2\nabla(\Delta^K\rho_T)\cdot\nabla\widetilde\Psi
		\Bigr]
		\chi\rho_D^{p-2}\rho_T\widetilde\rho_m
		\notag\\
		&-
		2m(p-2)\int
		\chi\rho_T^2\partial_Z\widetilde\Psi_m
		\Biggl[
		\partial_Z
		\Bigl(
		\rho_D^{p-3}\partial_Z\rho_D\,
		\partial_Z\Delta^{K-1}\widetilde\rho
		\Bigr)
		-\rho_D^{p-3}\partial_Z\rho_D\,\widetilde\rho_m
		\Biggr]
		\notag\\
		&+
		2\int
		\nabla\widetilde\Psi\cdot\nabla\widetilde\Psi_m\,
		\nabla\cdot
		\Bigl(
		\chi\rho_T^2\nabla\widetilde\Psi_m
		\Bigr)
		-
		m\int
		\chi\rho_T^2\widetilde\Psi_m
		\nabla\widetilde\Psi_m\cdot
		\nabla\bigl(
		\widetilde H_2+\Lambda\widetilde H_2
		\bigr)
		\notag\\
		&-
		\int
		\chi\frac{\rho_T^2}{(\gamma-1)\theta_T}
		\widetilde\theta_m\,
		\nabla(\Delta^K\theta_T)\cdot\nabla\widetilde\Psi
		-
		\int
		\chi\frac{\rho_T^2}{\theta_T}
		(\Delta^K\theta_T)\widetilde\theta_m\Delta\widetilde\Psi .
	\end{align}

\subsection{Quadratic forms}
\textit{Step 1. Leading order $m\chi$ quadratic form.}
The leading quadratic form is
\[
\begin{aligned}
	&m\chi(\widetilde H_2+\Lambda\widetilde H_2)
	\left[
	\frac{2\theta_D}{\rho_D}\rho_T\widetilde\rho_m^2
	+\rho_T^2|\nabla\widetilde\Psi_m|^2
	+\frac{\rho_T^2}{(p-1)\theta_T}\widetilde\theta_m^2
	\right] \\
	&
	+2m\chi\rho_D\partial_Z\theta_D\,\widetilde\rho_m\partial_Z\widetilde\Psi_m
	+m\chi\frac{\rho_D^2\partial_Z\theta_D}{\theta_D}\,
	\widetilde\theta_m\partial_Z\widetilde\Psi_m .
\end{aligned}
\]
We claim  that there exists a constant \(c_{d,p,r}>0\) such that, on the
region under consideration,
\begin{equation}\label{quad1}
	\begin{aligned}
	&m(\widetilde H_2+\Lambda\widetilde H_2)
	\left[
	\frac{2\theta_D}{\rho_D}\rho_T\widetilde\rho_m^2
	+\rho_T^2|\nabla\widetilde\Psi_m|^2
	+\frac{\rho_T^2}{(p-1)\theta_T}\widetilde\theta_m^2
	\right] \\
	&
	+2m\rho_D\partial_Z\theta_D\,\widetilde\rho_m\partial_Z\widetilde\Psi_m
	+m\frac{\rho_D^2\partial_Z\theta_D}{\theta_D}\,
	\widetilde\theta_m\partial_Z\widetilde\Psi_m \\
		\qquad\ge&
		c_{d,p,r}
		\left[
		\frac{2\theta_D}{\rho_D}\rho_T\widetilde\rho_m^2
		+\rho_T^2|\nabla\widetilde\Psi_m|^2
		+\frac{\rho_T^2}{(p-1)\theta_T}\widetilde\theta_m^2
		\right].
	\end{aligned}
\end{equation}
For $Z$ large, using $|\partial_Z\theta_D|\lesssim \theta_D/\langle Z\rangle$ and
$\rho_T\sim\rho_D$, $\theta_T\sim\theta_D$, for $Z\ge Z(\alpha)$
\[
\begin{aligned}
	&\left|2\rho_D\partial_Z\theta_D\,\widetilde\rho_m\partial_Z\widetilde\Psi_m
	+\frac{\rho_D^2\partial_Z\theta_D}{\theta_D}\,
	\widetilde\theta_m\partial_Z\widetilde\Psi_m\right| \\
	\qquad\lesssim&
	\frac{\sqrt{\theta_D}}{\langle Z\rangle}
	\left[
	\frac{2\theta_D}{\rho_D}\rho_T\widetilde\rho_m^2
	+\rho_T^2|\nabla\widetilde\Psi_m|^2
	+\frac{\rho_T^2}{(p-1)\theta_T}\widetilde\theta_m^2
	\right].
\end{aligned}
\]
Moreover, for $Z$ sufficiently large,
\[
\widetilde H_2+\Lambda\widetilde H_2
=1+O(\langle Z\rangle^{-r})>0.
\]
Hence the cross terms are lower order for $Z\ge Z(\alpha)$.
On the region $Z\le Z(\alpha)$ where the profile coercivity holds, the smallness assumption \eqref{point} reduces the estimate \eqref{quad1} to
\begin{equation}\label{no mqua}
	\begin{aligned}
		&(H_2+\Lambda H_2)
		\left[
		2\theta_P\widetilde\rho_m^2
		+\rho_P^2|\partial_Z\widetilde\Psi_m|^2
		+\frac{\rho_P^2}{(p-1)\theta_P}\widetilde\theta_m^2
		\right] \\
		&
		+2\rho_P\partial_Z\theta_P\,\widetilde\rho_m\partial_Z\widetilde\Psi_m
		+\frac{\rho_P^2\partial_Z\theta_P}{\theta_P}\,
		\widetilde\theta_m\partial_Z\widetilde\Psi_m \\
		\qquad\ge& c_{d,p,r}
		\left[
		2\theta_P\widetilde\rho_m^2
		+\rho_P^2|\partial_Z\widetilde\Psi_m|^2
		+\frac{\rho_P^2}{(p-1)\theta_P}\widetilde\theta_m^2
		\right].
	\end{aligned}
\end{equation}
The first two leading principal minors are positive. The determinant of the corresponding
$3\times3$ quadratic form is
\[
\begin{aligned}
	\det
	&=\frac{\rho_P^4(H_2+\Lambda H_2)}{2(p-1)\theta_P}
	\left[4\theta_P(H_2+\Lambda H_2)^2-(p+1)(\partial_Z\theta_P)^2\right].
\end{aligned}
\]
Since
\[
\theta_P=\frac{Z^2\sigma_P^2}{p+1},
\qquad
\partial_Z\theta_P=\frac{2Z\sigma_P}{p+1}F,
\qquad
(p+1)(\partial_Z\theta_P)^2=4\theta_PF^2,
\]
we obtain
\[
\det
=\frac{2\rho_P^4(H_2+\Lambda H_2)}{p-1}
\left[(H_2+\Lambda H_2)^2-F^2\right]>0.
\]
Thus \eqref{quad1} follows from the repulsive conditions
\[
H_2+\Lambda H_2>0,
\qquad
(H_2+\Lambda H_2)^2-F^2>0.
\]
\textit{Step 2. Leading order $\Lambda\chi$ quadratic form.}
The quadratic form containing $\Lambda\chi$ is
\begin{equation}\label{lamchi qua}
	\begin{aligned}
		-\Lambda\chi\Bigg\{&
		\frac{H_2}{2}
		\left[
		2\theta_P\widetilde\rho_m^2
		+\rho_P^2|\partial_Z\widetilde\Psi_m|^2
		+\frac{\rho_P^2}{(p-1)\theta_P}\widetilde\theta_m^2
		\right] \\
		&-\frac{2\rho_P\theta_P}{Z}\widetilde\rho_m\partial_Z\widetilde\Psi_m
		-\frac{\rho_P^2}{Z}\widetilde\theta_m\partial_Z\widetilde\Psi_m
		\Bigg\}.
	\end{aligned}
\end{equation}
The corresponding symmetric matrix is
\[
\begin{pmatrix}
	H_2 \theta_P & -\dfrac{\rho_P \theta_P}{Z} & 0 \\[8pt]
	-\dfrac{\rho_P \theta_P}{Z} & \dfrac{H_2 \rho_P^2}{2} & -\dfrac{\rho_P^2}{2Z} \\[8pt]
	0 & -\dfrac{\rho_P^2}{2Z} & \dfrac{H_2 \rho_P^2}{2(p-1)\theta_P}
\end{pmatrix}.
\]
According to Sylvester's criterion, it suffices that the three leading principal minors are all positive.
Again, the first two leading principal minors are positive. Its determinant is
\[
\det
=\frac{H_2\rho_P^4}{4(p-1)}
\left[H_2^2-\frac{(p+1)\theta_P}{Z^2}\right]
=\frac{H_2\rho_P^4}{4(p-1)}\left(H_2^2-\sigma_P^2\right)>0
\]
for $Z>Z_2$, since
\[
1-w+\sigma_P>0,
\qquad
1-w-\sigma_P>0,
\qquad H_2=1-w.
\]
Hence the form in \eqref{lamchi qua} is positive definite for $Z>Z_2$.

For $d=3$ and $\ell>\sqrt{3}$, the global
repulsivity estimates give
\[
H_2+\Lambda H_2\ge c_{d,p,r}>0,
\qquad
(H_2+\Lambda H_2)^2-F^2
\ge c_{d,p,r}>0,
\qquad Z\ge0.
\]
Thus, the $m\chi$ quadratic form is coercive
with $\chi\equiv1$, using the pointwise bootstrap
bounds. For the remaining admissible Euler cases,
we combine the $m\chi$ and $-\Lambda\chi$
quadratic forms.

Choose
\begin{equation}\label{quad chi}
	\chi(Z)=
	\begin{cases}
		1, & 0\le Z\le Z_2,\\
		e^{-m^*(Z-Z_2)}, & Z>Z_2,
	\end{cases}
	\qquad m^*\gg m.
\end{equation}
Then
\[
-\Lambda\chi
=m^* Z\chi\,\mathbf{1}_{\{Z>Z_2\}}.
\]
The weight $\chi$ is Lipschitz continuous,
and the following integrations by parts
are understood in the weak sense.

\noindent
\noindent\textbf{Case 1. $0\le Z\le Z_2+\delta$.}
By the interior repulsivity estimates,
\[
H_2+\Lambda H_2\ge c_{d,p,r}>0,
\qquad
(H_2+\Lambda H_2)^2-F^2\ge c_{d,p,r}>0,
\quad 0\le Z\le Z_2.
\]
By continuity, for some $\delta>0$ sufficiently small,
\[
H_2+\Lambda H_2\ge c_{d,p,r}>0,
\qquad
(H_2+\Lambda H_2)^2-F^2\ge c_{d,p,r}>0,
\quad 0\le Z\le Z_2+\delta,
\]
after decreasing $c_{d,p,r}$ if necessary.

Consequently, the stationary-profile
$m\chi$ quadratic form is coercive on
$0\le Z\le Z_2+\delta$.
Moreover,
\[
-\Lambda\chi=0,\qquad 0\le Z\le Z_2,
\]
while
\[
-\Lambda\chi=m^* Z\chi>0,
\qquad
H_2^2-\sigma_P^2>0,
\qquad Z_2<Z\le Z_2+\delta.
\]
Thus the stationary-profile
$-\Lambda\chi$ quadratic form is nonnegative.
Taking $\tau_0$ sufficiently large and using
the pointwise bootstrap bounds, the full
quadratic form remains coercive on
$0\le Z\le Z_2+\delta$.

\medskip
\noindent\textbf{Case 2.
	$Z_2+\delta\le Z\le Z(\alpha)$.}
Since
\[
H_2^2-\sigma_P^2\ge c_\delta>0,
\]
the $-\Lambda\chi$ quadratic form satisfies
\[
\begin{aligned}
	&-\Lambda\chi
	\Bigg\{
	\frac{H_2}{2}
	\left[
	2\theta_P\widetilde\rho_m^2
	+\rho_P^2|\partial_Z\widetilde\Psi_m|^2
	+\frac{\rho_P^2}{(p-1)\theta_P}
	\widetilde\theta_m^2
	\right]\\
	&\qquad
	-\frac{2\rho_P\theta_P}{Z}
	\widetilde\rho_m\partial_Z\widetilde\Psi_m
	-\frac{\rho_P^2}{Z}
	\widetilde\theta_m\partial_Z\widetilde\Psi_m
	\Bigg\}\\
	\quad\ge&
	c_\delta m^* Z\chi
	\left[
	2\theta_P\widetilde\rho_m^2
	+\rho_P^2|\partial_Z\widetilde\Psi_m|^2
	+\frac{\rho_P^2}{(p-1)\theta_P}
	\widetilde\theta_m^2
	\right].
\end{aligned}
\]
On the same compact interval, the
$m\chi$ quadratic form is bounded below by
\[
-Cm\chi
\left[
2\theta_P\widetilde\rho_m^2
+\rho_P^2|\partial_Z\widetilde\Psi_m|^2
+\frac{\rho_P^2}{(p-1)\theta_P}
\widetilde\theta_m^2
\right].
\]
Choose $m^*$ such that
\[
c_\delta m^*(Z_2+\delta)-Cm
\ge c_{d,p,r}m>0.
\]
Then the sum of the two quadratic forms is
coercive on $Z_2+\delta\le Z\le Z(\alpha)$.

\medskip
\noindent\text{Case 3. $Z\ge Z(\alpha)$.}
By the far-field estimates,
\[
\widetilde H_2+\Lambda\widetilde H_2
=1+O(\langle Z\rangle^{-r})
+O(d)>0,
\]
and
\[
\rho_T\sim\rho_D,\qquad
\theta_T\sim\theta_D,\qquad
|\partial_Z\theta_D|
\lesssim\frac{\theta_D}{\langle Z\rangle}.
\]
Consequently,
\begin{align*}
	&\left|
	2\rho_D\partial_Z\theta_D
	\widetilde\rho_m\partial_Z\widetilde\Psi_m
	+\frac{\rho_T^2\partial_Z\theta_D}{\theta_D}
	\widetilde\theta_m\partial_Z\widetilde\Psi_m
	\right|\\
	\quad\lesssim&
	\frac{\sqrt{\theta_D}}{\langle Z\rangle}
	\left[
	\frac{2\theta_D}{\rho_D}\rho_T\widetilde\rho_m^2
	+\rho_T^2|\nabla\widetilde\Psi_m|^2
	+\frac{\rho_T^2}{(p-1)\theta_T}
	\widetilde\theta_m^2
	\right].
\end{align*}
Taking $Z(\alpha)$ sufficiently large,
the cross terms are absorbed by the
positive diagonal terms. Thus the $m\chi$
quadratic form is coercive in the far field.

Furthermore,
\[
-\Lambda\chi\ge0,
\qquad
H_2^2-\sigma_P^2>0,
\qquad Z>Z_2,
\]
so the profile $-\Lambda\chi$ quadratic
form is nonnegative.

For $0\le Z\le Z_2+\delta$, the interior
$m\chi$ quadratic form is uniformly coercive.
The perturbation of the profile
$-\Lambda\chi$ quadratic form is bounded by
$Cm^*d\chi$ times the energy density,
and is absorbed by the interior coercivity
for sufficiently small bootstrap constant $d$.

For $Z_2+\delta\le Z\le Z(\alpha)$,
the strict profile gap
\begin{equation*}
	H_2^2-\sigma_P^2\ge c_\delta>0
\end{equation*}
persists for the actual coefficients,
provided the bootstrap perturbations are
sufficiently small. Thus the
$-\Lambda\chi$ contribution absorbs the
possible negative part of the $m\chi$ form
by choosing $m^*\gg m$.

For $Z\ge Z(\alpha)$, the far-field bounds give
\begin{equation*}
	\begin{aligned}
		&\widetilde H_2=1+O(\langle Z\rangle^{-r})+O(d),\\
		&\frac{2\rho_D^{p-2}\rho_T+(p-1)\theta_T}{Z^2}
		\lesssim\frac{\theta_D}{Z^2}\ll1.
	\end{aligned}
\end{equation*}
Hence both quadratic forms are coercive.

\medskip

\noindent\textit{Conclusion.}
Combining the three regions and taking $\tau_0$
sufficiently large and the pointwise bootstrap
constant sufficiently small, we obtain
\begin{equation}\label{quad2}
	\begin{aligned}
		&m\chi(\widetilde H_2+\Lambda\widetilde H_2)
		\left[
		\frac{2\theta_D}{\rho_D}\rho_T\widetilde\rho_m^2
		+\rho_T^2|\nabla\widetilde\Psi_m|^2
		+\frac{\rho_T^2}{(p-1)\theta_T}
		\widetilde\theta_m^2
		\right]\\
		&
		+2m\chi\rho_D\partial_Z\theta_D
		\widetilde\rho_m\partial_Z\widetilde\Psi_m
		+m\chi\frac{\rho_T^2\partial_Z\theta_D}{\theta_D}
		\widetilde\theta_m\partial_Z\widetilde\Psi_m\\
		&
		-\Lambda\chi
		\Bigg\{
		\frac{\widetilde H_2}{2}
		\left[
		\frac{2\theta_D}{\rho_D}\rho_T\widetilde\rho_m^2
		+\rho_T^2|\partial_Z\widetilde\Psi_m|^2
		+\frac{\rho_T^2}{(p-1)\theta_T}
		\widetilde\theta_m^2
		\right]\\
		&\qquad\qquad
		+\frac{2\rho_D^{p-2}\rho_T^2}{Z}
		\widetilde\rho_m\partial_Z\widetilde\Psi_m
		+\frac{\rho_T^2}{Z}
		\widetilde\theta_m\partial_Z\widetilde\Psi_m
		\Bigg\}\\
		\ge& c_{d,p,r}m\chi
		\left[
		\frac{2\theta_D}{\rho_D}\rho_T\widetilde\rho_m^2
		+\rho_T^2|\nabla\widetilde\Psi_m|^2
		+\frac{\rho_T^2}{(p-1)\theta_T}
		\widetilde\theta_m^2
		\right].
	\end{aligned}
\end{equation}

	\section{The highest-order unweighted energy estimate}
	
	We establish the highest-order energy bound for the
	non-isentropic Euler flow. The estimate relies on
	the coercivity of the coupled density--velocity--temperature
	quadratic form. For the remaining admissible Euler cases,
	we combine unweighted and piecewise weighted energy
	estimates to recover coercivity.
	
	\subsection{Control of the highest-order unweighted energy}
	
	Let
	\[
	m=2K,\qquad K\in\mathbb N,
	\]
	and denote
	\[
	\widetilde\rho_m=\Delta^K\widetilde\rho,
	\qquad
	\widetilde\Psi_m=\Delta^K\widetilde\Psi,
	\qquad
	\widetilde\theta_m=\Delta^K\widetilde\theta.
	\]
	We consider the highest-order energy
	\begin{equation}\label{Im definition}
		I_m:=\int
		\Bigg[
		\frac{2\theta_D}{\rho_D}\rho_T
		|\widetilde\rho_m|^2
		+\rho_T^2|\nabla\widetilde\Psi_m|^2+\frac{\rho_T^2}{(p-1)\theta_T}
		|\widetilde\theta_m|^2
		\Bigg].
	\end{equation}
	We use the quasilinear energy identity with $\chi\equiv1$.
	\begin{lemma}[Control of the highest unweighted energy norm]
		For some universal constant $c_m$ satisfying
		\[
		0<c_m\ll\delta_g,
		\]
		Hence,
		\begin{equation}\label{Highest energy }
				\begin{aligned}
				&2\int
				\rho_D^{p-2}\rho_T\widetilde\rho_m^2
				+\int
				\rho_T^2\left|\nabla\widetilde\Psi_m\right|^2
				+\int
				\frac{\rho_T^2}{2(\gamma-1)\theta_T}
				\widetilde\theta_m^2
				\leq e^{-c_m\tau}.
			\end{aligned}
		\end{equation}
	\end{lemma}
	
	\noindent
	\textbf{Proof.}
	\textit{Step 1. Control of lower-order terms.}
	By the weighted bootstrap assumption,
	\[
	\int
	\left[
	\frac{2\theta_D}{\rho_D}\rho_T\widetilde\rho_m^2
	+\rho_T^2\left|\nabla\widetilde\Psi_m\right|^2
	+\frac{\rho_T^2}{2(\gamma-1)\theta_T}\widetilde\theta_m^2
	\right]
	\le 1.
	\]
	Let
	\[
	\widehat Z:=(Z^*)^c.
	\]
	
	For $Z\le\widehat Z$, we interpolate between the local
	low-order Sobolev bound and the global high-order
	weighted bootstrap bound. For $k_0\le j\le m-1$,
	with $k_0+1\le 2k_b$, we obtain
	\begin{align*}
		&\|(\widetilde\rho,\nabla\widetilde\Psi,
		\widetilde\theta)\|_{H^j(Z\le\widehat Z)}
		\\
		\quad\lesssim&
		\|(\widetilde\rho,\nabla\widetilde\Psi,
		\widetilde\theta)\|_{
			H^{k_0}(Z\le\widehat Z)}^{\frac{m-j}{m-k_0}}
		\|(\widetilde\rho,\nabla\widetilde\Psi,
		\widetilde\theta)\|_{
			H^m(Z\le\widehat Z)}^{\frac{j-k_0}{m-k_0}}
		\\
		\quad\lesssim&
		\widehat Z^{C_m}
		\exp\left(
		-\frac{3\delta_g(m-j)}{8(m-k_0)}\tau
		\right)
		\lesssim e^{-c_m\tau}.
	\end{align*}
	Here we used the local bootstrap estimate at order
	$k_0+1$ and the weighted bootstrap control of
	the $m$-th derivatives. Since
	$\widehat Z=(Z^*)^c=e^{c\tau}$ and
	$m-j\ge1$, the last inequality follows by
	choosing $c=c(m,\delta_g)>0$ and $c_m=c_m(m,\delta_g)>0$ sufficiently small,
	with
	\[
	cC_m+2c_m<
	\frac{3\delta_g}{8(m-k_0)}.
	\]
	For $0\le j<k_0$, the same bound follows directly
	from the local Sobolev bootstrap.

		For $Z\le\widehat Z$, since
	\[
	\langle Z\rangle^{-2(m-j)}\le1,
	\]
	and the energy coefficients are bounded by
	$C_m\widehat Z^{C_m}$, we obtain
	\begin{align*}
		&\sum_{j=0}^{m-1}
		\int_{Z\le\widehat Z}
		\frac{1}{\langle Z\rangle^{2(m-j)}}
		\bigg[
		2\rho_D^{p-2}\rho_T
		|\nabla^j\widetilde\rho|^2
		+\rho_T^2|\nabla^j\nabla\widetilde\Psi|^2
		+\frac{\rho_T^2}{2(\gamma-1)\theta_T}
		|\nabla^j\widetilde\theta|^2
		\bigg]
		\\
		&\qquad\lesssim
		\widehat Z^{C_m}
		\sum_{j=0}^{m-1}
		\|(\widetilde\rho,\nabla\widetilde\Psi,
		\widetilde\theta)\|_{H^j(Z\le\widehat Z)}^2
		\le e^{-c_m\tau},
	\end{align*}
	after choosing $c>0$ and $c_m>0$
	sufficiently small.
	
	For $Z\ge\widehat Z=(Z^*)^c$, recalling
	the definition of $\chi_j$, we have
	\begin{align*}
		\frac{\langle Z\rangle^{-2(m-j)}}{\chi_j}
		={}&
		\langle Z\rangle^{
			-2m+2\sigma+d-\frac{2(r-1)(p+1)}{p-1}}
	\times
		\left\langle\frac{Z}{Z^*}\right\rangle^{
			-2n_P-2\sigma+\frac{2(r-1)(p+1)}{p-1}}
		\\
		\le{}&
		\langle\widehat Z\rangle^{
			-2m+2\sigma+d-\frac{2(r-1)(p+1)}{p-1}},
	\end{align*}
	where $m$ and $n_P$ are sufficiently large.
	
	Consequently, the weighted bootstrap yields
	\begin{align*}
		&\sum_{j=0}^{m-1}
		\int_{Z\ge\widehat Z}
		\frac{1}{\langle Z\rangle^{2(m-j)}}
		\bigg[
		2\rho_D^{p-2}\rho_T
		|\nabla^j\widetilde\rho|^2
		+\rho_T^2|\nabla^j\nabla\widetilde\Psi|^2
		+\frac{\rho_T^2}{2(\gamma-1)\theta_T}
		|\nabla^j\widetilde\theta|^2
		\bigg]
		\\
		\qquad\le&
		\langle\widehat Z\rangle^{
			-2m+2\sigma+d-\frac{2(r-1)(p+1)}{p-1}}
		\\
		&\times
		\sum_{j=0}^{m-1}
		\int_{Z\ge\widehat Z}\chi_j
		\bigg[
		2\rho_D^{p-2}\rho_T
		|\nabla^j\widetilde\rho|^2
		+\rho_T^2|\nabla^j\nabla\widetilde\Psi|^2
		+\frac{\rho_T^2}{2(\gamma-1)\theta_T}
		|\nabla^j\widetilde\theta|^2
		\bigg]
		\\
		\qquad\le&
		\langle\widehat Z\rangle^{
			-2m+2\sigma+d-\frac{2(r-1)(p+1)}{p-1}}
		e^{-2\sigma\tau}
		\lesssim e^{-c_m\tau}.
	\end{align*}
	Combined above
	\begin{equation}\label{low order}
			\begin{aligned}
			&\sum_{j=0}^{m-1}
			\int \frac{1}{\langle Z\rangle^{2(m-j)}}
			\bigg[
			2\rho_D^{p-2}\rho_T
			|\nabla^j\widetilde\rho|^2
			+\rho_T^2|\nabla^j\nabla\widetilde\Psi|^2
			+\frac{\rho_T^2}{2(\gamma-1)\theta_T}
			|\nabla^j\widetilde\theta|^2
			\bigg]
			\le e^{-c_m\tau}.
		\end{aligned}
	\end{equation}
	\noindent
	\textit{Step 2. Energy identity}
	Let $\chi=1$ in \eqref{highest chi energy identity}

		\begin{align}\label{highest unweighted energy identity}
			&\frac{1}{2}\frac{d}{d\tau} I_m\notag\\
			={}&
			\frac{1}{2}\int
			\left(
			\frac{\partial_\tau\theta_D}{\theta_D}
			-
			\frac{\partial_\tau\rho_D}{\rho_D}
			+
			\frac{\partial_\tau\rho_T}{\rho_T}
			\right)
			2\rho_D^{p-2}\rho_T\widetilde\rho_m^2
			\notag\\
			&+
			\frac{1}{2}\int
			\left(
			2\frac{\partial_\tau\rho_T}{\rho_T}
			\right)
			\rho_T^2
			\left|\nabla\widetilde\Psi_m\right|^2
			+
			\frac{1}{2}\int
			\left(
			2\frac{\partial_\tau\rho_T}{\rho_T}
			-
			\frac{\partial_\tau\theta_T}{\theta_T}
			\right)
			\frac{\rho_T^2}{2(\gamma-1)\theta_T}
			\widetilde\theta_m^2
			\notag\\
			&+
			2\int
			F_1\rho_D^{p-2}\rho_T\widetilde\rho_m
			+
			\int
			\rho_T^2\nabla F_2\cdot\nabla\widetilde\Psi_m
			+
			\int
			\frac{\rho_T^2}{2(\gamma-1)\theta_T}
			F_3\widetilde\theta_m
			\notag\\
			&+
			2\int
			\left(
			\left[
			\widetilde H_1
			-
			m\left(
			\widetilde H_2+\Lambda\widetilde H_2
			\right)
			\right]\widetilde\rho_m
			-
			\widetilde H_2\Lambda\widetilde\rho_m
			\right)
			\rho_D^{p-2}\rho_T\widetilde\rho_m
			\notag\\
			&+
			2\int
			\left[
			-(\Delta^K\rho_T)\Delta\widetilde\Psi
			-
			2\nabla(\Delta^K\rho_T)\cdot\nabla\widetilde\Psi
			\right]
			\rho_D^{p-2}\rho_T\widetilde\rho_m
			+
			2\int
			\nabla\widetilde\Psi\cdot\nabla\widetilde\Psi_m\,
			\nabla\cdot
			\left(
			\rho_T^2\nabla\widetilde\Psi_m
			\right)
			\notag\\
			&-
			\int
			\left[
			-m\left(
			\widetilde H_2+\Lambda\widetilde H_2
			\right)\widetilde\Psi_m
			-
			\widetilde H_2\Lambda\widetilde\Psi_m
			-
			(r-2)\widetilde\Psi_m
			\right]
			\nabla\cdot
			\left(
			\rho_T^2\nabla\widetilde\Psi_m
			\right)
			\notag\\
			&-
			2m\int
			\left(
			\nabla\rho_T\cdot\nabla\widetilde\Psi_m
			\right)
			\rho_D^{p-2}\rho_T\widetilde\rho_m
			+
			2m(p-2)\int
			\rho_D^{p-3}\nabla\rho_D
			\cdot
			\nabla\Delta^{K-1}\widetilde\rho\,
			\nabla\cdot
			\left(
			\rho_T^2\nabla\widetilde\Psi_m
			\right)
			\notag\\
			&+
			\int
			\left[
			-m\left(
			\widetilde H_2+\Lambda\widetilde H_2
			\right)\widetilde\theta_m
			-
			\widetilde H_2\Lambda\widetilde\theta_m
			-
			2(\gamma-1)\Delta\Psi_D\,\widetilde\theta_m
			-
			(\gamma-1)\ell(r-1)\widetilde\theta_m
			\right]
			\frac{\rho_T^2}{2(\gamma-1)\theta_T}
			\widetilde\theta_m
			\notag\\
			&+
			2\int
			\rho_T\widetilde\theta_m
			\nabla\rho_T\cdot\nabla\widetilde\Psi_m-
			\int
			\frac{\rho_T^2}{(\gamma-1)\theta_T}
			\widetilde\theta_m
			\nabla\theta_T\cdot\nabla\widetilde\Psi_m
			-
			m\int
			\frac{\rho_T^2}{\theta_T}
			\widetilde\theta_m
			\nabla\theta_T\cdot\nabla\widetilde\Psi_m
			\notag\\
			&-
			\int
			\frac{\rho_T^2}{(\gamma-1)\theta_T}
			\widetilde\theta_m
			\nabla(\Delta^K\theta_T)\cdot\nabla\widetilde\Psi
			-
			\int
			\frac{\rho_T^2}{\theta_T}
			(\Delta^K\theta_T)
			\widetilde\theta_m
			\Delta\widetilde\Psi .
		\end{align}
	
	\medskip
\noindent\textit{Density potential cross term}
	Let
	\begin{align*}
		\mathcal{C}_{\rho,1}  :=& -2m \int \left( \nabla \rho_T \cdot \nabla \widetilde{\Psi}_m \right) \rho_D^{p-2} \rho_T \tilde{\rho}_m\\
		=& - 2m \int \rho_D^{p-1} \nabla \rho_D \cdot \nabla \widetilde{\Psi}_m \tilde{\rho}_m - 2m \int \rho_D^{p-1} \nabla \tilde{\rho} \cdot \nabla \widetilde{\Psi}_m \tilde{\rho}_m \\
		& - 2m \int \rho_D^{p-2} \tilde{\rho} \nabla \rho_D \cdot \nabla \widetilde{\Psi}_m \tilde{\rho}_m  - 2m \int \rho_D^{p-2} \tilde{\rho} \nabla \tilde{\rho} \cdot \nabla \widetilde{\Psi}_m \tilde{\rho}_m.
	\end{align*}
	we use
	\begin{equation}\label{0 order }
		\left| \frac{\tilde{\rho}}{\rho_T} \right| + \left| \frac{\nabla \tilde{\rho}}{\rho_T} \right| \lesssim d, \qquad \rho_T \sim \rho_D.
	\end{equation}
	Since $Z^*=e^\tau\ge1$ and $r>1$, we have
	\[
	\langle Z\rangle^{r-1}
	\left\langle\frac{Z}{Z^*}\right\rangle^{-(r-1)}
	\ge1.
	\]
	Hence, the pointwise bootstrap bound \eqref{point} yields
	\[
	\langle Z\rangle^k
	|\nabla\widetilde\Psi_k|
	\le d,
	\qquad Z\ge1.
	\]
	Then
	\begin{equation}\label{high cross rho 1}
		\begin{aligned}
			\mathcal{C}_{\rho,1}
			&= -2m \int \rho_D^{p-1} \nabla \rho_D \cdot \nabla \widetilde{\Psi}_m \tilde{\rho}_m + O(d I_m) \\
			&= -\frac{2m}{p-1} \int \rho_D \nabla \theta_D \cdot \nabla \widetilde{\Psi}_m \tilde{\rho}_m + O(d I_m).
		\end{aligned}
	\end{equation}
	Let
	\[
	\mathcal{C}_{\rho,2} := 2m(p-2) \int \nabla \cdot \left( \rho_T^2 \nabla \widetilde{\Psi}_m \right) \rho_D^{p-3} \nabla \rho_D \cdot \nabla \Delta^{K-1} \tilde{\rho}.
	\]
	Integrating by parts and using \eqref{0 order }, we get
	\begin{equation}\label{high cross rho 2}
		\begin{aligned}
			\mathcal{C}_{\rho,2}
			&= -2m(p-2) \int \rho_T^2 \nabla \widetilde{\Psi}_m \cdot \nabla \left( \rho_D^{p-3} \nabla \rho_D \cdot \nabla \Delta^{K-1} \tilde{\rho} \right) \\
			&= -2m(p-2) \int \rho_T^2 \rho_D^{p-3} \partial_Z \rho_D \partial_Z \widetilde{\Psi}_m \tilde{\rho}_m \\
			&\quad + O \left( \int c_m \rho_T |\nabla \widetilde{\Psi}_m| \rho_T^{p-1} \frac{|\partial^{m-1} \tilde{\rho}|}{\langle Z \rangle} \right) \\
			&= -2m(p-2) \int \rho_D^{p-1} \partial_Z \rho_D \partial_Z \widetilde{\Psi}_m \tilde{\rho}_m
			+ O \left(\int c_m \rho_T |\nabla \widetilde{\Psi}_m| \rho_T^{p-1} \frac{|\partial^{m-1} \tilde{\rho}|}{\langle Z \rangle}  + d I_m \right) \\
			&= -\frac{2m(p-2)}{p-1}  \int \rho_D \nabla \theta_D \cdot \nabla \widetilde{\Psi}_m \tilde{\rho}_m + O \left( e^{-c_m \tau} + d I_m \right).
		\end{aligned}
	\end{equation}
	Combining \eqref{high cross rho 1} and \eqref{high cross rho 2}, we get
	\[
	\mathcal{C}_{\rho,1} + \mathcal{C}_{\rho,2} = -2m \int \rho_D \nabla \theta_D \cdot \nabla \tilde{\Psi}_m \tilde{\rho}_m + O \left( e^{-c_m \tau} + d I_m \right).
	\]
	\medskip
\noindent\textit{Temperature and potential cross term}
	\[
	C_{\theta,\Psi} = 2 \int \rho_T \widetilde{\theta}_m \nabla \rho_T \cdot \nabla \tilde{\Psi}_m
	- \int \frac{\rho_T^2}{(\gamma - 1) \theta_T} \widetilde{\theta}_m \nabla \theta_T \cdot \nabla \tilde{\Psi}_m
	- m \int \frac{\rho_T^2}{\theta_T} \widetilde{\theta}_m \nabla \theta_T \cdot \nabla \tilde{\Psi}_m.
	\]
	For the first two terms
	\[
	2 \int \rho_T \widetilde{\theta}_m \nabla \rho_T \cdot \nabla \tilde{\Psi}_m
	- \int \frac{\rho_T^2}{(\gamma - 1) \theta_T} \widetilde{\theta}_m \nabla \theta_T \cdot \nabla \tilde{\Psi}_m = O \left( d I_m  \right),
	\]
	where we have the identity
	\[
	2\rho_D \nabla \rho_D - \frac{\rho_D^2}{(\gamma - 1)\theta_D} \nabla \theta_D = 0.
	\]
	For the last term, by \eqref{point}
	\[
	- m \int \frac{\rho_T^2}{\theta_T} \widetilde{\theta}_m \nabla \theta_T \cdot \nabla \tilde{\Psi}_m
	= -m \int \frac{\rho_D^2}{\theta_D} \widetilde{\theta}_m \nabla \theta_D \cdot \nabla \tilde{\Psi}_m + O \left( d I_m + e^{-c_m \tau} \right).
	\]
	Hence,
	\[
	C_{\theta, \Psi} = -m \int \frac{\rho_D^2}{\theta_D} \nabla \theta_D \cdot \nabla \tilde{\Psi}_m \widetilde{\theta}_m + O \left( d I_m + e^{-c_m \tau} \right).
	\]
	Combining the above estimates, we get
	\[
	\begin{aligned}
		C_{\rho,\theta}
		&= -2m \int \rho_D \nabla \theta_D \cdot \nabla \tilde{\Psi}_m \tilde{\rho}_m - m \int \frac{\rho_D^2}{\theta_D} \nabla \theta_D \cdot \nabla \tilde{\Psi}_m \widetilde{\theta}_m \\
		&\quad + O \left( e^{-c_m \tau} + d I_m \right).
	\end{aligned}
	\]
	\medskip
\noindent\textit{$\rho_{m} \, term $}
	We compute
	\[
	2 \int \left[ \tilde{H}_1 - m(\tilde{H}_2 + \Lambda \tilde{H}_2) \right] \rho_D^{p-2} \rho_T \tilde{\rho}_m^2
	= -2m \int \left[ 1 - \frac{\tilde{H}_1}{m(\tilde{H}_2 + \Lambda \tilde{H}_2)} \right] (\tilde{H}_2 + \Lambda \tilde{H}_2) \rho_D^{p-2} \rho_T\tilde{\rho}_m^2.
	\]
	Since
	\[
	\tilde{H}_2 + \Lambda \tilde{H}_2 \geq \frac{1}{2} c_{d,p,r} > 0,
	\]
	it follows that, for $m \gg 1$ using \eqref{H}
	\[
	2 \int \left[ \tilde{H}_1 - m(\tilde{H}_2 + \Lambda \tilde{H}_2) \right] \rho_D^{p-2} \rho_T \tilde{\rho}_m^2
	\leq -2m \int \left[ 1 + O_{m \to \infty} \left( \frac{1}{m} \right) \right] (\tilde{H}_2 + \Lambda \tilde{H}_2)\rho_D^{p-2} \rho_T \tilde{\rho}_m^2.
	\]
	Next, we decompose the integral as
	\[
	\begin{aligned}
		& 2 \int \left[ -(\Delta^K \rho_T) \Delta \tilde{\Psi} - 2 \nabla (\Delta^K \rho_T) \cdot \nabla \tilde{\Psi} \right] \rho_D^{p-2} \rho_T \tilde{\rho}_m \\
		=& 2 \int \left[ -(\Delta^K \rho_D) \Delta \tilde{\Psi} - 2 \nabla (\Delta^K \rho_D) \cdot \nabla \tilde{\Psi} \right] \rho_D^{p-2} \rho_T \tilde{\rho}_m \\
		& + 2 \int \left[ -\tilde{\rho}_m \Delta \tilde{\Psi} - 2 \nabla \tilde{\rho}_m \cdot \nabla \tilde{\Psi} \right] \rho_D^{p-2} \rho_T \tilde{\rho}_m.
	\end{aligned}
	\]
Since $\Delta^K\rho_T=\Delta^K\rho_D+\widetilde\rho_m$,
integration by parts gives
	\[
	\begin{aligned}
		& \left| 2 \int \left[ -(\Delta^K \rho_D) \Delta \tilde{\Psi} - 2 \nabla (\Delta^K \rho_D) \cdot \nabla \tilde{\Psi} \right] \rho_D^{p-2} \rho_T \tilde{\rho}_m \right| \\
		\le &  d \int \rho_D^{p-2} \rho_T \tilde{\rho}_m^2 + \frac{C}{d} \int \rho_D^{p} \rho_T \left[ \frac{|\partial^2 \tilde{\Psi}|^2}{\langle Z \rangle^{2m}} + \frac{|\partial \tilde{\Psi}|^2}{\langle Z \rangle^{2(m+1)}} \right] \\
	\le	&  d I_m +  e^{-c_m \tau}.
	\end{aligned}
	\]
Hence, Young's inequality and the lower-order estimates yield
	\[
	\begin{aligned}
		& 2 \int \left[ -\tilde{\rho}_m \Delta \tilde{\Psi} - 2 \nabla \tilde{\rho}_m \cdot \nabla \tilde{\Psi} \right] \rho_D^{p-2} \rho_T \tilde{\rho}_m \\
		&= 2 \int \nabla \left( \rho_D^{p-2} \rho_T \right) \cdot \nabla \tilde{\Psi} \tilde{\rho}_m^2\lesssim d \int \rho_D^{p-2} \rho_T \tilde{\rho}_m^2.
	\end{aligned}
	\]
	Using integration by parts and the identity $\Lambda f = Z \partial_Z f$, we get
	\[
	\begin{aligned}
		& - 2 \int \tilde{H}_2 \Lambda \tilde{\rho}_m \rho_D^{p-2} \rho_T \tilde{\rho}_m
		+ \int \partial_\tau \left( \rho_D^{p-2} \rho_T \right) \tilde{\rho}_m^2 \\
		=& \int \tilde{\rho}_m^2 \left[ \nabla \cdot \left( Z \tilde{H}_2 \rho_D^{p-2} \rho_T \right)
		+ \partial_\tau \left( \rho_D^{p-2} \rho_T \right) \right]\\
		=& O\left(\int \rho_D^{p-2} \rho_T \tilde{\rho}_m^2\right).
	\end{aligned}
	\]
	using
	\begin{equation}\label{tauD}
			\frac{\partial_\tau \rho_D + \Lambda \rho_D}{\rho_D} = -\frac{2(r-1)}{p-1} + O\left(\frac{1}{\langle Z \rangle^\delta}\right)
	\end{equation}
	and
	\begin{equation}\label{tauT}
		\frac{\partial_\tau \rho_T + \Lambda \rho_T}{\rho_T} = -\frac{2(r-1)}{p-1} + O\left(\frac{1}{\langle Z \rangle^\delta}\right)
	\end{equation}
	\textit{Proof of \eqref{tauD} and \eqref{tauT} } From \eqref{zeta rho} and  $\lambda = e^{-\tau}$, therefore,
	\[
	\partial_\tau \rho_D + \Lambda \rho_D = -\Lambda \zeta(\lambda Z) \rho_P(Z) + \Lambda \zeta(\lambda Z) \rho_P(Z) + \zeta(\lambda Z) \Lambda \rho_P = \zeta(\lambda Z) \Lambda \rho_P.
	\]
	Hence,
	\[
	\frac{\partial_\tau \rho_D + \Lambda \rho_D}{\rho_D} = \frac{\Lambda \rho_P}{\rho_P} = -\frac{2(r-1)}{p-1} + O\left(\frac{1}{\langle Z \rangle^\delta}\right),
	\]
	and\eqref{tauD}is proved. We then recall \eqref{self similar transformation}:
	\[
	\partial_\tau \rho_T = -\rho_T \Delta \Psi_T - \frac{\ell(r-1)}{2} \rho_T - (2 \partial_Z \Psi_T + Z) \partial_Z \rho_T,
	\]
	which yields
	\[
	\left| \frac{\partial_\tau \rho_T + \Lambda \rho_T}{\rho_T} + \frac{\ell(r-1)}{2} \right|
	= \left| -\Delta \Psi_T - 2 \frac{\partial_Z \Psi_T \partial_Z \rho_T}{\rho_T} \right|.
	\]
	Then \eqref{tauT} follows from\eqref{point}.

	\medskip
\noindent\textit{$\Phi_m$ term}
	Using integration by parts, hence,
	\[
	(r - 2) \int \tilde{\Psi}_m \nabla \cdot \left( \rho_T^2 \nabla \tilde{\Psi}_m \right)
	= -(r - 2) \int \rho_T^2 |\nabla \tilde{\Psi}_m|^2.
	\]
	Applying integration by parts twice, using \eqref{point} and \eqref{low order} we get
	\[
	\begin{aligned}
		& m \int (\tilde{H}_2 + \Lambda \tilde{H}_2) \tilde{\Psi}_m \nabla \cdot \left( \rho_T^2 \nabla \tilde{\Psi}_m \right) \\
		=& -m \int (\tilde{H}_2 + \Lambda \tilde{H}_2) \rho_T^2 |\nabla \tilde{\Psi}_m|^2  + \frac{m}{2} \int \tilde{\Psi}_m^2 \nabla \cdot \left[ \rho_T^2 \nabla (\tilde{H}_2 + \Lambda \tilde{H}_2) \right]\\
		=& -m \int \left( \tilde{H}_2 + \Lambda \tilde{H}_2 \right) \rho_T^2 |\nabla \tilde{\Psi}_m|^2 + O(e^{-c_m \tau}).
	\end{aligned}
	\]
Similiarily,
	\[
	\begin{aligned}
		& 2 \int \nabla \tilde{\Psi} \cdot \nabla \tilde{\Psi}_m \nabla \cdot \left( \rho_T^2 \nabla \tilde{\Psi}_m \right) \\
		=&- 2 \int \rho_T^2 \sum_{i,j=1}^d \partial_{ij} \widetilde{\Psi} \, \partial_i \widetilde{\Psi}_m \, \partial_j \widetilde{\Psi}_m +  \int \nabla \cdot(\rho_T^2 \nabla \tilde{\Psi} ) |\nabla \tilde{\Psi}_m|^2 \\\
		\lesssim& d \int \rho_T^2 |\nabla \tilde{\Psi}_m|^2.
	\end{aligned}
	\]
Using spherical symmetry, \(\Lambda = Z\partial_Z\), and integration by parts, we directly obtain the following equation.
	\[
	\begin{aligned}
		&\quad\int \widetilde H_2\Lambda\widetilde\Psi_m
		\nabla\cdot\left(\rho_T^2\nabla\widetilde\Psi_m\right)\\
		&=-\int \rho_T^2\nabla\widetilde\Psi_m\cdot
		\nabla\left(\widetilde H_2\Lambda\widetilde\Psi_m\right)\\
		&=-\int\rho_T^2
		(\widetilde H_2+\Lambda\widetilde H_2)
		|\nabla\widetilde\Psi_m|^2
		-\frac12\int\widetilde H_2\rho_T^2
		\Lambda\left(|\nabla\widetilde\Psi_m|^2\right)\\
		&=-\int\rho_T^2
		(\widetilde H_2+\Lambda\widetilde H_2)
		|\nabla\widetilde\Psi_m|^2\\
		&\quad+\frac12\int
		\left[
		d\widetilde H_2\rho_T^2
		+(\Lambda\widetilde H_2)\rho_T^2
		+2\widetilde H_2\rho_T\Lambda\rho_T
		\right]|\nabla\widetilde\Psi_m|^2\\
		&=\int\rho_T^2|\nabla\widetilde\Psi_m|^2
		\left[
		\frac{d-2}{2}\widetilde H_2
		-\frac12\Lambda\widetilde H_2
		+\widetilde H_2\frac{\Lambda\rho_T}{\rho_T}
		\right]\\
		&\lesssim \int\rho_T^2|\nabla\widetilde\Psi_m|^2.
	\end{aligned}
	\]
	where we have used
	\[
	\left| \tilde{H}_2 \right| + \left| \Lambda \tilde{H}_2 \right| + \left| \frac{\Lambda \rho_T}{\rho_T} \right| \lesssim 1,
	\]
	\medskip
\noindent\textit{Time Derivatives.}
	Since
	\[
	\theta_D = \rho_D^{p-1},
	\]
	Hence,
	\begin{equation}\label{thetaD}
			\frac{\partial_\tau \theta_D + \Lambda \theta_D}{\theta_D} = (p-1) \frac{\partial_\tau \rho_D + \Lambda \rho_D}{\rho_D}.
	\end{equation}
	and
	\begin{equation}\label{thetaT}
			\begin{aligned}
			\frac{\partial_\tau \theta_T + \Lambda \theta_T}{\theta_T}
			&= -2(r-1) - 2(\gamma-1)\Delta \Psi_T -2\frac{\nabla \Psi_T \cdot \nabla \theta_T}{\theta_T} \\
			&= -2(r-1)+ O\left(\frac{1}{\langle Z \rangle^\delta}\right),
		\end{aligned}
	\end{equation}
	The remaining coefficient terms are given by
	\[
	\begin{aligned}
		R
		&= \frac{1}{2} \int \left( \frac{\partial_\tau \theta_D}{\theta_D} - \frac{\partial_\tau \rho_D}{\rho_D} + \frac{\partial_\tau \rho_T}{\rho_T} \right) 2 \rho_D^{p-2} \rho_T \tilde{\rho}_m^2 \\
		&\quad + \frac{1}{2} \int 2 \frac{\partial_\tau \rho_T}{\rho_T} \rho_T^2 |\nabla \tilde{\Psi}_m|^2 \\
		&\quad + \frac{1}{2} \int \left( 2 \frac{\partial_\tau \rho_T}{\rho_T} - \frac{\partial_\tau \theta_T}{\theta_T} \right) \frac{\rho_T^2}{2(\gamma - 1) \theta_T} \widetilde{\theta}_m^2\\
		&\lesssim I_m
	\end{aligned}
	\]
	\textit{Step 4. $F_1$ terms}
	Recall \eqref{F1}
	
	\noindent
\textit{Source term}
Since
	\[
	\begin{aligned}
		\tilde{\mathcal{E}}_{P,\rho}
		&= \partial_\tau \rho_D + \rho_D \left[ \Delta \Psi_D + \frac{\ell(r-1)}{2} + (2\partial_Z \Psi_D + Z) \frac{\partial_Z \rho_D}{\rho_D} \right] \\
		&= \partial_\tau \rho_D + \Lambda \rho_D + \frac{\ell(r-1)}{2} \rho_D + \rho_D \Delta \Psi_D + 2\partial_Z \Psi_D \partial_Z \rho_D.
	\end{aligned}
	\]
	Hence, using \eqref{tauD}
	\begin{equation}\label{Source rho}
			\left| \nabla^m \tilde{\mathcal{E}}_{P, \rho} \right| \lesssim c_m \frac{\rho_D}{\langle Z \rangle^{m+\delta}} \mathbf{1}_{\{Z \ge Z^*\}}, \quad \delta > 0.
	\end{equation}
Therefore
	\[
	\begin{aligned}
		\int \rho_D^{p-2} \rho_T \left| \Delta^K \tilde{\mathcal{E}}_{P, \rho} \right|^2
		&\lesssim \int_{Z \geq Z^*} \rho_D^{p-2} \rho_T \frac{\rho_D^2}{\langle Z \rangle^{2m+2\delta}} \lesssim e^{-c_m \tau}.
	\end{aligned}
	\]

\noindent\textit{\(\left[ \Delta^K, H_1 \right]\) term}
	By the commutator expansion
	\[
	[\Delta^K, \tilde{H}_1] \tilde{\rho} = \sum_{\substack{|\alpha| + |\beta| = m \\ |\alpha| \geq 1}} c_{\alpha, \beta} \partial^\alpha \tilde{H}_1 \partial^\beta \tilde{\rho},
	\]
	using \eqref{H}, which implies the pointwise bound
	\[
	\left| [\Delta^K, \tilde{H}_1] \tilde{\rho} \right| \leq \sum_{j=0}^{m-1} \frac{|\nabla^j \tilde{\rho}|}{\langle Z \rangle^{r+m-j}}.
	\]
	Hence, from \eqref{low order}
	\[
	\begin{aligned}
		\int \rho_D^{p-2} \rho_T \left| [\Delta^K, \tilde{H}_1] \tilde{\rho} \right|^2
		&\leq \sum_{j=0}^{m-1} \int \rho_D^{p-2} \rho_T \frac{|\nabla^j \tilde{\rho}|^2}{\langle Z \rangle^{2(r+m-j)}} \\
		&\leq e^{-c_m \tau}.
	\end{aligned}
	\]
	\medskip
\noindent\textit{\(\mathcal{A}_{m}(\tilde{\rho})\) term} From \eqref{commutator-remainder} and \eqref{low order}
	\[
	\begin{aligned}
		\int \rho_D^{p-2} \rho_T |\mathcal{A}_m(\tilde{\rho})|^2
		&\lesssim \sum_{j=1}^{m-1} \int \rho_D^{p-2} \rho_T \frac{|\nabla^j \tilde{\rho}|^2}{\langle Z \rangle^{2(r+m-j)}} \\
		&\lesssim e^{-c_m \tau}.
	\end{aligned}
	\]
	\medskip
\noindent\textit{Nonlinear term}
	Recall
	\[
	\nabla^{j_1} \rho_T \nabla^{j_2} \nabla \tilde{\Psi}, \quad j_1 + j_2 = m + 1, \quad j_1 \leq m, \quad j_2 \leq m - 1.
	\]
	\textbf{Case 1:} \( j_1 \leq m - 1 \).First suppose \(j_1 \leq (m + 1)/2\), which is within the density pointwise range for \(m \geq 8\).
	By the pointwise derivative estimates for the density,
	\[
	|\nabla^{j_1} \rho_T| \leq \frac{\rho_D}{\langle Z \rangle^{j_1}},
	\]
	Hence, we use \eqref{low order} and \eqref{point}
	\[
	\begin{aligned}
		\int \rho_D^{p-2} \rho_T \left| \nabla^{j_1} \rho_T \nabla^{j_2} \nabla \tilde{\Psi} \right|^2
		&\lesssim \int \rho_T^2 \frac{|\nabla^{j_2} \nabla \tilde{\Psi}|^2}{\langle Z \rangle^{2(m+1-j_2)+2(r-1)}} \\
		&\le e^{-c_m \tau},
	\end{aligned}
	\]
	since $ j_2 \leq m-1 $.
	
	If \(j_1 > (m+1)/2\), then \(j_2 = m + 1 - j_1 < (m+1)/2\), we use \eqref{low order} and \eqref{point}.  For the perturbation part put the velocity factor in \(L^\infty\); for the background part retain that factor in \(L^2\):
	\[
	\begin{aligned}
		\int \rho_D^{p-2} \rho_T |\nabla^{j_1} \tilde{\rho}|^2 |\nabla^{j_2} \nabla \widetilde{\Psi}|^2 &\leq C_m d^2 \int \rho_D^{p-2} \rho_T \frac{|\nabla^{j_1} \tilde{\rho}|^2}{\langle Z \rangle^{2j_2}} \le e^{-c_m \tau}, \\
		\int \rho_D^{p-2} \rho_T |\nabla^{j_1} \rho_D|^2 |\nabla^{j_2} \nabla \widetilde{\Psi}|^2 &\leq C_m \int \rho_T^2 \theta_D \frac{|\nabla^{j_2} \nabla \widetilde{\Psi}|^2}{\langle Z \rangle^{2j_1}} \le e^{-c_m \tau}.
	\end{aligned}
	\]
	
	\noindent\textbf{Case 2:} \( j_1 = m, \, j_2 = 1 \).
	\[
	\begin{aligned}
		\int \rho_D^{p-2} \rho_T \left| \nabla^m \rho_T \nabla^2 \tilde{\Psi} \right|^2
		&\lesssim \int \rho_D^{p-2} \rho_T \left| \nabla^m \rho_D \right|^2 \left| \nabla^2 \tilde{\Psi} \right|^2 \\
		&\quad + \int \rho_D^{p-2} \rho_T \left| \nabla^m \tilde{\rho} \right|^2 \left| \nabla^2 \tilde{\Psi} \right|^2\\
		&\lesssim e^{-c_m \tau}+dI_m.
	\end{aligned}
	\]
	Combining the above estimates, we get
	\begin{equation}\label{high F1 estimate}
		\int \rho_D^{p-2} \rho_T |F_1|^2 \lesssim d I_m + e^{-c_m \tau}.
	\end{equation}
	\textit{Step 5. $F_2$ term}
	Recall \eqref{F2}
	
	\medskip
\noindent\textit{Source term.}
Since $u_D=\zeta(\lambda Z)u_P$ and
$\partial_\tau\lambda=-\lambda$, we have
\[
\begin{aligned}
	&\partial_\tau u_D+\Lambda u_D+(r-1)u_D\\
	=&-\lambda Z\zeta'(\lambda Z)u_P
	+\lambda Z\zeta'(\lambda Z)u_P
	+\zeta(\lambda Z)
	\bigl[\Lambda u_P+(r-1)u_P\bigr]\\
	=&\zeta(\lambda Z)
	\bigl[\Lambda u_P+(r-1)u_P\bigr].
\end{aligned}
\]
Using the definition of the localization error
and the profile estimates,
\begin{equation}\label{Source psi}
	\left|\nabla\nabla^j\widetilde{\mathcal E}_{P,\Psi}\right|
	\lesssim
	\frac{\mathbf{1}_{\{Z\ge Z^*\}}}
	{\langle Z\rangle^{j+r-1+\delta}},
	\qquad 0\le j\le m,\quad \delta>0.
\end{equation}
Consequently, for $m=2K$ sufficiently large,
\[
\begin{aligned}
	\int \rho_T^2
	\left|\nabla\Delta^K
	\widetilde{\mathcal E}_{P,\Psi}\right|^2
	&\lesssim
	\int_{Z\ge Z^*}
	\frac{Z^{d-1}\rho_T^2}
	{\langle Z\rangle^{2m+2(r-1)+2\delta}}\,dZ\\
	&\lesssim
	(Z^*)^{d-2m-2(r-1)-2\delta}
	\le e^{-c_m\tau}.
\end{aligned}
\]

	\medskip
\noindent\textit{$\mathcal{A}_m(\widetilde{\Psi}) $ term}
	Recall
	\[
	\mathcal{A}_m(\widetilde{\Psi}) = [\Delta^K, \widetilde{H}_2] \Lambda \widetilde{\Psi} - m(\Lambda \widetilde{H}_2) \widetilde{\Psi}_m.
	\]
	Then, from \eqref{point}, we have the pointwise estimate
	\[
	\left| \nabla \mathcal{A}_m(\widetilde{\Psi}) \right| \lesssim \sum_{j=1}^m \frac{|\nabla^j \widetilde{\Psi}|}{\langle Z \rangle^{r+m-j+1}}.
	\]
	Hence, from \eqref{low order}
	\[
	\begin{aligned}
		\int \rho_T^2 \left| \nabla \mathcal{A}_m(\widetilde{\Psi}) \right|^2
		&\lesssim \sum_{j=1}^m \int \rho_T^2 \frac{|\nabla^j \widetilde{\Psi}|^2}{\langle Z \rangle^{2(r+m-j+1)}} \\
		&\lesssim \sum_{j=0}^{m-1} \int \rho_T^2 \frac{|\nabla^j \widetilde{\Psi}|^2}{\langle Z \rangle^{2(r+m-j)}}\\
		&\lesssim e^{-c_m \tau}.
	\end{aligned}
	\]
	
	\noindent\textit{Density commutator.}
	Using $\theta_D=\rho_D^{p-1}$ \eqref{profile PsiD estimate} and \cite[(7.28)]{MRRSII}
	\[
	|\nabla^q(\rho_D^\alpha)|
	\lesssim_{\alpha,q}
	\frac{\rho_D^\alpha}{\langle Z\rangle^q},
	\]
We may use the pointwise bound \eqref{point} to estimate
	\[
	\left| \left[ \Delta^K, \rho_D^{p-2} \right] \tilde{\rho} - m(p-2) \rho_D^{p-3} \nabla \rho_D \cdot \nabla \Delta^{K-1} \tilde{\rho} \right|
	\lesssim \rho_D^{p-2} \sum_{j=0}^{m-2} \frac{|\nabla^j \tilde{\rho}|}{\langle Z \rangle^{m-j}}.
	\]
	Consequently, by $\rho_T\asymp\rho_D$,
	$\theta_D\lesssim1$, and \eqref{low order},
	\[
	\begin{aligned}
		&\int\rho_T^2
		\left|
		\nabla\left(
		[\Delta^K,\rho_D^{p-2}]\widetilde\rho
		-m(p-2)\rho_D^{p-3}\nabla\rho_D
		\cdot\nabla\Delta^{K-1}\widetilde\rho
		\right)
		\right|^2\\
		&\quad\lesssim
		\sum_{j=0}^{m-1}
		\int
		\rho_T^2\rho_D^{2(p-2)}
		\frac{|\nabla^j\widetilde\rho|^2}
		{\langle Z\rangle^{2(m-j)+2}}\\
		&\quad\lesssim
		\sum_{j=0}^{m-1}
		\int
		\rho_D^{p-2}\rho_T
		\frac{|\nabla^j\widetilde\rho|^2}
		{\langle Z\rangle^{2(m-j)+2}}\\
		&\quad\le e^{-c_m\tau}.
	\end{aligned}
	\]

	\medskip
\noindent\textit{Linear profile terms.}
	Recall
	\[
	\mathcal{R}_{\rho,D}[f](Z) = -2 \int_{0}^{Z} \frac{\partial_{\zeta} \theta_D}{\rho_D} f \, d\zeta, \qquad
	\mathcal{R}_{\theta,D}[g](Z) = 2 \int_{0}^{Z} \frac{\partial_{\zeta} \rho_D}{\rho_D} g \, d\zeta,
	\]
	By the \eqref{profile rhoD estimate}, \eqref{profile thetaD estimate} and \eqref{low order},
	\[
	\begin{aligned}
		\int \rho_T^2 \left| \nabla \Delta^K(\mathcal{R}_{\rho,D} \tilde{\rho}) \right|^2
		&\lesssim \sum_{j=0}^m \int \rho_D^{p-2} \rho_T \frac{|\nabla^j \tilde{\rho}|^2}{\langle Z \rangle^{2(m-j+1)}} \\
		&\lesssim \int \rho_D^{p-2} \rho_T \frac{|\tilde{\rho}_m|^2}{\langle Z \rangle^2}
		+ \sum_{j=0}^{m-1} \int \rho_D^{p-2} \rho_T \frac{|\nabla^j \tilde{\rho}|^2}{\langle Z \rangle^{2(m-j+1)}}\\
		&\lesssim I_m + e^{-c_m \tau}.
	\end{aligned}
	\]
	Similarly,
	\[
	\begin{aligned}
		\int \rho_T^2 \left| \nabla \Delta^K (\mathcal{R}_{\theta, D} \widetilde{\theta}) \right|^2
		&\lesssim \sum_{j=0}^m \int \frac{\rho_T^2}{2(\gamma - 1)\theta_T} \frac{\left| \nabla^j \widetilde{\theta} \right|^2}{\langle Z \rangle^{2(m-j+1)}} \\
		&\lesssim I_m + e^{-c_m \tau}.
	\end{aligned}
	\]
	\medskip
\noindent\textit{Nonlinear $\Psi$ term}
	Let
	\[
	\mathcal{N}_{j_1, j_2} = \nabla^{j_1} \nabla \Psi \cdot \nabla^{j_2} \nabla \Psi, \quad j_1 + j_2 = m + 1, \quad j_1 \leq j_2, \quad j_1, j_2 \geq 1.
	\]
	We have $j_1 \leq \frac{m}{2}$, hence the $L^\infty$ smallness from \eqref{point} yields
	\[
	\int \rho_T^2 \left| \nabla^{j_1} \nabla \Psi \nabla^{j_2} \nabla \Psi \right|^2
	\leq d \int \rho_T^2 \frac{|\nabla^{j_2} \nabla \Psi|^2}{\langle Z \rangle^{2(m - j_2)}}
	\lesssim e^{-c_m \tau} + d I_m.
	\]

	\noindent\textit{Nonlinear pressure remainder.}
	Recall
	
	\[
	\begin{aligned}
		P(\rho, \theta)(Z)& :=1+ \int_0^Z \frac{1}{\rho(\zeta)^2} \partial_\zeta \left( \rho(\zeta)^2 \theta(\zeta) \right) \, d\zeta, \\
		L_D f(Z) &:= 2 \int_0^Z \theta_D(\zeta) \partial_\zeta \left( \frac{f}{\rho_D} \right)(\zeta) \, d\zeta, \\
		K_D g(Z) &:=\frac{p+1}{p-1}g(0)
		+\int_0^Z
		\left[
		\partial_\zeta g
		+2\frac{\partial_\zeta\rho_D}{\rho_D}g
		\right](\zeta)\,d\zeta.
	\end{aligned}
	\]
Set
\[
q=\frac{\widetilde\rho}{\rho_D},
\qquad
h=\frac{\widetilde\theta}{\theta_D},
\qquad
A(q,h)=\frac{h-q}{1+q}.
\]
Then
\[
\begin{aligned}
	\mathcal{NL}_P(\widetilde\rho,\widetilde\theta)
	={}&\mathcal P(\rho_D+\widetilde\rho,
	\theta_D+\widetilde\theta)\\
	&-\mathcal P(\rho_D,\theta_D)
	-L_D\widetilde\rho-K_D\widetilde\theta.
\end{aligned}
\]
Since
\[
\begin{aligned}
	&\partial_Z\mathcal P
	(\rho_D+\widetilde\rho,\theta_D+\widetilde\theta)\\
	&=\partial_Z\theta_D+\partial_Z\widetilde\theta
	+2(\theta_D+\widetilde\theta)
	\left(
	\frac{\partial_Z\rho_D}{\rho_D}
	+\frac{\partial_Zq}{1+q}
	\right),\\
	&\partial_Z\mathcal P(\rho_D,\theta_D)
	=\partial_Z\theta_D
	+2\theta_D\frac{\partial_Z\rho_D}{\rho_D},\\
	&\partial_ZL_D\widetilde\rho
	=2\theta_D\partial_Zq,\\
	&\partial_ZK_D\widetilde\theta
	=\partial_Z\widetilde\theta
	+2\frac{\partial_Z\rho_D}{\rho_D}
	\widetilde\theta,
\end{aligned}
\]
we obtain
\[
\begin{aligned}
	\partial_Z\mathcal{NL}_P
	&=2(\theta_D+\widetilde\theta)
	\frac{\partial_Zq}{1+q}
	-2\theta_D\partial_Zq\\
	&=2\theta_D\frac{h-q}{1+q}\partial_Zq
	=2\theta_D A(q,h)\partial_Zq.
\end{aligned}
\]
Consequently, combined with $\mathcal{N}\mathcal{L}_P(0) = 0$,
\begin{equation}\label{NLp identity}
	\mathcal{NL}_P(\widetilde\rho,\widetilde\theta)(Z)
	=2\int_0^Z
	\theta_D(\zeta)A(q,h)(\zeta)
	\partial_\zeta q(\zeta)\,d\zeta.
\end{equation}

\noindent\textit{Faà di Bruno expansion of the nonlinear pressure term.}
	From the definition of the pressure potential,
	\[
	\nabla\mathcal{NL}_P(\widetilde\rho,\widetilde\theta)
	=2\theta_D A(q,h)\nabla q.
	\]
	For \(1\le n\le m\), the multivariable Faà di Bruno formula yields
	\[
	\nabla^nA(q,h)
	=A_q(q,h)\nabla^nq+A_h(q,h)\nabla^nh+\mathcal C_n,
	\]
	where
	\[
	A_q(q,h)=-\frac{1+h}{(1+q)^2},
	\qquad
	A_h(q,h)=\frac{1}{1+q},
	\]
	and, using the pointwise bounds on \(q\) and \(h\),
	\[
	|\mathcal C_n|
	\lesssim
	d\sum_{j=1}^{n-1}
	\frac{|\nabla^jq|+|\nabla^jh|}
	{\langle Z\rangle^{\,n-j}}.
	\]
Using \eqref{profile PsiD estimate} and \eqref{profile thetaD estimate}
	\[
	\begin{aligned}
		\nabla\Delta^K q
		&=\frac{\nabla\widetilde\rho_m}{\rho_D}
		+O\left(
		\frac{1}{\rho_D}\sum_{j=0}^{m}
		\frac{|\nabla^j\widetilde\rho|}
		{\langle Z\rangle^{m+1-j}}
		\right),\\
		\Delta^K q
		&=\frac{\widetilde\rho_m}{\rho_D}
		+O\left(
		\frac{1}{\rho_D}\sum_{j=0}^{m-1}
		\frac{|\nabla^j\widetilde\rho|}
		{\langle Z\rangle^{m-j}}
		\right),\\
		\Delta^K h
		&=\frac{\widetilde\theta_m}{\theta_D}
		+O\left(
		\frac{1}{\theta_D}\sum_{j=0}^{m-1}
		\frac{|\nabla^j\widetilde\theta|}
		{\langle Z\rangle^{m-j}}
		\right),
	\end{aligned}
	\]
Consequently,
	\[
	\begin{aligned}
		\nabla\Delta^K\mathcal{NL}_P
		={}&
		2\frac{\widetilde\theta-\theta_Dq}{1+q}
		\frac{\nabla\widetilde\rho_m}{\rho_D}
		+2\frac{\nabla q}{1+q}\,\widetilde\theta_m
		+\mathcal R_m,
	\end{aligned}
	\]
where
	\[
	|\mathcal R_m|
	\lesssim
	d\,\rho_D^{p-2}
	\sum_{j=0}^{m}
	\frac{|\nabla^j\widetilde\rho|}
	{\langle Z\rangle^{m+1-j}}
	+
	d\sum_{j=0}^{m-1}
	\frac{|\nabla^j\widetilde\theta|}
	{\langle Z\rangle^{m+1-j}}.
	\]
	By the \eqref{point} and \eqref{low order},
	\[
	\begin{aligned}
		\int\rho_T^2|\mathcal R_m|^2
		\lesssim d^2I_m+e^{-c_m\tau},
	\end{aligned}
	\]
and
	\[
	\begin{aligned}
		\left| 2 \int \rho_T^2 \frac{\nabla q}{1+q} \widetilde{\theta}_m \cdot \nabla \tilde{\Psi}_m \right|
		&\lesssim d \int \frac{\rho_T^2}{\langle Z \rangle} |\widetilde{\theta}_m| |\nabla \tilde{\Psi}_m| \\
		&\lesssim d I_m,
	\end{aligned}
	\]
	Set
	\[
	B=\widetilde\theta
	-\theta_D\frac{\widetilde\rho}{\rho_D}
	=\theta_D(h-q)
	=\frac{\rho_T\theta_D}{\rho_D}A(q,h).
	\]
	By the \eqref{point},
	\begin{equation}\label{B}
			|B|+\langle Z\rangle|\nabla B|+|\Lambda B|
		\lesssim d\theta_D.
	\end{equation}
Integration by parts gives
	\[
	\begin{aligned}
		&\int\rho_T^2
		\nabla\Delta^K\mathcal{NL}_P
		\cdot\nabla\widetilde\Psi_m\\
		=&2\int
		\frac{B}{\rho_T}\rho_T^2
		\nabla\widetilde\rho_m
		\cdot\nabla\widetilde\Psi_m
		+O(dI_m+e^{-c_m\tau})\\
			=&-2\int\frac{B}{\rho_T}\widetilde\rho_m
		\nabla\cdot(\rho_T^2\nabla\widetilde\Psi_m)\\
		&
		-2\int\widetilde\rho_m\rho_T^2
		\nabla\left(\frac{B}{\rho_T}\right)
		\cdot\nabla\widetilde\Psi_m
		+O(dI_m+e^{-c_m\tau}).
	\end{aligned}
	\]
Since
\[
\begin{aligned}
	\left|
	\rho_T^2\nabla\left(\frac{B}{\rho_T}\right)
	\right|
	&=\left|\rho_T\nabla B-B\nabla\rho_T\right|\lesssim
	d\frac{\rho_T\theta_D}{\langle Z\rangle},
\end{aligned}
\]
Using Young's inequality yields
\[
\begin{aligned}
	&\left|
	2\int\widetilde\rho_m\rho_T^2
	\nabla\left(\frac{B}{\rho_T}\right)
	\cdot\nabla\widetilde\Psi_m
	\right|\lesssim dI_m.
\end{aligned}
\]
Hence,
\[
\begin{aligned}
	&\int\rho_T^2
	\nabla\Delta^K\mathcal{NL}_P
	\cdot\nabla\widetilde\Psi_m\\
	&=-2\int B\widetilde\rho_m
	\left(
	\rho_T\Delta\widetilde\Psi_m
	+2\nabla\rho_T\cdot\nabla\widetilde\Psi_m
	\right)
	+O(dI_m+e^{-c_m\tau}).
\end{aligned}
\]
Recall \eqref{psim}
\[
\begin{aligned}
	&\quad\rho_T\Delta\widetilde\Psi_m
	+2\nabla\rho_T\cdot\nabla\widetilde\Psi_m\\
	&=-\partial_\tau\widetilde\rho_m
	+\left[
	\widetilde H_1
	-m(\widetilde H_2+\Lambda\widetilde H_2)
	\right]\widetilde\rho_m-\widetilde H_2\Lambda\widetilde\rho_m
	-(\Delta^K\rho_T)\Delta\widetilde\Psi\\
	&\quad-m\nabla\rho_T\cdot\nabla\widetilde\Psi_m
	-2\nabla(\Delta^K\rho_T)\cdot\nabla\widetilde\Psi
	+F_1,
\end{aligned}
\]
we obtain
\[
\begin{aligned}
	&\int\rho_T^2
	\nabla\Delta^K\mathcal{NL}_P
	\cdot\nabla\widetilde\Psi_m\\
	&=2\int B\widetilde\rho_m
	\Big[
	\partial_\tau\widetilde\rho_m
	-\big(\widetilde H_1
	-m(\widetilde H_2+\Lambda\widetilde H_2)\big)
	\widetilde\rho_m
	+\widetilde H_2\Lambda\widetilde\rho_m
	+(\Delta^K\rho_T)\Delta\widetilde\Psi\\
	&\qquad\qquad
	+m\nabla\rho_T\cdot\nabla\widetilde\Psi_m
	+2\nabla(\Delta^K\rho_T)\cdot\nabla\widetilde\Psi
	-F_1
	\Big]\\
	&\quad+O(dI_m+e^{-c_m\tau})\\
	&:=\tilde{J}_1+...+\tilde{J}_7+O(dI_m+e^{-c_m\tau})
\end{aligned}
\]
	Explicitly,
	\[
	\partial_\tau B = \partial_\tau \widetilde{\theta} - \frac{\theta_D}{\rho_D} \partial_\tau \tilde{\rho} - \frac{\partial_\tau \theta_D}{\rho_D} \tilde{\rho} + \frac{\theta_D \tilde{\rho}}{\rho_D^2} \partial_\tau \rho_D.
	\]
	Hence
	\begin{align*}
		\widetilde J_1
		=2\int B\widetilde\rho_m
		\partial_\tau\widetilde\rho_m=\frac{d}{d\tau}\int B\widetilde\rho_m^2
		-\int(\partial_\tau B)\widetilde\rho_m^2,
	\end{align*}
By \eqref{thetam}, \eqref{rhom} and \eqref{point}
	\[
	\left|
	\widetilde J_1
	-\frac{d}{d\tau}\int B\widetilde\rho_m^2
	\right|
	\lesssim dI_m.\]
	Using \eqref{H},
	\begin{align*}
		|\widetilde J_2|
		&\le
		2\int |B|
		\left[
		|\widetilde H_1|
		+m|\widetilde H_2+\Lambda\widetilde H_2|
		\right]\widetilde\rho_m^2\\
		&\lesssim
		md\int\theta_D\widetilde\rho_m^2
		\lesssim mdI_m.
	\end{align*}
By integration by parts and \eqref{H},
\[
\begin{aligned}
	|\widetilde J_3|
	&=\left|2\int B\widetilde H_2
	\widetilde\rho_m\Lambda\widetilde\rho_m\right|\\
	&=\left|-\int
	\left[
	dB\widetilde H_2
	+\widetilde H_2\Lambda B
	+B\Lambda\widetilde H_2
	\right]\widetilde\rho_m^2\right|\\
	&\lesssim d\int\theta_D\widetilde\rho_m^2
	\lesssim dI_m.
\end{aligned}
\]
	Since
	\[
	\Delta^K\rho_T
	=\widetilde\rho_m+\Delta^K\rho_D,
	\qquad
	|\Delta^K\rho_D|
	\lesssim_m\frac{\rho_D}{\langle Z\rangle^m},
	\]
	the \eqref{low order} and \eqref{point} yield
	\[
	\begin{aligned}
		|\widetilde J_4|
		=\left|2\int B\widetilde\rho_m
		(\Delta^K\rho_T)\Delta\widetilde\Psi\right|
		&\lesssim C_m dI_m
		+C_m d\int
		\frac{\rho_T^2\theta_D}{\langle Z\rangle^{2m}}
		|\Delta\widetilde\Psi|^2\\
		&\lesssim C_m dI_m+ e^{-c_m\tau}.
	\end{aligned}
	\]
	Using $|\nabla\rho_T|\lesssim\rho_T/\langle Z\rangle$
	and $\theta_D\lesssim1$, we obtain
	\begin{align*}
		|\widetilde J_5|
		=\left|
		2m\int B\widetilde\rho_m
		\nabla\rho_T\cdot\nabla\widetilde\Psi_m
		\right|
		&\lesssim
		md\int
		\frac{\theta_D\rho_T}{\langle Z\rangle}
		|\widetilde\rho_m|\,|\nabla\widetilde\Psi_m|\\
		&\lesssim
		md\int
		\left[
		\theta_D\widetilde\rho_m^2
		+\rho_T^2|\nabla\widetilde\Psi_m|^2
		\right]
		\lesssim mdI_m.
	\end{align*}
	For $\widetilde J_6$, we decompose and integrate by parts:
	\begin{align*}
		\widetilde J_6
		&=4\int B\widetilde\rho_m
		\nabla(\Delta^K\rho_T)\cdot\nabla\widetilde\Psi\\
		&=4\int B\widetilde\rho_m
		\nabla\widetilde\rho_m\cdot\nabla\widetilde\Psi
		+4\int B\widetilde\rho_m
		\nabla\Delta^K\rho_D\cdot\nabla\widetilde\Psi\\
		&=-2\int
		\left(
		B\Delta\widetilde\Psi
		+\nabla B\cdot\nabla\widetilde\Psi
		\right)\widetilde\rho_m^2
		+4\int B\widetilde\rho_m
		\nabla\Delta^K\rho_D\cdot\nabla\widetilde\Psi.
	\end{align*}
	Using
	$|\nabla\Delta^K\rho_D|
	\lesssim_m\rho_D\langle Z\rangle^{-m-1}$,
	\[
	\begin{aligned}
		|\widetilde J_6|
		&\lesssim C_m dI_m
		+C_m d\int
		\frac{\rho_T^2\theta_D}
		{\langle Z\rangle^{2m+2}}
		|\nabla\widetilde\Psi|^2\lesssim C_m dI_m+ e^{-c_m\tau}.
	\end{aligned}
	\]
	Finally, by the preceding estimate
	\[
	\int\theta_D|F_1|^2
	\le C_m dI_m+ e^{-c_m\tau},
	\]
	Cauchy--Schwarz and Young's inequalities give
	\[
	\begin{aligned}
		|\widetilde J_7|
		=\left|-2\int B\widetilde\rho_m F_1\right|&\le 2
		\left(\int\theta_D\widetilde\rho_m^2\right)^{1/2}
		\left(\int\frac{B^2}{\theta_D}|F_1|^2\right)^{1/2}\\
		&\lesssim C_m d I_m^{1/2}
		\left(dI_m+e^{-c_m\tau}\right)^{1/2}\\
		&\lesssim C_m dI_m+ e^{-c_m\tau}.
	\end{aligned}
	\]
	Combining these bounds with the preceding
	pressure-remainder estimates, we obtain
	\begin{align*}
		\left|
		-\int\rho_T^2
		\nabla\Delta^K
		\mathcal{NL}_P(\widetilde\rho,\widetilde\theta)
		\cdot\nabla\widetilde\Psi_m
		+\frac{d}{d\tau}\int B\widetilde\rho_m^2
		\right|
		\lesssim
		I_m+C_m dI_m+e^{-c_m\tau}.
	\end{align*}
	Together with the estimates for the other terms
	in $F_2$, this yields
	\begin{equation}\label{F2-unweighted-estimate}
		\begin{aligned}
			\left|
			\int\rho_T^2\nabla F_2\cdot\nabla\widetilde\Psi_m
			+\frac{d}{d\tau}\int B\widetilde\rho_m^2
			\right|
			\lesssim
			I_m+C_m dI_m+ e^{-c_m\tau},
		\end{aligned}
	\end{equation}
	where $C$ is independent of $m$.

\noindent
\textit{Step 6. $F_3 $ term}
	Recall \eqref{F3}
	
	\medskip
\noindent\textit{Source term}
Since
\[
\begin{aligned}
	\widetilde{\mathcal E}_{P,\theta}
	={}&\partial_\tau\theta_D+\Lambda\theta_D
	+2u_D\partial_Z\theta_D\\
	&+(p-1)\theta_D\Delta\Psi_D
	+2(r-1)\theta_D.
\end{aligned}
\]
Hence, using \eqref{thetaD}, we get
\begin{equation}\label{Source theta}
	\begin{aligned}
		\left| \nabla^j  \tilde{\mathcal{E}}_{P,\theta} \right| \leq \frac{\theta_D}{\langle Z \rangle^{j+\delta}}\mathbf{1}_{\{Z \geq Z^*\}}, \quad 0 \leq j \leq m,
	\end{aligned}
\end{equation}
	Consequently, using $\rho_T\sim\rho_D$,
	$\theta_T\sim\theta_D$, we obtain
	\begin{align*}
		\int
		\frac{\rho_T^2}{(p-1)\theta_T}
		|\Delta^K\widetilde{\mathcal E}_{P,\theta}|^2\,dZ
		&\le C_m\int_{Z\ge Z^*}
		\rho_D^2\theta_D\langle Z\rangle^{-2m}\\
		&\le C_m(Z^*)^{d-2m-(\ell+2)(r-1)}
		\le C_m e^{-c_m\tau}.
	\end{align*}
	\medskip
\noindent\textit{$\mathcal{A}_m(\widetilde{\theta})$ term}
By \eqref{H} and \eqref{low order},
\[
\begin{aligned}
	\mathcal A_m(\widetilde\theta)
	&=\Delta^K(\widetilde H_2\Lambda\widetilde\theta)
	-\widetilde H_2\Lambda\widetilde\theta_m
	-m(\widetilde H_2+\Lambda\widetilde H_2)
	\widetilde\theta_m,\\
	|\mathcal A_m(\widetilde\theta)|
	&\lesssim
	\sum_{j=0}^{m-1}
	\frac{|\nabla^j\widetilde\theta|}
	{\langle Z\rangle^{m+1-j}}.
\end{aligned}
\]
Consequently,
\[
\begin{aligned}
	\int
	\frac{\rho_T^2}{2(\gamma-1)\theta_T}
	|\mathcal A_m(\widetilde\theta)|^2
	\lesssim
	\sum_{j=0}^{m-1}
	\int\frac{\rho_T^2}{\theta_T}
	\frac{|\nabla^j\widetilde\theta|^2}
	{\langle Z\rangle^{2(m+1-j)}}\le e^{-c_m\tau}.
\end{aligned}
\]

	\medskip
\noindent\textit{$[ \Delta^K, \tilde{\mathcal{H}}_\theta ] \widetilde{\theta}$ term}
	Since
	\[
	\tilde{\mathcal{H}}_\theta = 2(\gamma - 1)\Delta \Psi_D + (\gamma - 1)\ell(r - 1),
	\]
	Hence,
	\[
	[\Delta^K, \tilde{\mathcal{H}}_\theta] \widetilde{\theta} = 2(\gamma - 1)[\Delta^K, \Delta \Psi_D] \widetilde{\theta}.
	\]
	By the profile derivative estimates and  \eqref{low order}
	\[
	\left| [\Delta^K, \tilde{\mathcal{H}}_\theta] \widetilde{\theta} \right| \lesssim \sum_{j=0}^{m-1} \frac{|\nabla^j \widetilde{\theta}|}{\langle Z \rangle^{m+r-j}}.
	\]
	Consequently,
	\[
	\int \frac{\rho_T^2}{\theta_T} \left| [\Delta^K, \tilde{\mathcal{H}}_\theta] \widetilde{\theta} \right|^2 \le e^{-c_m \tau}.
	\]
	\medskip
\noindent\textit{\(\nabla \tilde{\Psi} \cdot \nabla \theta_T\) \textit{ term}}
By the \eqref{point} and \eqref{low order},
	\[
	\begin{aligned}
		&\left|
		\nabla^{j+1}\widetilde\Psi
		\cdot\nabla^{m-j+1}\theta_T
		\right|^2
		\lesssim
		\begin{cases}
			\displaystyle
			d^2\frac{|\nabla^{m-j+1}\theta_T|^2}
			{\langle Z\rangle^{2j}},
			&1\le j\le m/2,\\[2mm]
			\displaystyle
			\frac{\theta_T^2}{\langle Z\rangle^{2(m-j+1)}}
			|\nabla^{j+1}\widetilde\Psi|^2,
			&m/2<j\le m-1.
		\end{cases}
	\end{aligned}
	\]
	Consequently,
	\[
	\begin{aligned}
		\sum_{j=1}^{m-1}
		\int\frac{\rho_T^2}{2(\gamma-1)\theta_T}
		\left|
		\nabla^{j+1}\widetilde\Psi
		\cdot\nabla^{m-j+1}\theta_T
		\right|^2
		\lesssim
		d^2I_m+e^{-c_m\tau}.
	\end{aligned}
	\]

	\medskip
\noindent\textit{$\theta_T \Delta \Psi_T \text{ term}$}

\noindent\textit{Temperature--Laplacian term.}
For $j_1+j_2=m$, $j_1\ge2$, $j_2\ge1$,
we estimate
\[
\sum_{\substack{j_1+j_2=m\\j_1\ge2,\ j_2\ge1}}
\int\frac{\rho_T^2}{\theta_T}
|\nabla^{j_1}\theta_T|^2
|\nabla^{j_2}\Delta\widetilde\Psi|^2.
\]
If $j_2\le m/2$, by \eqref{point}
\[
|\nabla^{j_2}\Delta\widetilde\Psi|
\lesssim\frac{d}{\langle Z\rangle^{j_2+1}}.
\]
Using $\theta_T=\theta_D+\widetilde\theta$,
the perturbation contribution satisfies
\[
\begin{aligned}
	\int\frac{\rho_T^2}{\theta_T}
	|\nabla^{j_1}\widetilde\theta|^2
	|\nabla^{j_2}\Delta\widetilde\Psi|^2
	\lesssim
	d^2\int\frac{\rho_T^2}{\theta_T}
	\frac{|\nabla^{j_1}\widetilde\theta|^2}
	{\langle Z\rangle^{2(j_2+1)}}
	\le d^2e^{-c_m\tau},
	\qquad j_1=m-j_2\le m-1.
\end{aligned}
\]
For the background contribution, using
$|\nabla^{j_1}\theta_D|
\lesssim\theta_D\langle Z\rangle^{-j_1}$
and \eqref{low order},
\[
\begin{aligned}
	\quad\quad\int\frac{\rho_T^2}{\theta_T}
	|\nabla^{j_1}\theta_D|^2
	|\nabla^{j_2}\Delta\widetilde\Psi|^2
	&\quad\lesssim
	\int\frac{\rho_T^2\theta_D}
	{\langle Z\rangle^{2j_1}}
	|\nabla^{j_2+1}\nabla\widetilde\Psi|^2\\
	&\quad\lesssim
	\int\frac{\rho_T^2}
	{\langle Z\rangle^{2(m-j_2-1)}}
	|\nabla^{j_2+1}\nabla\widetilde\Psi|^2\\
	&\quad\le e^{-c_m\tau},
	\qquad j_2+1\le m-1.
\end{aligned}
\]
If $j_2>m/2$, \eqref{point} and profile derivative bounds give
\[
|\nabla^{j_1}\theta_T|
\lesssim\frac{\theta_T}{\langle Z\rangle^{j_1}}.
\]
Therefore, by \eqref{low order},
\[
\begin{aligned}
	\quad\quad\int\frac{\rho_T^2}{\theta_T}
	|\nabla^{j_1}\theta_T|^2
	|\nabla^{j_2}\Delta\widetilde\Psi|^2
	&\quad\lesssim
	\int\frac{\rho_T^2\theta_T}
	{\langle Z\rangle^{2j_1}}
	|\nabla^{j_2+1}\nabla\widetilde\Psi|^2\\
	&\quad\lesssim
	\int\frac{\rho_T^2}
	{\langle Z\rangle^{2(m-j_2-1)}}
	|\nabla^{j_2+1}\nabla\widetilde\Psi|^2\\
	&\quad\le e^{-c_m\tau},
	\qquad j_2+1\le m-1.
\end{aligned}
\]
Combining both cases,
\[
\sum_{\substack{j_1+j_2=m\\j_1\ge2,\ j_2\ge1}}
\int\frac{\rho_T^2}{\theta_T}
|\nabla^{j_1}\theta_T|^2
|\nabla^{j_2}\Delta\widetilde\Psi|^2
\lesssim e^{-c_m\tau}.
\]
	Adding the above estimates, we get
	\[
	 \int \frac{\rho_T^2}{2(\gamma - 1)\theta_T} |F_3|^2  \lesssim C d^2 I_m +  e^{-c_m \tau}.
	\]
	In particular,
	\[
	\left| \int \frac{\rho_T^2}{2(\gamma - 1)\theta_T} F_3 \widetilde{\theta}_m \right| \lesssim C d I_m +  e^{-c_m \tau}.
	\]
	\textbf{Conclusion}
	Define
	\[
	\hat{I}_m := I_m + 2 \int \left( \widetilde{\theta} - \theta_D \frac{\tilde{\rho}}{\rho_D} \right) \tilde{\rho}_m^2.
	\]
	Since
	\[
	\left| \widetilde{\theta} - \theta_D \frac{\tilde{\rho}}{\rho_D} \right| \lesssim d\theta_D \sim d \rho_D^{p-2} \rho_T,
	\]
	Hence,
	\[
	\hat{I}_m = I_m \left( 1 + O(d) \right).
	\]
	Combining all the preceding estimates, we get
	\[
	\begin{aligned}
		\frac{1}{2} \frac{d}{d\tau} \hat{I}_m
		&\leq -m \left[ 1 + O\left( \frac{1}{m} \right) \right] \int \left( \tilde{H}_2 + \Lambda \tilde{H}_2 \right) \left[ 2 \rho_D^{p-2} \rho_T \tilde{\rho}_m^2 + \rho_T^2 |\nabla \tilde{\Psi}_m|^2 + \frac{\rho_T^2}{2(\gamma-1)\theta_T} \widetilde{\theta}_m^2 \right] \\
		&\quad - 2m \int \rho_D \partial_z \theta_D \tilde{\rho}_m \partial_z \tilde{\Psi}_m  - m \int \frac{\rho_D^2 \partial_z \theta_D}{\theta_D} \widetilde{\theta}_m \partial_z \tilde{\Psi}_m + C(1 + m d) I_m +  e^{-c_m \tau}.
	\end{aligned}
	\]
	Recall that if \(d = 3\) and \(\ell > \sqrt{3}\), \eqref{quad1} can be used globally. there exists $c_{d,p,r} > 0$ such that for all $Z \geq 0$,
	\[
	\begin{aligned}
		& (\tilde{H}_2 + \Lambda \tilde{H}_2) \left[ 2\rho_D^{p-2} \rho_T \tilde{\rho}_m^2 + \rho_T^2 |\nabla \tilde{\Psi}_m|^2 + \frac{\rho_T^2}{2(\gamma-1)\theta_T} \widetilde{\theta}_m^2 \right] \\
		& \quad + 2\rho_D \partial_Z \theta_D \tilde{\rho}_m \partial_Z \tilde{\Psi}_m + \frac{\rho_D^2 \partial_Z \theta_D}{\theta_D} \widetilde{\theta}_m \partial_Z \tilde{\Psi}_m \\
		& \geq c_{d,p,r} \left[ 2\rho_D^{p-2} \rho_T \tilde{\rho}_m^2 + \rho_T^2 |\nabla \tilde{\Psi}_m|^2 + \frac{\rho_T^2}{2(\gamma-1)\theta_T} \widetilde{\theta}_m^2 \right].
	\end{aligned}
	\]
	Hence,
	\[
	\frac{1}{2} \frac{d}{d\tau} \hat{I}_m + (c_{d,p,r} m - C -  Cm d) I_m \leq  e^{-c_m \tau}.
	\]
	Hence, we get
	\[
	\frac{d}{d\tau} \hat{I}_m + \sqrt{m} \hat{I}_m \leq  e^{-c_m \tau}.
	\]
	Multiplying by the integrating factor $e^{\sqrt{m} \tau}$ and integrating from $\tau_0$ to $\tau$, we get
	\[
	\hat{I}_m(\tau) \leq e^{-\sqrt{m}(\tau-\tau_0)} \hat{I}_m(\tau_0) + C \int_{\tau_0}^{\tau} e^{-\sqrt{m}(\tau-s)} e^{-c_m s} \, ds.
	\]
	Hence,
	\[
	\hat{I}_m(\tau) \leq \left[ e^{c_m \tau_0} \hat{I}_m(\tau_0) + \frac{1}{\sqrt{m} - c_m} \right] e^{-c_m \tau}.
	\]
	Thus, first choosing $m$ sufficiently large so that
	\[
	\frac{1}{\sqrt{m} - c_m} \leq \frac{1}{8},
	\]
	and then choosing the initial data sufficiently small so that
	\[
	\hat{I}_m(\tau_0) \leq \frac{1}{8} e^{-c_m \tau_0},
	\]
	we get
	\[
	\hat{I}_m(\tau) \leq \frac{1}{4} e^{-c_m \tau}.
	\]
	Then
	\[
	I_m(\tau) \leq 2\hat{I}_m(\tau) \leq \frac{1}{2} e^{-c_m \tau}.
	\]
	Hence, we finally obtain
	\[
	I_m(\tau) \leq \frac{1}{2} e^{-c_m \tau}, \quad \tau \geq \tau_0.
	\]
	\subsection{ Weighted Energy Estimates}
	We now complete the estimate for \(d = 2\) and for \(d = 3\), \(0 < \ell \leq \sqrt{3}\).
	
	\noindent
	\textit{Step 1.}\quad For the second identity take exactly
	\[
	\chi(Z) =
	\begin{cases}
		1, & 0 \leq Z \leq Z_2, \\
		e^{-m^*(Z-Z_2)}, & Z > Z_2,
	\end{cases} \quad - \Lambda\chi = m^* Z \chi \mathbf{1}_{\{Z > Z_2\}}, \qquad m^* \gg m.
	\]
	With the same energy density as above, set
	\[
	I_{m,\chi} = \int \chi \left[ \frac{2\theta_D}{\rho_D} \rho_T \tilde{\rho}_m^2 + \rho_T^2 |\nabla \widetilde{\Psi}_m|^2 + \frac{\rho_T^2}{(p-1)\theta_T} \tilde{\theta}_m^2 \right] dZ,
	\]
	\[
	\widehat{I}_{m,\chi} = I_{m,\chi} + 2 \int \chi B \tilde{\rho}_m^2 \, dZ, \qquad B = \tilde{\theta} - \theta_D \frac{\tilde{\rho}}{\rho_D}.
	\]
	For \(\chi = 1\) these are \(I_m\) and \(\widehat{I}_m\). The identity
	\[
	\frac{2\theta_D}{\rho_D} \rho_T + 2B = 2\theta_T
	\]
	gives, without any new change of variables,
	\[
	\widehat{I}_{m,\chi} = \int \chi \left[ 2\theta_T \tilde{\rho}_m^2 + \rho_T^2 |\nabla \widetilde{\Psi}_m|^2 + \frac{\rho_T^2}{(p-1)\theta_T} \tilde{\theta}_m^2 \right] dZ.
	\]
	By \eqref{point}, for either choice of weight,
	\[
	\frac{1}{2} I_{m,\chi} \leq \widehat{I}_{m,\chi} \leq 2 I_{m,\chi}, \qquad 0 \leq I_{m,\chi} \leq I_m.
	\]
	Recall
		\begin{align*}
		&\frac{1}{2}\frac{d}{d\tau}\mathcal E_m\\
		=&
		\frac{1}{2}\int
		\left(
		\frac{\partial_\tau\chi}{\chi}
		+\frac{\partial_\tau\rho_T}{\rho_T}
		+(p-2)\frac{\partial_\tau\rho_D}{\rho_D}
		\right)
		2\chi\rho_D^{p-2}\rho_T\widetilde\rho_m^2
		\\
		&+
		\frac{1}{2}\int
		\left(
		\frac{\partial_\tau\chi}{\chi}
		+2\frac{\partial_\tau\rho_T}{\rho_T}
		\right)
		\chi\rho_T^2\left|\nabla\widetilde\Psi_m\right|^2
		+
		\frac{1}{2}\int
		\left(
		\frac{\partial_\tau\chi}{\chi}
		+2\frac{\partial_\tau\rho_T}{\rho_T}
		-\frac{\partial_\tau\theta_T}{\theta_T}
		\right)
		\chi\frac{\rho_T^2}{2(\gamma-1)\theta_T}\widetilde\theta_m^2
		\\[1mm]
		&-
		2\int
		\chi\rho_D^{p-2}\rho_T\widetilde\rho_m^2
		\Biggl[
		-\widetilde H_1
		+m\bigl(\widetilde H_2+\Lambda\widetilde H_2\bigr)
		-\frac{d}{2}\widetilde H_2
		-\frac{1}{2}\Lambda\widetilde H_2
		-\frac{p-2}{2}\widetilde H_2\frac{\Lambda\rho_D}{\rho_D}
		\\[-1mm]
		&\hspace{68mm}
		-\frac{1}{2}\widetilde H_2\frac{\Lambda\rho_T}{\rho_T}
		-\frac{1}{2}\widetilde H_2\frac{\Lambda\chi}{\chi}
		\Biggr]
		\\
		&-
		\int
		\chi\rho_T^2\left|\nabla\widetilde\Psi_m\right|^2
		\Biggl[
		m\bigl(\widetilde H_2+\Lambda\widetilde H_2\bigr)
		+r-2
		-\frac{d-2}{2}\widetilde H_2
		+\frac{1}{2}\Lambda\widetilde H_2
		-\frac{1}{2}\widetilde H_2\frac{\Lambda\chi}{\chi}
		-\widetilde H_2\frac{\Lambda\rho_T}{\rho_T}
		\Biggr]
		\\
		&-
		\int
		\chi\frac{\rho_T^2}{2(\gamma-1)\theta_T}\widetilde\theta_m^2
		\Biggl[
		m\bigl(\widetilde H_2+\Lambda\widetilde H_2\bigr)
		+\widetilde H_\theta
		-\frac{d}{2}\widetilde H_2
		-\frac{1}{2}\Lambda\widetilde H_2
		-\frac{1}{2}\widetilde H_2\frac{\Lambda\chi}{\chi}
		-\widetilde H_2\frac{\Lambda\rho_T}{\rho_T}
		+\frac{1}{2}\widetilde H_2\frac{\Lambda\theta_T}{\theta_T}
		\Biggr]
		\\[1mm]
		&+
		2\int
		\widetilde\rho_m\partial_Z\widetilde\Psi_m
		\Biggl[
		-m\chi\rho_D^{p-2}\rho_T\partial_Z\rho_T
		-m(p-2)\chi\rho_T^2\rho_D^{p-3}\partial_Z\rho_D
		+\rho_D^{p-2}\rho_T^2\partial_Z\chi
		\Biggr]
		\\
		&+
		\int
		\widetilde\theta_m
		\Biggl[
		2\chi\rho_T\nabla\rho_T
		+\rho_T^2\nabla\chi
		-\left(
		m+\frac{1}{\gamma-1}
		\right)
		\chi\frac{\rho_T^2}{\theta_T}\nabla\theta_T
		\Biggr]
		\cdot\nabla\widetilde\Psi_m
		\\[1mm]
		&+
		2\int
		F_1\chi\rho_D^{p-2}\rho_T\widetilde\rho_m
		+
		\int
		\chi\rho_T^2\nabla F_2\cdot\nabla\widetilde\Psi_m
		+
		\int
		\chi\frac{\rho_T^2}{2(\gamma-1)\theta_T}F_3\widetilde\theta_m
		\\
		&+
		2\int
		\Bigl[
		-(\Delta^K\rho_T)\Delta\widetilde\Psi
		-2\nabla(\Delta^K\rho_T)\cdot\nabla\widetilde\Psi
		\Bigr]
		\chi\rho_D^{p-2}\rho_T\widetilde\rho_m
		\\
		&-
		2m(p-2)\int
		\chi\rho_T^2\partial_Z\widetilde\Psi_m
		\Biggl[
		\partial_Z
		\Bigl(
		\rho_D^{p-3}\partial_Z\rho_D\,
		\partial_Z\Delta^{K-1}\widetilde\rho
		\Bigr)
		-\rho_D^{p-3}\partial_Z\rho_D\,\widetilde\rho_m
		\Biggr]
		\\
		&+
		2\int
		\nabla\widetilde\Psi\cdot\nabla\widetilde\Psi_m\,
		\nabla\cdot
		\Bigl(
		\chi\rho_T^2\nabla\widetilde\Psi_m
		\Bigr)
		-
		m\int
		\chi\rho_T^2\widetilde\Psi_m
		\nabla\widetilde\Psi_m\cdot
		\nabla\bigl(
		\widetilde H_2+\Lambda\widetilde H_2
		\bigr)
		\\
		&-
		\int
		\chi\frac{\rho_T^2}{(\gamma-1)\theta_T}
		\widetilde\theta_m\,
		\nabla(\Delta^K\theta_T)\cdot\nabla\widetilde\Psi
		-
		\int
		\chi\frac{\rho_T^2}{\theta_T}
		(\Delta^K\theta_T)\widetilde\theta_m\Delta\widetilde\Psi .
	\end{align*}
	
	\noindent
\noindent\textit{Step 2. Coefficient bounds.}
Recall \eqref{tauD}, \eqref{tauT} and \eqref{thetaT},
\[
\left|\frac{\partial_\tau\rho_D}{\rho_D}\right|
+\left|\frac{\partial_\tau\rho_T}{\rho_T}\right|
+\left|\frac{\partial_\tau\theta_T}{\theta_T}\right|
\le C.
\]
Since $\chi$ is independent of $\tau$, the time-coefficient
terms satisfy
\begin{align*}
	&\left|
	\int\chi\rho_D^{p-2}\rho_T
	\left(
	(p-2)\frac{\partial_\tau\rho_D}{\rho_D}
	+\frac{\partial_\tau\rho_T}{\rho_T}
	\right)\widetilde\rho_m^2
	\right|
	\le CI_{m,\chi},\\
	&\left|
	\int\chi\rho_T^2
	\frac{\partial_\tau\rho_T}{\rho_T}
	|\nabla\widetilde\Psi_m|^2
	\right|
	\le CI_{m,\chi},\\
	&\left|
	\frac12\int\chi\frac{\rho_T^2}{(p-1)\theta_T}
	\left(
	2\frac{\partial_\tau\rho_T}{\rho_T}
	-\frac{\partial_\tau\theta_T}{\theta_T}
	\right)\widetilde\theta_m^2
	\right|
	\le CI_{m,\chi}.
\end{align*}
Similarly, using
\[
|\widetilde H_1|+|\widetilde H_2|
+|\widetilde H_\theta|+|\Lambda\widetilde H_2|
+\left|\frac{\Lambda\rho_D}{\rho_D}\right|
+\left|\frac{\Lambda\rho_T}{\rho_T}\right|
+\left|\frac{\Lambda\theta_T}{\theta_T}\right|
\le C,
\]
the remaining zeroth-order coefficient terms are bounded by
\begin{align*}
	&\left|
	\int\chi\rho_D^{p-2}\rho_T\widetilde\rho_m^2
	\left(
	2\widetilde H_1+d\widetilde H_2
	+\Lambda\widetilde H_2
	+(p-2)\widetilde H_2\frac{\Lambda\rho_D}{\rho_D}
	+\widetilde H_2\frac{\Lambda\rho_T}{\rho_T}
	\right)
	\right|
	\le CI_{m,\chi},\\
	&\left|
	\int\chi\rho_T^2|\nabla\widetilde\Psi_m|^2
	\left(
	r-2-\frac{d-2}{2}\widetilde H_2
	+\frac12\Lambda\widetilde H_2
	-\widetilde H_2\frac{\Lambda\rho_T}{\rho_T}
	\right)
	\right|
	\le CI_{m,\chi},\\
	&\left|
	\int\chi\frac{\rho_T^2}{(p-1)\theta_T}
	\widetilde\theta_m^2
	\left(
	\widetilde H_\theta-\frac d2\widetilde H_2
	-\frac12\Lambda\widetilde H_2
	-\widetilde H_2\frac{\Lambda\rho_T}{\rho_T}
	+\frac12\widetilde H_2\frac{\Lambda\theta_T}{\theta_T}
	\right)
	\right|
	\le CI_{m,\chi}.
\end{align*}
	
	\noindent
	\noindent\textit{Step 3. Coercivity of the Quadratic Forms.}

	Applying \eqref{quad2} to the actual coefficients,
	and using the radiality of
	$\widetilde\Psi_m=\Delta^K\widetilde\Psi$,
	we obtain
	\begin{equation}	\label{weighted-coercivity}
		\begin{aligned}
			&m\int\chi
			(\widetilde H_2+\Lambda\widetilde H_2)
			\left[
			\frac{2\theta_D}{\rho_D}\rho_T\widetilde\rho_m^2
			+\rho_T^2|\partial_Z\widetilde\Psi_m|^2
			+\frac{\rho_T^2}{(p-1)\theta_T}
			\widetilde\theta_m^2
			\right]\notag\\
			&+2m\int\chi\rho_D\partial_Z\theta_D
			\widetilde\rho_m\partial_Z\widetilde\Psi_m+m\int\chi
			\frac{\rho_D^2\partial_Z\theta_D}{\theta_D}
			\widetilde\theta_m\partial_Z\widetilde\Psi_m\notag\\
			&-\int\Lambda\chi\Bigg\{
			\frac{\widetilde H_2}{2}
			\left[
			\frac{2\theta_D}{\rho_D}\rho_T\widetilde\rho_m^2
			+\rho_T^2|\partial_Z\widetilde\Psi_m|^2
			+\frac{\rho_T^2}{(p-1)\theta_T}
			\widetilde\theta_m^2
			\right]\notag\\
			&\hspace{20mm}
			+\frac{2\rho_D^{p-2}\rho_T^2}{Z}
			\widetilde\rho_m\partial_Z\widetilde\Psi_m
			+\frac{\rho_T^2}{Z}
			\widetilde\theta_m\partial_Z\widetilde\Psi_m
			\Bigg\}\,dZ\notag\\
			&\ge c_{d,p,r}mI_{m,\chi}.
		\end{aligned}
	\end{equation}

	\noindent\textit{Step 4. Estimates for $F_1$ and $F_3$.}
	Since $0<\chi\le 1$, the preceding estimates yield
	\begin{align*}
		\int\chi\rho_D^{p-2}\rho_T|F_1|^2
		&\lesssim  d^2 I_m+e^{-c_m\tau},\\
		\int\chi\frac{\rho_T^2}{(p-1)\theta_T}|F_3|^2
		&\lesssim  d^2 I_m+e^{-c_m\tau}.
	\end{align*}
	Hence, by Cauchy--Schwarz and
	$I_{m,\chi}\le I_m\le 1$,
	\begin{align*}
		\left|2\int\chi\rho_D^{p-2}\rho_T
		F_1\widetilde\rho_m\right|
		&\lesssim  I_{m,\chi}^{1/2}
		\left(d^2 I_m+e^{-c_m\tau}\right)^{1/2}\lesssim  d^2 I_m+C_de^{-c_m\tau},\\[2mm]
		\left|\int\chi\frac{\rho_T^2}{(p-1)\theta_T}
		F_3\widetilde\theta_m\right|
		&\lesssim I_{m,\chi}^{1/2}
		\left(d^2 I_m+e^{-c_m\tau}\right)^{1/2}\lesssim  d^2 I_m+C_de^{-c_m\tau}.
	\end{align*}
	
	\noindent\textit{Step 5. Estimates for $F_2$.}
	Since
	\begin{align*}
		& \int \chi \rho_T^2 \nabla F_2 \cdot \nabla \widetilde{\Psi}_m \\
		={}& - \int \chi \rho_T^2 \nabla \Delta^K \widetilde{\mathcal{E}}_{P,\Psi} \cdot \nabla \widetilde{\Psi}_m - \int \chi \rho_T^2 \nabla \mathcal{A}_m(\widetilde{\Psi}) \cdot \nabla \widetilde{\Psi}_m \\
		&- \sum_{\substack{j_1+j_2=m \\ j_1,j_2 \geq 1}} c_{j_1,j_2} \int \chi \rho_T^2 \nabla (\nabla^{j_1} \nabla \widetilde{\Psi} \cdot \nabla^{j_2} \nabla \widetilde{\Psi}) \cdot \nabla \widetilde{\Psi}_m \\
		&- 2 \sum_{\substack{|\alpha|+|\beta|=m \\ |\alpha| \geq 2}} c_{\alpha,\beta} \int \chi \rho_T^2 \nabla (\partial^\alpha \rho_D^{p-2} \partial^\beta \tilde{\rho}) \cdot \nabla \widetilde{\Psi}_m \\
		&- \int \chi \rho_T^2 \nabla \Delta^K (\mathcal{R}_{\rho,D} \tilde{\rho}) \cdot \nabla \widetilde{\Psi}_m - \int \chi \rho_T^2 \nabla \Delta^K (\mathcal{R}_{\theta,D} \tilde{\theta}) \cdot \nabla \widetilde{\Psi}_m \\
		&- \int \chi \rho_T^2 \nabla \Delta^K \mathcal{N} \mathcal{L}_P(\tilde{\rho}, \tilde{\theta}) \cdot \nabla \widetilde{\Psi}_m.
	\end{align*}

	Since $0<\chi\le1$, the localization, commutator,
	velocity-product, and linear pressure terms are
	controlled by the preceding unweighted estimates.
	It remains to estimate the nonlinear pressure term.
	
	\noindent
	\textit{Nonlinear term} Recall
	\[
	\nabla \Delta^K \mathcal{N} \mathcal{L}_P = \frac{2B}{\rho_T} \nabla \tilde{\rho}_m + \frac{2\nabla q}{1+q} \tilde{\theta}_m + \mathcal{R}_m.
	\]
	By \eqref{point} and \eqref{low order}, the last two terms contribute at most
	$C_m d I_m+C_m e^{-c_m\tau}$. For the only derivative-losing term,
	\[
	\begin{aligned}
		 -2 \int \chi \rho_T B \nabla \tilde{\rho}_m \cdot \nabla \widetilde{\Psi}_m \, dZ
		&= 2 \int \chi B \tilde{\rho}_m \rho_T \Delta \widetilde{\Psi}_m \, dZ
		+ 2 \int \chi \tilde{\rho}_m \nabla (\rho_T B) \cdot \nabla \widetilde{\Psi}_m \, dZ \\
		&\quad + 2 \int \rho_T B \tilde{\rho}_m \nabla \chi \cdot \nabla \widetilde{\Psi}_m \, dZ.
	\end{aligned}
	\]
	The remaining terms involving derivatives of $\chi$
	are estimated using $|B|\lesssim d\theta_D$,
	the pointwise bootstrap bounds \eqref{point}, and
	\[
	|\nabla\chi|
	=m^*\chi\mathbf{1}_{\{Z>Z_2\}},
	\qquad
	\sup_{Z>Z_2}Z\chi
	\le Z_2+\frac{1}{em^*}.
	\]
	We obtain
	\[
	\begin{aligned}
		\left| 2 \int \rho_T B \tilde{\rho}_m \nabla \chi \cdot \nabla \widetilde{\Psi}_m \right|
		\leq C m^* d \int \chi \left[ \theta_D \tilde{\rho}_m^2 + \rho_T^2 |\nabla \widetilde{\Psi}_m|^2 \right] \lesssim C_{m*}I_{m, \chi},
	\end{aligned}
	\]
	Substitute the same differentiated continuity equation:
	\[
	\begin{aligned}
		\rho_T \Delta \widetilde{\Psi}_m
		&= - \partial_\tau \tilde{\rho}_m + [\widetilde{H}_1 - m(\widetilde{H}_2 + \Lambda \widetilde{H}_2)] \tilde{\rho}_m - \widetilde{H}_2 \Lambda \tilde{\rho}_m \\
		&\quad - (\Delta^K \rho_T) \Delta \widetilde{\Psi} - (m+2) \nabla \rho_T \cdot \nabla \widetilde{\Psi}_m - 2\nabla(\Delta^K \rho_T) \cdot \nabla \widetilde{\Psi} + F_1.
	\end{aligned}
	\]
	In particular,
	\[
	\begin{aligned}
		&-2 \int \chi B \tilde{\rho}_m \partial_\tau \tilde{\rho}_m
		= -\frac{d}{d\tau} \int \chi B \tilde{\rho}_m^2 + \int \chi (\partial_\tau B) \tilde{\rho}_m^2, \\
		&-2 \int \chi B \widetilde{H}_2 \tilde{\rho}_m \Lambda \tilde{\rho}_m
		= \int \chi \operatorname{div}(B \widetilde{H}_2 Z) \tilde{\rho}_m^2 + \int B \widetilde{H}_2 (\Lambda \chi) \tilde{\rho}_m^2, \\
		&-4 \int \chi B \tilde{\rho}_m \nabla \tilde{\rho}_m \cdot \nabla \widetilde{\Psi}
		= 2 \int \chi \operatorname{div}(B \nabla \widetilde{\Psi}) \tilde{\rho}_m^2 + 2 \int B (\nabla \widetilde{\Psi} \cdot \nabla \chi) \tilde{\rho}_m^2.
	\end{aligned}
	\]
	 We obtain
	 	\[
	 \begin{aligned}
	 	\left| \int B \widetilde{H}_2 (\Lambda \chi) \tilde{\rho}_m^2 \right|
	 	&\leq C m^* d \sup_{Z > Z_2} (Z \chi) \int \theta_D \tilde{\rho}_m^2 \lesssim dm^*I_{m}, \\
	 	\left| 2 \int B (\nabla \widetilde{\Psi} \cdot \nabla \chi) \tilde{\rho}_m^2 \right|
	 	&\lesssim  dm^*I_{m, \chi}.
	 \end{aligned}
	 \]
	
	 Consequently, after fixing $m,m^*$ and $\eta$
	 and taking the pointwise bootstrap constant
	 $d>0$ sufficiently small, all three terms
	 are absorbed by the coercivity established
	 in \eqref{weighted-coercivity}.
	
	 Altogether,
	\[
	\begin{aligned}
		- \int \chi \rho_T^2 \nabla \Delta^K \mathcal{N} \mathcal{L}_P \cdot \nabla \widetilde{\Psi}_m
		= - \frac{d}{d\tau} \int \chi B \tilde{\rho}_m^2
		 + O\left(dm^* I_{m,\chi} + d m^*I_m + e^{-c_m \tau} \right).
	\end{aligned}
	\]
	Altogether,
	\[
	\begin{aligned}
		&\left| \int \chi \rho_T^2 \nabla F_2 \cdot \nabla \widetilde{\Psi}_m + \frac{d}{d\tau} \int \chi B \tilde{\rho}_m^2 \right| \\
		&\qquad \lesssim C I_{m,\chi} +  d I_m +  e^{-c_m \tau}.
	\end{aligned}
	\]
	
	\noindent
	\textit{Step 5. Remaining high-order terms.}
	
	\noindent
	\underline{$\Delta^K \rho_T$ term }
	\[
	\begin{aligned}
		& -2 \int \chi \rho_D^{p-2} \rho_T \tilde{\rho}_m \left[ \tilde{\rho}_m \Delta \widetilde{\Psi} + 2\nabla \tilde{\rho}_m \cdot \nabla \widetilde{\Psi} \right] \\
		&= 2 \int \nabla \left( \chi \rho_D^{p-2} \rho_T \right) \cdot \nabla \widetilde{\Psi} \, \tilde{\rho}_m^2 \\
		&= 2 \int \chi \nabla \left( \rho_D^{p-2} \rho_T \right) \cdot \nabla \widetilde{\Psi} \, \tilde{\rho}_m^2 + 2 \int \rho_D^{p-2} \rho_T (\nabla \chi \cdot \nabla \widetilde{\Psi}) \tilde{\rho}_m^2,
	\end{aligned}
	\]
	whose absolute value is at most \(C_m d I_{m,\chi} + C_{m^*} d I_m\). For the background parts, the profile derivative bounds yield
	\[
	\begin{aligned}
		&\left| 2 \int \chi \rho_D^{p-2} \rho_T \tilde{\rho}_m \left[ (\Delta^K \rho_D) \Delta \widetilde{\Psi} + 2\nabla (\Delta^K \rho_D) \cdot \nabla \widetilde{\Psi} \right] \right| \\
		&\leq  \left( \int \chi \rho_D^{p-2} \rho_T \tilde{\rho}_m^2 \right)^{1/2} \left( \int \rho_T^2 \theta_D \left[ \frac{|\nabla^2 \widetilde{\Psi}|^2}{\langle Z \rangle^{2m}} + \frac{|\nabla \widetilde{\Psi}|^2}{\langle Z \rangle^{2m+2}} \right] \right)^{1/2} \\
		&\lesssim I_{m,\chi}+e^{-c_m\tau}.
	\end{aligned}
	\]
	\underline{Cross term}
	\[
	\begin{aligned}
		&\partial_Z \left( \rho_D^{p-3} \partial_Z \rho_D \partial_Z \Delta^{K-1} \tilde{\rho} \right) - \rho_D^{p-3} \partial_Z \rho_D \tilde{\rho}_m \\
		&= \left[ \partial_Z \left( \rho_D^{p-3} \partial_Z \rho_D \right) - \frac{d-1}{Z} \rho_D^{p-3} \partial_Z \rho_D \right] \partial_Z \Delta^{K-1} \tilde{\rho}.
	\end{aligned}
	\]
	Since the square bracket is bounded by \(C_m \rho_D^{p-2} \langle Z \rangle^{-2}\), then
	\[
	\begin{aligned}
		&\left| 2m(p-2) \int \chi \rho_T^2 \partial_Z \widetilde{\Psi}_m \left[ \partial_Z \left( \rho_D^{p-3} \partial_Z \rho_D \partial_Z \Delta^{K-1} \tilde{\rho} \right) - \rho_D^{p-3} \partial_Z \rho_D \tilde{\rho}_m \right] \right| \\
		&\leq C_m \left( \int \chi \rho_T^2 |\partial_Z \widetilde{\Psi}_m|^2 \right)^{1/2} \left( \int \frac{\rho_D^{p-2}}{\langle Z \rangle^2} \rho_T |\nabla^{m-1} \tilde{\rho}|^2 \right)^{1/2} \\
		&\lesssim I_{m,\chi}+C_me^{-c_m\tau}.
	\end{aligned}
	\]
	 \underline{$ \nabla \widetilde{\Psi}_m $ term}
	  Integration by parts
	 \[
	 \begin{aligned}
	 	& 2 \int \nabla \widetilde{\Psi} \cdot \nabla \widetilde{\Psi}_m \nabla \cdot (\chi \rho_T^2 \nabla \widetilde{\Psi}_m) \\
	 	&= -2 \int \chi \rho_T^2 \nabla \widetilde{\Psi}_m \cdot \nabla (\nabla \widetilde{\Psi} \cdot \nabla \widetilde{\Psi}_m) \\
	 	&= \int \operatorname{div}(\chi \rho_T^2 \nabla \widetilde{\Psi}) |\nabla \widetilde{\Psi}_m|^2 - 2 \int \chi \rho_T^2 (\nabla^2 \widetilde{\Psi} \nabla \widetilde{\Psi}_m) \cdot \nabla \widetilde{\Psi}_m.
	 \end{aligned}
	 \]
	 By \eqref{point} and \(|\nabla \chi| \leq m^*\chi\),
	 \[
	 \left| 2 \int \nabla \widetilde{\Psi} \cdot \nabla \widetilde{\Psi}_m \nabla \cdot (\chi \rho_T^2 \nabla \widetilde{\Psi}_m) \right| \lesssim I_{m,\chi} + d I_m.
	 \]
	 \underline{ \(\nabla(\widetilde{H}_2 + \Lambda \widetilde{H}_2)\) term } Integrating by parts once more,
	 \[
	 \begin{aligned}
	 	& - m \int \chi \rho_T^2 \widetilde{\Psi}_m \nabla \widetilde{\Psi}_m \cdot \nabla(\widetilde{H}_2 + \Lambda \widetilde{H}_2) \\
	 	&= \frac{m}{2} \int \widetilde{\Psi}_m^2 \operatorname{div} \left[ \chi \rho_T^2 \nabla(\widetilde{H}_2 + \Lambda \widetilde{H}_2) \right].
	 \end{aligned}
	 \]
	 By \eqref{H} and \eqref{point} imply
	 \[
	 \left| \operatorname{div} \left[ \chi \rho_T^2 \nabla(\widetilde{H}_2 + \Lambda \widetilde{H}_2) \right] \right| \leq C_{m^*} \frac{\chi \rho_T^2}{\langle Z \rangle^2}.
	 \]
	 Therefore
	 \[
	 \left| -m \int \chi \rho_T^2 \widetilde{\Psi}_m \nabla \widetilde{\Psi}_m \cdot \nabla(\widetilde{H}_2 + \Lambda \widetilde{H}_2) \right| \leq C_{m,m^*} \int\chi \frac{\rho_T^2}{\langle Z \rangle^2} |\nabla^m \widetilde{\Psi}|^2 \leq e^{-c_m \tau}.
	 \]
	 \underline{$\Delta^K \theta_T$ term}
	 \[
	 \begin{aligned}
	 	& \left|- \int \chi \frac{\rho_T^2}{(\gamma - 1)\theta_T} \tilde{\theta}_m \nabla \tilde{\theta}_m \cdot \nabla \widetilde{\Psi}\right|\\
	 	=& \left|\frac{1}{2} \int \tilde{\theta}_m^2 \operatorname{div} \left( \chi \frac{\rho_T^2}{(\gamma - 1)\theta_T} \nabla \widetilde{\Psi} \right)\right|\\
	 	\lesssim& d I_{m,\chi} + d I_m.
	 \end{aligned}
	 \]
	 and
	 \[
	 \left| \frac{1}{2} \int \tilde{\theta}_m^2 \operatorname{div} \left( \chi \frac{\rho_T^2}{(\gamma - 1)\theta_T} \nabla \widetilde{\Psi} \right) \right| \lesssim  d I_{m,\chi} + d I_m.
	 \]
	 The terms containing a background derivative are bounded separately:
	 \[
	 \begin{aligned}
	 	\left| \int \chi \frac{\rho_T^2}{(\gamma - 1)\theta_T} \tilde{\theta}_m \nabla \Delta^K \theta_D \cdot \nabla \widetilde{\Psi} \right|
	 	&\lesssim I_{m,\chi}^{1/2} \left( \int \rho_T^2 \theta_D \frac{|\nabla \widetilde{\Psi}|^2}{\langle Z \rangle^{2m+2}} \right)^{1/2} \lesssim  I_{m,\chi}+e^{-c_m\tau}, \\
	 	\left| \int \chi \frac{\rho_T^2}{\theta_T} (\Delta^K \theta_D) \tilde{\theta}_m \Delta \widetilde{\Psi} \right|
	 	&\lesssim I_{m,\chi}^{1/2} \left( \int \rho_T^2 \theta_D \frac{|\Delta \widetilde{\Psi}|^2}{\langle Z \rangle^{2m}} \right)^{1/2}\lesssim I_{m,\chi}+e^{-c_m\tau}.
	 \end{aligned}
	 \]
	 The remaining last term is
	 \[
	 \left| \int \chi \frac{\rho_T^2}{\theta_T} \tilde{\theta}_m^2 \Delta \widetilde{\Psi} \right| \lesssim d I_{m,\chi}.
	 \]
	 \textit{Step 6. Conclusion}.
	
	 \noindent
	 Collecting the weighted identity, the pressure correction, and all these bounds,  gives
	 \begin{equation}\label{high chi}
	 	 \frac{1}{2} \frac{d}{d\tau} \widehat{I}_{m,\chi} + 8\sqrt{m} \, I_{m,\chi} \leq m^* d I_{m,\chi}+m^* d I_{m} + e^{-c_m \tau}.
	 \end{equation}
	 Here \(m\) was chosen large enough that \(c_{d,p,r} m - C \geq 8\sqrt{m}\) before fixing \(m^*\). Choosing $d$ small enough satisfying $m^*d\ll\sqrt{m}$.
	
	 For \(\chi = 1\), \eqref{quad1} is used only on \(Z \leq Z_2\) and \(Z \geq Z(\alpha)\). On \(Z_2 < Z < Z(\alpha)\) its quadratic form is bounded below by minus a fixed multiple of the energy density. Thus the unweighted calculation already performed yields
	 \begin{equation}\label{high nochi}
	 	\begin{aligned}
	 		\frac{1}{2} \frac{d}{d\tau} \widehat{I}_m + 8\sqrt{m} \, I_m
	 		&\leq C m \int_{Z_2 < Z < Z(\alpha)} \left[ \frac{2\theta_D}{\rho_D} \rho_T \tilde{\rho}_m^2 + \rho_T^2 |\nabla \widetilde{\Psi}_m|^2 + \frac{\rho_T^2}{(p-1)\theta_T} \tilde{\theta}_m^2 \right] dZ \\
	 		&\quad +  e^{-c_m \tau}.
	 	\end{aligned}
	 \end{equation}
	 Multiply \eqref{high nochi} by a constant \(\delta > 0\) and add it to \eqref{high chi}. The resulting energy is kept explicitly as \(\widehat{I}_{m,\chi} + \delta \widehat{I}_m\):
	 \[
	 \begin{aligned}
	 	& \frac{1}{2} \frac{d}{d\tau} (\widehat{I}_{m,\chi} + \delta \widehat{I}_m) + 8\sqrt{m} (I_{m,\chi} + \delta I_m) \\
	 	&\leq C \delta m \int_{Z_2 < Z < Z(\alpha)} \left[ \frac{2\theta_D}{\rho_D} \rho_T \tilde{\rho}_m^2 + \rho_T^2 |\nabla \widetilde{\Psi}_m|^2 + \frac{\rho_T^2}{(p-1)\theta_T} \tilde{\theta}_m^2 \right] dZ  +  e^{-c_m \tau}.
	 \end{aligned}
	 \]
	 There \(\chi \geq e^{-m^*(Z(\alpha)-Z_2)}\), and hence
	 \[
	 \begin{aligned}
	 	& C \delta m \int_{Z_2 < Z < Z(\alpha)} \left[ \frac{2\theta_D}{\rho_D} \rho_T \tilde{\rho}_m^2 + \rho_T^2 |\nabla \widetilde{\Psi}_m|^2 + \frac{\rho_T^2}{(p-1)\theta_T} \tilde{\theta}_m^2 \right] dZ \\
	 	&\leq C \delta m \, e^{m^*(Z(\alpha)-Z_2)} I_{m,\chi} \leq \sqrt{m} \, I_{m,\chi},
	 \end{aligned}
	 \]
	 provided,
	 \[
	 0 < \delta \ll \frac{1}{\sqrt{m}} e^{-m^*(Z(\alpha)-Z_2)}.
	 \]
We obtain, with room to spare,
\begin{equation*}
	\frac12\frac{d}{d\tau}
	\left(\widehat I_{m,\chi}+\delta\widehat I_m\right)
	+2\sqrt m
	\left(\widehat I_{m,\chi}+\delta\widehat I_m\right)
	\le e^{-c_m\tau}.
\end{equation*}
For $0<c_m<\sqrt m$, multiplication by
$e^{4\sqrt m\tau}$ and integration give
\begin{equation*}
	\begin{aligned}
		&\left(\widehat I_{m,\chi}
		+\delta\widehat I_m\right)(\tau)\\
		&\quad\le
		e^{-4\sqrt m(\tau-\tau_0)}
		\left(\widehat I_{m,\chi}
		+\delta\widehat I_m\right)(\tau_0)
		+2\int_{\tau_0}^{\tau}
		e^{-4\sqrt m(\tau-s)}e^{-c_ms}\,ds\\
		&\quad\le
		e^{-4\sqrt m(\tau-\tau_0)}
		\left(\widehat I_{m,\chi}
		+\delta\widehat I_m\right)(\tau_0)
		+\frac{2}{4\sqrt m-c_m}e^{-c_m\tau}\\
		&\quad\le
		\left[
		e^{c_m\tau_0}
		\left(\widehat I_{m,\chi}
		+\delta\widehat I_m\right)(\tau_0)
		+\frac{2}{4\sqrt m-c_m}
		\right]e^{-c_m\tau}.
	\end{aligned}
\end{equation*}
After fixing $m,m^*,\delta$, choose the initial
data and $\tau_0$ so that
\begin{equation*}
	e^{c_m\tau_0}
	\left(\widehat I_{m,\chi}
	+\delta\widehat I_m\right)(\tau_0)
	\le\frac{\delta}{8}.
\end{equation*}
Consequently,
\begin{equation*}
	\begin{aligned}
		I_m(\tau)
		&\le\frac2\delta
		\left(\widehat I_{m,\chi}
		+\delta\widehat I_m\right)(\tau)\\
		&\le
		\left[
		\frac14+\frac{4}{\delta(4\sqrt m-c_m)}
		\right]e^{-c_m\tau}.
	\end{aligned}
\end{equation*}
After fixing $m,m^*,\delta$ and $c_m$, choose
$\tau_0$ sufficiently large so that
\begin{equation*}
	\left[
	\frac14+\frac{4}{\delta(4\sqrt m-c_m)}
	\right]
	e^{-\frac{c_m}{2}\tau_0}
	\le\frac12.
\end{equation*}
Then, for $\tau\in[\tau_0,\tau^*)$,
\begin{equation*}
	\begin{aligned}
		I_m(\tau)
		&\le
		\left[
		\frac14+\frac{4}{\delta(4\sqrt m-c_m)}
		\right]e^{-c_m\tau}\\
		&\le
		\left[
		\frac14+\frac{4}{\delta(4\sqrt m-c_m)}
		\right]
		e^{-\frac{c_m}{2}\tau_0}
		e^{-\frac{c_m}{2}\tau}\\
		&\le\frac12e^{-\frac{c_m}{2}\tau}.
	\end{aligned}
\end{equation*}
Relabeling the smaller decay rate as $c_m$,
we conclude that
\begin{equation*}
	I_m(\tau)\le\frac12e^{-c_m\tau},
	\qquad \tau\in[\tau_0,\tau^*).
\end{equation*}
	 which yields
	
	 \begin{lemma}[Control of the highest unweighted energy norm]
	 	\label{highest-unweighted-energy euler }
	 	Let $m=2K$ be sufficiently large.
	 	There exists $0<c_m\ll\delta_g$ such that,
	 	for $\tau_0$ sufficiently large and
	 	all $\tau\in[\tau_0,\tau^*)$,
	 	\begin{equation}\label{highest-energy-improved}
	 		\begin{aligned}
	 		\int_{\mathbb R^d}
	 			\Bigg[
	 			\frac{2\theta_D}{\rho_D}\rho_T
	 			|\widetilde\rho_m|^2
	 			+\rho_T^2|\nabla\widetilde\Psi_m|^2
	 			+\frac{\rho_T^2}{(p-1)\theta_T}
	 			|\widetilde\theta_m|^2
	 			\Bigg]\,dZ\le\frac12e^{-c_m\tau}.
	 		\end{aligned}
	 	\end{equation}
	 \end{lemma}

	\section{ Weighted energy estimates}
	Recall
	\begin{equation}\label{Chi}
		\chi_{k,\sigma}(\tau, Z) := \langle Z \rangle^{2k-2\sigma-d+\frac{2(r-1)(p+1)}{p-1}} \left\langle \frac{Z}{Z^*} \right\rangle^{2n_p - \frac{2(r-1)(p+1)}{p-1} + 2\sigma}, \quad Z^* = e^{\tau}.
	\end{equation}
	For $m \geq 0$, define the non-isentropic weighted energy norm
	\[
	\| (\tilde{\rho}, \tilde{\Psi}, \widetilde{\theta}) \|_{N,\sigma}^2 := \sum_{k=0}^N \int \chi_{k,\sigma} \left[ 2\rho_D^{p-2} \rho_T \tilde{\rho}_k^2 + \rho_T^2 |\nabla \tilde{\Psi}_k|^2 + \frac{\rho_T^2}{2(\gamma-1)\theta_T} \widetilde{\theta}_k^2 \right].
	\]
	\begin{lemma}[Weighted energy bounds]
		Let \(m\geq 1\) be fixed. There exist
		\[
		0<\sigma=\sigma(N)\ll \delta_g,
		\qquad
		\tau_0\geq \tau_0(N)\gg 1,
		\]
		such that, for every \(1\leq k\leq m\) and every
		\(\tau\geq\tau_0\), the weighted energy
		\[
		I_{k,\sigma}(\tau)
		:=
		\int \chi_{k,\sigma}
		\left[
		\frac{2\theta_D}{\rho_D}\rho_T\widetilde\rho_k^{\,2}
		+\rho_T^2\left|\nabla\widetilde\Psi_k\right|^2
		+\frac{\rho_T^2}{2(\gamma-1)\theta_T}
		\widetilde\theta_k^{\,2}
		\right]
		\]
		satisfies
		\begin{equation}\label{Weighted improved}
			I_{k,\sigma}(\tau)
			\leq d_0 e^{-2\sigma\tau},
		\end{equation}
		and \(d_0>0\) is a sufficiently small constant depending on the
		initial data and on \(\tau_0\).
	\end{lemma}
	\noindent\textbf{Proof.}

	\noindent \textit{Step 1. Equation}
	Recall that $m$ is the fixed highest order. For any $1 \leq k \leq m$, we write
	\[
	\partial^k = (\partial_1^k, \dots, \partial_d^k), \qquad \widetilde{\partial}_k f= \partial^k \widetilde{f},
	\]
	\[
	\widetilde{\Psi}_k = \partial^k \widetilde{\Psi}, \qquad \widetilde{\theta}_k = \partial^k \widetilde{\theta}.
	\]
	We also denote
	\[
	\widetilde{H}_\theta = 2(\gamma - 1)\Delta \Psi_D + (\gamma - 1)\ell(r - 1).
	\]
	Using the commutation relation
	\[
	[\partial^k, \Lambda] = k \partial^k,
	\]
	we get
	\[
	\begin{aligned}
		\partial_\tau \tilde{\rho}_k
		=& (\tilde{H}_1 - k\tilde{H}_2)\tilde{\rho}_k - \tilde{H}_2 \Lambda \tilde{\rho}_k - (\partial^k \rho_T)\Delta \widetilde{\Psi} - k \partial \rho_T \partial^{k-1} \Delta \widetilde{\Psi} \\
		&- \rho_T \Delta \widetilde{\Psi}_k - 2\nabla(\partial^k \rho_T) \cdot \nabla \widetilde{\Psi} - 2\nabla \rho_T \cdot \nabla \widetilde{\Psi}_k + F_{1,k},
	\end{aligned}
	\]
	where
	\begin{equation}\label{F1k}
			\begin{aligned}
			F_{1,k}
			&= - \partial^k \widetilde{\mathcal{E}}_{P,\rho} + [\partial^k, \tilde{H}_1] \tilde{\rho} - [\partial^k, \tilde{H}_2] \Lambda \tilde{\rho} \\
			&\quad - \sum_{\substack{j_1+j_2=k \\ j_1 \geq 2,\ j_2 \geq 1}} c_{j_1,j_2} \partial^{j_1} \rho_T \partial^{j_2} \Delta \tilde{\Psi} \\
			&\quad - 2 \sum_{\substack{j_1+j_2=k \\ j_1,\ j_2 \geq 1}} \tilde{c}_{j_1,j_2} \partial^{j_1} \nabla \rho_T \cdot \partial^{j_2} \nabla \tilde{\Psi}.
		\end{aligned}
	\end{equation}
	For the second equation
	\[
	\begin{aligned}
		\partial_\tau \widetilde{\Psi}_k
		=&-k\tilde{H}_2 \widetilde{\Psi}_k - \tilde{H}_2 \Lambda \widetilde{\Psi}_k - (r-2)\widetilde{\Psi}_k - 2\nabla \widetilde{\Psi} \cdot \nabla \widetilde{\Psi}_k \\
		&- \Big[ 2\rho_D^{p-2} \tilde{\rho}_k + \tilde{\theta}_k + 2k(p-2)\rho_D^{p-3} \partial \rho_D \partial^{k-1} \tilde{\rho} \Big] + F_{2,k},
	\end{aligned}
	\]
	where
	\begin{equation}\label{F2k}
		\begin{aligned}
			F_{2,k}
			&= - \partial^k \widetilde{\mathcal{E}}_{P,\Psi} - [\partial^k, \tilde{H}_2] \Lambda \tilde{\Psi} \\
			&\quad - \sum_{\substack{j_1+j_2=k \\ j_1, j_2 \geq 1}} c_{j_1, j_2} \partial^{j_1} \nabla \tilde{\Psi} \cdot \partial^{j_2} \nabla \tilde{\Psi} \\
			&\quad - \mathcal{R}_{\rho,D,k} - \mathcal{R}_{\theta,D,k} - \partial^k NL_P(\tilde{\rho}, \widetilde{\theta}).
		\end{aligned}
	\end{equation}
	where
\[
\begin{aligned}
	R_{\rho,D,k} &:= \partial^k (L_D \tilde{\rho}) - 2\rho_D^{p-2} \tilde{\rho}_k - 2k(p-2)\rho_D^{p-3} \partial \rho_D \partial^{k-1} \tilde{\rho}, \\
	R_{\theta,D,k} &:= \partial^k (K_D \tilde{\theta}) - \tilde{\theta}_k.
\end{aligned}
\]
	For the last equation
	\[
	\begin{aligned}
		\partial_\tau \widetilde{\theta}_k
		&= -\left(k \tilde{H}_2 + \tilde{H}_\theta\right) \widetilde{\theta}_k - \tilde{H}_2 \Lambda \widetilde{\theta}_k \\
		&\quad - 2 \nabla \left(\partial^k \theta_T\right) \cdot \nabla \tilde{\Psi} - 2 \nabla \theta_T \cdot \nabla \tilde{\Psi}_k \\
		&\quad - 2(\gamma - 1) \left(\partial^k \theta_T\right) \Delta \tilde{\Psi} - 2k(\gamma - 1) \partial \theta_T \partial^{k-1} \Delta \tilde{\Psi} \\
		&\quad - 2(\gamma - 1) \theta_T \Delta \tilde{\Psi}_k + F_{3,k},
	\end{aligned}
	\]
	where
	\begin{equation}\label{F3k}
			\begin{aligned}
			F_{3,k}
			&= -\partial^k \widetilde{\mathcal{E}}_{P,\theta} - \left[\partial^k, \tilde{H}_2\right] \Lambda \widetilde{\theta} - \left[\partial^k, \tilde{H}_\theta\right] \widetilde{\theta}  \\
			&\quad - 2 \sum_{\substack{j_1+j_2=k \\ j_1, j_2 \geq 1}} c_{j_1, j_2} \partial^{j_1} \nabla \tilde{\Psi} \cdot \partial^{j_2} \nabla \theta_T \\
			&\quad - 2(\gamma - 1) \sum_{\substack{j_1+j_2=k \\ j_1\geq2, j_2 \geq 1}} \tilde{c}_{j_1, j_2} \partial^{j_1} \theta_T \partial^{j_2} \Delta \tilde{\Psi}.
		\end{aligned}
	\end{equation}
	\textit{Step 2. Algebraic energy identity}. Let $\chi$ be a smooth function $\chi=\chi(\tau, Z)$.
	Define
	\[
	I_{k,\chi} := \int \chi \left[ 2 \rho_D^{p-2} \rho_T \tilde{\rho}_k^2 + \rho_T^2 |\nabla \tilde{\Psi}_k|^2 + \frac{\rho_T^2}{2(\gamma-1)\theta_T} \widetilde{\theta}_k^2 \right].
	\]
	we compute

	\begin{align}\label{chi energy identity}
		&\quad\frac{1}{2} \frac{d}{d\tau} I_{k,\chi}\notag\\
		&= \frac{1}{2} \int \left( \frac{\partial_\tau \chi}{\chi} + \frac{\partial_\tau \rho_T}{\rho_T} + (p - 2) \frac{\partial_\tau \rho_D}{\rho_D} \right) 2 \chi \rho_D^{p-2} \rho_T \tilde{\rho}_k^2 \notag\\
		&\quad + \frac{1}{2} \int \left( \frac{\partial_\tau \chi}{\chi} + 2 \frac{\partial_\tau \rho_T}{\rho_T} \right) \chi \rho_T^2 \left| \nabla \tilde{\Psi}_k \right|^2 \notag\\
		&\quad + \frac{1}{2} \int \left( \frac{\partial_\tau \chi}{\chi} + 2 \frac{\partial_\tau \rho_T}{\rho_T} - \frac{\partial_\tau \theta_T}{\theta_T} \right) \chi \frac{\rho_T^2}{2(\gamma - 1) \theta_T} \widetilde{\theta}_k^2 \notag\\
		&\quad + 2 \int F_{1,k} \chi \rho_D^{p-2} \rho_T \tilde{\rho}_k
		+ \int \chi \rho_T^2 \nabla F_{2,k} \cdot \nabla \tilde{\Psi}_k
		+ \int \chi \frac{\rho_T^2}{2(\gamma - 1) \theta_T} F_{3,k} \widetilde{\theta}_k\notag \\
		&\quad + 2 \int \left[ (\tilde{H}_1 - k\tilde{H}_2) \tilde{\rho}_k - \tilde{H}_2 \Lambda \tilde{\rho}_k - (\partial^{k} \rho_T) \Delta \tilde{\Psi} - 2 \nabla (\partial^{k} \rho_T) \cdot \nabla \tilde{\Psi} \right] \chi \rho_D^{p-2} \rho_T \tilde{\rho}_k \notag\\
		&\quad - \int \left[ -k\tilde{H}_2 \tilde{\Psi}_k - \tilde{H}_2 \Lambda \tilde{\Psi}_k - (r - 2) \tilde{\Psi}_k  - 2 \nabla \tilde{\Psi} \cdot \nabla \tilde{\Psi}_k \right] \nabla \cdot \left( \chi \rho_T^2 \nabla \tilde{\Psi}_k \right)\notag \\
		&\quad + 2k(p - 2) \int \rho_D^{p-3} \partial \rho_D \cdot \partial^{k-1} \tilde{\rho} \, \nabla \cdot \left( \chi \rho_T^2 \nabla \tilde{\Psi}_k \right)\notag \notag\\
		&\quad + 2 \int \rho_D^{p-2} \tilde{\rho}_k \rho_T^2 \nabla \chi \cdot \nabla \tilde{\Psi}_k- \int2 k \partial \rho_T \partial^{k-1} \Delta \widetilde{\Psi} \left[ \chi \rho_D^{p-2} \rho_T \tilde{\rho}_k \right]
	\notag	\\
		&\quad - \int \left[ k\tilde{H}_2 + 2(\gamma - 1) \Delta \Psi_D + (\gamma - 1) \ell(r - 1) \right] \chi \frac{\rho_T^2}{2(\gamma - 1) \theta_T} \widetilde{\theta}_k^2 \notag\\
		&\quad - \int \tilde{H}_2 \Lambda \widetilde{\theta}_k \chi \frac{\rho_T^2}{2(\gamma - 1) \theta_T} \widetilde{\theta}_k \notag\\
		&\quad - \int \chi \frac{\rho_T^2}{(\gamma - 1) \theta_T} \widetilde{\theta}_k \nabla (\partial^{k}\theta_T) \cdot \nabla \tilde{\Psi}
		- \int \chi \frac{\rho_T^2}{\theta_T} (\partial^{k} \theta_T) \widetilde{\theta}_k \Delta \tilde{\Psi} \notag\\
		&\quad + \int \widetilde{\theta}_k \left[ 2 \chi \rho_T \nabla \rho_T + \rho_T^2 \nabla \chi - \frac{1}{\gamma - 1} \chi \frac{\rho_T^2}{\theta_T} \nabla \theta_T \right] \cdot \nabla \tilde{\Psi}_k\notag\\
		&\quad - k \int \chi \frac{\rho_T^2}{\theta_T} \tilde{\theta}_k (\partial \theta_T) \partial^{k-1} \Delta \widetilde{\Psi}.
	\end{align}
For $k=1$, the endpoint contributions are included
in the remainders:
\begin{equation}\label{F11,F31}
	\begin{aligned}
		F_{1,1}
		={}&-\partial\widetilde{\mathcal E}_{P,\rho}
		+[\partial,\widetilde H_1]\widetilde\rho
		-[\partial,\widetilde H_2]\Lambda\widetilde\rho
		+(\partial\rho_T)\Delta\widetilde\Psi,
		\\[3pt]
		F_{3,1}
		={}&-\partial\widetilde{\mathcal E}_{P,\theta}
		-[\partial,\widetilde H_2]\Lambda\widetilde\theta
		-[\partial,\widetilde H_\theta]\widetilde\theta
	+2(\gamma-1)(\partial\theta_T)\Delta\widetilde\Psi.
	\end{aligned}
\end{equation}
	\textit{Step 3. Bootstrap bound}
	Recall
	\[
	\chi=\chi(\tau, Z)=\chi_{k,\sigma} = \langle Z \rangle^{2k-2\sigma-d+\ell(r-1)+2(r-1)} \left\langle \frac{Z}{Z^*} \right\rangle^{2n_P-\ell(r-1)-2(r-1)+2\sigma}.
	\]
	By the construction of the damped density profile,
	\[
	\left| Z^k \partial_Z^k \rho_D \right| \lesssim \frac{1}{\langle Z \rangle^{\frac{2(r-1)}{p-1}}} \mathbf{1}_{\{Z \leq Z^*\}} + \frac{1}{\left( Z^* \right)^{\frac{2(r-1)}{p-1}}} \left( \frac{Z}{Z^*} \right)^{n_p} \mathbf{1}_{\{Z \geq Z^*\}},
	\]
	and moreover,
	\[
	\left| Z^k \partial_Z^k \rho_D \right| \leq C_k.
	\]
	Since the background entropy is constant, Hence,
	\[
	\theta_D = \rho_D^{p-1}.
	\]
	Thus, by the Faà di Bruno formula,
	\[
	\left| Z^k \partial_Z^k \theta_D \right| \leq C_k,
	\]
	and furthermore,
	\[
	\left| Z^k \partial_Z^k \theta_D \right| \lesssim \frac{1}{\langle Z \rangle^{2(r-1)}} \mathbf{1}_{\{Z \leq Z^*\}} + \frac{1}{\left( Z^* \right)^{2(r-1)}} \frac{1}{\left( \frac{Z}{Z^*} \right)^{(p-1)n_p}} \mathbf{1}_{\{Z \geq Z^*\}}.
	\]
	Then
	\[
	\rho_D \sim \langle Z \rangle^{-\frac{2(r-1)}{p-1}} \left\langle \frac{Z}{Z^*}  \right\rangle^{-n_p + \frac{2(r-1)}{p-1}},
	\]
	and
	\[
	\theta_D \sim \langle Z \rangle^{-2(r-1)} \left\langle \frac{Z}{Z^*}  \right\rangle^{-(p-1)n_p + 2(r-1)}.
	\]
	In particular,
	\begin{equation}\label{Chi rhoD^2}
		\begin{aligned}
				\chi_{k,\sigma} \rho_D^2 &\sim \langle Z \rangle^{2k-2\sigma-d+\ell(r-1)+2(r-1)} \rho_P^2 \left\langle \frac{Z}{Z^*} \right\rangle^{2\sigma-2(r-1)}\\
					&\sim \langle Z \rangle^{2k-d+2(r-1)} \langle Z \rangle^{-2\sigma} \left\langle \frac{Z}{Z^*} \right\rangle^{2\sigma-2(r-1)}.
		\end{aligned}
	\end{equation}
	as well as
	\begin{equation}\label{chi rho relation}
		\chi_{k,\sigma} \lesssim \frac{\langle Z \rangle^{2k-d}}{\rho_D^2 \rho_P^{p-1}} \langle Z \rangle^{-2\sigma} \left\langle \frac{Z}{Z^*} \right\rangle^{2\sigma-2(r-1)}.
	\end{equation}
	The following interpolation inequality introduces our main tool:
	\begin{lemma} For any $a>0$,
		\begin{equation}\label{Sigma a}
				\| (\tilde{\rho}, \tilde{\Psi}, \widetilde{\theta}) \|_{j, \sigma+a}^2 \lesssim e^{-c_{a,m} \tau}, \quad 0 \leq j \leq m.
		\end{equation}
	\end{lemma}
	\noindent\textbf{Proof.}
	\noindent\medskip
\noindent\textit{\( Z \leq Z_c^*=(Z^*)^c, \quad 0\le c\ll 1\).}
	\[
	\begin{aligned}
		\| (\tilde{\rho}, \tilde{\Psi}, \widetilde{\theta}) \|_{j, \sigma+a; Z \leq Z_c^*}& \lesssim (Z_c^*)^C \left( \| \tilde{\rho} \|_{H^m(Z \leq Z_c^*)}^2 + \| \nabla \tilde{\Psi} \|_{H^m(Z \leq Z_c^*)}^2+ \|\tilde{\theta} \|_{H^m(Z \leq Z_c^*)}^2  \right)\\
		&\lesssim (Z_c^*)^C e^{-c_m \tau} = e^{-(c_m - cC) \tau}\leq e^{-\frac{c_m}{2} \tau}.
	\end{aligned}
	\]
	\medskip
\noindent\textit{On the set \( Z \geq Z_c^* \). }
	By the definition of the weights,
	\[
	\frac{\chi_{k, \sigma+a}}{\chi_{k, \sigma}} = \langle Z \rangle^{-2a} \left\langle \frac{Z}{Z^*} \right\rangle^{2a}.
	\]
	When \( Z_c^* \leq Z \leq Z^* \),
	\[
	\langle Z \rangle^{-2a} \left\langle \frac{Z}{Z^*} \right\rangle^{2a} \lesssim \langle Z_c^* \rangle^{-2a}.
	\]
	When \( Z \geq Z^* \),
	\[
	\langle Z \rangle^{-2a} \left\langle \frac{Z}{Z^*} \right\rangle^{2a} \lesssim \langle Z^* \rangle^{-2a} \leq \langle Z_c^* \rangle^{-2a}.
	\]
	Hence, in the entire region \( Z \geq Z_c^* \),
	\[
	\chi_{k, \sigma+a} \lesssim \frac{1}{\langle Z_c^* \rangle^{2a}} \chi_{k, \sigma}.
	\]
	then
	\[
	\| (\tilde{\rho}, \tilde{\Psi}, \widetilde{\theta}) \|_{j, \sigma+a; \, Z \geq Z_c^*}^2
	\lesssim \frac{1}{(Z_c^*)^{2a}} \| (\tilde{\rho}, \tilde{\Psi}, \widetilde{\theta}) \|_{j, \sigma}^2
	\lesssim e^{-2ac\tau} e^{-2\sigma\tau} \lesssim e^{-2ac\tau}.
	\]
	Combining the estimates, we get
	\[
	\| (\tilde{\rho}, \tilde{\Psi}, \widetilde{\theta}) \|_{j, \sigma+a}^2 \lesssim e^{-\frac{c_m}{2}\tau} + e^{-2ac\tau}
	\lesssim e^{-c_{a,m}\tau},
	\]
	where we take
	\[
	c_{a,m} = \min \left\{ \frac{c_m}{2}, \, 2ac \right\} > 0.
	\]
	Then, we can conclude
		\[
	I_{j, \sigma+a} \lesssim e^{-c_{a,m}\tau}.
	\]
	\textit{Step 4. Leading order terms}
	
	\noindent\medskip
\noindent\textit{Cross terms. }
The case $k=0$ follows directly from the
uncommuted equations. The following cross-term
estimates are therefore given for $1\le k\le m$.

Using $\rho_T\asymp\rho_D$, the profile
derivative bounds, and the localized
weighted elliptic estimate, we obtain

\begin{equation*}
	\begin{aligned}
		\sum_{i=1}^d \int \frac{\chi_k \rho_T^2}{\langle Z \rangle} |\partial^{k-1} \Delta \widetilde{\Psi}|^2
		\lesssim_k& \sum_{j=0}^k \sum_{i=1}^d \int \frac{\chi_j \rho_T^2}{\langle Z \rangle} |\nabla \partial^j \widetilde{\Psi}|^2 \\
		\lesssim& \|(\tilde{\rho}, \widetilde{\Psi}, \tilde{\theta})\|_{k,\sigma+\frac{1}{2}}^2, \qquad 1 \leq k \leq m.
	\end{aligned}
\end{equation*}
Therefore, using \eqref{Sigma a},
\begin{equation*}
	\begin{aligned}
		\int 2k \partial \rho_T \partial^{k-1} \Delta \widetilde{\Psi} \left( \chi \rho_D^{p-2} \rho_T \tilde{\rho}_k \right)
		\lesssim_{c_k}& \int \chi \frac{\rho_T^{p-1}}{\langle Z \rangle} |\rho_T \partial^{k-1} \Delta \widetilde{\Psi}| |\tilde{\rho}_k| \\
		\lesssim& \int \frac{\chi_k}{\langle Z \rangle} \rho_D^{p-1} |\tilde{\rho}_k|^2 + \int \frac{\chi_k}{\langle Z \rangle} \rho_T^2 |\partial^{k-1} \Delta \widetilde{\Psi}|^2 \\
		\lesssim& \|(\tilde{\rho}, \widetilde{\Psi}, \tilde{\theta})\|_{k,\sigma+\frac{1}{2}}^2 \lesssim e^{-c_m\tau}.
	\end{aligned}
\end{equation*}
For the second density--potential cross term,
integration by parts and \eqref{Sigma a} yield
	\begin{align*}
		&	2k(p-2)
		\int
		\rho_D^{p-3}\nabla\rho_D\cdot
		\partial^{k-1}\widetilde\rho\,
		\nabla\cdot
		\left(
		\chi\rho_T^2\nabla\widetilde\Psi_k
		\right)\\
		=&-2k(p-2)
		\int
		\nabla\left(
		\rho_D^{p-3}\nabla\rho_D\,
		\partial^{k-1}\widetilde\rho
		\right)
		\cdot
		\chi\rho_T^2\nabla\widetilde\Psi_k \\
			\lesssim{}&
		\int
		\frac{\rho_D^{p-2}}{\langle Z\rangle^2}
		\left|\partial^{k-1}\widetilde\rho\right|
		\chi\rho_T^2
		\left|\nabla\widetilde\Psi_k\right|
		+
		\int
		\frac{\rho_D^{p-2}}{\langle Z\rangle}
		\left|\widetilde\rho_k\right|
		\chi\rho_T^2
		\left|\nabla\widetilde\Psi_k\right|
		\\
		\lesssim{}&
		\int
		\frac{\chi}{\langle Z\rangle}
		\rho_T^2
		\left|\nabla\widetilde\Psi_k\right|^2
		+
		\int
		\frac{\chi}{\langle Z\rangle}
		\rho_D^{p-2}\rho_T
		\widetilde\rho_k^2
		+
		\int
		\frac{\chi}{\langle Z\rangle^3}
		\rho_D^{p-2}\rho_T
		\left|\widetilde\rho_{k-1}\right|^2
		\\
		\lesssim{}&
	\| (\tilde{\rho}, \tilde{\Psi}, \widetilde{\theta}) \|_{k, \sigma+\frac12}^2
		\lesssim e^{-c_m\tau},
	\end{align*}
where we used
	\[
	\frac{1}{\langle Z\rangle^3}
	\leq
	\frac{1}{\langle Z\rangle},
	\qquad
	I_{k,\sigma+\frac32}
	\leq
	I_{k,\sigma+\frac12}.
	\]
	For the cross term generated by the derivative of the weight, Hence,
	\begin{align*}
		2\left|
		\int
		\rho_D^{p-2}\widetilde\rho_k\rho_T^2
		\nabla\chi\cdot\nabla\widetilde\Psi_k
		\right|
		&\lesssim
		\int
		\frac{\chi}{\langle Z\rangle}
		\rho_D^{p-2}\rho_T\widetilde\rho_k^2
		+
		\int
		\frac{\chi}{\langle Z\rangle}
		\rho_T^2
		\left|\nabla\widetilde\Psi_k\right|^2
		\\
		&\lesssim
		\| (\tilde{\rho}, \tilde{\Psi}, \widetilde{\theta}) \|_{j, \sigma+\frac12}^2
		\lesssim e^{-c_m\tau}.
	\end{align*}
	For potential and termperature cross term , by \eqref{Sigma a}
	we get
	\begin{align*}
		&\quad\int
		\widetilde\theta_k
		\Bigg[
		2\chi\rho_T\nabla\rho_T
		+\rho_T^2\nabla\chi-
		\frac{1}{\gamma-1}
		\chi\frac{\rho_T^2}{\theta_T}
		\nabla\theta_T
		\Bigg]
		\cdot\nabla\widetilde\Psi_k \\
		&\lesssim
		\int
		\left|\widetilde\theta_k\right|
		\left|\nabla\widetilde\Psi_k\right|
		\frac{\chi}{\langle Z\rangle}\rho_T^2
		\\
		&\lesssim
		\int
		\frac{\rho_T^2}{2(\gamma-1)\theta_T}
		\frac{\chi}{\langle Z\rangle}
		\widetilde\theta_k^2
		+
		\int
		\theta_T\rho_T^2
		\frac{\chi}{\langle Z\rangle}
		\left|\nabla\widetilde\Psi_k\right|^2
		\\
		&\lesssim
	\| (\tilde{\rho}, \tilde{\Psi}, \widetilde{\theta}) \|_{k, \sigma+\frac12}^2
		\lesssim e^{-c_m\tau},
	\end{align*}
	The last cross term, using \eqref{Sigma a}
	\begin{align*}
		 k \int \chi \frac{\rho_T^2}{\theta_T} \tilde{\theta}_k (\partial \theta_T) \partial^{k-1} \Delta \widetilde{\Psi}
		\lesssim &c_k  \int \chi \frac{\rho_T^2}{\langle Z\rangle} |\tilde{\theta}_k| | \partial^{k-1} \Delta \widetilde{\Psi}|\\
		\lesssim & \int \chi \frac{\rho_T^2}{\langle Z \rangle\theta_T} \tilde{\theta}_k^2+\int \frac{\chi}{\langle Z \rangle} \rho_T^2 |\nabla \partial^k \widetilde{\Psi}|^2\\
		\lesssim&\| (\tilde{\rho}, \tilde{\Psi}, \widetilde{\theta}) \|_{k, \sigma+\frac12}^2
		\lesssim e^{-c_m\tau},
	\end{align*}
	\medskip
\noindent\textit{\(\widetilde\rho_k\)-terms}
	Using \eqref{H},
	we get
	\begin{align*}
		2\int
		\chi\bigl(\widetilde H_1-k\widetilde H_2\bigr)
		\rho_D^{p-2}\rho_T\widetilde\rho_k^2
		&\lesssim
		-2\int
		\chi
		\left(
		k+\frac{2(r-1)}{p-1}
		\right)
		\rho_D^{p-2}\rho_T\widetilde\rho_k^2
		+dI_{k,\sigma+\frac12}
		\\
		&\lesssim
		-2\int
		\chi
		\left(
		k+\frac{2(r-1)}{p-1}
		\right)
		\rho_D^{p-2}\rho_T\widetilde\rho_k^2
		+e^{-c_m\tau}.
	\end{align*}
	By the definition of the norm,
	\begin{align*}
	\| (\tilde{\rho}, \tilde{\Psi}, \widetilde{\theta}) \|_{k, \sigma}^2
		\gtrsim
		\sum_{j=0}^{k}
		\int
		\chi\rho_T^2
		\frac{
			\left|Z^j\partial^j\nabla\widetilde\Psi\right|^2
		}{
			\langle Z\rangle^{2k}
		}
		\gtrsim
		\sum_{j=1}^{k+1}
		\int
		\chi\rho_T^2
		\frac{
			\left|Z^j\partial^j\widetilde\Psi\right|^2
		}{
			\langle Z\rangle^{2k+2}
		}.
	\end{align*}
	Then, by we estimate
	\begin{align*}
		&2\left|
		\int
		\chi
		\left[
		(\partial^k\rho_D)\Delta\widetilde\Psi
		+
		2\nabla(\partial^k\rho_D)\cdot\nabla\widetilde\Psi
		\right]
		\rho_D^{p-2}\rho_T\widetilde\rho_k
		\right|
		\\
		&\quad\lesssim
		\int
		\frac{\chi}{\langle Z\rangle}
		\rho_D^{p-2}\rho_T\widetilde\rho_k^2
		+
		\int
		\chi\rho_T^2
		\frac{
			|\partial^2\widetilde\Psi|^2
		}{
			\langle Z\rangle^{2k-1}
		}
		+
		\int
		\chi\rho_T^2
		\frac{
			|\partial\widetilde\Psi|^2
		}{
			\langle Z\rangle^{2k+1}
		}
		\\
		&\quad\lesssim
	\| (\tilde{\rho}, \tilde{\Psi}, \widetilde{\theta}) \|_{k, \sigma+\frac12}^2
		\lesssim e^{-c_m\tau}.
	\end{align*}
	For the nonlinear density term,
	integration by parts and \eqref{Sigma a} yield
	\begin{align*}
		2\int
		\left[
		-\widetilde\rho_k\Delta\widetilde\Psi
		-
		2\nabla\widetilde\rho_k\cdot\nabla\widetilde\Psi
		\right]
		\chi\rho_D^{p-2}\rho_T\widetilde\rho_k
		&=
		-2\int
		\nabla\cdot
		\left(
		\widetilde\rho_k^2\nabla\widetilde\Psi
		\right)
		\chi\rho_D^{p-2}\rho_T
		\\
		&=
		2\int
		\widetilde\rho_k^2\nabla\widetilde\Psi\cdot
		\nabla\left(
		\chi\rho_D^{p-2}\rho_T
		\right)
		\\
		&\lesssim
		d\int
		\frac{\chi}{\langle Z\rangle}
		\rho_D^{p-2}\rho_T\widetilde\rho_k^2
		\lesssim e^{-c_m\tau}.
	\end{align*}
	Integrating by parts and using \eqref{tauD} and \eqref{tauT}, we obtain
	
	\begin{align*}
		&\quad-\int
		\chi\widetilde H_2
		\Lambda\left(\widetilde\rho_k^2\right)
		\rho_D^{p-2}\rho_T
		+
		\int
		\left(
		\frac{\partial_\tau\rho_T}{\rho_T}
		+
		(p-2)\frac{\partial_\tau\rho_D}{\rho_D}
		\right)
		\chi\rho_D^{p-2}\rho_T\widetilde\rho_k^2
		\\
		&=
		\int
		\chi\rho_D^{p-2}\rho_T\widetilde\rho_k^2
		\Bigg[
		\frac{\partial_\tau\rho_T}{\rho_T}
		+
		(p-2)\frac{\partial_\tau\rho_D}{\rho_D}
		+d\widetilde H_2
		+\Lambda\widetilde H_2
		+\widetilde H_2\frac{\Lambda\chi}{\chi}
		\\
		&\hspace{57mm}
		+\widetilde H_2(p-2)\frac{\Lambda\rho_D}{\rho_D}
		+\widetilde H_2\frac{\Lambda\rho_T}{\rho_T}
		\Bigg]
		\\
		&=
		\int
		\chi\rho_D^{p-2}\rho_T\widetilde\rho_k^2
		\left[
		d+\frac{\Lambda\chi}{\chi}-2(r-1)
		\right]
		+O\left(e^{-c_m\tau}\right).
	\end{align*}
	\medskip
\noindent\textit{\(\widetilde\Psi_k\)-terms}
We first integrate by parts and use \eqref{H} to obtain
	\begin{align*}
		&\quad\quad k\int
		\widetilde H_2\widetilde\Psi_k\,
		\nabla\cdot
		\left(
		\chi\rho_T^2\nabla\widetilde\Psi_k
		\right)
		\\
		&\quad=
		k\int
		\chi\widetilde H_2\widetilde\Psi_k\,
		\nabla\cdot
		\left(
		\rho_T^2\nabla\widetilde\Psi_k
		\right)
		+
		k\int
		\widetilde H_2\widetilde\Psi_k\rho_T^2
		\nabla\chi\cdot\nabla\widetilde\Psi_k
		\\
		&\quad=
		-k\int
		\rho_T^2\nabla\widetilde\Psi_k\cdot
		\left(
		\widetilde H_2\widetilde\Psi_k\nabla\chi
		+\chi\widetilde\Psi_k\nabla\widetilde H_2
		+\chi\widetilde H_2\nabla\widetilde\Psi_k
		\right)
		\\
		&\qquad
		+k\int
		\widetilde H_2\widetilde\Psi_k\rho_T^2
		\nabla\chi\cdot\nabla\widetilde\Psi_k
		\\
		&\quad=
		-k\int
		\chi\rho_T^2
		\left|\nabla\widetilde\Psi_k\right|^2
		\left[
		1+O\left(\frac{1}{\langle Z\rangle^r}\right)
		\right]
		+
		\frac{k}{2}
		\int
		\left|\widetilde\Psi_k\right|^2
		\nabla\cdot
		\left(
		\rho_T^2\chi\nabla\widetilde H_2
		\right)
		\\
		&\quad=
		-k\int
		\chi\rho_T^2
		\left|\nabla\widetilde\Psi_k\right|^2
		\left[
		1+O\left(\frac{1}{\langle Z\rangle^r}\right)
		\right]
		+
		O\left(
		\int
		\chi\rho_T^2
		\left|\widetilde\Psi_k\right|^2
		\frac{1}{\langle Z\rangle^{r+2}}
		\right)
		\\
		&\quad=
		-k\int
		\chi\rho_T^2
		\left|\nabla\widetilde\Psi_k\right|^2
		+
		O\left(e^{-c_m\tau}\right).
	\end{align*}
	Also,
	\begin{align*}
		(r-2)\int
		\widetilde\Psi_k\,
		\nabla\cdot
		\left(
		\chi\rho_T^2\nabla\widetilde\Psi_k
		\right)
		=
		-(r-2)\int
		\chi\rho_T^2
		\left|\nabla\widetilde\Psi_k\right|^2.
	\end{align*}
Using \eqref{point} yields
	\begin{align*}
		\left|
		\int
		2\chi
		\left(
		\nabla\widetilde\Psi\cdot\nabla\widetilde\Psi_k
		\right)
		2\rho_T\nabla\rho_T\cdot\nabla\widetilde\Psi_k
		\right|
		\lesssim
		\int
		\frac{\chi}{\langle Z\rangle}
		\rho_T^2
		\left|\nabla\widetilde\Psi_k\right|^2
		\lesssim
		e^{-c_m\tau}.
	\end{align*}
Recall the Pohozaev identity for radial functions:
\[
\begin{aligned}
	\int_{\mathbb R^d}f\Delta g\,\partial_r g\,dx
	&=c_d\int_{\mathbb R_+}
	\frac{f}{r^{d-1}}
	\partial_r(r^{d-1}\partial_r g)
	r^{d-1}\partial_r g\,dr\\
	&=-\frac12\int_{\mathbb R^d}
	|\partial_r g|^2
	\left[f'-\frac{d-1}{r}f\right]dx.
\end{aligned}
\]
For general functions,
\begin{equation}\label{Pohozaev}
	\begin{aligned}
		\int\Delta g\,F\cdot\nabla g\,dx
		&=\sum_{i,j=1}^d
		\int\partial_i^2g\,F_j\partial_jg\,dx\\
		&=-\sum_{i,j=1}^d
		\int\partial_i g
		\left(
		\partial_iF_j\partial_jg
		+F_j\partial_{i,j}^2g
		\right)dx\\
		&=-\sum_{i,j=1}^d
		\int\partial_iF_j\partial_i g\partial_jg\,dx
		+\frac12\int|\nabla g|^2\nabla\cdot F\,dx.
	\end{aligned}
\end{equation}
Then, we have
\[
\begin{aligned}
	\left| \int 2\chi \rho_T \nabla \widetilde{\Psi} \cdot \nabla \widetilde{\Psi}_k (\rho_T \Delta \widetilde{\Psi}_k) \right|
	&\lesssim \int \chi |\nabla \widetilde{\Psi}_k|^2 \left( |\partial(\rho_T^2 \nabla \widetilde{\Psi})| + \frac{|\rho_T^2 \nabla \widetilde{\Psi}|}{\langle Z \rangle} \right) \\
	&\lesssim \int \chi \frac{\rho_T^2 |\nabla \widetilde{\Psi}_k|^2}{\langle Z \rangle^2} \lesssim e^{-c_m \tau}.
\end{aligned}
\]
	Integrating by parts, we get
	\begin{equation}
		\begin{aligned}
			&\int \widetilde H_2\Lambda\widetilde\Psi_k
			\nabla\cdot\left(
			\chi\rho_T^2\nabla\widetilde\Psi_k
			\right)\\
			\quad=&
			\int\chi\rho_T^2|\nabla\widetilde\Psi_k|^2
			\left[
			\frac{d-2}{2}\widetilde H_2
			-\frac12\Lambda\widetilde H_2
			+\frac12\widetilde H_2\frac{\Lambda\chi}{\chi}
			+\widetilde H_2\frac{\Lambda\rho_T}{\rho_T}
			\right]\\
			&+
			\int\chi\rho_T^2(\Lambda\widetilde H_2)
			\left(
			|\nabla\widetilde\Psi_k|^2
			-|\partial_Z\widetilde\Psi_k|^2
			\right)\\
			\quad=&
			\int\chi\rho_T^2|\nabla\widetilde\Psi_k|^2
			\left[
			\frac{d-2}{2}
			+\frac12\frac{\Lambda\chi}{\chi}
			+\frac{\Lambda\rho_T}{\rho_T}
			+O\left(\langle Z\rangle^{-r}\right)
			\right].
		\end{aligned}
	\end{equation}
	Hence, from \eqref{tauD}, \eqref{tauT} and \eqref{Sigma a}
	\begin{align*}
		&\int
		\widetilde H_2\Lambda\widetilde\Psi_k\,
		\nabla\cdot
		\left(
		\chi\rho_T^2\nabla\widetilde\Psi_k
		\right)
		+
		\int
		\chi(\partial_\tau\rho_T)\rho_T
		\left|\nabla\widetilde\Psi_k\right|^2
		\\
	\quad=	&
		\int
		\chi\rho_T^2
		\left|\nabla\widetilde\Psi_k\right|^2
		\left[
		\frac{d-2}{2}
		+\frac12\frac{\Lambda\chi}{\chi}
		+\frac{\Lambda\rho_T+\partial_\tau\rho_T}{\rho_T}
		+O\left(\frac{1}{\langle Z\rangle^r}\right)
		\right]
		\\
	\quad=	&
		\int
		\chi\rho_T^2
		\left|\nabla\widetilde\Psi_k\right|^2
		\left[
		\frac{d-2}{2}
		+\frac12\frac{\Lambda\chi}{\chi}
		-\frac{2(r-1)}{p-1}
		\right]
		+
		O\left(e^{-c_m\tau}\right).
	\end{align*}
	
	\noindent
	\textit{\(\widetilde\theta_k\)-terms. }
Integrating by parts, we have
	\begin{align*}
		&-\int
		\widetilde H_2\Lambda\widetilde\theta_k\,
		\chi\frac{\rho_T^2}{2(\gamma-1)\theta_T}
		\widetilde\theta_k
		\\
	\quad=	&
		\frac12
		\int
		\chi\frac{\rho_T^2}{2(\gamma-1)\theta_T}
		\widetilde\theta_k^2
		\Bigg[
		d\widetilde H_2
		+\Lambda\widetilde H_2
		+\widetilde H_2\frac{\Lambda\chi}{\chi}
		+2\widetilde H_2\frac{\Lambda\rho_T}{\rho_T}
		-\widetilde H_2\frac{\Lambda\theta_T}{\theta_T}
		\Bigg].
	\end{align*}
	Combining this with the time derivatives of the coefficients and using \eqref{thetaT} and \eqref{tauT},   we get
	\begin{align*}
		&-\int
		\widetilde H_2\Lambda\widetilde\theta_k\,
		\chi\frac{\rho_T^2}{2(\gamma-1)\theta_T}
		\widetilde\theta_k
		\\
		&
		+\frac12
		\int
		\left(
		2\frac{\partial_\tau\rho_T}{\rho_T}
		-\frac{\partial_\tau\theta_T}{\theta_T}
		\right)
		\chi\frac{\rho_T^2}{2(\gamma-1)\theta_T}
		\widetilde\theta_k^2
		\\
	=	&
		\int
		\chi\frac{\rho_T^2}{2(\gamma-1)\theta_T}
		\widetilde\theta_k^2
		\left[
		\frac d2
		-\frac{2(r-1)}{p-1}
		+(r-1)
		+\frac12\frac{\Lambda\chi}{\chi}
		\right]
		+
		O\left(e^{-c_m\tau}\right).
	\end{align*}
Integrating by parts and using \eqref{H}, we get
	\begin{align*}
		&-\int
		\left[
		k\widetilde H_2
		+2(\gamma-1)\Delta\Psi_D
		+(\gamma-1)\ell(r-1)
		\right]
		\chi\frac{\rho_T^2}{2(\gamma-1)\theta_T}
		\widetilde\theta_k^2
		\\
	\quad=	&
		-\int
		\chi\frac{\rho_T^2}{2(\gamma-1)\theta_T}
		\widetilde\theta_k^2
		\left[
		k+2(r-1)
		\right]
		+
		O\left(e^{-c_m\tau}\right).
	\end{align*}
	We decompose and from \eqref{Sigma a}
	\begin{align*}
		&-\int
		\chi\frac{\rho_T^2}{(\gamma-1)\theta_T}
		\widetilde\theta_k
		\nabla\left(\partial^k\theta_T\right)
		\cdot\nabla\widetilde\Psi
		-
		\int
		\chi\frac{\rho_T^2}{\theta_T}
		\left(\partial^k\theta_T\right)
		\widetilde\theta_k\Delta\widetilde\Psi
		\\
	\quad=	&
		-\int
		\chi\frac{\rho_T^2}{(\gamma-1)\theta_T}
		\widetilde\theta_k\nabla\widetilde\theta_k
		\cdot\nabla\widetilde\Psi
		-
		\int
		\chi\frac{\rho_T^2}{\theta_T}
		\widetilde\theta_k^2\Delta\widetilde\Psi
		\\
		&
		-\int
		\chi\frac{\rho_T^2}{(\gamma-1)\theta_T}
		\widetilde\theta_k
		\nabla\left(\partial^k\theta_D\right)
		\cdot\nabla\widetilde\Psi
		-\int
		\chi\frac{\rho_T^2}{\theta_T}
		\left(\partial^k\theta_D\right)
		\widetilde\theta_k\Delta\widetilde\Psi
		\\
	\quad\lesssim	&
		I_{k,\sigma+\frac12}
		+
		\int
		\chi\rho_T^2\theta_D
		\frac{1}{\langle Z\rangle^{2(k+1)}}
		\left|\nabla\widetilde\Psi\right|^2+
		\int
		\chi\rho_T^2\theta_D
		\frac{1}{\langle Z\rangle^{2k}}
		\left|\Delta\widetilde\Psi\right|^2
		\\
\quad\le		&
		e^{-c_m\tau}.
	\end{align*}
Since
	\begin{align*}
		&-k+\frac{d}{2}-(r-1)-\frac{2(r-1)}{p-1}
		\\
		&
		+\frac{1}{2}
		\left[
		2k-2\sigma-d
		+\frac{2(r-1)(p+1)}{p-1}
		\right]
		+O\left(\frac{1}{\langle Z\rangle^2}\right)
		\\
	=	&
		-\sigma
		+O\left(\frac{1}{\langle Z\rangle^2}\right),
	\end{align*}
	and
	\begin{align*}
		\frac{\partial_\tau\chi+\Lambda\chi}{\chi}
		=
		2k-2\sigma-d
		+\frac{2(r-1)(p+1)}{p-1}
		+O\left(\frac{1}{\langle Z\rangle^2}\right).
	\end{align*}
Hence, combining the above estimates yields
	\begin{align*}
		\frac{1}{2}\frac{d}{d\tau}I_k+\sigma I_k
		\lesssim{}&
		2\int
		F_{1,k}\chi\rho_D^{p-2}\rho_T\widetilde\rho_k
		+
		\int
		\chi\rho_T^2
		\nabla F_{2,k}\cdot\nabla\widetilde\Psi_k
		\\
		&+
		\int
		\chi\frac{\rho_T^2}{2(\gamma-1)\theta_T}
		F_{3,k}\widetilde\theta_k
		+
		e^{-c_m\tau}.
	\end{align*}
	\medskip
\noindent\textit{Step 5. $F_1 $ term}	Recall \eqref{F1k} and \eqref{F11,F31}.
 We claim
\begin{equation}\label{ F1k estimate}
	\int\chi_k\rho_D^{p-2}\rho_T
	|F_{1,k}|^2
	\lesssim e^{-c_m\tau}.
\end{equation}


\noindent\textit{The endpoint $k=1$.}
For $k=1$, the two leading contributions
coincide, and hence
\[
\begin{aligned}
	-(\partial\rho_T)\Delta\widetilde\Psi
	-(\partial\rho_T)\Delta\widetilde\Psi
	+(\partial\rho_T)\Delta\widetilde\Psi
	=-(\partial\rho_T)\Delta\widetilde\Psi.
\end{aligned}
\]
By the profile estimates and \eqref{point},
\[
|\partial\rho_T|
\lesssim\frac{\rho_D}{\langle Z\rangle},
\qquad
\rho_T\asymp\rho_D,
\qquad
\theta_D=\rho_D^{p-1}.
\]
Thus, using \eqref{Sigma a},
\begin{equation*}
	\begin{aligned}
		\int\chi_1\rho_D^{p-2}\rho_T
		\left|(\partial\rho_T)\Delta\widetilde\Psi\right|^2
		&\lesssim
		\int\chi_1
		\frac{\rho_T^2\theta_D}{\langle Z\rangle^2}
		|\Delta\widetilde\Psi|^2\\
		&\lesssim
		\int\chi_{1,\sigma+1}\rho_T^2
		|\nabla\widetilde\Psi_1|^2\\
		&\lesssim
		\|(\widetilde\rho,\widetilde\Psi,
		\widetilde\theta)\|_{1,\sigma+1}^2
		\lesssim e^{-c_m\tau}.
	\end{aligned}
\end{equation*}
The remaining terms in $F_{1,1}$ are
controlled by the localization and
commutator estimates below.

\noindent\textit{Source term by localization. }
Recalling \eqref{Source rho}
	\[
	\left|\partial^k\tilde{\mathcal{E}}_{P,\rho}\right|
	\lesssim
	\frac{\rho_D}{\langle Z\rangle^{k+\delta}}
	\mathbf 1_{\{Z\geq Z^*\}},
	\qquad
	\chi_k
	=
	\langle Z\rangle^{
		2k-2\sigma-d+
		\frac{2(r-1)(p+1)}{p-1}
	}.
	\]
	for some $\delta>0$.
	Hence, using $\sigma< r-1$
	\begin{align*}
		&\quad\int
		\chi_k\rho_D^{p-2}\rho_T
		\left|\partial^k\tilde{\mathcal{E}}_{P,\rho}\right|^2\\
		&\lesssim
		\int_{Z\geq Z^*}
		\langle Z\rangle^{2k-2\sigma-d}\left\langle \frac{Z}{Z^*} \right\rangle^{2\sigma-2(r-1)}
		\frac{\rho_D^2}{\rho_D^2\rho_P^{p+1}}
		\rho_D^{p-2}\rho_D
		\frac{\rho_D^2}{\langle Z\rangle^{2k+2\delta}}
		\,dZ
		\\
		&\lesssim
		\int_{Z\geq Z^*}
		\frac{dZ}{\langle Z\rangle^{2\delta+1}}
		\lesssim
		e^{-2\delta\tau}.
	\end{align*}
	\noindent\medskip
\noindent\textit{\({[\partial^k,\widetilde H_1]\widetilde\rho}\)-term.}
	By \eqref{H}, we have
	\begin{align*}
		2\int
		\chi_k\rho_D^{p-1}
		\left|
		[\partial^k,\widetilde H_1]\widetilde\rho
		\right|^2
		&\lesssim
		\sum_{j=0}^{k-1}
		\int
		\rho_D^{p-1}\chi_k
		\frac{|\partial^j\widetilde\rho|^2}
		{\langle Z\rangle^{2(r+k-j)}}
		\\
		&\lesssim
		\|\tilde{\rho}, \widetilde{\Psi},\tilde{\theta}\|_{k-1,\sigma+r}^2
		\le
		e^{-c_m\tau}.
	\end{align*}
	\noindent\medskip
\noindent\textit{\({[\partial^k,\widetilde H_2]\Lambda\widetilde\rho}\)-term.}
	Similarly,
	\begin{align*}
		2\int
		\chi_k\rho_D^{p-1}
		\left|
		[\partial^k,\widetilde H_2]\Lambda\widetilde\rho
		\right|^2
		&\lesssim
		\sum_{j=1}^{k}
		\int
		\chi_k\rho_D^{p-1}
		\frac{|\partial^j\widetilde\rho|^2}
		{\langle Z\rangle^{2(r+k-j)}}
		\\
		&\lesssim
		\|\tilde{\rho}, \widetilde{\Psi},\tilde{\theta}\|_{k,\sigma+r}
		\le
		e^{-c_m\tau}.
	\end{align*}
	\noindent\medskip
\noindent\textit{Nonlinear terms.}
	Set
	\[
	N_{j_1,j_2}
	:=
	\partial^{j_1}\rho_T\,
	\partial^{j_2}\nabla\widetilde\Psi,
	\qquad
	j_1+j_2=k+1,
	\]
	where
	\[
	2\leq j_1\leq k,
	\qquad
	1\leq j_2\leq k-1.
	\]
	If \(j_1\leq \frac m2\), then
	\begin{align*}
		\left|
		\partial^{j_1}\rho_T\,
		\partial^{j_2}\nabla\widetilde\Psi
		\right|
		&\lesssim
		\rho_D
		\frac{
			\left|\partial^{j_2}\nabla\widetilde\Psi\right|
		}{
			\langle Z\rangle^{j_1}
		}
		=
		\rho_D
		\frac{
			\left|\partial^{j_2}\nabla\widetilde\Psi\right|
		}{
			\langle Z\rangle^{k+1-j_2}
		}.
	\end{align*}
	Hence,
	\begin{align*}
		2\int
		\chi_k N_{j_1,j_2}^2
		\rho_D^{p-2}\rho_T
		&\lesssim
		\int
		\chi_k
		\frac{
			\rho_T^2
			\left|\partial^{j_2}\nabla\widetilde\Psi\right|^2
		}{
			\langle Z\rangle^{
				2(k+1-j_2)+2(r-1)
			}
		}
		\\
		&\le
		e^{-c_m\tau}.
	\end{align*}
	If \(j_1\geq \frac m2\), we write schematically
	\begin{align*}
		\partial^{j_1}\rho_T\,
		\nabla^{j_2}\nabla\widetilde\Psi
		={}&
		\widetilde\rho_k\nabla^2\widetilde\Psi
		+
		\partial^k\rho_D\,\nabla^2\widetilde\Psi
		+
		\frac{\rho_T}{\langle Z\rangle^{j_1}}
		\nabla^{j_2}\nabla\widetilde\Psi.
	\end{align*}
	Hence
	\begin{align*}
		2\int
		\chi_kN_{j_1,j_2}^2
		\rho_D^{p-2}\rho_T
		\lesssim{}&
		2\int
		\frac{
			\chi_k\rho_D^{p-2}\rho_T
			\widetilde\rho_k^2
		}{
			\langle Z\rangle^2
		}
		\\
		&+
		2\int
		\frac{
			\chi_k\rho_D^{p-2}\rho_T\rho_D^2
		}{
			\langle Z\rangle^{2k}
		}
		\left|\nabla^2\widetilde\Psi\right|^2
		+
		e^{-c_m\tau}
		\\
		\lesssim{}&
		I_{k,\sigma+1}
		+
		2\int
		\chi_k\rho_T^2
		\left|\nabla^2\widetilde\Psi\right|^2
		\frac{1}{
			\langle Z\rangle^{2k+2(r-1)}
		}
		+
		e^{-c_m\tau}
		\\
		\le{}&
		e^{-c_m\tau}.
	\end{align*}

	\noindent
		\textit{Step 6. $F_3$ term}
Recall \eqref{F3k} and \eqref{F11,F31}. We claim
		\begin{equation}\label{ F3k estimate}
		\int\chi_k\frac{\rho_T^2}{(p-1)\theta_T}
		|F_{3,k}|^2
		\lesssim e^{-c_m\tau}.
	\end{equation}
	\noindent\textit{The endpoint $F_{3,1}$.}
	For $k=1$, recall
	\[
	\begin{aligned}
		F_{3,1}
		={}&-\partial\widetilde{\mathcal E}_{P,\theta}
		-[\partial,\widetilde H_2]\Lambda\widetilde\theta
		-[\partial,\widetilde H_\theta]\widetilde\theta\\
		&+2(\gamma-1)(\partial\theta_T)
		\Delta\widetilde\Psi.
	\end{aligned}
	\]
	By the profile estimates and \eqref{point},
	\[
	|\partial\theta_T|
	\lesssim\frac{\theta_D}{\langle Z\rangle},
	\qquad
	\theta_T\asymp\theta_D.
	\]
	Hence, using \eqref{Sigma a},
	\begin{equation*}
		\begin{aligned}
			\int\chi_1\frac{\rho_T^2}{(p-1)\theta_T}
			\left|
			2(\gamma-1)(\partial\theta_T)
			\Delta\widetilde\Psi
			\right|^2
			&\lesssim
			\int\chi_1\rho_T^2\theta_D
			\frac{|\Delta\widetilde\Psi|^2}
			{\langle Z\rangle^2}\\
			&\lesssim
			\sum_{i=1}^d
			\int\chi_{1,\sigma+1}\rho_T^2
			|\nabla\partial_i\widetilde\Psi|^2\\
			&\lesssim
			\|(\widetilde\rho,\widetilde\Psi,
			\widetilde\theta)\|_{1,\sigma+1}^2
			\lesssim e^{-c_m\tau}.
		\end{aligned}
	\end{equation*}
	Moreover, the localization and profile
	commutator estimates yield
	\begin{equation*}
		\begin{aligned}
			&\int\chi_1\frac{\rho_T^2}{(p-1)\theta_T}
			\Bigl(
			|\partial\widetilde{\mathcal E}_{P,\theta}|^2
			+|[\partial,\widetilde H_2]
			\Lambda\widetilde\theta|^2
			+|[\partial,\widetilde H_\theta]
			\widetilde\theta|^2
			\Bigr)
			\lesssim e^{-c_m\tau}.
		\end{aligned}
	\end{equation*}
	Consequently,
	\begin{equation*}
		\int\chi_1\frac{\rho_T^2}{(p-1)\theta_T}
		|F_{3,1}|^2
		\lesssim e^{-c_m\tau}.
	\end{equation*}

	\noindent\textit{Source term form the localization}
Recall \eqref{Source theta}, since
	\[
	\chi_k \lesssim \frac{\rho_P^2 \langle Z \rangle^{2k-d}}{\rho_D^2 \rho_P^{p+1}},
	\]
	Hence,
	\[
	\begin{aligned}
		\int \chi_k \frac{\rho_T^2}{\theta_T} \left| \partial^k \tilde{\mathcal{E}}_{P,\theta} \right|^2
		&\lesssim \int_{Z \geq Z^*} \frac{\rho_P^2 \langle Z \rangle^{2k-d}}{\rho_D^2 \rho_P^{p+1}}
		\frac{\rho_D^2}{\theta_D}
		\frac{\theta_D^2}{\langle Z \rangle^{2k+2\delta}} Z^{d-1} \, dZ \\
		&= \int_{Z \geq Z^*} \frac{\theta_D}{\rho_P^{p-1}} \frac{dZ}{\langle Z \rangle^{2\delta+1}}\lesssim e^{-2\delta \tau}.
	\end{aligned}
	\]
	\medskip
	\noindent\textit{$[\partial^k, \tilde{H}_2]$ term}
	\[
	[\partial^k, \tilde{H}_2] \Lambda \widetilde{\theta} = \sum_{j=1}^k c_{k,j} \partial^j \tilde{H}_2 \partial^{k-j} \Lambda \widetilde{\theta}.
	\]
	Then, from \eqref{H}
	\[
	\left| [\partial^k, \tilde{H}_2] \Lambda \widetilde{\theta} \right| \leq \sum_{j=1}^k \frac{|\partial^j \widetilde{\theta}|}{\langle Z \rangle^{r-1+k-j}}.
	\]
		Hence, using \eqref{Sigma a} yields
	\[
	\begin{aligned}
		\left| \int \chi_k \frac{\rho_T^2}{2(\gamma-1)\theta_T} \left|[\partial^k, \tilde{H}_2] \Lambda \widetilde{\theta}\right| ^2 \right|
		& \leq \sum_{j=1}^k \int \chi_k \frac{\rho_T^2}{\theta_T} \frac{|\partial^j \widetilde{\theta}|^2}{\langle Z \rangle^{2(r-1+k-j)}}  \\
		& \leq \sum_{j=1}^k  \int \chi_j \frac{\rho_T^2}{\theta_T} \frac{|\partial^j \widetilde{\theta}|^2}{\langle Z \rangle^{2(r-1)}}\\
		& \lesssim e^{-c_m \tau}.
	\end{aligned}
	\]
	\medskip
	\noindent\textit{$[\partial^k, \tilde{H}_\theta]$ term}
	\[
	[\partial^k, \tilde{H}_\theta] \widetilde{\theta} = \sum_{j=1}^k c_{k,j} \partial^j \tilde{H}_\theta \partial^{k-j} \widetilde{\theta}.
	\]
	Since
	\[
	|\partial^j \tilde{H}_\theta| \lesssim \frac{1}{\langle Z \rangle^{r+j}},
	\]
	Using \eqref{Sigma a}, we compute
	\[
	\begin{aligned}
		\left| \int \chi_k \frac{\rho_T^2}{2(\gamma-1)\theta_T} \left|[\partial^k, \tilde{H}_\theta] \widetilde{\theta} \right|^2 \right|
		&\lesssim \sum_{j=1}^k \int \chi_k \frac{\rho_T^2}{\theta_T} \frac{|\partial^{k-j} \widetilde{\theta}|^2}{\langle Z \rangle^{2(r+j)}}  \\
		&\lesssim e^{-c_m \tau}.
	\end{aligned}
	\]
	\medskip
	\noindent\textit{Nonlinear terms. }Recall
	\[
	-\frac{1}{\gamma - 1} \sum_{\substack{j_1 + j_2 = k \\ j_1, j_2 \geq 1}} c_{j_1, j_2} \int \chi_k \frac{\rho_T^2}{\theta_T} \partial^{j_1} \nabla \tilde{\Psi} \cdot \partial^{j_2} \nabla \theta_T \, \widetilde{\theta}_k.
	\]
	Let
	\[M_{j_1,j_2}=\partial^{j_1} \nabla \tilde{\Psi} \cdot \partial^{j_2} \nabla \theta_T\]
	If $j_1\le k/2$, by \eqref{point},
	\begin{equation*}
		|\partial^{j_1}\nabla\widetilde\Psi|
		\lesssim d
		\frac{\langle Z/Z^*\rangle^{r-1}}
		{\langle Z\rangle^{j_1+r-1}}.
	\end{equation*}
	Decompose
	\begin{equation*}
		\partial^{j_2}\nabla\theta_T
		=
		\partial^{j_2}\nabla\theta_D
		+\partial^{j_2}\nabla\widetilde\theta.
	\end{equation*}
	For the background term, the profile bounds
	and \eqref{Sigma a} give
	\begin{equation*}
		\begin{aligned}
			\int\chi_k\frac{\rho_T^2}{\theta_T}
			\left|
			\partial^{j_1}\nabla\widetilde\Psi
			\cdot\partial^{j_2}\nabla\theta_D
			\right|^2
			&\lesssim
			\int\chi_k\rho_T^2\theta_D
			\frac{|\partial^{j_1}\nabla\widetilde\Psi|^2}
			{\langle Z\rangle^{2(j_2+1)}}\\
			&\lesssim
			\int\chi_{j_1,\sigma+1}\rho_T^2
			|\nabla\widetilde\Psi_{j_1}|^2\\
			&\lesssim
			\|(\widetilde\rho,\widetilde\Psi,
			\widetilde\theta)\|_{k,\sigma+1}^2\\
			&\lesssim e^{-c_m\tau}.
		\end{aligned}
	\end{equation*}
	For the perturbation term,
	\begin{equation*}
		\begin{aligned}
			\int\chi_k\frac{\rho_T^2}{\theta_T}
			\left|
			\partial^{j_1}\nabla\widetilde\Psi
			\cdot\partial^{j_2}\nabla\widetilde\theta
			\right|^2
			&\lesssim
			d^2\int\chi_{j_2+1,\sigma+1}
			\frac{\rho_T^2}{\theta_T}
			|\partial^{j_2+1}\widetilde\theta|^2\\
			&\lesssim
			d^2\|(\widetilde\rho,\widetilde\Psi,
			\widetilde\theta)\|_{k,\sigma+1}^2.
		\end{aligned}
	\end{equation*}
	Consequently, in both cases,
	\begin{equation*}
		\begin{aligned}
			\int\chi_k\frac{\rho_T^2}{\theta_T}
			|M_{j_1,j_2}|^2
			&\lesssim
			(1+d^2)
			\|(\widetilde\rho,\widetilde\Psi,
			\widetilde\theta)\|_{k,\sigma+1}^2\\
			&\lesssim e^{-c_m\tau}.
		\end{aligned}
	\end{equation*}
	If $j_2 \leq k/2$, we use \eqref{point} for the velocity factor:
	\[
	\left|\partial^{j_2} \nabla \theta_T\right| \lesssim \frac{\theta_D}{\langle Z \rangle^{j_2+1}}.
	\]
	Hence, again using \eqref{Sigma a}
	\begin{equation*}
		\begin{aligned}
			\int \chi_k \frac{\rho_T^2}{\theta_T} |M_{j_1,j_2}|^2
			&\lesssim \int \chi_k \rho_T^2 \theta_D \frac{|\partial^{j_1} \nabla \widetilde{\Psi}|^2}{\langle Z \rangle^{2(j_2+1)}} \\
			&\lesssim \int \chi_{j_1,\sigma+1} \rho_T^2 |\nabla \widetilde{\Psi}_{j_1}|^2 \\
			&\lesssim \| (\tilde{\rho}, \widetilde{\Psi}, \tilde{\theta}) \|_{k,\sigma+1}^2\\
			&\lesssim  e^{-c_m\tau}.
		\end{aligned}
	\end{equation*}
	For
	\begin{equation*}
		-2(\gamma - 1) \sum_{\substack{j_1+j_2=k \\ j_1 \geq 2, j_2 \geq 1}} \tilde{c}_{j_1,j_2} (\partial^{j_1} \theta_T) \partial^{j_2} \Delta \widetilde{\Psi}.
	\end{equation*}
	Let
		\[N_{j_1,j_2}= \partial^{j_1} \theta_T \partial^{j_2} \Delta \widetilde{\Psi}\]
		If $j_1 \leq k/2$, we use \eqref{point} for the velocity factor:
	\[
	\left|\partial^{j_1} \theta_T\right| \lesssim \frac{\theta_D}{\langle Z \rangle^{j_1}}.
	\]
Consequently,
\begin{equation*}
	\begin{aligned}
		\int \chi_k \frac{\rho_T^2}{\theta_T} |N_{j_1,j_2}|^2
		&\lesssim \int \chi_k \rho_T^2 \theta_D \frac{|\partial^{j_2} \Delta \widetilde{\Psi}|^2}{\langle Z \rangle^{2j_1}} \\
		&\lesssim \int \chi_{j_2+1,\sigma+1} \rho_T^2 |\nabla \partial^{j_2+1} \widetilde{\Psi}|^2 \\
		&\lesssim \|(\tilde{\rho}, \widetilde{\Psi}, \tilde{\theta})\|_{k,\sigma+1}^2\\
		&\lesssim e^{-c_m\tau}.
	\end{aligned}
\end{equation*}

If $j_2\le k/2$, the same estimate follows
by applying the pointwise bound to
$\partial^{j_2}\Delta\widetilde\Psi$
and the weighted estimates to
$\partial^{j_1}\theta_T$.

Finally, by Cauchy--Schwarz,

	\medskip
\noindent\textit{Conclusion.}
Set
	\begin{equation*}
		I
		:=
		\sum_{k=0}^{m}C_k I_{k,\sigma}.
	\end{equation*}
Hence, for all $k\le m$,
	\[
	\begin{aligned}
		\frac{1}{2} \frac{dI}{d\tau} + \sigma I
		&\lesssim  \sum_{k=1}^m C_k \int \chi_k \rho_T^2 \nabla \tilde{F}_{2,k} \cdot \nabla \tilde{\Psi}_k + C e^{-c_m \tau}.
	\end{aligned}
	\]
	
		\noindent
	\textit{Step 7. $F_2$ term}
	\noindent\medskip
	
\noindent\textit{Source term by localization}

Recalling \eqref{Source psi}
\[
\begin{aligned}
	|\partial_Z\widetilde{\mathcal E}_{P,\Psi}|
	&\lesssim
	\frac{\rho_D^{\frac{p-1}{2}}}
	{\langle Z\rangle^\delta}
	\mathbf1_{\{Z\ge Z^*\}},\\
	|\nabla\partial_Z^k\widetilde{\mathcal E}_{P,\Psi}|
	&\lesssim
	\frac{\rho_D^{\frac{p-1}{2}}}
	{\langle Z\rangle^{k+\delta}}
	\mathbf1_{\{Z\ge Z^*\}},
	\qquad \delta>0.
\end{aligned}
\]
where we have used
\[|u_D| + \rho_D^{\frac{p-1}{2}} \sim \langle Z \rangle^{-(r-1)},\quad Z^* \leq Z \leq 10Z^*\]
	then, from \eqref{Chi rhoD^2},
	\[
	\begin{aligned}
		\int \chi_k \rho_T^2 \left| \nabla \partial^k \tilde{\mathcal{E}}_{P,\Psi} \right|^2
		&\lesssim \int_{Z \geq Z^*} \chi_k \rho_T^2 \frac{\rho_D^{p-1}}{\langle Z \rangle^{2k+2\delta}} \\
		&\lesssim \int_{Z \geq Z^*} \chi_k \frac{\rho_D^{p+1}}{\langle Z \rangle^{2k+2\delta}} \\
		&\lesssim \int_{Z \geq Z^*} \frac{\langle Z \rangle^{2k-d}}{\rho_D^2 \rho_D^{p-1}} \langle Z \rangle^{-2\sigma} \frac{\rho_D^{p+1}}{\langle Z \rangle^{2k+2\delta}} \, dZ \\
		&\lesssim \int_{Z \geq Z^*} \frac{dZ}{\langle Z \rangle^{2\delta+1}} \\
		&\lesssim (Z^*)^{-2\delta} \lesssim e^{-2\delta\tau}.
	\end{aligned}
	\]
	
	\medskip
\noindent\textit{\(-[\partial^k, \tilde{H}_2] \Lambda \tilde{\Psi}\)  term}
From \eqref{H}, we have
	\[\left| \nabla \left( [\partial^k, \tilde{H}_2] \Lambda \tilde{\Psi} \right) \right|
	\lesssim \sum_{j=0}^k \frac{|\nabla \partial^j \tilde{\Psi}|}{\langle Z \rangle^{r+k-j}},\]
	then, using \eqref{Sigma a}
	\[
	\begin{aligned}
		\int \chi_k \rho_T^2 \left| \nabla \left( [\partial^k, \tilde{H}_2] \Lambda \tilde{\Psi} \right) \right|^2
		&\lesssim \sum_{j=0}^k \int \chi_k \rho_T^2 \frac{|\nabla \partial^j \tilde{\Psi}|^2}{\langle Z \rangle^{2(k-j)+2r}} \\
		&\lesssim \sum_{j=0}^k \int \chi_j \rho_T^2 \frac{|\nabla \partial^j \tilde{\Psi}|^2}{\langle Z \rangle^{2r}}  \\
		&\lesssim \| (\tilde{\rho}, \tilde{\Psi}, \widetilde{\theta}) \|_{k, \sigma+r}^2 \le e^{-c_m \tau}.
	\end{aligned}
	\]
	\medskip
\noindent\textit{Remainder term}
	Recall \eqref{LD}
	\[
	\mathcal{R}_{\rho, D, k} := \partial^k (L_D \tilde{\rho}) - 2 \rho_D^{p-2} \tilde{\rho}_k - 2k(p-2) \rho_D^{p-3} \partial \rho_D \partial^{k-1} \tilde{\rho}.
	\]
	By the Leibniz rule,
	\[
	|R_{\rho,D,k}| \lesssim \rho_D^{p-2} \sum_{j=0}^{k-1} \frac{|\partial^j \tilde{\rho}|}{\langle Z \rangle^{k-j}}.
	\]
	and
	\[
	|\nabla R_{\rho,D,k}| \lesssim \rho_D^{p-2} \sum_{j=0}^{k} \frac{|\partial^j \tilde{\rho}|}{\langle Z \rangle^{k-j+1}}.
	\]
	Hence, using \eqref{Sigma a} yields
	\[\begin{aligned}
		\int \chi_k \rho_T^2 |\nabla R_{\rho,D,k}|^2
		&\lesssim \sum_{j=0}^{k} \int \chi_k \rho_T^2 \rho_D^{2(p-2)} \frac{|\partial^j \tilde{\rho}|^2}{\langle Z \rangle^{2(k-j)+2}}
		\\
		&\lesssim \| (\tilde{\rho}, \tilde{\Psi}, \widetilde{\theta}) \|_{k, \sigma+1}^2 \le e^{-c_m \tau}.
	\end{aligned}
	\]
	Recall \eqref{KD}
	\[
	R_{\theta, D, k} := \partial^k (K_D \widetilde{\theta}) - \widetilde{\theta}_k.
	\]
	By the Leibniz rule,
	\[
	|R_{\theta, D, k}| \lesssim \sum_{j=0}^{k-1} \frac{|\partial^j \widetilde{\theta}|}{\langle Z \rangle^{k-j}}.
	\]
	Hence,
	\[
	|\nabla R_{\theta, D, k}| \lesssim \sum_{j=0}^{k} \frac{|\partial^j \widetilde{\theta}|}{\langle Z \rangle^{k-j+1}}.
	\]
	Hence,
		\[\begin{aligned}
			\int \chi_k \rho_T^2 |\nabla R_{\theta, D, k}|^2
		&	\lesssim \sum_{j=0}^{k} \int \chi_k \rho_T^2 \frac{|\partial^j \widetilde{\theta}|^2}{\langle Z \rangle^{2(k-j)+2}}
		\\
		&\lesssim \| (\tilde{\rho}, \tilde{\Psi}, \widetilde{\theta}) \|_{k, \sigma+1}^2\le e^{-c_m \tau}.
	\end{aligned}
	\]

\noindent\textit{Nonlinear $\tilde{\Psi}$ term.}
	After applying the gradient, we set
	\[
	N_{j_1,j_2} = \partial^{j_1} \nabla \tilde{\Psi} \, \partial^{j_2} \nabla \tilde{\Psi}, \qquad j_1 + j_2 = k + 1,\quad 1\leq j_1 \leq j_2, \quad j_1  \leq \frac{m}{2} + 1.
	\]
	For the lower-order factor, we use the pointwise bootstrap bounds:
	\[
	|\partial^{j_1} \nabla \tilde{\Psi}| \lesssim
	\begin{cases}
		\dfrac{d}{\langle Z \rangle^{j_1+r-1}}, & Z \leq Z^*, \\[6pt]
		d e^{-(r-1)\tau} \dfrac{1}{\langle Z \rangle^{j_1}}, & Z \geq Z^*.
	\end{cases}
	\]
	Hence, the pointwise estimate \eqref{point} implies
	\[
	\begin{aligned}
		\int \chi_k \rho_T^2 |N_{j_1,j_2}|^2
		&\lesssim d^2 \int_{Z \leq Z^*} \chi_k \rho_T^2 \frac{|\partial^{j_2} \nabla \tilde{\Psi}|^2}{\langle Z \rangle^{2(k+1-j_2)+2(r-1)}} \\
		&\quad + d^2 e^{-2(r-1)\tau} \int_{Z \geq Z^*} \chi_k \rho_T^2 \frac{|\partial^{j_2} \nabla \tilde{\Psi}|^2}{\langle Z \rangle^{2(k+1-j_2)}}\\
		&\lesssim  \| (\tilde{\rho}, \tilde{\Psi}, \widetilde{\theta}) \|_{j_2, \sigma+r}^2+e^{-2(r-1)\tau} \| (\tilde{\rho}, \tilde{\Psi}, \widetilde{\theta}) \|_{j_2, \sigma+1}^2\le e^{-c_m \tau}.
	\end{aligned}
	\]
Using Cauchy–Schwarz inequality
	\[
	\left| \int \chi_k \rho_T^2 \nabla \left( \partial^{j_1} \nabla \widetilde{\Psi} \cdot \partial^{j_2} \nabla \widetilde{\Psi} \right) \cdot \nabla \widetilde{\Psi}_k \right| \lesssim e^{-c_m \tau}, \qquad j_1 + j_2 = k.
	\]
\medskip
\noindent\textit{$NL_P$ term}
Recall
\[
q:=\frac{\widetilde\rho}{\rho_D},
\qquad
h:=\frac{\widetilde\theta}{\theta_D},
\qquad
A(q,h):=\frac{h-q}{1+q}.
\]
Then
\[
\nabla\mathcal{NL}_P
=2\theta_D A(q,h)\nabla q.
\]
By the pointwise bootstrap bounds \eqref{point},
\begin{equation}\label{A}
	|A(q,h)|\lesssim d,
	\qquad
	|\nabla^j A(q,h)|
	\lesssim_j\frac{d}{\langle Z\rangle^j},
	\quad 1\le j\le k_0.
\end{equation}
For higher-order derivatives,
\[
\nabla\partial^k\mathcal{NL}_P
=2\partial^k\left(
\theta_D A(q,h)\nabla q
\right).
\]
Expanding by the Leibniz rule,
\[
\nabla \partial^k NL_{P}
= 2 \theta_D A(q, h) \nabla \partial^k q
+ 2 \sum_{\substack{a+b+c=k \\ a+b \geq 1}} C_{a,b,c} \partial^a \theta_D \, \partial^b A(q, h) \, \nabla \partial^c q.
\]
For the first term
\[
\begin{aligned}
	\nabla \partial^k q
	&= \nabla \partial^k \left( \rho_D^{-1} \tilde{\rho} \right) \\
	&= \frac{\nabla \tilde{\rho}_k}{\rho_D} + \sum_{j=0}^k C_{k,j} \partial^{k+1-j} \left( \rho_D^{-1} \right) \partial^j \tilde{\rho}, \\
\end{aligned}
\]
then
\[
\nabla \partial^k NL_{P} =2A(q, h) \rho_D^{p-2}\nabla \tilde{\rho}_k
+ \mathcal{R}_{P,k}
\]
where
	\[|\mathcal{R}_{P,k}|\leq d \rho_D^{p-2} \sum_{j=0}^k \frac{|\partial^j \tilde{\rho}|}{\langle Z \rangle^{k+1-j}}
	+ d \sum_{j=0}^k \frac{|\partial^j \widetilde{\theta}|}{\langle Z \rangle^{k+1-j}}.\]
	Consequently,
	\begin{equation*}
		\begin{aligned}
			\int\chi_k\rho_T^2
			|\mathcal R_{P,k}|^2
			&\lesssim
			d^2\sum_{j=0}^{k}
			\int\frac{\chi_k}
			{\langle Z\rangle^{2(k-j+1)}}
			\left[
			\rho_D^{p-2}\rho_T
			|\partial^j\widetilde\rho|^2
			+\frac{\rho_T^2}{\theta_T}
			|\partial^j\widetilde\theta|^2
			\right]\\
			&\lesssim
			d^2
			\|(\widetilde\rho,\widetilde\Psi,
			\widetilde\theta)\|_{k,\sigma+1}^2.
		\end{aligned}
	\end{equation*}
	Hence, by Cauchy--Schwarz and \eqref{Sigma a},
	\begin{equation*}
		\begin{aligned}
			&\left|
			\int\chi_k\rho_T^2
			\mathcal R_{P,k}\cdot
			\nabla\widetilde\Psi_k
			\right|\\
			&\quad\lesssim
			d\|(\widetilde\rho,\widetilde\Psi,
			\widetilde\theta)\|_{k,\sigma+1}
			\|(\widetilde\rho,\widetilde\Psi,
			\widetilde\theta)\|_{k,\sigma}\\
			&\quad\lesssim e^{-c_m\tau},
			\qquad 0\le k\le m,
		\end{aligned}
	\end{equation*}
	For $0\le k\le m-1$, using
	$|A(q,h)|\lesssim d$ and \eqref{Sigma a},
	we obtain
	\begin{equation*}
		\begin{aligned}
			&\left|
			2\int\chi_k\rho_T^2
			A(q,h)\rho_D^{p-2}
			\nabla\widetilde\rho_k
			\cdot\nabla\widetilde\Psi_k
			\right|\\
			&\quad\lesssim d
			\left(
			\int\chi_{k+1,\sigma}
			\rho_D^{p-2}\rho_T
			|\nabla\widetilde\rho_k|^2
			\right)^{1/2}
			\times
			\left(
			\int\chi_{k,\sigma+1}
			\rho_T^2|\nabla\widetilde\Psi_k|^2
			\right)^{1/2}\\
			&\quad\lesssim
			d\|(\widetilde\rho,\widetilde\Psi,
			\widetilde\theta)\|_{k+1,\sigma}
			\|(\widetilde\rho,\widetilde\Psi,
			\widetilde\theta)\|_{k,\sigma+1}\\
			&\quad\lesssim e^{-c_m\tau}.
		\end{aligned}
	\end{equation*}
		For $ k=m$, the corresponding first term should be kept exactly as
\[
\begin{aligned}
	-2\int \chi_k \rho_T^2 A(q,h)\rho_D^{p-2}
	\nabla\widetilde\rho_k\cdot\nabla\widetilde\Psi_k
	=&2\int \chi_k A(q,h)\rho_D^{p-2}\widetilde\rho_k
	\nabla\cdot(\rho_T^2\nabla\widetilde\Psi_k)\\
	&+2\int \rho_T^2\widetilde\rho_k
	\nabla\!\left[\chi_k A(q,h)\rho_D^{p-2}\right]
	\cdot\nabla\widetilde\Psi_k.
\end{aligned}
\]
Using \eqref{point} and \eqref{A}
	\[
\begin{aligned}
	\left|\nabla\!\left(\chi_k\rho_D^{p-2}A(q,h)\right)\right|
	&\le |\nabla\chi_k|\rho_D^{p-2}|A|
	+\chi_k|\nabla\rho_D^{p-2}||A|
	+\chi_k\rho_D^{p-2}|\nabla A|\\
	&\lesssim d\,\frac{\chi_k\rho_D^{p-2}}{\langle Z\rangle}.
\end{aligned}
\]
Hence, from \eqref{Sigma a}
\[
\begin{aligned}
	\left| 2 \int \rho_T^2 \tilde{\rho}_k \nabla \left[ \chi_k \rho_D^{p-2} A(q, h) \right] \cdot \nabla \tilde{\Psi}_k \right|
	&\leq d \int \chi_k \rho_T^2 \rho_D^{p-2} \frac{|\tilde{\rho}_k|}{\langle Z \rangle} |\nabla \tilde{\Psi}_k| \\
	&\lesssim e^{-c_m \tau},
\end{aligned}
\]
By the differentiated continuity equation,
\[
\begin{aligned}
	&2\int \chi_k A(q,h)\rho_D^{p-2}\widetilde\rho_k
	\nabla\cdot(\rho_T^2\nabla\widetilde\Psi_k)\\
	&=-2\int\chi_k A(q,h)\rho_D^{p-2}\rho_T
	\widetilde\rho_k
	\Big[
	\partial_\tau\widetilde\rho_k
	-\big(\widetilde H_1
	-k\widetilde H_2\big)
	\widetilde\rho_k\\
	&\qquad
	+\widetilde H_2\Lambda\widetilde\rho_k
	+(\partial^k\rho_T)\Delta\widetilde\Psi
	+k\partial\rho_T\cdot\partial_{k-1}\Delta\widetilde\Psi\\
	&\qquad
	+2\nabla(\partial^k\rho_T)\cdot\nabla\widetilde\Psi
	-F_{1,k}
	\Big].
\end{aligned}
\]
Integration by parts gives
\[
-2 \int \chi_k A(q, h) \rho_D^{p-2} \rho_T \tilde{\rho}_k \partial_\tau \tilde{\rho}_k = -\frac{d}{d\tau} \left\{ \int \chi_k A(q, h) \rho_D^{p-2} \rho_T \tilde{\rho}_k^2 \right\}
+ \int \tilde{\rho}_k^2 \partial_\tau \left[ \chi_k A(q, h) \rho_D^{p-2} \rho_T \right],
\]
and
\[
\begin{aligned}
	&-2 \int \chi_k A(q, h) \rho_D^{p-2} \rho_T \tilde{H}_2 \tilde{\rho}_k \Lambda \tilde{\rho}_k \\
	&= \int \tilde{\rho}_k^2 \left[ d \chi_k A(q, h) \rho_D^{p-2} \rho_T \tilde{H}_2
	+ \Lambda \left( \chi_k A(q, h) \rho_D^{p-2} \rho_T \tilde{H}_2 \right) \right].
\end{aligned}
\]
Combining the three leading contributions,
\[
\begin{aligned}
	& \int \tilde{\rho}_k^2 \Bigg\{ \partial_\tau \left[ \chi_k A(q, h) \rho_D^{p-2} \rho_T \right]
	+ 2 \chi_k A(q, h) \rho_D^{p-2} \rho_T \left( \tilde{H}_1 - k\tilde{H}_2  \right) \\
	& \quad + d \chi_k A(q, h) \rho_D^{p-2} \rho_T \tilde{H}_2
	+ \Lambda \left[ \chi_k A(q, h) \rho_D^{p-2} \rho_T \tilde{H}_2 \right] \Bigg\} \\
	&= \int A(q, h) \tilde{\rho}_k^2 \Bigg\{ \partial_\tau \left( \chi_k \rho_D^{p-2} \rho_T \right)
	+ 2 \chi_k \rho_D^{p-2} \rho_T \left( \tilde{H}_1 - k\tilde{H}_2  \right) \\
	& \quad + d \chi_k \rho_D^{p-2} \rho_T \tilde{H}_2
	+ \Lambda \left( \chi_k \rho_D^{p-2} \rho_T \tilde{H}_2 \right) \Bigg\} \\
	& \quad + \int \chi_k \rho_D^{p-2} \rho_T \tilde{\rho}_k^2 \left[ \partial_\tau A(q, h) + \tilde{H}_2 \Lambda A(q, h) \right] \\
	&{= \int A(q, h) \tilde{\rho}_k^2 \chi_k \rho_D^{p-2} \rho_T \left[ -2\sigma + O\left( \frac{1}{\langle Z \rangle^r} \right) \right]} \\
	&{\quad + \int \chi_k \rho_D^{p-2} \rho_T \tilde{\rho}_k^2
		\left[\partial_\tau A(q,h)+\tilde H_2\Lambda A(q,h)\right].}
\end{aligned}
\]
where
\[
\begin{aligned}
	& \frac{1}{\chi_k \rho_D^{p-2} \rho_T} \Bigg\{ \frac{1}{2} \partial_\tau \left( \chi_k \rho_D^{p-2} \rho_T \right)
	+ \chi_k \rho_D^{p-2} \rho_T \left( \tilde{H}_1 - k\tilde{H}_2  \right) \\
	& \quad + \frac{d}{2} \chi_k \rho_D^{p-2} \rho_T \tilde{H}_2
	+ \frac{1}{2} \Lambda \left( \chi_k \rho_D^{p-2} \rho_T \tilde{H}_2 \right) \Bigg\}
	= -\sigma + O\left( \frac{1}{\langle Z \rangle^r} \right),
\end{aligned}
\]
Moreover, $D_\tau=\partial_\tau+\widetilde H_2\Lambda$.
we get
Since $A(q,h)=(h-q)/(1+q)$,
\[
\begin{aligned}
	D_\tau A(q,h)
	&=\frac{D_\tau h-D_\tau q}{1+q}
	-\frac{h-q}{(1+q)^2}D_\tau q\\
	&=\frac{(1+q)D_\tau h-(1+h)D_\tau q}
	{(1+q)^2}.
\end{aligned}
\]
	Since
	\[
	\begin{aligned}
		&	D_\tau q = -(1+q)\Delta \tilde{\Psi} - 2\frac{\nabla \rho_T}{\rho_D} \cdot \nabla \tilde{\Psi} - (1+q)\frac{\tilde{\mathcal{E}}_{P,\rho}}{\rho_D},\\
		&D_\tau h = -2\frac{\nabla \theta_T}{\theta_D} \cdot \nabla \tilde{\Psi} - (p-1)(1+h)\Delta \tilde{\Psi} - (1+h)\frac{\tilde{\mathcal{E}}_{P,\theta}}{\theta_D}.
	\end{aligned}
	\]
By the pointwise bootstrap bounds and the localization source estimates,
\[
|D_\tau A| \lesssim \varepsilon \langle Z \rangle^{-1} +  \mathbf{1}_{\{Z \gtrsim Z^*\}} \langle Z \rangle^{-\delta},
\]
Consequently,
\[
\begin{aligned}
	\left|
	\int\chi_k\rho_D^{p-2}\rho_T
	\widetilde\rho_k^2
	\bigl[
	\partial_\tau A(q,h)
	+\widetilde H_2\Lambda A(q,h)
	\bigr]\right|
	&\lesssim \| (\tilde{\rho}, \tilde{\Psi}, \widetilde{\theta}) \|_{k, \sigma+\frac12}^2+
	e^{-\delta\tau} I_{k,\sigma}
	\\
	&\lesssim \| (\tilde{\rho}, \tilde{\Psi}, \widetilde{\theta}) \|_{k, \sigma+\frac12}^2+ e^{-c_m \tau}.
\end{aligned}
\]


\noindent\textit{Low-order terms}
Since
\begin{equation*}
	\begin{aligned}
		- 2 \int \chi_k A \rho_D^{p-2} \rho_T \left[ \tilde{\rho}_k^2 \Delta \widetilde{\Psi} + 2\tilde{\rho}_k \nabla \tilde{\rho}_k \cdot \nabla \widetilde{\Psi} \right]
		=& 2 \int \tilde{\rho}_k^2 \nabla \left( \chi_k A \rho_D^{p-2} \rho_T \right) \cdot \nabla \widetilde{\Psi}.
	\end{aligned}
\end{equation*}
Therefore
\begin{equation*}
	-2\int \chi_k A(q,h)\rho_D^{p-2} \rho_T \tilde{\rho}_k \Bigl[ (\partial^k \rho_T)\Delta\widetilde{\Psi} + k(\partial \rho_T) \partial^{k-1}\Delta\widetilde{\Psi} + 2\nabla(\partial^k \rho_T) \cdot \nabla\widetilde{\Psi} - F_{1,k} \Bigr]\leq e^{-c_m\tau}.
\end{equation*}
Define
\begin{equation*}
	\mathcal{K} = \int \chi_k A(q, h) \rho_D^{p-2} \rho_T |\tilde{\rho}_k|^2.
\end{equation*}
Thus the contribution is
\begin{equation*}
	\begin{aligned}
		- 2 \int \chi_k \rho_T^2 A(q, h) \rho_D^{p-2} \nabla \tilde{\rho}_k \cdot \nabla \widetilde{\Psi}_k
		=& - \frac{d}{d\tau} \mathcal{K} - 2\sigma \mathcal{K} + O(e^{-c_m\tau}).
	\end{aligned}
\end{equation*}
Moreover, since \eqref{A}
\[
\left|
\int\chi_k A(q,h)\rho_D^{p-2}
\rho_T\widetilde\rho_k^2
\right|
\lesssim dI_{k,\sigma}.
\]
	\noindent\textit{Conclusion}
	Consequently,
	setting
	\begin{equation*}
		\begin{aligned}
			\frac12\frac{d}{d\tau}
			\left(I_{k,\sigma}+2\mathcal K\right)
			+\sigma\left(I_{k,\sigma}+2\mathcal K\right)\lesssim
			e^{-c_m\tau}.
		\end{aligned}
	\end{equation*}
	Moreover, by \eqref{A},
	\begin{equation*}
		|\mathcal K|\lesssim dI_{k,\sigma},
		\qquad
		I_{k,\sigma}+ 2K\sim I_{k,\sigma}
	\end{equation*}
	Choose \(0 < 2\sigma < c_m\). Multiplying by the integrating factor \(e^{2\sigma\tau}\) and integrating from \(\tau_0\) to \(\tau\), we obtain
\[
I_{k,\sigma}(\tau) \leq \left[ 4 e^{2\sigma\tau_0} I(\tau_0) + \frac{4}{c_m - 2\sigma} e^{-(c_m - 2\sigma)\tau_0} \right] e^{-2\sigma\tau}.
\]
If
\[
I_{k,\sigma}(\tau_0) \leq \frac{d_0}{8} e^{-2\sigma\tau_0},
\]
and choosing \(\tau_0\) sufficiently large so that
\[
\frac{4}{c_m - 2\sigma} e^{-(c_m - 2\sigma)\tau_0} \leq \frac{d_0}{2},
\]
we obtain
\[
I_{k,\sigma}(\tau) \leq \left( \frac{d_0}{2} + \frac{d_0}{2} \right) e^{-2\sigma\tau} = d_0 e^{-2\sigma\tau}.
\]
	This concludes the proof of \eqref{Weighted improved}. $\square$
	\section{$L^{\infty}$ bounds}
	\begin{lemma}[Improved \( L^\infty \) bounds]
		For all \( 0 \leq k \leq m - 2 \),
		\[
		\left\| \frac{\langle Z \rangle^k \nabla^k \tilde{\rho}}{\rho_D} \right\|_{L^\infty} +\left\| \frac{\langle Z \rangle^k \nabla^k \widetilde{\theta}}{\theta_D} \right\|_{L^\infty}
		+ \left\| \langle Z \rangle^{k+(r-1)} \nabla^k \tilde{u} \right\|_{L^\infty(Z \leq Z^*)} \leq d_0,
		\]
		and for all \( 0 \leq k \leq m - 1 \),
		\[
		\left\| \langle Z \rangle^{k+(r-1)} \left\langle \frac{Z}{Z^*} \right\rangle^{-(r-1)} \nabla^k \tilde{u} \right\|_{L^\infty(Z \geq 1)} \leq d_0.
		\]
	\end{lemma}
	
	\noindent
	\textbf{Proof.}
	For any spherically symmetric function \(f\) vanishing at infinity,
	\[
	|f|^2(Z) \lesssim \int_Z^\infty R^{-d} |R\partial_R f|^2 R^{d-1} \, dR + \int_Z^\infty R^{-d} |f|^2 R^{d-1} \, dR.
	\]
	Applying this to
	\[
	f^2=\langle Z\rangle^d
	\chi_k\rho_D^2|\nabla^k\widetilde u|^2,
	\]
	and using the weighted energy bounds, we obtain
	\[
	\begin{aligned}
		\langle Z\rangle^d\chi_k\rho_D^2
		|\nabla^k\widetilde u|^2\lesssim
		\int\chi_{k+1}\rho_D^2
		|\nabla^{k+1}\widetilde u|^2
		+\int\chi_k\rho_D^2
		|\nabla^k\widetilde u|^2\lesssim
		\ d_0e^{-2\sigma\tau},
		\qquad Z\ge1.
	\end{aligned}
	\]
	Recall \eqref{Chi rhoD^2},
	\[
	\langle Z\rangle^d\chi_k\rho_D^2
	\asymp
	\langle Z\rangle^{2k+2(r-1)-2\sigma}
	\left\langle\frac Z{Z^*}\right\rangle^{
		2\sigma-2(r-1)}.
	\]
	Consequently,
	\[
	\begin{aligned}
		\langle Z\rangle^{k+r-1}
		\left\langle\frac Z{Z^*}\right\rangle^{-(r-1)}
		|\nabla^k\widetilde u|\lesssim
		d_0^{1/2}e^{-\sigma\tau}
		\langle Z\rangle^\sigma
		\left\langle\frac Z{Z^*}\right\rangle^{
			-\sigma-(r-1)}\lesssim d_0^{1/2},
		\qquad Z\ge1,
	\end{aligned}
	\]
	where we used
	\[
	\frac{\langle Z\rangle}
	{\langle Z/Z^*\rangle}\le Z^*,
	\qquad
	Z^*=e^\tau.
	\]
	For $1\le Z\le Z^*$,
	\[
	\begin{aligned}
		\langle Z\rangle^{k+r-1}
		|\nabla^k\widetilde u|
		&\lesssim
		d_0^{1/2}e^{-\sigma\tau}
		\langle Z\rangle^\sigma
		\left\langle\frac Z{Z^*}\right\rangle^{
			r-1-\sigma}\\
		&\lesssim d_0^{1/2}.
	\end{aligned}
	\]
	For $Z\ge1$, the velocity pointwise estimates
	follow from the weighted energy bounds for
	$0\le k\le m-1$.
	
	For $Z\le1$, since $d\le3$, the local Sobolev
	bounds for $(\widetilde\rho,\nabla\widetilde\Psi,
	\widetilde\theta)$ and the Sobolev embedding
	\[
	H^2(\mathbb R^d)\hookrightarrow L^\infty(\mathbb R^d)
	\]
	yield
	\[
	\|\nabla^k\widetilde\rho\|_{L^\infty(Z\le1)}
	+\|\nabla^k\widetilde u\|_{L^\infty(Z\le1)}
	+\|\nabla^k\widetilde\theta\|_{L^\infty(Z\le1)}
	\lesssim e^{-c_m\tau},
	\qquad 0\le k\le m-2.
	\]
	
	For $Z\ge 12Z^*$, the exterior estimates give
	\[
	\begin{aligned}
		&\left\|
		\left\langle\frac{Z}{Z^*}\right\rangle^{\frac{\mu}{2}-\sigma}
		\frac{\langle Z\rangle^k\nabla^k\widetilde\rho}{\rho_D}
		\right\|_{L^\infty(Z\ge12Z^*)}
		\le d_0,\\
		&\left\|
		\left\langle\frac{Z}{Z^*}\right\rangle^{\frac{\mu}{2}-\sigma}
		\frac{\langle Z\rangle^k\nabla^k\widetilde\theta}{\theta_D}
		\right\|_{L^\infty(Z\ge12Z^*)}
		\le d_0,
		\qquad 0\le k\le m-2.
	\end{aligned}
	\]
	For $1\le Z\le12Z^*$, the radial Sobolev
	inequality yields
	\[
	\begin{aligned}
		\langle Z\rangle^d\chi_k
		\frac{\rho_D^2}{\theta_D}
		|\nabla^k\widetilde\theta|^2
		\quad\lesssim&
		\left.
		\langle Z\rangle^d\chi_k
		\frac{\rho_D^2}{\theta_D}
		|\nabla^k\widetilde\theta|^2
		\right|_{Z=12Z^*}+
		\int_{Z\le12Z^*}
		\chi_{k+1}\frac{\rho_D^2}{\theta_D}
		|\nabla^{k+1}\widetilde\theta|^2\\
		&+
		\int_{Z\le12Z^*}
		\chi_k\frac{\rho_D^2}{\theta_D}
		|\nabla^k\widetilde\theta|^2,
	\end{aligned}
	\]
	and
	\[
	\begin{aligned}
		\langle Z\rangle^d\chi_k\rho_D^{p-1}
		|\nabla^k\widetilde\rho|^2
	\quad\lesssim	&
		\left.
		\langle Z\rangle^d\chi_k\rho_D^{p-1}
		|\nabla^k\widetilde\rho|^2
		\right|_{Z=12Z^*}\\
		&+
		\int_{Z\le 12Z^*}
		\chi_{k+1}\rho_D^{p-1}
		|\nabla^{k+1}\widetilde\rho|^2+
		\int_{Z\le 12Z^*}
		\chi_k\rho_D^{p-1}
		|\nabla^k\widetilde\rho|^2.
	\end{aligned}
	\]
	By the damped-profile bounds, for
	$1\le Z\le12Z^*$,
	\[
	\begin{aligned}
		\langle Z\rangle^d\chi_k
		\frac{\rho_D^2}{\theta_D}
		&\asymp
		\langle Z\rangle^{2k-2\sigma+4(r-1)}
		\asymp
		\frac{\langle Z\rangle^{2k-2\sigma}}{\theta_D^2},\\
		\langle Z\rangle^d\chi_k\rho_D^{p-1}
		&\asymp
		\langle Z\rangle^{2k-2\sigma+\ell(r-1)}
		\asymp
		\frac{\langle Z\rangle^{2k-2\sigma}}{\rho_D^2}.
	\end{aligned}
	\]
	Using the exterior boundary bounds and \eqref{Weighted improved}, we obtain
	\[
	\begin{aligned}
		\langle Z\rangle^{-2\sigma}
		\left|
		\frac{\langle Z\rangle^k
			\nabla^k\widetilde\theta}{\theta_D}
		\right|^2
		&\lesssim
		(Z^*)^{-2\sigma}d_0
		+e^{-2\sigma\tau}d_0,\\
		\langle Z\rangle^{-2\sigma}
		\left|
		\frac{\langle Z\rangle^k
			\nabla^k\widetilde\rho}{\rho_D}
		\right|^2
		&\lesssim
		(Z^*)^{-2\sigma}d_0
		+e^{-2\sigma\tau}d_0.
	\end{aligned}
	\]
	Since
	\[
	Z^*=e^\tau,\qquad
	\langle Z\rangle\lesssim Z^*,
	\qquad 1\le Z\le12Z^*,
	\]
	it follows that
	\[
	\begin{aligned}
		&\left|
		\frac{\langle Z\rangle^k
			\nabla^k\widetilde\theta}{\theta_D}
		\right|
		+
		\left|
		\frac{\langle Z\rangle^k
			\nabla^k\widetilde\rho}{\rho_D}
		\right|
		\lesssim d_0+\sqrt{d_0},
	\quad 1\le Z\le12Z^*.
	\end{aligned}
	\]
	The conclusion is now a direct consequence of above. $\square$
\section{Control of low Sobolev norms and proof of Theorem 1.1}

We establish the interior low-order Sobolev estimates,
with $m$ the fixed highest derivative order and
$0\le N\le 2k_b$. The hydrodynamic spectral operator
remains unchanged, while the entropy coupling
$\mathcal E_S\bar S$ is included in the forcing term.

For $Z\le 5Z^*$,
\[
\rho_D=\rho_P,\qquad
\Psi_D=\Psi_P,\qquad
\theta_D=\theta_P,
\]
and
\[
\begin{aligned}
	\rho_T&=\rho_P+\bar\rho,
	&\Psi_T&=\Psi_P+\bar\Psi,\quad
	\Phi=\rho_P\bar\Psi,
\end{aligned}
\]
we have $(\bar\rho, \bar\Psi, \bar\theta)=(\tilde\rho, \tilde\Psi, \tilde\theta)$.

\subsection{Exponential decay slightly beyond the light cone}
We use the exponential decay estimate for the linearized hydrodynamic operator~\cite{MRRSII,MRRSNLS} to prove exponential decay for the nonlinear non-isentropic evolution in a region slightly past the light cone.  Let $Z_a$ be as in the spectral theory and set
\[
\widetilde Z_a=\frac{Z_2+Z_a}{2}.
\]
\begin{lemma}[Exponential decay slightly past the light cone]
	For $\tau_0$ sufficiently large and for the non-isentropic initial entropy chosen below,
	\begin{equation}\label{Za estimate}
		\|\nabla\Phi(\tau)\|_{H^{2k_b}(Z\le \widetilde Z_a)}
		+\|\bar\rho(\tau)\|_{H^{2k_b}(Z\le \widetilde Z_a)}
		+\|\bar\theta(\tau)\|_{H^{2k_b}(Z\le \widetilde Z_a)}
		\lesssim e^{-\frac{\delta_g}{2}\tau}.
	\end{equation}
	Also,
	\begin{equation}\label{ S estimate}
		\|\bar S(\tau)\|_{H^{2k_b+10}(Z\le Z_a)}
		\lesssim \varepsilon_S e^{-\frac{2\delta_g}{3}\tau}.
	\end{equation}
\end{lemma}
\begin{proof}
	\textit{Entropy estimate}
	The entropy equation is
	\[
	\partial_\tau\bar S+H_2\Lambda\bar S+2\nabla\bar\Psi\cdot\nabla\bar S=0.
	\]
	For radial solutions,
	\[
	\partial_\tau\bar S+V(\tau,Z)\partial_Z\bar S=0,
	\qquad
	V(\tau,Z)=ZH_2(Z)+2\partial_Z\bar\Psi(\tau,Z).
	\]
	Taking $a>0$ sufficiently small in the spectral
	construction, the profile repulsivity extends to
	$[0,Z_a]$, so that
	\begin{equation}
		H_2+\Lambda H_2
		\ge c_{d,p,r}>0,
		\qquad 0\le Z\le Z_a.
	\end{equation}
	By the repulsive property of the profile and the local bootstrap bound,
	\[
	H_2+\Lambda H_2\ge c_{d,p,r}>0,
	\qquad
	\|\partial_Z^2\bar\Psi\|_{L^\infty(Z\le Z_a)}\le d_{\rm boot},
	\qquad 2d_{\rm boot}\le \frac{c_{d,p,r}}2,
	\]
	hence
	\[
	\partial_ZV
	=H_2+\Lambda H_2+2\partial_Z^2\bar\Psi
	\ge \frac{c_{d,p,r}}2=: \kappa>0.
	\]
	Since $\bar\Psi$ is smooth and radial, $\partial_Z\bar\Psi(\tau,0)=0$, and therefore $V(\tau,0)=0$ and
	\begin{equation}		\label{V positive}
		V(\tau,Z)\ge \kappa Z,
		\qquad 0\le Z\le Z_a.
	\end{equation}
	Let $X_c(s;\tau,Z)$ solve
	\begin{equation}		\label{char}
		\frac{d}{ds}X_c(s;\tau,Z)=V\bigl(s,X_c(s;\tau,Z)\bigr),
		\qquad
		X_c(\tau;\tau,Z)=Z,
	\end{equation}
	and set $X_0(\tau,Z)=X_c(\tau_0;\tau,Z)$,
	then
	\[
	\frac{d}{ds}X_c(s;\tau,Z) \geq \kappa X_c(s;\tau,Z).
	\]
	Multiplied by \(e^{-\kappa s}\), we have
	\[
	\frac{d}{ds}\left( e^{-\kappa s} X_c(s;\tau,Z) \right) = e^{-\kappa s} \left[ V\left( s, X_c(s;\tau,Z) \right) - \kappa X_c(s;\tau,Z) \right] \geq 0.
	\]
	for \(s \leq \tau\),
	\[
	e^{-\kappa s} X_c(s;\tau,Z) \leq e^{-\kappa \tau} X_c(\tau;\tau,Z) = e^{-\kappa \tau} Z.
	\]
	that is
	\[
	0 \leq X_c(s;\tau,Z) \leq Z e^{-\kappa(\tau-s)}.
	\]
	let \(s = \tau_0\), and from the definition of \(X_0\),
	\[
0 \leq X_0(\tau,Z) \leq Z e^{-\kappa(\tau-\tau_0)}.
	\]From \eqref{V positive},
	\begin{equation}		\label{X0}
		0\le X_0(\tau,Z)\le Ze^{-\kappa(\tau-\tau_0)}.
	\end{equation}
	Differentiating \eqref{char} with respect to $Z$ gives
	\[
	\partial_s(\partial_ZX_c)=(\partial_ZV)(s,X_c)\partial_ZX_c,
	\qquad
	\partial_ZX_c(\tau;\tau,Z)=1,
	\]
	so that
	\[
	|\partial_ZX_0(\tau,Z)|
	=\exp\!\left[-\int_{\tau_0}^{\tau}\partial_ZV(s,X_c(s;\tau,Z))\dd s\right]
	\le e^{-\kappa(\tau-\tau_0)}.
	\]
	For the second derivative,
	\[
	\partial_s(\partial_Z^2X_c)
	=(\partial_ZV)\partial_Z^2X_c+(\partial_Z^2V)(\partial_ZX_c)^2,
	\qquad
	\partial_Z^2X_c(\tau;\tau,Z)=0,
	\]
	and variation of constants yields
	\[
	|\partial_Z^2X_0(\tau,Z)|\le C_ae^{-\kappa(\tau-\tau_0)}.
	\]
	On the fixed region \(Z\le Z_a\), the smoothness of the profile, the local
	high Sobolev control, and Sobolev embedding imply
	\[
	\sup_{\tau\in[\tau_0,\tau^*]}
	\|\partial_Z^jV(\tau)\|_{L^\infty(Z\le Z_a)}
	\le C_{j,a},
	\qquad
	2\le j\le 2k_b+10.
	\]
	Using these bounds in the differentiated characteristic equations and
	arguing inductively,
	\begin{equation}		\label{Xj}
		|\partial_Z^jX_0(\tau,Z)|
		\le C_{j,a}e^{-\kappa(\tau-\tau_0)},
		\qquad 1\le j\le 2k_b+10.
	\end{equation}
	Since $\bar S_0$ is smooth and radial, $\partial_Z\bar S_0(0)=0$; together with $\bar S_0(0)=0$,
	\begin{equation}		\label{Sfactor}
		\bar S_0(Z)=Z^2s_0(Z),
		\qquad
		s_0(Z)=\int_0^1(1-t)\bar S_0''(tZ)\dd t.
	\end{equation}
	Along the characteristics,
	\[
	\bar S(\tau,Z)=\bar S_0(X_0(\tau,Z)).
	\]
	For $j=0$, \eqref{X0} and \eqref{Sfactor} give the factor $e^{-2\kappa(\tau-\tau_0)}$.  For $j\ge1$, Fa\`a di Bruno's formula gives
	\[
	\partial_Z^j\bar S
	=\sum_{\ell=1}^{j}\bar S_0^{(\ell)}(X_0)
	\sum_{\substack{m_1+\cdots+m_\ell=j\\m_i\ge1}}
	C_{j,\ell,\bm m}\prod_{i=1}^{\ell}\partial_Z^{m_i}X_0.
	\]
	If $\ell\ge2$, \eqref{Xj} gives two factors of $e^{-\kappa(\tau-\tau_0)}$; if $\ell=1$, then
	$|\bar S_0'(X_0)|\le C_a|X_0|\|\bar S_0\|_{C^2}$ and \eqref{X0}, \eqref{Xj} give the same gain.  Hence
	\begin{equation}		\label{SHK}
			\begin{aligned}
			\|\bar{S}(\tau)\|_{H^{2k_b+10}(Z \le Z_a)}
			&\le C_a e^{-2\kappa(\tau-\tau_0)} \|\bar{S}_0\|_{H^m(Z \le Z_a)} \\
			&\le C_a \varepsilon_S e^{-2\kappa(\tau-\tau_0)} e^{-\frac{2\delta_g}{3}\tau_0} \\
			&= C_a \varepsilon_S e^{-\frac{2\delta_g}{3}\tau} e^{-2\left(\kappa-\frac{\delta_g}{3}\right)(\tau-\tau_0)}.
		\end{aligned}
	\end{equation}
	Since $\bar S$ is smooth and radial, its odd radial
	derivatives vanish at the origin. By radial Taylor
	expansion, the preceding derivative estimates also
	hold in the standard Cartesian $H^{2k_b+10}(B_{Z_a})$
	norm. Taking $\delta_g/3\le\kappa$, we obtain
	\[
	\|\bar{S}(\tau)\|_{H^{2k_b+10}(Z \le Z_a)} \le C_a \varepsilon_S e^{-\frac{2\delta_g}{3}\tau} \lesssim \varepsilon_S e^{-\frac{2\delta_g}{3}\tau}.
	\]
	Recall
	\[
	\cK_Pf(Z)=\frac1{C_v}\int_0^Z
	\Big[(p+1)\rho_P^{p-2}\rho_P'f+\rho_P^{p-1}\partial_\zeta f\Big](\zeta)\dd\zeta,
	\qquad
	\cB_Pf=\rho_P\cK_Pf,
	\]
	and
	\[
	D_P=H_1+H_2\frac{\Lambda Q_P}{Q_P},
	\qquad
	\cE_Sf=D_P(\cB_Pf)-H_2\Lambda(\cB_Pf)+\cB_P(H_2\Lambda f).
	\]
	Since $f(0)=0$, integration by parts gives
	\[
	\cK_Pf(Z)=\frac1{C_v}\left[\rho_P^{p-1}(Z)f(Z)
	+2\int_0^Z\rho_P^{p-2}\rho_P'f\dd\zeta\right].
	\]
	All profile coefficients are smooth on $Z\le Z_a$, and therefore
	\[
	\|\cE_Sf\|_{H^s(Z\le Z_a)}\le C_a\|f\|_{H^{s+1}(Z\le Z_a)}.
	\]
	Thus
	\begin{equation}\label{GS}
		\|\cE_S\bar S(\tau)\|_{H^{2k_b}}
		\le C_a\varepsilon_S e^{-\frac{2\delta_g}{3}\tau}.
	\end{equation}

	\noindent\textit{Step 1. Estimate for the forcing.}
	Fix $Z_0>Z_a$. Interpolating \eqref{low sobolev boots} with the highest-order energy estimate \eqref{Highest energy },
	for $m$ sufficiently large, yields
	\[
	\begin{aligned}
		&\|\bar\rho\|_{H^{2k_b+10}(Z\le Z_0)}
		+\|\nabla\bar\Psi\|_{H^{2k_b+10}(Z\le Z_0)}
		+\|\bar\theta\|_{H^{2k_b+10}(Z\le Z_0)}\\
		&\qquad\le
		C_m e^{-\left(\frac38-\frac1{100}\right)\delta_g\tau}
		\le e^{-\left(\frac38-\frac1{50}\right)\delta_g\tau}.
	\end{aligned}
	\]
	The entropy estimate gives
	\[
	\|\bar S(\tau)\|_{H^{2k_b+10}(Z\le Z_a)}
	\le C_a\varepsilon_S e^{-\frac{2\delta_g}{3}\tau}.
	\]
	Recall
	\[
	\begin{aligned}
		G_\rho
		&=-\bar\rho\Delta\bar\Psi
		-2\nabla\bar\rho\cdot\nabla\bar\Psi,\\
		G_\Phi
		&=-\rho_P\bigl(|\nabla\bar\Psi|^2+NL_P\bigr),\\
		G_S
		&=-2\nabla\bar\Psi\cdot\nabla\bar S.
	\end{aligned}
	\]
	Moreover,
	\[
	\begin{aligned}
		G_\Theta
		={}&\partial_\tau G_\Phi-D_PG_\Phi
		+H_2\Lambda G_\Phi-(p-1)Q_PG_\rho-\mathcal B_PG_S.
	\end{aligned}
	\]
	By the evolution equations and the algebra
	property of $H^{2k_b}$,
	\[
	\begin{aligned}
		&\|\partial_\tau G_\Phi\|_{H^{2k_b+5}(Z\le Z_a)}
		+\|G_\rho\|_{H^{2k_b+5}(Z\le Z_a)}\\
		&\quad+
		\|G_\Phi\|_{H^{2k_b+5}(Z\le Z_a)}
		+\|G_S\|_{H^{2k_b+5}(Z\le Z_a)}\\
		&\lesssim
		\Bigl(
		\|\bar\rho\|_{H^{2k_b+10}(Z\le Z_0)}
		+\|\bar\Psi\|_{H^{2k_b+10}(Z\le Z_0)}
		+\|\bar S\|_{H^{2k_b+10}(Z\le Z_a)}
		\Bigr)^2\\
		&\lesssim e^{-\left(\frac34-\frac1{20}\right)\delta_g\tau}.
	\end{aligned}
	\]
	Consequently,
	\[
	\|G_\Theta\|_{H^{2k_b}(Z\le Z_a)}
	\lesssim e^{-\frac7{10}\delta_g\tau}.
	\]
	Since
	\[
	\frac7{10}=\frac23+\frac1{30},
	\]
	taking $\tau_0$ sufficiently large gives
	\[
	\left\|
	\begin{pmatrix}
		0\\G_\Theta(\tau)
	\end{pmatrix}
	\right\|_{\mathbb H_{2k_b}}
	\le\frac14e^{-\frac{2\delta_g}{3}\tau}.
	\]
	Choosing $\varepsilon_S$ sufficiently small,
	the entropy forcing satisfies
	\[
	\left\|
	\begin{pmatrix}
		0\\\mathcal E_S\bar S(\tau)
	\end{pmatrix}
	\right\|_{\mathbb H_{2k_b}}
	\le\frac14e^{-\frac{2\delta_g}{3}\tau}.
	\]
	Thus
	\begin{equation}\label{Forcing-improved}
		\left\|
		\begin{pmatrix}
			0\\\mathcal E_S\bar S(\tau)+G_\Theta(\tau)
		\end{pmatrix}
		\right\|_{\mathbb H_{2k_b}}
		\lesssim\frac12e^{-\frac{2\delta_g}{3}\tau}.
	\end{equation}

	\noindent\textit{Step 2. Semigroup decay in $X$ variables.}
	Recall
	\begin{equation}\label{Theta}
			X=(\Phi,\Theta),\qquad
		\Phi=\rho_P\bar\Psi,\qquad
		\Theta=\partial_\tau\Phi+aH_2\Lambda\Phi.
	\end{equation}
	The evolution equation is
	\[
	\partial_\tau X
	=\mathcal M_hX+
	\begin{pmatrix}
		0\\
		\mathcal E_S\bar S+G_\Theta
	\end{pmatrix}.
	\]
	On the maximal bootstrap interval
	$[\tau_0,\tau^*)$, Step 1 gives
	\[
	\left\|
	\begin{pmatrix}
		0\\
		\mathcal E_S\bar S(\tau)+G_\Theta(\tau)
	\end{pmatrix}
	\right\|_{\mathbb H_{2k_b}}
	\le\frac12e^{-\frac{2\delta_g}{3}\tau},
	\qquad \tau\in[\tau_0,\tau^*).
	\]
	Let $P$ be the unstable spectral projection.
	The initial data satisfy
	\[
	\|(I-P)X(\tau_0)\|_{\mathbb H_{2k_b}}
	\le e^{-\frac{\delta_g}{2}\tau_0}, \quad \|PX(\tau_0)\|_{\mathbb H_{2k_b}}
	\le e^{-\frac{3\delta_g}{5}\tau_0}.
	\]
		Finally, for any fixed $\Gamma>0$,
	\cite[Lemma~3.6]{MRRSII} applies to the finite-dimensional
	unstable evolution, provided $\tau_0$
	is sufficiently large and the forcing estimate \eqref{Forcing-improved}, such that
	\[
	\|PX(\tau)\|_{\mathbb H_{2k_b}}
	\le e^{-\frac{\delta_g}{2}\tau},
	\qquad \tau\in[\tau_0,\tau_0+\Gamma).
	\]
Together with the strict improvement of the remaining
bootstrap bounds established in \eqref{Low-sobolev-improved }, this yields
\[
\tau^*\ge\tau_0+\Gamma.
\]
	By the stable semigroup estimate and
	Duhamel's formula,
	\[
	\begin{aligned}
		\|(I-P)X(\tau)\|_{\mathbb H_{2k_b}}
		&\lesssim
		e^{-\frac{\delta_g}{2}(\tau-\tau_0)}
		\|(I-P)X(\tau_0)\|_{\mathbb H_{2k_b}}+
		\int_{\tau_0}^{\tau}
		e^{-\frac{\delta_g}{2}(\tau-s)}
		e^{-\frac{2\delta_g}{3}s}\,ds\\
		&\lesssim
		e^{-\frac{\delta_g}{2}\tau}
		\left(
		1+\int_{\tau_0}^{\tau}
		e^{-\frac{\delta_g}{6}s}\,ds
		\right)\\
		&\lesssim e^{-\frac{\delta_g}{2}\tau},
		\qquad \tau\in[\tau_0,\tau^*).
	\end{aligned}
	\]
	Combining the stable and unstable estimates,
	\begin{equation}\label{X-decay}
		\|X(\tau)\|_{\mathbb H_{2k_b}}
		\lesssim e^{-\frac{\delta_g}{2}\tau},
		\qquad \tau\in[\tau_0,\tau^*).
	\end{equation}

\noindent\textit{Step 3. Decay of the perturbation variables.}
On $Z\le\widetilde Z_a=(Z_2+Z_a)/2<Z_a$, recall
\[
\bar\Psi=\frac{\Phi}{\rho_P}.
\]
Moreover,
\[
\begin{aligned}
	(p-1)Q_P\bar\rho
	={}&-\Theta-(1-a)H_2\Lambda\Phi
	+\bigl(H_1-(r-2)\bigr)\Phi\\
	&-\mathcal B_P\bar S+G_\Phi.
\end{aligned}
\]
By the local coercivity of the spectral norm,
\[
\begin{aligned}
	&\|\bar\rho\|_{H^{2k_b}(Z\le\widetilde Z_a)}
	+\|\bar\Psi\|_{H^{2k_b+1}(Z\le\widetilde Z_a)}\\
	\qquad\lesssim&
	\|X\|_{\mathbb H_{2k_b}}
	+\|\bar S\|_{H^{2k_b+1}(Z\le\widetilde Z_a)}
	+\|G_\Phi\|_{H^{2k_b}(Z\le\widetilde Z_a)}.
\end{aligned}
\]
Since
\[
G_\Phi=-\rho_P\bigl(|\nabla\bar\Psi|^2+NL_P\bigr),
\]
the pressure remainder estimates and the algebra
property of $H^{2k_b}$ give
\[
\begin{aligned}
	\|G_\Phi\|_{H^{2k_b}(Z\le\widetilde Z_a)}
	\lesssim{}&
	\|\nabla\bar\Psi\|_{H^{2k_b}(Z\le\widetilde Z_a)}^2
	+\|\bar\rho\|_{H^{2k_b}(Z\le\widetilde Z_a)}^2\\
	&+\|\bar S\|_{H^{2k_b+1}(Z\le\widetilde Z_a)}^2.
\end{aligned}
\]
Taking $\tau_0$ sufficiently large, the quadratic
terms are absorbed by the bootstrap smallness.
By the definition of $X$ and the relation
\eqref{Theta},
\[
\begin{aligned}
	\|X(\tau_0)\|_{\mathbb H_{2k_b}}
	\lesssim{}&
	\|\bar\Psi(\tau_0)\|_{H^{2k_b+1}(Z\le\widehat Z)}
	+\|\bar\rho(\tau_0)\|_{H^{2k_b}(Z\le\widehat Z)}\\
	&+\|\bar S(\tau_0)\|_{H^{2k_b+1}(Z\le\widehat Z)}
	+\|G_\Phi(\tau_0)\|_{H^{2k_b}(Z\le\widehat Z)}\\
	\lesssim& e^{-\frac{\delta_g}{2}\tau_0},
\end{aligned}
\]
The entropy estimate and \eqref{X-decay} therefore yield
\begin{equation}\label{local-hydrodynamic-decay}
	\|\bar\rho(\tau)\|_{H^{2k_b}(Z\le\widetilde Z_a)}
	+\|\bar\Psi(\tau)\|_{H^{2k_b+1}(Z\le\widetilde Z_a)}
	\lesssim e^{-\frac{\delta_g}{2}\tau}.
\end{equation}
The temperature is recovered from
\[
\bar\theta
=\theta_P\left[
e^{\bar S/C_v}
\left(1+\frac{\bar\rho}{\rho_P}\right)^{p-1}
-1
\right].
\]
Thus, by the composition estimates,
\begin{equation}\label{local-temperature-decay}
	\begin{aligned}
		\|\bar\theta(\tau)\|_{H^{2k_b}(Z\le\widetilde Z_a)}
		&\lesssim
		\|\bar\rho(\tau)\|_{H^{2k_b}(Z\le\widetilde Z_a)}
		+\|\bar S(\tau)\|_{H^{2k_b}(Z\le\widetilde Z_a)}\\
		&\lesssim e^{-\frac{\delta_g}{2}\tau}.
	\end{aligned}
\end{equation}
These estimates remain conditional on the forcing
bound used in Step~1.
\end{proof}

\subsection{Weighted decay for low-order derivatives}
We extend the local exponential decay beyond the sonic cone
$Z=Z_2$ to a weighted Sobolev estimate, thereby closing
the remaining bootstrap \eqref{low sobolev boots}.
\begin{lemma}[Weighted Sobolev decay]
	\label{lem:weighted-sobolev-decay}
	Let $0\le N\le 2k_b$ and define $\nu_0
	=\frac{\delta_g}{2}-\frac{2(r-1)}{p-1}$
	\begin{equation}
		\label{Zeta N definition}
		\begin{aligned}
			\xi_{\nu_0,N}(\tau,Z)
			=\frac{1}{
				\langle Z\rangle^{d-2(r-1)+2(\nu_0-N)}
			}
			\zeta\left(\frac{Z}{Z^*}\right),
			\qquad Z^*=e^\tau,
		\end{aligned}
	\end{equation}
	where $\zeta\in C^\infty([0,\infty))$ satisfies
	\[
	0\le\zeta\le1,\qquad
	\zeta(s)=
	\begin{cases}
		1, & 0\le s\le2,\\
		0, & s\ge3.
	\end{cases}
	\]
	Then, for all $\tau\in[\tau_0,\tau^*]$,
	\begin{equation}
		\label{Low-sobolev-improved }
		\begin{aligned}
			&\sum_{N=0}^{2k_b}
			\int_{\mathbb R^d}\xi_{\nu_0,N}
			\Bigg[
			2\theta_P|\partial^N\bar\rho|^2
			+|\nabla\partial^N\Phi|^2
			+\frac{\rho_P^2}{(p-1)\theta_P}
			|\partial^N\bar\theta|^2
			\Bigg]\,dZ
			\le C e^{-\frac{4\delta_g}{5}\tau}.
		\end{aligned}
	\end{equation}
\end{lemma}

\noindent
	\textbf{Proof.}
	
	\noindent\textit{Step 1: Localized energy identity.}
	For each integer $N\geq 0$, set
	\[
	\bar{\rho}_N = \partial_i^N \bar{\rho}, \quad \Phi_N = \partial_i^N \Phi, \quad \bar{\theta}_N = \partial_i^N \bar{\theta}.
	\]
 	We recall \eqref{H1} and \eqref{H1 ESTIMATE},  commuting \eqref{Bar perturbation temperature} with \(\partial_i^N\), we obtain
	\[
	\begin{cases}
		\partial_\tau \bar{\rho}_N = H_1 \bar{\rho}_N - H_2 (N + \Lambda) \bar{\rho}_N - \Delta \Phi_N + \partial_i^N G_\rho + E_{N,\rho}, \\[6pt]
		\partial_\tau \Phi_N = -2 \theta_P \bar{\rho}_N - \rho_P \bar{\theta}_N - H_2 (N + \Lambda) \Phi_N + (H_1 - (r - 2)) \Phi_N + \partial_i^N G_\Phi^\theta + E_{N,\Phi}, \\[6pt]
		\partial_\tau \bar{\theta}_N = -H_2 (N + \Lambda) \bar{\theta}_N + (p - 1) H_1 \bar{\theta}_N - (p - 1) \frac{\theta_P}{\rho_P} \Delta \Phi_N + \partial_i^N G_\theta + E_{N,\theta}.
	\end{cases}
	\]
	where
	\begin{equation}\label{E}
		\left\{
		\begin{aligned}
			E_{N,\rho}
			={}&[\partial_i^N,H_1]\bar\rho
			-[\partial_i^N,H_2]\Lambda\bar\rho
			+\partial_i^N(H_3\Phi),\\[2mm]
			E_{N,\Phi}
			={}&-\mathcal R_{\rho,N}
			-\mathcal R_{\theta,N}
			-[\partial_i^N,H_2]\Lambda\Phi
			+[\partial_i^N,H_1]\Phi,\\[2mm]
			\mathcal R_{\rho,N}
			:={}&\partial_i^N
			(\rho_P\mathcal L_\rho\bar\rho)
			-2\theta_P\bar\rho_N,\\[2mm]
			\mathcal R_{\theta,N}
			:={}&\partial_i^N
			(\rho_P\mathcal K_\theta\bar\theta)
			-\rho_P\bar\theta_N,\\[2mm]
			E_{N,\theta}
			={}&-[\partial_i^N,H_2]\Lambda\bar\theta
			-[\partial_i^N,H_\theta]\bar\theta
			-R_{\theta\Phi,N},\\[2mm]
			R_{\theta\Phi,N}
			:={}&2\partial_i^N(\nabla\bar\Psi\cdot\nabla\theta_P)
			+(p-1)\partial_i^N(\theta_P\Delta\bar\Psi)
			-(p-1)\frac{\theta_P}{\rho_P}\Delta\Phi_N.
		\end{aligned}
		\right.
	\end{equation}
	and
		\[
	\left\{
	\begin{aligned}
		\mathcal L_\rho f
		&=2\int_0^Z
		\theta_P(\zeta)
		\partial_\zeta
		\left(\frac{f}{\rho_P}\right)(\zeta)
		\,d\zeta,\\[2mm]
		\mathcal K_\theta g
		&=\frac{p+1}{p-1}g(0)
		+\int_0^Z
		\left[
		\partial_\zeta g
		+2\frac{\partial_\zeta\rho_P}{\rho_P}g
		\right](\zeta)\,d\zeta.
	\end{aligned}
	\right.
	\]
	In particular,
	\begin{equation*}
		\begin{aligned}
			E_{0,\Phi}(Z)&= -\rho_P \mathcal{L}_{\rho}\bar{\rho} + 2\theta_P\bar{\rho} - \rho_P \mathcal{K}_{\theta}\bar{\theta} + \rho_P\bar{\theta}\\
			&=2\rho_P(Z)
			\Bigg[
			\frac{\theta_P(0)}{\rho_P(0)}\bar\rho(0)
			-\frac{\bar\theta(0)}{p-1}+\int_0^Z
			\left(
			\frac{\theta_P'(s)}{\rho_P(s)}\bar\rho(s)
			-\frac{\rho_P'(s)}{\rho_P(s)}\bar\theta(s)
			\right)\,ds
			\Bigg],\\[2mm]
			\partial_ZE_{0,\Phi}
			&=
			\frac{\rho_P'}{\rho_P}E_{0,\Phi}
			+2\theta_P'\bar\rho
			-2\rho_P'\bar\theta.
		\end{aligned}
	\end{equation*}
By the definition of $E_{0,\Phi}$ and
the commutator identity, we obtain
\begin{equation}\label{EN}
	\begin{aligned}
		E_{N,\Phi}
		=\partial_i^N E_{0,\Phi}
		-2[\partial_i^N,\theta_P]\bar\rho
		-[\partial_i^N,\rho_P]\bar\theta
		-[\partial_i^N,H_2]\Lambda\Phi
		+[\partial_i^N,H_1]\Phi.
	\end{aligned}
\end{equation}
Consequently, the profile derivative bounds give
\begin{equation*}
	\begin{aligned}
		|E_{N,\rho}|
		\lesssim{}&
		\sum_{j=0}^{N}
		\frac{|\partial^j\bar\rho|}
		{\langle Z\rangle^{N-j+\omega}}
		+
		\sum_{j=0}^{N}
		\frac{|\partial^j\Phi|}
		{\langle Z\rangle^{N-j+2}},
		\\[3mm]
		\left|
		\nabla E_{N,\Phi}
		-\partial_i^N\nabla E_{0,\Phi}
		\right|
		\lesssim{}&
		\theta_P\sum_{j=0}^{N}
		\frac{|\partial^j\bar\rho|}
		{\langle Z\rangle^{N-j+1}}+\rho_P\sum_{j=0}^{N}
		\frac{|\partial^j\bar\theta|}
		{\langle Z\rangle^{N-j+1}}+\sum_{j=0}^{N+1}
		\frac{|\partial^j\Phi|}
		{\langle Z\rangle^{N-j+1+\omega}},
		\\[3mm]
		|E_{N,\theta}|
		\lesssim{}&
		\sum_{j=0}^{N}
		\frac{|\partial^j\bar\theta|}
		{\langle Z\rangle^{N-j+\omega}}
		+
		\frac{\theta_P}{\rho_P}
		\sum_{j=0}^{N+1}
		\frac{|\partial^j\Phi|}
		{\langle Z\rangle^{N-j+2}}.
	\end{aligned}
\end{equation*}
	Let $\chi=\chi(\tau,Z)$ be a smooth, compactly supported,
	spherically symmetric weight function, we can derive the  energy identity:
	\begin{align*}
		&\quad\frac{1}{2} \frac{d}{d\tau} \int \chi \left[ 2\theta_P \bar{\rho}_N^2 + |\nabla \Phi_N|^2 + \frac{\rho_P^2}{(p-1)\theta_P} \bar{\theta}_N^2 \right]\\
		&= \frac{1}{2} \int (\partial_\tau \chi) \left[ 2\theta_P \bar{\rho}_N^2 + |\nabla \Phi_N|^2 + \frac{\rho_P^2}{(p-1)\theta_P} \bar{\theta}_N^2 \right] \\
		&\quad + 2 \int \chi \theta_P \bar{\rho}_N \left[ H_1 \bar{\rho}_N - H_2 (N + \Lambda) \bar{\rho}_N - \Delta \Phi_N + \partial_i^N G_\rho + E_{N,\rho} \right] \\
		&\quad + \int \chi \nabla \Phi_N \cdot \nabla \left[ -2\theta_P \bar{\rho}_N - \rho_P \bar{\theta}_N - H_2 (N + \Lambda) \Phi_N \right. \\
		&\qquad \left. + (H_1 - (r-2)) \Phi_N + \partial_i^N G_\Phi^\theta + E_{N,\Phi} \right] \\
		&\quad + \int \chi \frac{\rho_P^2}{(p-1)\theta_P} \bar{\theta}_N \left[ -H_2 (N + \Lambda) \bar{\theta}_N + (p-1)H_1 \bar{\theta}_N \right. \\
		&\qquad \left. - (p-1) \frac{\theta_P}{\rho_P} \Delta \Phi_N + \partial_i^N G_\theta + E_{N,\theta} \right]\\
			&= \frac{1}{2} \int (\partial_\tau \chi) \left[ 2\theta_P \bar{\rho}_N^2 + |\nabla \Phi_N|^2 + \frac{\rho_P^2}{(p-1)\theta_P} \bar{\theta}_N^2 \right] \\
		&\quad + 2 \int \theta_P \bar{\rho}_N \chi \Big[ H_1 \bar{\rho}_N - H_2 (N + \Lambda) \bar{\rho}_N + \partial_i^N G_\rho + E_{N,\rho} \Big] \\
		&\quad + \int \chi \nabla \Phi_N \cdot \nabla \Big[ -H_2 (N + \Lambda) \Phi_N + (H_1 - (r-2)) \Phi_N + \partial_i^N G_\Phi^\theta + E_{N,\Phi} \Big] \\
		&\quad + \int \chi \frac{\rho_P^2}{(p-1)\theta_P} \bar{\theta}_N \Big[ -H_2 (N + \Lambda) \bar{\theta}_N + (p-1)H_1 \bar{\theta}_N + \partial_i^N G_\theta + E_{N,\theta} \Big] \\
		&\quad + \int (2\theta_P \bar{\rho}_N + \rho_P \bar{\theta}_N) \nabla \chi \cdot \nabla \Phi_N.
	\end{align*}

\noindent\textit{$\bar{\rho}_N$ term}
We set $w>0$ as a small universal constant,
	\[
	\begin{aligned}
		&2 \int \theta_P \chi \bar{\rho}_N \left[ H_1 \bar{\rho}_N - H_2 (N + \Lambda) \bar{\rho}_N \right]\\
		&= -\int 2\theta_P \chi \bar{\rho}_N^2 \left[ \left( N - \frac{d}{2} + r - 1 \right) + \frac{2(r-1)}{p-1} + O\left(\frac{1}{\langle Z \rangle^\omega} \right) \right] \\
		&+ \frac{1}{2} \int 2\theta_P \bar{\rho}_N^2 H_2 \Lambda \chi.
	\end{aligned}
	\]
	\medskip
\noindent\textit{$\Phi_N$ term}
	\[
	\begin{aligned}
		\int \chi \nabla \Phi_N \cdot \nabla \left[ (-mH_2 + H_1 - (r-2)) \Phi_N \right]
		&= -\left[ (N+r-2) + \frac{2(r-1)}{p-1} \right] \int \chi |\nabla \Phi_N|^2 \\
		&\quad + O\left( \int \frac{\chi}{\langle Z \rangle^\omega} \left[ |\nabla \Phi_N|^2 + \frac{\Phi_N^2}{\langle Z \rangle^2} \right] \right).
	\end{aligned}
	\]
Recall \eqref{Pohozaev}, taking \( F = \chi H_2 (Z_1, \dots, Z_d) \) in the above:
\[
	\begin{aligned}
		&\quad- \int \chi \nabla \Phi_N \cdot \nabla (H_2 \Lambda \Phi_N)\\
		&= \int H_2 \Lambda \Phi_N [\chi \Delta \Phi_N + \nabla \chi \cdot \nabla \Phi_N] \\
		&= - \sum_{i,j=1}^d \int \partial_i F_j \, \partial_i \Phi_N \, \partial_j \Phi_N + \frac{1}{2} \int |\nabla \Phi_N|^2 \nabla \cdot F + \int H_2 \Lambda \Phi_N \, \nabla \chi \cdot \nabla \Phi_N \\
		&= \sum_{i,j=1}^d \partial_i \Phi_N \, \partial_j \Phi_N \left[ - \partial_i (\chi H_2 Z_j) + H_2 Z_j \partial_i \chi \right] + \frac{1}{2} \int |\nabla \Phi_N|^2 \chi H_2 \left[ d + \frac{\Lambda \chi}{\chi} + \frac{\Lambda H_2}{H_2} \right] \\
		&= \frac{(d-2)}{2} \int \chi |\nabla \Phi_N|^2 + \frac{1}{2} \int H_2 \Lambda \chi |\nabla \Phi_N|^2 + O\left( \int \frac{\chi}{\langle Z \rangle^\omega} |\nabla \Phi_N|^2 \right).
	\end{aligned}
	\]
	\medskip
\noindent\textit{$\bar{\theta}_N$ term} Integrating by parts and using \eqref{H1 ESTIMATE}
	\[
	\begin{aligned}
		- \int \chi \frac{\rho_P^2}{(p-1)\theta_P} H_2 \bar{\theta}_N \Lambda \bar{\theta}_N
		&= \frac{1}{2} \int \chi \frac{\rho_P^2}{(p-1)\theta_P} H_2 \bar{\theta}_N^2
		\left[ d + 2 \frac{\Lambda \rho_P}{\rho_P} - \frac{\Lambda \theta_P}{\theta_P} + \frac{\Lambda H_2}{H_2} + \frac{\Lambda \chi}{\chi} \right] \\
		&= \frac{1}{2} \int \chi \frac{\rho_P^2}{(p-1)\theta_P} \bar{\theta}_N^2 \left[ d + 2(r-1) - \frac{4(r-1)}{p-1} + O\left(\frac{1}{\langle Z \rangle^\omega} \right) \right] \\
		&\quad + \frac{1}{2} \int \frac{\rho_P^2}{(p-1)\theta_P} H_2 \Lambda \chi \bar{\theta}_N^2.
	\end{aligned}
	\]
	Then, using \eqref{H1 ESTIMATE}
	\[
	\begin{aligned}
		&\quad\int \chi \frac{\rho_P^2}{(p-1)\theta_P} \bar{\theta}_N \left[ -H_2(N+\Lambda) \bar{\theta}_N + (p-1)H_1 \bar{\theta}_N \right]\\
		&= -\int \chi \frac{\rho_P^2}{(p-1)\theta_P} \bar{\theta}_N^2 \left[ \left( N - \frac{d}{2} + r - 1 \right) + \frac{2(r-1)}{p-1} + O\left(\frac{1}{\langle Z \rangle^\omega}\right) \right] \\
		&\quad + \frac{1}{2} \int \frac{\rho_P^2}{(p-1)\theta_P} H_2 \Lambda \chi \bar{\theta}_N^2.
	\end{aligned}
	\]

	Combining the preceding identities with \eqref{E}, then, for some universal  constant $w>0$, we have

	\begin{align}\label{Energy sobolev}
		&\quad\frac{1}{2} \frac{d}{d\tau} \left\{ \int \chi \left[ 2\theta_P \bar{\rho}_N^2 + |\nabla \Phi_N|^2 + \frac{\rho_P^2}{(p-1)\theta_P} \bar{\theta}_N^2 \right] \right\}\notag\\
		&= - \int \chi \left[ 2\theta_P \bar{\rho}_N^2 + |\nabla \Phi_N|^2 + \frac{\rho_P^2}{(p-1)\theta_P} \bar{\theta}_N^2 \right]\notag \\
		&\quad \times \left[ \left( N - \frac{d}{2} + r - 1 \right) + \frac{2(r-1)}{p-1} + O\left( \frac{1}{\langle Z \rangle^\omega} \right) \right] \notag\\
		&\quad + \frac{1}{2} \int 2\theta_P \bar{\rho}_N^2 \left[ \partial_\tau \chi + H_2 \Lambda \chi \right] + \frac{1}{2} \int |\nabla \Phi_N|^2 \left[ \partial_\tau \chi + H_2 \Lambda \chi \right]\notag \\
		&\quad + \frac{1}{2} \int \frac{\rho_P^2}{(p-1)\theta_P} \bar{\theta}_N^2 \left[ \partial_\tau \chi + H_2 \Lambda \chi \right] + \int (2\theta_P \bar{\rho}_N + \rho_P \bar{\theta}_N) \nabla \chi \cdot \nabla \Phi_N \notag\\
		&\quad + O\Bigg( \int \chi \Bigg[ \sum_{j=0}^{N+1} \frac{|\partial^j \Phi|^2}{\langle Z \rangle^{2(N+1-j)+\omega}} + \sum_{j=0}^{N} \frac{\theta_P |\partial^j \bar{\rho}|^2}{\langle Z \rangle^{2(N-j)+\omega}} + \sum_{j=0}^{N} \frac{\rho_P^2}{(p-1)\theta_P} \frac{|\partial^j \bar{\theta}|^2}{\langle Z \rangle^{2(N-j)+\omega}} \Bigg] \Bigg) \notag\\
			&\quad+
		\int\chi\nabla\Phi_N\cdot
		\partial_i^N\nabla E_{0,\Phi}\notag\\
		&\quad + 2 \int \chi \theta_P \bar{\rho}_N \, \partial_i^N G_\rho + \int \chi \nabla \Phi_N \cdot \nabla \partial_i^N G_\Phi^\theta+ \int \chi \frac{\rho_P^2}{(p-1)\theta_P} \bar{\theta}_N \, \partial_i^N G_\theta.
	\end{align}

	\noindent\textit{Step 2. Nonlinear and source terms.} We claim the bound for \( \chi = \xi_{\nu_0, N} \):
	\begin{equation}\label{G weighted }
		\begin{aligned}
			&\sum_{N=0}^{2k_b} \sum_{i=1}^d \left[ \int \xi_{\nu_0, N} \left| \nabla \partial_i^N G_\Phi^\theta \right|^2 + \int 2\theta_P \xi_{\nu_0, N} |\partial_i^N G_\rho|^2 \right. \left. + \int \frac{\rho_P^2}{(p-1)\theta_P} \xi_{\nu_0, N} |\partial_i^N G_\theta|^2 \right] \\
			\lesssim & \sum_{N=0}^{2k_b} \sum_{i=1}^d \int \xi_{\nu_0+1, N} \left[ 2\theta_P |\bar{\rho}_N|^2 + |\nabla \Phi_N|^2 + \frac{\rho_P^2}{(p-1)\theta_P} |\bar{\theta}_N|^2 \right].
		\end{aligned}
	\end{equation}

	\medskip
\noindent\textit{$G_\rho$ term} Recall \eqref{G},
then, we compute
\[|\partial^m G_\rho|^2 \lesssim \sum_{j_1+j_2=N+2, j_2 \geq 1} |\partial^{j_1} \bar{\rho}|^2 |\partial^{j_2} \bar{\Psi}|^2.\]
By using \eqref{point},
	\[
|\partial^{j_1} \bar{\rho}| \lesssim \frac{1}{\langle Z \rangle^{j_1+\frac{2(r-1)}{p-1}}},\quad |\partial^{j_2} \bar{\Psi}| \lesssim \frac{1}{\langle Z \rangle^{j_2+r-2}}\ \quad Z \leq 3Z^*.
\]
Moreover, we can derive
\begin{equation}\label{N qiuhe}
	|Z^N \partial^N \bar{\rho}| \lesssim \sum_{j=1}^N Z^N \frac{|\partial_Z^j \bar{\rho}|}{Z^{N-j}} \lesssim \sum_{j=1}^N Z^j |\partial_Z^j \bar{\rho}|,
\end{equation}

\noindent
	Case 1: \( j_1 \leq 2k_b \). Using \eqref{N qiuhe}
	\[
	\begin{aligned}
		\int \left| 2\theta_P \xi_{\nu_0, N} |\partial^{j_1} \bar{\rho}|^2 |\partial^{j_2} \bar{\Psi}|^2 \right|
		&\lesssim \int 2\theta_P \xi_{\nu_0,N} \frac{|\partial^{j_1} \bar{\rho}|^2}{\langle Z \rangle^{2(j_2+r-2)}} \\
		&\lesssim \int 2\theta_P \xi_{\nu_0+1, j_1} |\partial^{j_1} \bar{\rho}|^2\\
		&\lesssim \sum_{N=0}^{2k_b} \sum_{i=1}^d \int \xi_{\nu_0+1,N} \left[ 2\theta_P |\bar{\rho}_N|^2 + |\nabla \Phi_N|^2 + |\nabla \Phi_N|^2 + \frac{\rho_P^2}{(p-1)\theta_P} |\bar{\theta}_N|^2 \right].
	\end{aligned}
	\]
	Case 2: \( j_1 = N + 1, \, j_2 = 1 \). From \eqref{point}
	\[
	|\partial^{N+1} \bar{\rho}| \lesssim \frac{\rho_P}{\langle Z \rangle^{N+1}}.
	\]
	Hence,
	\[
	\begin{aligned}
			\int 2\theta_P \xi_{\nu_0,N} |\partial^{N+1} \bar{\rho}|^2 |\nabla \bar{\Psi}|^2
		&\lesssim \int 2\theta_P \xi_{\nu_0,N} \frac{\rho_P^2}{\langle Z \rangle^{2N+2}} |\nabla \bar{\Psi}|^2\\
		&\lesssim \sum_{j=0}^{1}\int \xi_{\nu_0+1,j}|\partial_j \Phi|^2 \\
		&\lesssim \sum_{N=0}^{2k_b} \sum_{i=1}^d \int \xi_{\nu_0+1,N} \left[ 2\theta_P |\bar{\rho}_N|^2 + |\nabla \Phi_N|^2 \right].
	\end{aligned}
	\]
Thus, summing over \( 0 \leq N \leq 2k_b \),
\[
\sum_{N=0}^{2k_b} \sum_{i=1}^d \int 2\theta_P \xi_{\nu_0,N} |\partial_i^N G_\rho|^2
\lesssim \sum_{N=0}^{2k_b} \sum_{i=1}^d \int \xi_{\nu_0+1,N} \left[ 2\theta_P |\bar{\rho}_N|^2 + |\nabla \Phi_N|^2 \right].
\]

\noindent\textit{\( G_{\Phi}^\theta \) term.}
Recall \eqref{G}
\[
G_{\Phi}^\theta = -\rho_P (|\nabla \bar{\Psi}|^2 + {\mathcal{NL}_P}) .
\]
We estimate using \eqref{point} for \( j_3 \leq 2k_b \):
\[
\begin{aligned}
	|\nabla \partial^N (\rho_P |\nabla \bar{\Psi}|^2)|
	&\lesssim \sum_{\substack{j_1 + j_2 + j_3 = N+1 \\ j_2 \leq j_3}} \frac{\rho_P}{\langle Z \rangle^{j_1}} |\partial^{j_2+1} \bar{\Psi} \partial^{j_3+1} \bar{\Psi}|\\
	&\lesssim \sum_{\substack{j_1 + j_2 + j_3 = N+1 \\ j_2 \leq j_3}} \frac{\rho_P}{\langle Z \rangle^{j_1+r-2+j_2+1}} |\partial^{j_3+1} \bar{\Psi}|\\
	&\lesssim \sum_{j_3=0}^{2k_b} \frac{|\partial^{j_3+1} \Phi|}{\langle Z \rangle^{r+N-j_3}}+ \frac{|\Phi|}{\langle Z \rangle^{r+N+1}}.
\end{aligned}
\]
where we have used
\begin{equation*}
	|\rho_P \partial^{j+1} \widetilde{\Psi}| \lesssim |\partial^{j+1} \Phi| + \sum_{\ell=0}^j \frac{|\partial^\ell \Phi|}{\langle Z \rangle^{j+1-\ell}}.
\end{equation*}
Consequently,
\begin{equation*}
	\begin{aligned}
		\sum_{N=0}^{2k_b}\sum_{i=1}^d
		\int\xi_{\nu_0,N}
		\left|
		\nabla\partial^N
		\left(\rho_P|\nabla\bar\Psi|^2\right)
		\right|^2
		&\lesssim
		d^2\sum_{j=0}^{2k_b}\sum_{i=1}^d
		\int\xi_{\nu_0+1,j}
		|\nabla\Phi_j|^2+
		d^2\int\xi_{\nu_0+1,0}
		\frac{|\Phi|^2}{\langle Z\rangle^{2r}}\\
		&\lesssim
		d^2\sum_{j=0}^{2k_b}\sum_{i=1}^d
		\int\xi_{\nu_0+1,j}
		|\nabla\Phi_j|^2+
		d^2\int\xi_{\nu_0+1,0}
		\frac{|\Phi|^2}{\langle Z\rangle^{2r}}
	\end{aligned}
\end{equation*}
\noindent\textit{The zeroth-order contribution.}
Write $Z=|z|$ and fix
$R_0=\widetilde Z_a/2>0$.
Since $\ell=4/(p-1)$,
\begin{equation*}
	\begin{aligned}
		\nu_0
		&=\frac{\delta_g}{2}
		-\frac{2(r-1)}{p-1},\\
		4+2\nu_0
		&=4+\delta_g-\ell(r-1)
		>2+\delta_g>0.
	\end{aligned}
\end{equation*}
By the weight definition,
\begin{equation*}
	\begin{aligned}
		\xi_{\nu_0+1,0}
		&=\zeta\left(\frac{Z}{Z^*}\right)
		\langle Z\rangle^{-d+2r-4-2\nu_0},\\
		\frac{\xi_{\nu_0+1,0}}{\langle Z\rangle^{2r}}
		&=\zeta\left(\frac{Z}{Z^*}\right)
		\langle Z\rangle^{-d-4-2\nu_0},
		\qquad Z^*=e^\tau.
	\end{aligned}
\end{equation*}
Thus,
\begin{equation*}
	\begin{aligned}
		\int_{\mathbb R^d}
		\xi_{\nu_0+1,0}
		\frac{|\Phi|^2}{\langle Z\rangle^{2r}}\,dz
		&=
		|\mathbb S^{d-1}|
		\int_0^{3Z^*}
		\zeta\left(\frac{Z}{Z^*}\right)
		\frac{Z^{d-1}|\Phi|^2}
		{\langle Z\rangle^{d+4+2\nu_0}}\,dZ.
	\end{aligned}
\end{equation*}

\medskip
\noindent\textit{Local control $Z\le R_0$}
Since the spectral norm of \cite[(3.35), (3.44)]{MRRSNLS}
contains the zeroth-order term
$\int\chi g|\Phi|^2$, by \eqref{X-decay},
\[
\int_{B_R}\chi g|\Phi|^2
\lesssim
\|X(\tau)\|_{\mathbb H_{2k_b}}^2
\lesssim e^{-\delta_g\tau}.
\]
Consequently, by the Poincaré inequality,
\[
\begin{aligned}
	\|\Phi\|_{H^1(B_R)}^2
	&\lesssim_R
	\|\nabla\Phi\|_{L^2(B_R)}^2
	+\int_{B_R}\chi g|\Phi|^2\\
	&\lesssim e^{-\delta_g\tau},
	\qquad R=\widetilde Z_a.
\end{aligned}
\]
By \eqref{local-hydrodynamic-decay},
$\Phi=\rho_P\bar\Psi$, and the profile bounds,
\begin{equation*}
	\|\Phi\|_{H^1(Z\le\widetilde Z_a)}
	+\|\bar\Psi\|_{H^1(Z\le\widetilde Z_a)}
	\lesssim e^{-\frac{\delta_g}{2}\tau}.
\end{equation*}
The one-dimensional trace estimate on the fixed
annulus $R_0/2\le Z\le3R_0/2$ gives
\begin{equation*}
	\begin{aligned}
		|\Phi(R_0)|^2+|\bar\Psi(R_0)|^2
		&\lesssim
		\int_{R_0/2}^{3R_0/2}
		\left(
		|\Phi|^2+|\partial_Z\Phi|^2
		+|\bar\Psi|^2+|\partial_Z\bar\Psi|^2
		\right)Z^{d-1}\,dZ\\
		&\lesssim e^{-\delta_g\tau}.
	\end{aligned}
\end{equation*}
In particular,
\begin{equation*}
	\begin{aligned}
		\int_{Z\le R_0}
		\xi_{\nu_0+1,0}
		\frac{|\Phi|^2}{\langle Z\rangle^{2r}}\,dz
		&\lesssim
		\|\Phi\|_{L^2(Z\le R_0)}^2\\
		&\lesssim e^{-\delta_g\tau}.
	\end{aligned}
\end{equation*}

\medskip
\noindent\textit{The region $R_0\le Z\le2Z^*$.}
Taking $\tau_0$ sufficiently large that $2Z^*>R_0$,
integration by parts yields
\begin{equation*}
	\begin{aligned}
		\int_{R_0}^{2Z^*}
		Z^{-5-2\nu_0}|\Phi|^2\,dZ
	\quad=	&
		\frac{
			R_0^{-4-2\nu_0}|\Phi(R_0)|^2
			-(2Z^*)^{-4-2\nu_0}|\Phi(2Z^*)|^2
		}{4+2\nu_0}\\&+
		\frac{2}{4+2\nu_0}
		\int_{R_0}^{2Z^*}
		Z^{-4-2\nu_0}\Phi\,\partial_Z\Phi\,dZ.
	\end{aligned}
\end{equation*}
The upper boundary term is nonpositive.
By Cauchy--Schwarz and Young's inequality,
\begin{equation*}
	\begin{aligned}
		&\int_{R_0}^{2Z^*}
		Z^{-5-2\nu_0}|\Phi|^2\,dZ\\
		\quad\le&
		\frac{R_0^{-4-2\nu_0}}{4+2\nu_0}
		|\Phi(R_0)|^2+
		\frac{2}{4+2\nu_0}
		\left(
		\int_{R_0}^{2Z^*}
		Z^{-5-2\nu_0}|\Phi|^2\,dZ
		\right)^{1/2}
		\left(
		\int_{R_0}^{2Z^*}
		Z^{-3-2\nu_0}|\partial_Z\Phi|^2\,dZ
		\right)^{1/2}\\
	\quad\le&
		\frac{R_0^{-4-2\nu_0}}{4+2\nu_0}
		|\Phi(R_0)|^2
		+\frac12\int_{R_0}^{2Z^*}
		Z^{-5-2\nu_0}|\Phi|^2\,dZ+
		\frac{2}{(4+2\nu_0)^2}
		\int_{R_0}^{2Z^*}
		Z^{-3-2\nu_0}|\partial_Z\Phi|^2\,dZ.
	\end{aligned}
\end{equation*}
Hence,
\begin{equation*}
	\begin{aligned}
		\int_{R_0}^{2Z^*}
		Z^{-5-2\nu_0}|\Phi|^2\,dZ\lesssim
		|\Phi(R_0)|^2
		+\int_{R_0}^{2Z^*}
		Z^{-3-2\nu_0}|\partial_Z\Phi|^2\,dZ.
	\end{aligned}
\end{equation*}
Since $\zeta(Z/Z^*)=1$ on this region and $r>1$,
\begin{equation*}
	\begin{aligned}
		Z^{-3-2\nu_0}
		&=Z^{-2(r-1)}Z^{2r-5-2\nu_0}\\
		&\lesssim_{R_0}
		Z^{d-1}\langle Z\rangle^{-d+2r-4-2\nu_0}.
	\end{aligned}
\end{equation*}
Consequently,
\begin{equation*}
	\begin{aligned}
		\int_{R_0\le Z\le2Z^*}
		\xi_{\nu_0+1,0}
		\frac{|\Phi|^2}{\langle Z\rangle^{2r}}\,dz
		&\lesssim
		\int_{R_0}^{2Z^*}
		Z^{-5-2\nu_0}|\Phi|^2\,dZ\\
		&\lesssim
		e^{-\delta_g\tau}
		+\int_{R_0}^{2Z^*}
		Z^{-3-2\nu_0}|\partial_Z\Phi|^2\,dZ\\
		&\lesssim
		e^{-\delta_g\tau}
		+\int_{Z\le2Z^*}
		\xi_{\nu_0+1,0}|\nabla\Phi|^2\,dz.
	\end{aligned}
\end{equation*}

\medskip
\noindent\textit{The transition region
	$2Z^*\le Z\le3Z^*$.}
Here $\bar\Psi=\widetilde\Psi$.
The pointwise bounds \eqref{point} imply
\begin{equation*}
	|\partial_Z\bar\Psi|
	\lesssim d\langle Z\rangle^{1-r},
	\qquad R_0\le Z\le3Z^*.
\end{equation*}
Since $1<r<2$,
\begin{equation*}
	\begin{aligned}
		|\bar\Psi(Z)|
		&\le
		|\bar\Psi(R_0)|
		+\int_{R_0}^{Z}
		|\partial_s\bar\Psi(s)|\,ds\\
		&\lesssim
		e^{-\frac{\delta_g}{2}\tau}
		+d\int_{R_0}^{Z}\langle s\rangle^{1-r}\,ds\\
		&\lesssim
		e^{-\frac{\delta_g}{2}\tau}
		+d\langle Z\rangle^{2-r}\\
		&\lesssim\langle Z\rangle^{2-r}.
	\end{aligned}
\end{equation*}
Using $\Phi=\rho_P\bar\Psi$ and the profile decay,
\begin{equation*}
	|\Phi(Z)|^2
	\lesssim
	\langle Z\rangle^{4-2r-\frac{4(r-1)}{p-1}}.
\end{equation*}
Therefore, since
$2\nu_0+\frac{4(r-1)}{p-1}=\delta_g$,
\begin{equation*}
	\begin{aligned}
		\int_{2Z^*\le Z\le3Z^*}
		\xi_{\nu_0+1,0}
		\frac{|\Phi|^2}{\langle Z\rangle^{2r}}\,dz
		&\lesssim
		\int_{2Z^*}^{3Z^*}
		Z^{-5-2\nu_0}
		Z^{4-2r-\frac{4(r-1)}{p-1}}\,dZ\\
		&=
		\int_{2Z^*}^{3Z^*}
		Z^{-1-2r-\delta_g}\,dZ\\
		&\lesssim
		(Z^*)^{-2r-\delta_g}
		=e^{-(2r+\delta_g)\tau}.
	\end{aligned}
\end{equation*}

\medskip
\noindent\textit{Conclusion.}
Combining the three regions,
\begin{equation*}
	\begin{aligned}
		d^2\int_{\mathbb R^d}
		\xi_{\nu_0+1,0}
		\frac{|\Phi|^2}{\langle Z\rangle^{2r}}\,dz
		&\lesssim
		d^2\int_{\mathbb R^d}
		\xi_{\nu_0+1,0}|\nabla\Phi|^2\,dz
		+d^2e^{-\delta_g\tau}
		+d^2e^{-(2r+\delta_g)\tau}\\
		&\lesssim
		d^2\int_{\mathbb R^d}
		\xi_{\nu_0+1,0}|\nabla\Phi|^2\,dz
		+e^{-\delta_g\tau}.
	\end{aligned}
\end{equation*}
Consequently,
\begin{equation*}
	\begin{aligned}
		&\sum_{N=0}^{2k_b}\sum_{i=1}^{d}
		\int_{\mathbb R^d}\xi_{\nu_0,N}
		\left|
		\nabla\partial^N
		\left(\rho_P|\nabla\bar\Psi|^2\right)
		\right|^2\,dz
		\lesssim
		d^2\sum_{j=0}^{2k_b}\sum_{i=1}^{d}
		\int_{\mathbb R^d}
		\xi_{\nu_0+1,j}
		|\nabla\partial^j\Phi|^2\,dz
		+e^{-\delta_g\tau},
	\end{aligned}
\end{equation*}
Here the endpoint $j_3=2k_b+1$ corresponds to
$j_1=j_2=0$ and is estimated by
\begin{equation*}
	\begin{aligned}
		\rho_P|\nabla\bar\Psi|
		|\partial^{N+2}\bar\Psi|
		&\lesssim
		d\rho_P\frac{|\nabla\bar\Psi|}
		{\langle Z\rangle^{N+r}}.
	\end{aligned}
\end{equation*}
For the nonlinear pressure term, by the Leibniz rule,
\begin{equation*}
	\begin{aligned}
		\left|\nabla\partial_i^N(\rho_P\mathcal{NL}_P)\right|
		\lesssim{}&
		\sum_{j=0}^{N}
		\frac{\rho_P}{\langle Z\rangle^{N-j}}
		\left|\nabla\partial_i^j\mathcal{NL}_P\right|+\frac{\rho_P}{\langle Z\rangle^{N+1}}
		|\mathcal{NL}_P|.
	\end{aligned}
\end{equation*}
On $0\le Z\le3Z^*$, the damped and stationary
profiles coincide, so that
\begin{equation*}
	(\rho_D,\theta_D)=(\rho_P,\theta_P),
	\qquad
	(\widetilde\rho,\widetilde\theta)
	=(\bar\rho,\bar\theta).
\end{equation*}
Set $f=|q|+|h|$. The pointwise bootstrap bounds
and the profile estimates imply
\begin{equation*}
	\begin{aligned}
		|q|+|h|&\lesssim1,
		\qquad 1+q\ge\frac12,
		&&0\le Z\le3Z^*,\\
		|q''(Z)|&\lesssim1,
		&&0\le Z\le1,\\
		|q'(Z)|&\lesssim\langle Z\rangle^{-1},
		&&0\le Z\le3Z^*.
	\end{aligned}
\end{equation*}
Since $q$ is smooth and radial, $q'(0)=0$, and hence
\begin{equation*}
	|q'(Z)|
	=
	\left|\int_0^Zq''(s)\,ds\right|
	\lesssim Z,
	\qquad 0\le Z\le1.
\end{equation*}
Combining these estimates gives
\begin{equation*}
	|q'(Z)|
	\lesssim\frac{Z}{\langle Z\rangle^2},
	\qquad 0\le Z\le3Z^*.
\end{equation*}
Therefore, recall \eqref{NLp identity}
and \eqref{point}
\begin{equation*}
	\begin{aligned}
		|\mathcal{NL}_P(Z)|
		&=
		2\left|
		\int_0^Z
		\theta_P(s)A(q,h)(s)q'(s)\,ds
		\right|\\
		&\lesssim
		\int_0^Z
		\frac{s\theta_P(s)}{\langle s\rangle^2}
		f(s)\,ds,
		\qquad 0\le Z\le3Z^*.
	\end{aligned}
\end{equation*}
Since
\begin{equation*}
	\begin{aligned}
		\xi_{\nu_0+1,0}\rho_P^2
		&\asymp
		\zeta\left(\frac{Z}{Z^*}\right)
		\langle Z\rangle^{2r-d-4-\delta_g},\\
		\xi_{\nu_0+1,0}\rho_P^2\theta_P
		&\asymp
		\zeta\left(\frac{Z}{Z^*}\right)
		\langle Z\rangle^{-d-2-\delta_g},\\
		\theta_P(Z)
		&\lesssim\langle Z\rangle^{-2(r-1)},
	\end{aligned}
\end{equation*}
Moreover, for $d\in\{2,3\}$ and $1<r<2$,
\begin{equation*}
	\begin{aligned}
		&\int_s^\infty
		Z^{d-1}\langle Z\rangle^{2r-d-4-\delta_g}\,dZ
		\lesssim
		\langle s\rangle^{2r-4-\delta_g},\\
		&\int_0^\infty
		s^{3-d}\langle s\rangle^{d-2-2r}\,ds
		<\infty.
	\end{aligned}
\end{equation*}
Consequently, since $\zeta(Z/Z^*)=1$ for
$Z\le 2Z^*$, by Cauchy--Schwarz, radial integration,
and Fubini's theorem, we obtain
	\begin{align*}
		&\int_{Z\le 2Z^*}
		\xi_{\nu_0+1,0}\rho_P^2
		\left|
		\int_0^Z
		\frac{s\theta_P(s)}{\langle s\rangle^2}f(s)\,ds
		\right|^2dZ\\
		&\lesssim
		\int_0^{2Z^*}
		Z^{d-1}\langle Z\rangle^{2r-d-4-\delta_g}
		\left(
		\int_0^Z
		t^{d-1}\langle t\rangle^{-d-2-\delta_g}
		|f(t)|^2\,dt
		\right)\\
		&\qquad\times
		\left(
		\int_0^Z
		s^{3-d}\langle s\rangle^{d+2+\delta_g-4r}
		\,ds
		\right)dZ\\
		&\le
		\left(
		\int_0^{2Z^*}
		t^{d-1}\langle t\rangle^{-d-2-\delta_g}
		|f(t)|^2\,dt
		\right)\\
		&\qquad\times
		\int_0^{2Z^*}
		Z^{d-1}\langle Z\rangle^{2r-d-4-\delta_g}
		\left(
		\int_0^Z
		s^{3-d}\langle s\rangle^{d+2+\delta_g-4r}
		\,ds
		\right)dZ\\
		&=
		\left(
		\int_0^{2Z^*}
		t^{d-1}\langle t\rangle^{-d-2-\delta_g}
		|f(t)|^2\,dt
		\right)\\
		&\qquad\times
		\int_0^{2Z^*}
		s^{3-d}\langle s\rangle^{d+2+\delta_g-4r}
		\left(
		\int_s^{2Z^*}
		Z^{d-1}\langle Z\rangle^{2r-d-4-\delta_g}
		\,dZ
		\right)ds.\\
		&\lesssim
		\int_{Z\le 2Z^*}
		\xi_{\nu_0+1,0}\rho_P^2\theta_P
		|f|^2\,dZ.
	\end{align*}
For $2Z^*\le Z\le3Z^*$, the pointwise bounds
and $r>1$ imply
\begin{equation*}
	\begin{aligned}
		|\mathcal{NL}_P(Z)|
		&\lesssim
		\int_0^Z
		\frac{s\theta_P(s)}{\langle s\rangle^2}
		(|q(s)|+|h(s)|)\,ds\\
		&\lesssim
		\int_0^Z
		s\langle s\rangle^{-2r}\,ds
		\lesssim 1.
	\end{aligned}
\end{equation*}
Consequently, since $1<r<2$
\begin{equation*}
	\begin{aligned}
		\int_{2Z^*\le Z\le3Z^*}
		\xi_{\nu_0+1,0}\rho_P^2
		|\mathcal{NL}_P|^2\,dZ
		&\lesssim
		\int_{2Z^*}^{3Z^*}
		Z^{d-1}\langle Z\rangle^{2r-d-4-\delta_g}\,dZ\\
		&\lesssim
		(Z^*)^{2r-4-\delta_g}\\
		&=
		e^{-(4-2r+\delta_g)\tau}
		\le e^{-\delta_g\tau},
	\end{aligned}
\end{equation*}
Combining the above estimates, we conclude that
\begin{equation*}
	\begin{aligned}
		\int_{\mathbb R^d}
		\xi_{\nu_0+1,0}\rho_P^2
		|\mathcal{NL}_P|^2\,dZ
		&\lesssim
		\int_{\mathbb R^d}
		\xi_{\nu_0+1,0}\rho_P^2\theta_P
		(|q|^2+|h|^2)\,dZ
		+e^{-\delta_g\tau}\\
		&\lesssim
		\int_{\mathbb R^d}
		\xi_{\nu_0+1,0}
		\left[
		2\theta_P|\bar\rho|^2
		+\frac{\rho_P^2}{(p-1)\theta_P}
		|\bar\theta|^2
		\right]dZ
		+e^{-\delta_g\tau}.
	\end{aligned}
\end{equation*}
For $1\le b\le 2k_b$, Fa\`a di Bruno's formula gives
\begin{equation*}
	\begin{aligned}
		\partial^b A(q,h)
		={}&-\frac{1+h}{(1+q)^2}\partial^b q
		+\frac{1}{1+q}\partial^b h+C_b,\\
		|C_b|
		\lesssim{}&
		\delta\sum_{j=1}^{b-1}
		\frac{|\partial^j q|+|\partial^j h|}
		{\langle Z\rangle^{b-j}}.
	\end{aligned}
\end{equation*}
Consequently,
\begin{equation*}
	\begin{aligned}
		|\partial^b A(q,h)|
		\lesssim{}&
		\frac{1}{\rho_P}
		\sum_{j=0}^{b}
		\frac{|\partial^j\bar\rho|}
		{\langle Z\rangle^{b-j}}
		+\frac{1}{\theta_P}
		\sum_{j=0}^{b}
		\frac{|\partial^j\bar\theta|}
		{\langle Z\rangle^{b-j}}.
	\end{aligned}
\end{equation*}
Moreover, by the Leibniz rule,
\begin{equation*}
	\begin{aligned}
		\left|\nabla\partial_i^N
		(\rho_P\mathcal{NL}_P)\right|
		\lesssim
		\sum_{a+b+c=N}
		\frac{\rho_P\theta_P}{\langle Z\rangle^a}
		|\partial^b A(q,h)|
		\left|\nabla\partial_i^c q\right|.
	\end{aligned}
\end{equation*}
Case 1: \( b \leq N/2, \quad c\le N-1\).
\[
\begin{aligned}
	\sum_{\substack{a+b+c=N \\ b \leq N/2}} \frac{\rho_P \theta_P}{\langle Z \rangle^a} |\partial^b A| |\nabla \partial_i^c q|
	&\lesssim \sum_{\substack{a+b+c=N \\ b \leq N/2}} \frac{\rho_P \theta_P}{\langle Z \rangle^{a+b}} \left[ \frac{1}{\rho_P} \sum_{j=0}^{c+1} \frac{|\partial^j \bar{\rho}|}{\langle Z \rangle^{c+1-j}} \right] \\
	&\lesssim \theta_P \sum_{j=0}^{N} \frac{|\partial^j \bar{\rho}|}{\langle Z \rangle^{N+1-j}}.
\end{aligned}
\]
Case 2: \( b > N/2 \).
\[
\begin{aligned}
	\sum_{\substack{a+b+c=N \\ b > N/2}} \frac{\rho_P \theta_P}{\langle Z \rangle^a} |\partial^b A| |\nabla \partial_i^c q|
	&\lesssim \sum_{\substack{a+b+c=N \\ b > N/2}} \frac{\rho_P \theta_P}{\langle Z \rangle^{a+c+1}} \left[ \frac{1}{\rho_P} \sum_{j=0}^{b} \frac{|\partial^j \bar{\rho}|}{\langle Z \rangle^{b-j}} + \frac{1}{\theta_P} \sum_{j=0}^{b} \frac{|\partial^j \bar{\theta}|}{\langle Z \rangle^{b-j}} \right] \\
	&\lesssim \theta_P \sum_{j=0}^{N} \frac{|\partial^j \bar{\rho}|}{\langle Z \rangle^{N+1-j}} + \rho_P \sum_{j=0}^{N} \frac{|\partial^j \bar{\theta}|}{\langle Z \rangle^{N+1-j}}.
\end{aligned}
\]
Case 3: \( c = N \).
\[
\begin{aligned}
	\rho_P^2 \theta_P^2 |A(q, h)|^2 |\nabla \partial_i^N q|^2
	&\lesssim \frac{\delta^2}{\langle Z \rangle^{2(N+1)}} \rho_P^2 \theta_P^2 \left( \frac{|\bar{\rho}|^2}{\rho_P^2} + \frac{|\bar{\theta}|^2}{\theta_P^2} \right) \\
	&\lesssim \frac{\delta^2}{\langle Z \rangle^{2(N+1)}} \left[ 2\theta_P |\bar{\rho}|^2 + \frac{\rho_P^2}{(p-1)\theta_P} |\bar{\theta}|^2 \right].
\end{aligned}
\]
Combined above estimates
\[
\begin{aligned}
	\sum_{N=0}^{2k_b} \sum_{i=1}^d \int \xi_{\nu_0,N} \left| \nabla \partial_i^N (\rho_P N L_P) \right|^2
	&\lesssim \sum_{N=0}^{2k_b} \sum_{i=1}^d \int \xi_{\nu_0+1,N} \left[ 2\theta_P |\partial_i^N \bar{\rho}|^2 + \frac{\rho_P^2}{(p-1)\theta_P} |\partial_i^N \bar{\theta}|^2 \right].
\end{aligned}
\]
\noindent
\medskip
\noindent\textit{\( G_\theta \) term.}
\noindent Recall from \eqref{G}
\[
G_\theta = -2\nabla \bar{\Psi} \cdot \nabla \bar{\theta} - 2(\gamma - 1)\bar{\theta}\Delta\bar{\Psi}.
\]
By Leibniz,
\[
|\partial_i^N G_\theta|^2 \lesssim \sum_{\substack{j_1+j_2=N+2 \\ j_1,j_2 \geq 1}} |\partial^{j_1}\bar{\theta}|^2 |\partial^{j_2}\bar{\Psi}|^2 + \sum_{\substack{j_1+j_2=N+2 \\ j_1 \geq 0, \, j_2 \geq 2}} |\partial^{j_1}\bar{\theta}|^2 |\partial^{j_2}\bar{\Psi}|^2.
\]
For $1\le j_1\le N$, the pointwise bounds give
\[
|\partial^{j_2}\bar\Psi|
\lesssim \langle Z\rangle^{-(j_2+r-2)},
\]
and hence, since $r>1$,
\[
\begin{aligned}
	\int
	\frac{\rho_P^2}{(p-1)\theta_P}
	\xi_{\nu_0,N}
	|\partial^{j_1}\bar\theta|^2
	|\partial^{j_2}\bar\Psi|^2
	&\lesssim
	\int
	\frac{\rho_P^2}{(p-1)\theta_P}
	\xi_{\nu_0,N}
	\frac{|\partial^{j_1}\bar\theta|^2}
	{\langle Z\rangle^{2(N-j_1)+2}}\\
	&\lesssim
	\int
	\frac{\rho_P^2}{(p-1)\theta_P}
	\xi_{\nu_0+1,j_1}
	|\partial^{j_1}\bar\theta|^2.
\end{aligned}
\]
For $j_1=0$, $j_2=N+2$, using
$\Phi=\rho_P\bar\Psi$  and \eqref{point}
we obtain
\begin{equation*}
	\begin{aligned}
		\int
		\frac{\rho_P^2}{(p-1)\theta_P}
		\xi_{\nu_0,N}
		|\bar\theta|^2
		|\partial^{N+2}\bar\Psi|^2
		&\lesssim
		d^2\int
		\xi_{\nu_0,N}
		\frac{\rho_P^2}{(p-1)\theta_P}
		\frac{|\bar\theta|^2}
		{\langle Z\rangle^{2(N+r)}}\\
		&=
		d^2\int
		\xi_{\nu_0+1,0}
		\frac{\rho_P^2}{(p-1)\theta_P}
		\frac{|\bar\theta|^2}
		{\langle Z\rangle^{2(r-1)}}\\
		&\lesssim
		d^2\int
		\xi_{\nu_0+1,0}
		\frac{\rho_P^2}{(p-1)\theta_P}
		|\bar\theta|^2.
	\end{aligned}
\end{equation*}
For $j_1=N+1$, $j_2=1$, the pointwise
temperature bound yields
\[
|\partial^{N+1}\bar\theta|
\lesssim
\frac{\theta_P}{\langle Z\rangle^{N+1}}.
\]
Consequently,
\[
\begin{aligned}
	\int
	\frac{\rho_P^2}{(p-1)\theta_P}
	\xi_{\nu_0,N}
	|\partial^{N+1}\bar\theta|^2
	|\nabla\bar\Psi|^2
	&\lesssim
	\int\xi_{\nu_0,N}
	\frac{\rho_P^2\theta_P}
	{\langle Z\rangle^{2N+2}}
	|\nabla\bar\Psi|^2\\
	&\lesssim
	d^2\sum_{j=0}^{N+1}
	\int\xi_{\nu_0+1,j}|\nabla\Phi_j|^2.
\end{aligned}
\]
Thus,
\[
\begin{aligned}
	&\sum_{N=0}^{2k_b}\sum_{i=1}^{d}
	\int
	\frac{\rho_P^2}{(p-1)\theta_P}
	\xi_{\nu_0,N}|\partial_i^N G_\theta|^2\\
	\lesssim&
	\sum_{N=0}^{2k_b}\sum_{i=1}^{d}
	\int\xi_{\nu_0+1,N}
	\left[
	|\nabla\Phi_N|^2
	+\frac{\rho_P^2}{(p-1)\theta_P}
	|\bar\theta_N|^2
	\right].
\end{aligned}
\]
For $\chi=\xi_{\nu_0,N}$, choose
\begin{equation*}
	0<\omega<\min\{2(r-1),\,4-2r\}.
\end{equation*}
\textit{Zeroth order $E_{0,\Phi}$}
Since
\begin{equation*}
	\begin{aligned}
		\partial_Z\left(\frac{E_{0,\Phi}}{\rho_P}\right)
		&=
		2\frac{\theta_P'}{\rho_P}\bar\rho
		-2\frac{\rho_P'}{\rho_P}\bar\theta\\
		&=
		2\frac{\rho_P'}{\rho_P}\theta_P
		\bigl((p-1)q-h\bigr),\\
		|\partial_ZE_{0,\Phi}|^2
		&\lesssim
		\frac{\rho_P^2}{\langle Z\rangle^2}
		\left|\frac{E_{0,\Phi}}{\rho_P}\right|^2
		+\frac{\theta_P^2|\bar\rho|^2
			+\rho_P^2|\bar\theta|^2}
		{\langle Z\rangle^2}.
	\end{aligned}
\end{equation*}
Write $Z=|z|$ and fix $R_0=\widetilde Z_a/2$.
By \eqref{local-hydrodynamic-decay},
\eqref{local-temperature-decay}, and Sobolev embedding,
\begin{equation*}
	\begin{aligned}
		\int_{Z\le R_0}
		\xi_{\nu_0,0}|\nabla E_{0,\Phi}|^2\,dz
		+\left|
		\frac{E_{0,\Phi}(R_0)}{\rho_P(R_0)}
		\right|^2
		\lesssim
		\|(\bar\rho,\bar\theta)\|_{H^{2k_b}
			(Z\le\widetilde Z_a)}^2
		\lesssim e^{-\delta_g\tau}.
	\end{aligned}
\end{equation*}
The profile and weight estimates give
\begin{equation*}
	\begin{aligned}
		\left|\frac{\rho_P'}{\rho_P}\right|
		&\lesssim\frac{Z}{\langle Z\rangle^2},
		\qquad
		\theta_P\asymp\langle Z\rangle^{-2(r-1)},\\
		\xi_{\nu_0,0}\frac{\rho_P^2}{\langle Z\rangle^2}
		&\asymp
		\zeta\left(\frac{Z}{Z^*}\right)
		\langle Z\rangle^{2r-d-4-\delta_g},\\
		\xi_{\nu_0+1,0}\rho_P^2\theta_P
		&\asymp
		\zeta\left(\frac{Z}{Z^*}\right)
		\langle Z\rangle^{-d-2-\delta_g}.
	\end{aligned}
\end{equation*}
Since $1<r<2$, integration by parts yields
\begin{equation*}
	\begin{aligned}
		\int_{R_0}^{2Z^*}
		Z^{2r-5-\delta_g}
		\left|\frac{E_{0,\Phi}}{\rho_P}\right|^2\,dZ
		&=
		-\frac{1}{4-2r+\delta_g}
		\left[
		Z^{2r-4-\delta_g}
		\left|\frac{E_{0,\Phi}}{\rho_P}\right|^2
		\right]_{R_0}^{2Z^*}\\
		&+
		\frac{2}{4-2r+\delta_g}
		\int_{R_0}^{2Z^*}
		Z^{2r-4-\delta_g}
		\frac{E_{0,\Phi}}{\rho_P}
		\partial_Z\left(\frac{E_{0,\Phi}}{\rho_P}\right)\,dZ\\
		&\le
		Ce^{-\delta_g\tau}
		+\frac12\int_{R_0}^{2Z^*}
		Z^{2r-5-\delta_g}
		\left|\frac{E_{0,\Phi}}{\rho_P}\right|^2\,dZ\\
		&+
		C\int_{R_0}^{2Z^*}
		Z^{2r-3-\delta_g}
		\left|
		\partial_Z\left(\frac{E_{0,\Phi}}{\rho_P}\right)
		\right|^2\,dZ.
	\end{aligned}
\end{equation*}
Here the upper boundary contribution is nonpositive.
Moreover, since $\zeta(Z/Z^*)=1$ on this region,
\begin{equation*}
	\begin{aligned}
		\int_{R_0}^{2Z^*}
		Z^{2r-3-\delta_g}
		\left|
		\partial_Z\left(\frac{E_{0,\Phi}}{\rho_P}\right)
		\right|^2\,dZ
		&\lesssim
		\int_{R_0}^{2Z^*}
		Z^{-1-2r-\delta_g}
		\bigl(|q|^2+|h|^2\bigr)\,dZ\\
		&\lesssim_{R_0}
		\int_{R_0}^{2Z^*}
		Z^{-3-\delta_g}
		\bigl(|q|^2+|h|^2\bigr)\,dZ\\
		&\lesssim
		\int_{R_0\le Z\le2Z^*}
		\xi_{\nu_0+1,0}
		\left[
		\theta_P|\bar\rho|^2
		+\frac{\rho_P^2}{\theta_P}|\bar\theta|^2
		\right]\,dz.
	\end{aligned}
\end{equation*}
Consequently, using $\theta_P\lesssim1$,
\begin{equation*}
	\begin{aligned}
		\int_{Z\le2Z^*}
		\xi_{\nu_0,0}|\nabla E_{0,\Phi}|^2\,dz
		&\lesssim
		e^{-\delta_g\tau}
		+\int_{R_0}^{2Z^*}
		Z^{2r-5-\delta_g}
		\left|\frac{E_{0,\Phi}}{\rho_P}\right|^2\,dZ\\
		&\quad+
		\int_{Z\le2Z^*}
		\xi_{\nu_0+1,0}
		\left[
		\theta_P|\bar\rho|^2
		+\frac{\rho_P^2}{\theta_P}|\bar\theta|^2
		\right]\,dz\\
		&\lesssim
		\int_{Z\le2Z^*}
		\xi_{\nu_0+1,0}
		\left[
		\theta_P|\bar\rho|^2
		+\frac{\rho_P^2}{\theta_P}|\bar\theta|^2
		\right]\,dz
		+e^{-\delta_g\tau}.
	\end{aligned}
\end{equation*}
On $2Z^*\le Z\le3Z^*$, the pointwise bounds give
\begin{equation*}
	\begin{aligned}
		\left|\frac{E_{0,\Phi}(Z)}{\rho_P(Z)}\right|
		&\lesssim
		|\bar\rho(0)|+|\bar\theta(0)|
		+\int_0^Z
		\frac{s}{\langle s\rangle^{2r}}
		\bigl(|q(s)|+|h(s)|\bigr)\,ds\\
		&\lesssim1,\\
		|\partial_ZE_{0,\Phi}|&
		\lesssim\frac{\rho_P}{\langle Z\rangle}.
	\end{aligned}
\end{equation*}
Hence,
\begin{equation*}
	\begin{aligned}
		\int_{2Z^*\le Z\le3Z^*}
		\xi_{\nu_0,0}|\nabla E_{0,\Phi}|^2\,dz
		&\lesssim
		\int_{2Z^*}^{3Z^*}
		Z^{2r-5-\delta_g}\,dZ\\
		&\lesssim
		e^{-(4-2r+\delta_g)\tau}
		\le e^{-\delta_g\tau}.
	\end{aligned}
\end{equation*}
Combining the estimates and using
$\operatorname{supp}\xi_{\nu_0,0}
\subset\{Z\le3Z^*\}$, we obtain
\begin{equation*}
	\begin{aligned}
		\int_{\mathbb R^d}
		\xi_{\nu_0,0}|\nabla E_{0,\Phi}|^2\,dz
		\lesssim
		\int_{\mathbb R^d}
		\xi_{\nu_0+1,0}
		\left[
		\theta_P|\bar\rho|^2
		+\frac{\rho_P^2}{\theta_P}|\bar\theta|^2
		\right]\,dz
		+Ce^{-\delta_g\tau}.
	\end{aligned}
\end{equation*}
For $N=0$ and $\chi=\xi_{\nu_0,0}$,
the preceding pressure estimate and
Cauchy--Schwarz give
\begin{equation*}
	\begin{aligned}
		&\left|
		\int\xi_{\nu_0,0}
		\nabla\Phi\cdot\nabla E_{0,\Phi}
		\right|\\
		&\quad\le
		\left(
		\int\xi_{\nu_0,0}|\nabla\Phi|^2
		\right)^{1/2}
		\left(
		\int\xi_{\nu_0,0}|\nabla E_{0,\Phi}|^2
		\right)^{1/2}\\
		&\quad\lesssim
		\left(
		\int\xi_{\nu_0,0}|\nabla\Phi|^2
		\right)^{1/2}
		\left(
		\int\xi_{\nu_0+1,0}
		\left[
		\theta_P|\bar\rho|^2
		+\frac{\rho_P^2}{\theta_P}|\bar\theta|^2
		\right]
		+e^{-\delta_g\tau}
		\right)^{1/2}.
	\end{aligned}
\end{equation*}
\noindent\textit{The pressure remainder.}
Choose
\begin{equation*}
	0<\omega<\min\{2(r-1),\,4-2r\}.
\end{equation*}
Since
\begin{equation*}
	\nabla\left(\frac{E_{0,\Phi}}{\rho_P}\right)
	=
	2\frac{\nabla\theta_P}{\rho_P}\bar\rho
	-2\frac{\nabla\rho_P}{\rho_P}\bar\theta,
\end{equation*}
Leibniz's rule gives, for $0\le N\le2k_b$,
\begin{equation*}
	\begin{aligned}
		\partial_i^N\nabla E_{0,\Phi}
		={}&
		\frac{\nabla\partial_i^N\rho_P}{\rho_P}
		E_{0,\Phi}\\
		&+
		\sum_{j=1}^{N}\binom Nj
		\left(\nabla\partial_i^{N-j}\rho_P\right)
		\partial_i^j\left(\frac{E_{0,\Phi}}{\rho_P}\right)\\
		&+
		\sum_{j=0}^{N}\binom Nj
		\left(\partial_i^{N-j}\rho_P\right)
		\partial_i^j\nabla
		\left(\frac{E_{0,\Phi}}{\rho_P}\right).
	\end{aligned}
\end{equation*}
Consequently, by the profile derivative bounds,
\begin{equation*}
	\begin{aligned}
		\left|\partial_i^N\nabla E_{0,\Phi}\right|
		\lesssim{}&
		\frac{|E_{0,\Phi}|}{\langle Z\rangle^{N+1}}\\
		&+\theta_P\sum_{j=0}^{N}
		\frac{|\partial_i^j\bar\rho|}
		{\langle Z\rangle^{N+1-j}}
		+\rho_P\sum_{j=0}^{N}
		\frac{|\partial_i^j\bar\theta|}
		{\langle Z\rangle^{N+1-j}}.
	\end{aligned}
\end{equation*}

The preceding radial Hardy argument, with the
additional weight $\langle Z\rangle^\omega$, yields
\begin{equation*}
	\begin{aligned}
		\int_{\mathbb R^d}
		\xi_{\nu_0,0}
		\frac{|E_{0,\Phi}|^2}{\langle Z\rangle^{2-\omega}}
		\,dz
		&\lesssim
		e^{-\delta_g\tau}
		+\int_{R_0}^{2Z^*}
		Z^{2r-5-\delta_g+\omega}
		\left|\frac{E_{0,\Phi}}{\rho_P}\right|^2\,dZ\\
		&\lesssim
		e^{-\delta_g\tau}
		+\int_{R_0}^{2Z^*}
		Z^{-1-2r-\delta_g+\omega}
		\left(|q|^2+|h|^2\right)\,dZ\\
		&\lesssim
		e^{-\delta_g\tau}
		+\int_{R_0}^{2Z^*}
		Z^{-3-\delta_g}
		\left(|q|^2+|h|^2\right)\,dZ\\
		&\lesssim
		\int_{\mathbb R^d}\xi_{\nu_0+1,0}
		\left[
		\theta_P|\bar\rho|^2
		+\frac{\rho_P^2}{(p-1)\theta_P}|\bar\theta|^2
		\right]\,dz
		+e^{-\delta_g\tau}.
	\end{aligned}
\end{equation*}
Here the transition-region contribution is bounded by
\begin{equation*}
	\int_{2Z^*}^{3Z^*}
	Z^{2r-5-\delta_g+\omega}\,dZ
	\lesssim
	e^{-(4-2r+\delta_g-\omega)\tau}
	\le e^{-\delta_g\tau}.
\end{equation*}
we obtain
\begin{equation*}
	\begin{aligned}
		&\int_{\mathbb R^d}
		\xi_{\nu_0,N}\langle Z\rangle^\omega
		\left|\partial_i^N\nabla E_{0,\Phi}\right|^2\,dz\\
		&\quad\lesssim
		\int_{\mathbb R^d}
		\xi_{\nu_0,0}
		\frac{|E_{0,\Phi}|^2}{\langle Z\rangle^{2-\omega}}
		\,dz+
		\sum_{j=0}^{N}
		\int_{\mathbb R^d}
		\xi_{\nu_0+1,j}\langle Z\rangle^\omega
		\left[
		\theta_P^2|\partial_i^j\bar\rho|^2
		+\rho_P^2|\partial_i^j\bar\theta|^2
		\right]\,dz\\
		&\quad\lesssim
		\sum_{j=0}^{N}
		\int_{\mathbb R^d}
		\xi_{\nu_0+1,j}
		\left[
		\theta_P|\partial_i^j\bar\rho|^2
		+\frac{\rho_P^2}{(p-1)\theta_P}
		|\partial_i^j\bar\theta|^2
		\right]\,dz
		+e^{-\delta_g\tau}.
	\end{aligned}
\end{equation*}
Finally, for $\chi=\xi_{\nu_0,N}$,
Cauchy--Schwarz and Young's inequality give
\begin{equation}\label{E0,N}
	\begin{aligned}
		&\left|
		\int_{\mathbb R^d}
		\xi_{\nu_0,N}\nabla\Phi_N\cdot
		\partial_i^N\nabla E_{0,\Phi}\,dz
		\right|\\
	\quad\le	&
		\left(
		\int_{\mathbb R^d}
		\frac{\xi_{\nu_0,N}}{\langle Z\rangle^\omega}
		|\nabla\Phi_N|^2\,dz
		\right)^{1/2}
		\left(
		\int_{\mathbb R^d}
		\xi_{\nu_0,N}\langle Z\rangle^\omega
		|\partial_i^N\nabla E_{0,\Phi}|^2\,dz
		\right)^{1/2}\\
	\quad\le	&
		\frac12\int_{\mathbb R^d}
		\frac{\xi_{\nu_0,N}}{\langle Z\rangle^\omega}
		|\nabla\Phi_N|^2\,dz+
		C\sum_{j=0}^{N}
		\int_{\mathbb R^d}
		\xi_{\nu_0+1,j}
		\left[
		\theta_P|\partial_i^j\bar\rho|^2
		+\frac{\rho_P^2}{(p-1)\theta_P}
		|\partial_i^j\bar\theta|^2
		\right]\,dz\\
		&
		+Ce^{-\delta_g\tau}.
	\end{aligned}
\end{equation}
Moreover, by \eqref{E0,N},
the local estimate \eqref{Z0 estimate},
and
\[
\xi_{\nu_0+1,j}
=\langle Z\rangle^{-2}\xi_{\nu_0,j},
\]
the pressure remainder contributes at most
\[
\begin{aligned}
	&\sum_{N=0}^{2k_b}\sum_{i=1}^{d}
	\left|
	\int \xi_{\nu_0,N}\nabla\Phi_N
	\cdot\partial_i^N\nabla E_{0,\Phi}
	\right|\\
	&\quad\lesssim
	Z_0^{-\min\{\omega,2\}}
	\sum_{N=0}^{2k_b}\sum_{i=1}^{d}
	\int\xi_{\nu_0,N}
	\left[
	2\theta_P|\bar\rho_N|^2
	+|\nabla\Phi_N|^2
	+\frac{\rho_P^2}{(p-1)\theta_P}
	|\bar\theta_N|^2
	\right]\\
	&\qquad+C(Z_0)e^{-\delta_g\tau}.
\end{aligned}
\]
Choosing $Z_0$ sufficiently large,
this term is absorbed by the damping.

\noindent\textit{Step 3. Initialization and lower bound
	on the bootstrap time.}
Fix
\begin{equation}\label{hat Za}
	\widehat Z_a=\frac{\widetilde Z_a+Z_2}{2}>Z_2.
\end{equation}
Since
\begin{equation*}
	H_2(Z)-\sigma(Z)>0
	\quad\text{for }Z>Z_2,
	\qquad
	\lim_{Z\to\infty}\bigl(H_2(Z)-\sigma(Z)\bigr)=1,
\end{equation*}
we have
\begin{equation*}
	\inf_{Z\ge\widehat Z_a}
	\bigl(H_2(Z)-\sigma(Z)\bigr)>0.
\end{equation*}
Choose $\omega_0>0$ sufficiently small so that
\begin{equation}\label{w0}
	\begin{gathered}
		H_2(Z)-\omega_0\ge\frac{\omega_0}{2}>0,
		\qquad Z\ge0,\\[2mm]
		\omega_0<
		\frac12\inf_{Z\ge\widehat Z_a}
		\bigl(H_2(Z)-\sigma(Z)\bigr).
	\end{gathered}
\end{equation}
Fix $Z_0>2\widetilde Z_a$ sufficiently large and set
\begin{equation}\label{Gamma}
	\Gamma=\frac1{\omega_0}
	\log\frac{Z_0}{2\widehat Z_a}.
\end{equation}
Finally, choose $\tau_0$ sufficiently large.
We prove
\[
\tau^*\ge\tau_0+\Gamma.
\]
Suppose, to the contrary, that
$\tau^*<\tau_0+\Gamma$.

By the decay estimate beyond the light cone from \eqref{Za estimate}
\[
\begin{aligned}
	&\|\bar\rho(\tau)\|_{H^{2k_b}(Z\le\widetilde Z_a)}
	+\|\bar\Psi(\tau)\|_{H^{2k_b+1}(Z\le\widetilde Z_a)}+
	\|\bar\theta(\tau)\|_{H^{2k_b}(Z\le\widetilde Z_a)}
	\lesssim e^{-\frac{\delta_g}{2}\tau},
	\qquad \tau_0\le\tau<\tau^*.
\end{aligned}
\]
For $\chi=\xi_{\nu_0,N}$ using \eqref{H1 ESTIMATE},
\eqref{point}, and
$\operatorname{supp}\zeta'\subset\{2Z^*\le Z\le3Z^*\}$,
we have
\[
\begin{aligned}
	&\left|
	\frac12\int
	\left[
	2\theta_P|\bar\rho_N|^2
	+|\nabla\Phi_N|^2
	+\frac{\rho_P^2}{(p-1)\theta_P}|\bar\theta_N|^2
	\right]
	(\partial_\tau\chi+H_2\Lambda\chi)
	\right|\\
	&+
	\left|
	\int(2\theta_P\bar\rho_N+\rho_P\bar\theta_N)
	\nabla\chi\cdot\nabla\Phi_N
	\right|\\
	\lesssim&
	\int\chi
	\left[
	2\theta_P|\bar\rho_N|^2
	+|\nabla\Phi_N|^2
	+\frac{\rho_P^2}{(p-1)\theta_P}|\bar\theta_N|^2
	\right]
	+e^{-\delta_g\tau}.
\end{aligned}
\]
Combined with \eqref{G weighted } and \eqref{E0,N}, we obtain the rough bound
\[
\begin{aligned}
	&\frac{d}{d\tau}\sum_{N=0}^{2k_b}\sum_{i=1}^{d}
	\int\xi_{\nu_0,N}
	\Bigg[
	2\theta_P|\bar\rho_N|^2
	+|\nabla\Phi_N|^2+\frac{\rho_P^2}{(p-1)\theta_P}
	|\bar\theta_N|^2
	\Bigg](\tau)\\
	\lesssim& \sum_{N=0}^{2k_b}\sum_{i=1}^{d}
	\int\xi_{\nu_0,N}
	\Bigg[
	2\theta_P|\bar\rho_N|^2
	+|\nabla\Phi_N|^2+\frac{\rho_P^2}{(p-1)\theta_P}
	|\bar\theta_N|^2
	\Bigg]+e^{-\delta_g\tau},
	\qquad \tau_0\le\tau<\tau^*.
\end{aligned}
\]
By the initial smallness condition,
\[
\sum_{N=0}^{2k_b}\sum_{i=1}^{d}
\int\xi_{\nu_0,N}
\Bigg[
2\theta_P|\bar\rho_N|^2
+|\nabla\Phi_N|^2+\frac{\rho_P^2}{(p-1)\theta_P}
|\bar\theta_N|^2
\Bigg](\tau_0)
\le C_0e^{-\delta_g\tau_0}.
\]
Define
\[
\begin{aligned}
	\mathcal E_{\mathrm{loc}}(\tau)
	:=\sum_{N=0}^{2k_b}\sum_{i=1}^{d}
	\int\xi_{\nu_0,N}
	\Bigg[
	2\theta_P|\bar\rho_N|^2
	+|\nabla\Phi_N|^2+\frac{\rho_P^2}{(p-1)\theta_P}
	|\bar\theta_N|^2
	\Bigg].
\end{aligned}
\]
Hence, Gronwall's inequality gives
\[
\begin{aligned}
	\mathcal E_{\mathrm{loc}}(\tau)
	&\le e^{C(\tau-\tau_0)}
	\mathcal E_{\mathrm{loc}}(\tau_0)+
	C\int_{\tau_0}^{\tau}
	e^{C(\tau-s)}e^{-\delta_gs}\,ds\\
	&\le C_0e^{C\Gamma}e^{-\delta_g\tau_0}
	\\
	&\lesssim e^{C\Gamma}e^{-\delta_g\tau_0}.
\end{aligned}
\]
Since $\tau-\tau_0<\Gamma$,
\[
\begin{aligned}
	e^{\frac{4\delta_g}{5}\tau}
	\mathcal E_{\mathrm{loc}}(\tau)
	&\lesssim
	e^{(C+\frac{4\delta_g}{5})\Gamma}
	e^{-\frac{\delta_g}{5}\tau_0}\le\frac12,
\end{aligned}
\]
provided $\tau_0=\tau_0(\Gamma)$
is sufficiently large.
Consequently, for $0\le N\le2k_b$ and
$1\ll\widehat Z\le Z^*$,
\[
\begin{aligned}
	\|(\bar\rho,\bar\Psi,\bar\theta)
	\|_{H^N(Z\le\widehat Z)}\lesssim
	\widehat Z^{C}
	\mathcal E_{\mathrm{loc}}(\tau)^{1/2}\lesssim
	\widehat Z^{C}e^{-\frac{2\delta_g}{5}\tau}\le
	\frac12\widehat Z^{C}
	e^{-\frac{3\delta_g}{8}\tau},
\end{aligned}
\]
where
\[
\frac25-\frac38=\frac1{40}>0.
\]

Thus the local Sobolev bootstrap is strictly
improved. Together with the previously improved
bounds and the finite-dimensional estimate,
the continuation argument contradicts the
maximality of $\tau^*$.
Therefore,
\[
\tau^*\ge\tau_0+\Gamma.
\]

\noindent
\textit{Step 4 Finite speed of propagation.}
Fix $\tau_f\in[\tau_0+\Gamma,\tau^*)$ and
$Z_0>Z_a$. We prove
\begin{equation}\label{Z0 estimate}
	\|\bar\rho\|_{H^{2k_b}(Z\leq Z_0/2)}^2
	+\|\nabla\bar\Psi\|_{H^{2k_b}(Z\leq Z_0/2)}^2
	+\|\bar\theta\|_{H^{2k_b}(Z\leq Z_0/2)}^2
	\leq Ce^{-\delta_g\tau}.
\end{equation}
Recall \eqref{hat Za},
\[
\frac{\widetilde Z_a}{\widehat Z_a}\le2.
\]
Choose a smooth radial cutoff $\zeta$ satisfying
\begin{equation}\label{zeta function}
	\zeta(s)=
	\begin{cases}
		1,&0\le s\le\widehat Z_a,\\
		0,&s\ge\widetilde Z_a,
	\end{cases}
	\qquad \zeta'\le0.
\end{equation}
Set
\[
\chi(\tau,Z)=\zeta\left(\frac{Z}{\nu(\tau)}\right),
\qquad
R(\tau)=\frac{Z_0}{2\widehat Z_a}
e^{-\omega_0(\tau_f-\tau)},
\]
with
\[
\Gamma=\frac1{\omega_0}
\log\frac{Z_0}{2\widehat Z_a},
\qquad
\tau_\Gamma=\tau_f-\Gamma,
\]
we have
\[
\tau_\Gamma\ge\tau_0,
\qquad
\R(\tau_\Gamma)=1,
\qquad
\operatorname{supp}\chi(\tau_\Gamma,\cdot)
\subset\{Z\le\widetilde Z_a\}.
\]
By the local decay estimate \eqref{Za estimate},
\begin{equation}\label{Initial data sobolev}
	\begin{aligned}
		&\sum_{N=0}^{2k_b}\sum_{i=1}^{d}
		\int\chi(\tau_\Gamma,Z)
		\left[
		2\theta_P|\bar\rho_N|^2
		+|\nabla\Phi_N|^2
		+\frac{\rho_P^2}{(p-1)\theta_P}
		|\bar\theta_N|^2
		\right](\tau_\Gamma)\\
		&\qquad\lesssim e^{-\delta_g\tau_\Gamma}.
	\end{aligned}
\end{equation}

\noindent\textit{Boundary terms.}
$w_0$ was chosen by \eqref{w0}, since
\[
\partial_\tau R=\omega_0 R,
\]
we obtain
\[
\partial_\tau\chi
=-\omega_0\Lambda\chi,
\qquad
\Lambda\chi
=\frac{Z}{R}
\zeta'\left(\frac{Z}{R}\right)\le0.
\]
The terms containing derivatives of $\chi$ are
\[
\begin{aligned}
	&\frac12\int
	\left[
	2\theta_P|\bar\rho_N|^2
	+|\nabla\Phi_N|^2
	+\frac{\rho_P^2}{(p-1)\theta_P}
	|\bar\theta_N|^2
	\right]
	(\partial_\tau\chi+H_2\Lambda\chi)\\
	&\quad+
	\int(2\theta_P\bar\rho_N+\rho_P\bar\theta_N)
	\nabla\chi\cdot\nabla\Phi_N\\
	&=
	\int\Bigg\{
	\frac{H_2-\omega_0}{2}
	\left[
	2\theta_P|\bar\rho_N|^2
	+|\nabla\Phi_N|^2
	+\frac{\rho_P^2}{(p-1)\theta_P}
	|\bar\theta_N|^2
	\right]\\
	&\qquad\qquad+
	\frac{2\theta_P\bar\rho_N+\rho_P\bar\theta_N}{Z}
	\partial_Z\Phi_N
	\Bigg\}\Lambda\chi.
\end{aligned}
\]
Set
\[
a=H_2-\omega_0>0.
\]
The radial quadratic form is
\[
\begin{aligned}
	Q_N={}&
	a\theta_P\bar\rho_N^2
	+\frac{a\rho_P^2}{2(p-1)\theta_P}
	\bar\theta_N^2
	+\frac a2|\partial_Z\Phi_N|^2\\
	&+\frac{2\theta_P}{Z}\bar\rho_N\partial_Z\Phi_N
	+\frac{\rho_P}{Z}\bar\theta_N\partial_Z\Phi_N.
\end{aligned}
\]
Its associated matrix is
\[
M=
\begin{pmatrix}
	a\theta_P & 0 & \dfrac{\theta_P}{Z}\\[2mm]
	0 & \dfrac{a\rho_P^2}{2(p-1)\theta_P}
	& \dfrac{\rho_P}{2Z}\\[2mm]
	\dfrac{\theta_P}{Z}
	& \dfrac{\rho_P}{2Z} & \dfrac a2
\end{pmatrix}.
\]
The leading principal minors satisfy
\[
a\theta_P>0,
\qquad
\frac{a^2\rho_P^2}{2(p-1)}>0.
\]
Moreover, for $\tau_\Gamma\le\tau\le\tau_f$,
\begin{equation*}
	\begin{aligned}
		R(\tau)&=e^{\omega_0(\tau-\tau_\Gamma)}\ge1,\\
		Z\in\operatorname{supp}\Lambda\chi
		&\Longrightarrow
		\widehat Z_a\le\frac{Z}{R(\tau)}
		\le\widetilde Z_a\\
		&\Longrightarrow
		Z\ge R(\tau)\widehat Z_a
		\ge\widehat Z_a>Z_2.
	\end{aligned}
\end{equation*}
By the choice of $\omega_0$,
\begin{equation*}
	a-\sigma
	=H_2-\sigma-\omega_0
	\ge\frac12(H_2-\sigma)>0,
	\qquad Z\in\operatorname{supp}\Lambda\chi.
\end{equation*}
Recalling $\sigma^2=(p+1)\theta_P/Z^2$, we obtain
\begin{equation*}
	\begin{aligned}
		\det M
		&=\frac{a\rho_P^2}{4(p-1)}
		\left[
		a^2-\frac{(p+1)\theta_P}{Z^2}
		\right]\\
		&=\frac{a\rho_P^2}{4(p-1)}
		(a-\sigma)(a+\sigma)>0,
		\qquad Z\in\operatorname{supp}\Lambda\chi.
	\end{aligned}
\end{equation*}
Thus $M$ is positive definite and $Q_N\ge0$
on $\operatorname{supp}\Lambda\chi$.

No radiality of $\Phi_N=\partial_i^N\Phi$ is needed,
since
\begin{equation*}
	|\nabla\Phi_N|^2-|\partial_Z\Phi_N|^2\ge0.
\end{equation*}
Using $\partial_\tau\chi=-\omega_0\Lambda\chi$
and $\Lambda\chi\le0$, we conclude that
\begin{equation*}
	\begin{aligned}
		&\frac12\int
		\left[
		2\theta_P|\bar\rho_N|^2
		+|\nabla\Phi_N|^2
		+\frac{\rho_P^2}{(p-1)\theta_P}
		|\bar\theta_N|^2
		\right]
		(\partial_\tau\chi+H_2\Lambda\chi)\\
		&\quad+
		\int
		(2\theta_P\bar\rho_N+\rho_P\bar\theta_N)
		\nabla\chi\cdot\nabla\Phi_N\\
		&=
		\int
		\left[
		Q_N+\frac a2
		\left(
		|\nabla\Phi_N|^2-|\partial_Z\Phi_N|^2
		\right)
		\right]\Lambda\chi\le0.
	\end{aligned}
\end{equation*}

\medskip
\noindent\textit{Nonlinear terms.}
For $\tau_\Gamma\le\tau\le\tau_f$,
\[
\begin{aligned}
	\operatorname{supp}\chi(\tau,\cdot)
	&\subset\{Z\le R(\tau)\widetilde Z_a\}\subset
	\left\{Z\le
	\frac{Z_0\widetilde Z_a}{2\widehat Z_a}
	\right\}
	\subset\{Z\le Z_0\}.
\end{aligned}
\]

\noindent\textit{Pressure remainder.}
Since $\chi=\zeta(Z/R(\tau))$ is radially
nonincreasing and supported in $Z\le Z_0$,
the formula for $E_{0,\Phi}$ gives
\[
\begin{aligned}
	|\partial_i^N\nabla E_{0,\Phi}(Z)|
	\lesssim_{Z_0}{}&
	|E_{0,\Phi}(R_0)|
	+\sum_{j=0}^{N}
	\left(
	|\partial_i^j\bar\rho(Z)|
	+|\partial_i^j\bar\theta(Z)|
	\right)\\
	&+\int_{R_0}^{Z}
	\left(|\bar\rho(s)|+|\bar\theta(s)|\right)\,ds,
	\qquad R_0\le Z\le Z_0.
\end{aligned}
\]
Since $R_0=\widetilde Z_a/2$, the explicit
formula for $E_{0,\Phi}$, Sobolev embedding,
and \eqref{local-hydrodynamic-decay}--%
\eqref{local-temperature-decay} give
\[
\begin{aligned}
	\|\nabla E_{0,\Phi}\|_{H^{2k_b}(Z\le R_0)}
	+|E_{0,\Phi}(R_0)|
	&\lesssim_{R_0}
	\|\bar\rho\|_{H^{2k_b}(Z\le\widetilde Z_a)}
	+\|\bar\theta\|_{H^{2k_b}(Z\le\widetilde Z_a)}\\
	&\lesssim e^{-\frac{\delta_g}{2}\tau}.
\end{aligned}
\]
Consequently, for $0\le N\le2k_b$,
\[
\int_{Z\le R_0}
|\partial_i^N\nabla E_{0,\Phi}|^2\,dz
+|E_{0,\Phi}(R_0)|^2
\lesssim e^{-\delta_g\tau}.
\]
Moreover, since $\chi(Z)\le\chi(s)$ for $s\le Z$,
\[
\begin{aligned}
	&\int_{R_0}^{Z_0}\chi(Z)
	\left|
	\int_{R_0}^{Z}
	\left(|\bar\rho(s)|+|\bar\theta(s)|\right)\,ds
	\right|^2 Z^{d-1}\,dZ\\
	&\quad\lesssim_{Z_0}
	\int_{R_0}^{Z_0}
	\chi(Z)\left(|\bar\rho(Z)|^2
	+|\bar\theta(Z)|^2\right)Z^{d-1}\,dZ.
\end{aligned}
\]
Consequently,
\[
\begin{aligned}
	&\int\chi|\partial_i^N\nabla E_{0,\Phi}|^2\,dz\\
	&\quad\lesssim_{Z_0}
	\sum_{j=0}^{N}\int\chi
	\left[
	\theta_P|\partial_i^j\bar\rho|^2
	+\frac{\rho_P^2}{(p-1)\theta_P}
	|\partial_i^j\bar\theta|^2
	\right]\,dz
	+Ce^{-\delta_g\tau}.
\end{aligned}
\]
Hence, by Cauchy--Schwarz,
\[
\begin{aligned}
	&\left|
	\int\chi\nabla\Phi_N\cdot
	\partial_i^N\nabla E_{0,\Phi}\,dz
	\right|\\
	&\quad\lesssim_{Z_0}
	\sum_{j=0}^{N}\int\chi
	\left[
	2\theta_P|\bar\rho_j|^2
	+|\nabla\Phi_j|^2
	+\frac{\rho_P^2}{(p-1)\theta_P}
	|\bar\theta_j|^2
	\right]\,dz
	+Ce^{-\delta_g\tau}.
\end{aligned}
\]
By the nonlinear estimates \eqref{G} on $Z\le Z_0$,
\[
\begin{aligned}
	&\sum_{N=0}^{2k_b}\sum_{i=1}^{d}
	\int\chi\Bigg[
	2\theta_P|\partial_i^NG_\rho|^2
	+|\nabla\partial_i^NG_\Phi^\theta|^2
	+\frac{\rho_P^2}{(p-1)\theta_P}
	|\partial_i^NG_\theta|^2
	\Bigg]\\
	&\qquad\lesssim
	\|G_\rho\|_{H^{2k_b}(Z\le Z_0)}^2
	+\|\nabla G_\Phi^\theta\|_{H^{2k_b+1}(Z\le Z_0)}^2+
	\|G_\theta\|_{H^{2k_b}(Z\le Z_0)}^2
	\lesssim e^{-\frac{4\delta_g}{3}\tau}.
\end{aligned}
\]

\medskip
\noindent\textit{Conclusion.}
Combined above estimates into \eqref{Energy sobolev}, we obtain
\[
\begin{aligned}
	&\frac{d}{d\tau}
	\left\{
	\sum_{N=0}^{2k_b}\sum_{i=1}^{d}
	\int\chi
	\left[
	2\theta_P|\bar\rho_N|^2
	+|\nabla\Phi_N|^2
	+\frac{\rho_P^2}{(p-1)\theta_P}
	|\bar\theta_N|^2
	\right]
	\right\}\\
	\quad\le&
	C(Z_0)\sum_{N=0}^{2k_b}\sum_{i=1}^{d}
	\int\chi
	\left[
	2\theta_P|\bar\rho_N|^2
	+|\nabla\Phi_N|^2
	+\frac{\rho_P^2}{(p-1)\theta_P}
	|\bar\theta_N|^2
	\right]
	+Ce^{-\frac{4\delta_g}{3}\tau}.
\end{aligned}
\]
Integrating over $[\tau_\Gamma,\tau_f]$ and using \eqref{Initial data sobolev} gives
\[
\begin{aligned}
	&\sum_{N=0}^{2k_b}\sum_{i=1}^{d}
	\int\chi(\tau_f,Z)
	\left[
	2\theta_P|\bar\rho_N|^2
	+|\nabla\Phi_N|^2
	+\frac{\rho_P^2}{(p-1)\theta_P}
	|\bar\theta_N|^2
	\right](\tau_f)\\
	\quad\lesssim&
	e^{C(Z_0)(\tau_f-\tau_\Gamma)}
	e^{-\delta_g\tau_\Gamma}+
	\int_{\tau_\Gamma}^{\tau_f}
	e^{C(Z_0)(\tau_f-s)}
	e^{-\frac{4\delta_g}{3}s}\,ds\\
	\quad\lesssim& C(Z_0)e^{-\delta_g\tau_f},
\end{aligned}
\]
where $\tau_f-\tau_\Gamma=\Gamma(Z_0)$.

Since
\[
\chi(\tau_f,Z)=1,
\qquad Z\le\frac{Z_0}{2},
\]
 Since \(Z_0\) is fixed, on the compact set \(Z \leq Z_0/2\),
\[
0 < c(Z_0) \leq \rho_P, \, \theta_P \leq C(Z_0).
\]
and
\[
\|\nabla \bar{\Psi}\|_{H^{2k_b}(Z \leq Z_0/2)} \lesssim_{Z_0} \|\nabla \Phi\|_{H^{2k_b}(Z \leq Z_0/2)} + \|\Phi\|_{H^{2k_b}(Z \leq Z_0/2)}.
\]
combined with \eqref{Initial data sobolev} yields
\[
\begin{aligned}
	&\|\bar\rho(\tau_f)\|_{H^{2k_b}(Z\le Z_0/2)}^2
	+\|\nabla\bar\Psi(\tau_f)\|_{H^{2k_b}(Z\le Z_0/2)}^2+
	\|\bar\theta(\tau_f)\|_{H^{2k_b}(Z\le Z_0/2)}^2
	\lesssim C(Z_0)e^{-\delta_g\tau_f}.
\end{aligned}
\]

Since $\tau_f\in[\tau_0+\Gamma,\tau^*)$
is arbitrary, \eqref{Z0 estimate} follows.

\noindent\textit{Step 4 Proof of the weighted bound.}
Set \(\chi = \xi_{\nu_0, N}\)
\noindent

\medskip
\noindent\textit{Terms $ Z\leq Z_0/2$.}
By \eqref{low sobolev boots}
\[
\|\bar{\rho}\|_{H^{m}(Z \leq \frac{Z_0}{2})} + \|\nabla \bar{\Psi}\|_{H^{m}(Z \leq \frac{Z_0}{2})}+\|\bar{\theta}\|_{H^{m}(Z \leq \frac{Z_0}{2})} \lesssim 1.
\]
Combining this with the finite-speed estimate
\eqref{Z0 estimate} and Sobolev interpolation gives
\[
\begin{aligned}
	\|(\bar\rho,\nabla\bar\Psi,\bar\theta)
	\|_{H^N( Z\le Z_0/2)}
	&\lesssim
	\|(\bar\rho,\nabla\bar\Psi,\bar\theta)\|_{H^m}^{N/m}
	\|(\bar\rho,\nabla\bar\Psi,\bar\theta)\|_{L^2}^{1-N/m}\\
	&\lesssim
	e^{-\frac{\delta_g}{2}(1-\frac Nm)\tau}
	\lesssim e^{-\frac{2\delta_g}{5}\tau},
	\qquad 0\le N\le2k_b,
\end{aligned}
\]
provided $m\gtrsim 10k_b$.

\noindent\textit{Linear term.}
Recalling the weight definition
\[
\xi_{\nu_0,N}
=
\frac{\zeta(Z/Z^*)}
{\langle Z\rangle^{d-2(r-1)+2(\nu_0-N)}},
\qquad Z^*=e^\tau,
\]
we compute, for some universal $\omega>0$
\[
\begin{aligned}
	\partial_\tau\xi_{\nu_0,N}
	+H_2\Lambda\xi_{\nu_0,N}
	&=(H_2-1)
	\frac{\Lambda\zeta(Z/Z^*)}
	{\langle Z\rangle^{d-2(r-1)+2(\nu_0-N)}}\\
	&\quad-
	\bigl[d-2(r-1)+2(\nu_0-N)\bigr]
	H_2\frac{Z^2}{\langle Z\rangle^2}\xi_{\nu_0,N}\\
	&=-\bigl[d-2(r-1)+2(\nu_0-N)\bigr]\xi_{\nu_0,N}\\
	&\quad+
	O\left(
	\frac{1}{
		\langle Z\rangle^{
			d-2(r-1)+2(\nu_0-N)+\omega}}
	\right),
\end{aligned}
\]
 On $2Z^*\leq Z\leq3Z^*$, using \eqref{point} imply
 \[
 \begin{aligned}
 	|\partial^N\bar\rho|\lesssim\frac{\rho_P}{\langle Z\rangle^N},\quad
 	|\nabla\partial^N\Phi|
 	\lesssim
 	\frac{\rho_P\sqrt{\theta_P}}{\langle Z\rangle^N},\quad
 	|\partial^N\bar\theta|
 	\lesssim\frac{\theta_P}{\langle Z\rangle^N}.
 \end{aligned}
 \]
 Consequently,
 \[
 \begin{aligned}
 	&\int_{2Z^*\le Z\le3Z^*}
 	\frac{
 		2\theta_P|\partial^N\bar\rho|^2
 		+|\nabla\partial^N\Phi|^2
 		+\dfrac{\rho_P^2}{(p-1)\theta_P}
 		|\partial^N\bar\theta|^2
 	}{
 		\langle Z\rangle^{
 			d-2(r-1)+2(\nu_0-N)+\omega}}\\
 	\quad\lesssim&
 	\int_{2Z^*\le Z\le3Z^*}
 	\frac{\rho_P^2\theta_P}
 	{\langle Z\rangle^{d-2(r-1)+2\nu_0+\omega}}\\
 	\quad\lesssim&
 	\int_{2Z^*}^{3Z^*}
 	Z^{-1-2\nu_0-\frac{4(r-1)}{p-1}-\omega}\,dZ\\
 	\quad\lesssim&
 	(Z^*)^{-\delta_g-\omega}
 	\lesssim e^{-\delta_g\tau},
 \end{aligned}
 \]
 where
 \[
 \theta_P=\rho_P^{p-1},
 \qquad
 2\left(\nu_0+\frac{2(r-1)}{p-1}\right)
 =\delta_g.
 \]
 Similarly, the remaining lower-order terms
 on $2Z^*\le Z\le3Z^*$ satisfy
 \[
 \begin{aligned}
 	&\int_{2Z^*\le Z\le3Z^*}
 	\xi_{\nu_0,N}
 	\left[
 	\sum_{j=0}^{N+1}
 	\frac{|\partial^j\Phi|^2}
 	{\langle Z\rangle^{2(N+1-j)+2\omega}}
 	+\sum_{j=0}^{N}
 	\frac{2\theta_P|\partial^j\bar\rho|^2}
 	{\langle Z\rangle^{2(N-j)+2\omega}}
 	+\sum_{j=0}^{N}
 	\frac{\rho_P^2|\partial^j\bar\theta|^2}
 	{(p-1)\theta_P
 		\langle Z\rangle^{2(N-j)+2\omega}}
 	\right]\\
 	\lesssim& e^{-\delta_g\tau}.
 \end{aligned}
 \]

\medskip
\noindent\textit{Conclusion.}
Inserting the preceding estimates into \eqref{Energy sobolev} yields
\[
\begin{aligned}
	&\frac12\frac{d}{d\tau}
	\int\xi_{\nu_0,N}
	\Bigg[
	2\theta_P\bar\rho_N^2
	+|\nabla\Phi_N|^2
	+\frac{\rho_P^2}{(p-1)\theta_P}\bar\theta_N^2
	\Bigg]
	\\
	=&
	-\left[\nu_0+\frac{2(r-1)}{p-1}\right]
	\int\xi_{\nu_0,N}
	\Bigg[
	2\theta_P\bar\rho_N^2
	+|\nabla\Phi_N|^2
	+\frac{\rho_P^2}{(p-1)\theta_P}\bar\theta_N^2
	\Bigg]
	\\
	&+
	O\Bigg(
	\int_{\frac{Z_0}{2}\leq Z\leq2Z^*}\xi_{\nu_0,N}
	\Bigg[
	\sum_{j=0}^{N+1}\frac{|\partial_Z^j\Phi|^2}{\langle Z\rangle^{2(N+1-j)+2\omega}}
	+\sum_{j=0}^{N}\frac{2\theta_P|\partial_Z^j\bar\rho|^2}{\langle Z\rangle^{2(N-j)+2\omega}}
	\\
	&\hspace{44mm}
	+\sum_{j=0}^{N}
	\frac{\rho_P^2}{(p-1)\theta_P}
	\frac{|\partial_Z^j\bar\theta|^2}{\langle Z\rangle^{2(N-j)+2\omega}}
	\Bigg]
	+e^{-\frac{4\delta_g}{5}\tau}
	\Bigg)
	\\
	&+
	O\left(
	\int\xi_{\nu_0,N}|\nabla\Phi_N|\,|\nabla\partial_i^NG_\Phi^\theta|
	+\int 2\theta_P\xi_{\nu_0,N}|\bar\rho_N|\,|\partial_i^NG_\rho|
	+\int\frac{\rho_P^2}{(p-1)\theta_P}\xi_{\nu_0,N}
	|\bar\theta_N|\,|\partial_i^NG_\theta|
	\right).
\end{aligned}
\]
Summing over $0\le N\le2k_b$,
\[
\begin{aligned}
	&\frac{1}{2} \frac{d}{d\tau} \left\{ \sum_{N=0}^{2k_b} \int \xi_{\nu_0, N} \left[ 2\theta_P \bar{\rho}_N^2 + |\nabla \Phi_N|^2 + \frac{\rho_P^2}{(p-1)\theta_P} \bar{\theta}_N^2 \right] \right\}\\
	=& -\left[ \nu_0 + \frac{2(r-1)}{p-1} \right] \sum_{N=0}^{2k_b} \int \xi_{\nu_0, N} \left[ 2\theta_P \bar{\rho}_N^2 + |\nabla \Phi_N|^2 + \frac{\rho_P^2}{(p-1)\theta_P} \bar{\theta}_N^2 \right] \\
	& + O\Bigg( e^{-\frac{4\delta_g}{5}\tau} + \sum_{N=0}^{2k_b} \int_{\frac{Z_0}{2}\leq Z\leq2Z^*} \xi_{\nu_0+\omega, N} \left[ 2\theta_P \bar{\rho}_N^2 + |\nabla \Phi_N|^2 + \frac{\rho_P^2}{(p-1)\theta_P} \bar{\theta}_N^2 \right] \Bigg) \\
	& + \sum_{N=0}^{2k_b} O\Bigg( \int \xi_{\nu_0, N} |\nabla \Phi_N| |\nabla \partial_i^N G_\Phi| + \int \xi_{\nu_0, N} \theta_P |\bar{\rho}_N| |\partial_i^N G_\rho| + \int \xi_{\nu_0, N} \frac{\rho_P^2}{(p-1)\theta_P} |\bar{\theta}_N| |\partial_i^N G_\theta| \Bigg).
\end{aligned}
\]
Since for $Z\ge Z_0/2$,
\[
\begin{aligned}
	\xi_{\nu_0+\omega,N}
	&=\langle Z\rangle^{-2\omega}\xi_{\nu_0,N}
	\lesssim Z_0^{-2\omega}\xi_{\nu_0,N}.
\end{aligned}
\]
Applying Young's inequality together
with the nonlinear estimates \eqref{G weighted } gives
\[
\begin{aligned}
	&\frac12\frac{d}{d\tau}
	\Bigg\{
	\sum_{N=0}^{2k_b}\int\xi_{\nu_0,N}
	\Bigg[
	2\theta_P\bar\rho_N^2
	+|\nabla\Phi_N|^2
	+\frac{\rho_P^2}{(p-1)\theta_P}\bar\theta_N^2
	\Bigg]
	\Bigg\}
	\\
	=&
	-\left[
	\nu_0+\frac{2(r-1)}{p-1}+O\!\left(\frac1{Z_0^\omega}\right)
	\right]
	\sum_{N=0}^{2k_b}\int\xi_{\nu_0,N}
	\Bigg[
	2\theta_P\bar\rho_N^2
	+|\nabla\Phi_N|^2
	+\frac{\rho_P^2}{(p-1)\theta_P}\bar\theta_N^2
	\Bigg]
	\\
	&+
	O\Bigg(
	e^{-\frac{4\delta_g}{5}\tau}
	+\sum_{N=0}^{2k_b}\sum_{i=1}^{d}
	\int\xi_{\nu_0,N}
	\Bigg[
	|\nabla\partial_i^NG_\Phi^\theta|^2
	+2\theta_P|\partial_i^NG_\rho|^2
	+\frac{\rho_P^2}{(p-1)\theta_P}|\partial_i^NG_\theta|^2
	\Bigg]
	\Bigg)
		\\
	=&
	-\left[
	\nu_0+\frac{2(r-1)}{p-1}+O\!\left(\frac1{Z_0^\omega}\right)
	\right]
	\sum_{N=0}^{2k_b}\int\xi_{\nu_0,N}
	\Bigg[
	2\theta_P\bar\rho_N^2
	+|\nabla\Phi_N|^2
	+\frac{\rho_P^2}{(p-1)\theta_P}\bar\theta_N^2
	\Bigg]
	+
	O\Bigg(
	e^{-\frac{4\delta_g}{5}\tau}
	\Bigg).
\end{aligned}
\]
Hence, using the source estimate above and choosing $Z_0$ sufficiently large and $2\left(\nu_0+\frac{2(r-1)}{p-1}\right)=\delta_g$,
we get
\begin{equation*}
	\begin{aligned}
		&\frac{d}{d\tau}
		\Bigg\{
		\sum_{N=0}^{2k_b}\int\xi_{\nu_0,N}
		\Bigg[
		2\theta_P\bar\rho_N^2
		+|\nabla\Phi_N|^2
		+\frac{\rho_P^2}{(p-1)\theta_P}\bar\theta_N^2
		\Bigg]
		\Bigg\}\\
		\leq&
		-\frac9{10}\delta_g
		\sum_{N=0}^{2k_b}\int\xi_{\nu_0,N}
		\Bigg[
		2\theta_P\bar\rho_N^2
		+|\nabla\Phi_N|^2
		+\frac{\rho_P^2}{(p-1)\theta_P}\bar\theta_N^2
		\Bigg]
	+Ce^{-\frac{4\delta_g}{5}\tau}.
	\end{aligned}
\end{equation*}
Integrating in time and using \eqref{low Sobolev norms initial} yields the non-isentropic weighted Sobolev estimate
\[
\sum_{N=0}^{2k_b}\int\xi_{\nu_0,N}
\Bigg[
2\theta_P\bar\rho_N^2
+|\nabla\Phi_N|^2
+\frac{\rho_P^2}{(p-1)\theta_P}\bar\theta_N^2
\Bigg]
\lesssim e^{-\frac{4\delta_g}{5}\tau}.
\] $\square$
\subsection{Closing the bootstrap and proof of the main theorem}

\begin{proof}[Proof of Theorem~1.1]
	The preceding estimates strictly improve all bootstrap bounds
	except the unstable-mode bound. Recall that
\begin{equation*}
	\begin{aligned}
		\partial_\tau Y &= \mathcal{M}_h Y + G, \\
		\|G(\tau)\|_{\mathbb{H}_{2k_b}} &\lesssim e^{-\frac{2\delta_g}{3}\tau}, \qquad \tau \in [\tau_0, \tau^*).
	\end{aligned}
\end{equation*}
By the Brouwer exit-time argument
\cite[Lemma~3.5]{MRRSNLS},
the strict outward crossing at the exit boundary
ensures that one can choose $PY(\tau_0)\in V$
such that
\begin{equation*}
	\left\|e^{-\tau N}PY(\tau)\right\|_{\mathcal H_{2k_b}}
	<e^{-\frac{19\delta_g}{30}\tau},
	\qquad \tau\in[\tau_0,\tau^*).
\end{equation*}
Consequently,
\begin{equation*}
	\begin{aligned}
		\|PY(\tau)\|_{\mathcal H_{2k_b}}
		&\lesssim (1+\tau)^{J-1}
		e^{-\frac{19\delta_g}{30}\tau}\\
		&\le e^{-\frac{3\delta_g}{5}\tau}
		\le e^{-\frac{\delta_g}{2}\tau},
	\end{aligned}
\end{equation*}
where $N^J=0$ and $\tau_0$ is sufficiently large.

Thus the unstable component cannot exit
the strong bootstrap regime, while all
remaining bootstrap bounds are strictly
improved. The continuation criterion yields
\begin{equation*}
	\tau^*=+\infty,
	\qquad
	\tau\to+\infty\iff t\uparrow T.
\end{equation*}
By \eqref{point}, the damped-profile estimates,
and $Z^*=e^\tau$, for $Z_0\ge1$,
\[
\begin{aligned}
	\|\rho_T(\tau)\|_{L^\infty(Z\ge Z_0)}
	&\lesssim
	\langle Z_0\rangle^{-\frac{2(r-1)}{p-1}},\\
	\|\theta_T(\tau)\|_{L^\infty(Z\ge Z_0)}
	&\lesssim
	\langle Z_0\rangle^{-2(r-1)},\\
	\|u_T(\tau)\|_{L^\infty(Z\ge Z_0)}
	&\lesssim
	\langle Z_0\rangle^{-(r-1)}
	+e^{-(r-1)\tau}.
\end{aligned}
\]
Hence,
\[
\lim_{Z_0\to\infty}
\limsup_{\tau\to\infty}
\|(\rho_T,u_T,\theta_T)(\tau)\|_
{L^\infty(Z\ge Z_0)}
=0.
\]
Combining this with the local Sobolev convergence,
we obtain
\[
\begin{aligned}
	\|\rho_T(\tau)\|_{L^\infty}
	&\longrightarrow\|\rho_P\|_{L^\infty},\\
	\|u_T(\tau)\|_{L^\infty}
	&\longrightarrow\|u_P\|_{L^\infty},\\
	\|\theta_T(\tau)\|_{L^\infty}
	&\longrightarrow\|\theta_P\|_{L^\infty},
	\qquad \tau\to+\infty.
\end{aligned}
\]
Returning to the original variables yields
\eqref{th blow up rate }.
This completes the proof.
%
\end{proof}

\section*{Acknowledgements}

\begin{sloppypar}
This work was supported in part by the National Nature Science Foundation of China (Grant No. 12371204 and No. 12526408), Guangdong Basic and Applied Basic Research
Foundation (Grant No. 2026A1515010778), and Guangdong Provincial Key Laboratory of Applied Mathematics and Artificial Intelligence (Grant No. 2026B1212020015).
\end{sloppypar}

\section*{Declaration of competing interest}

The authors declare that they have no known competing financial interests or personal relationships that could have appeared to influence the work reported in this paper.

\section*{Data Availability Statement}

No data were used for the research described in this article.


\end{document}